\documentclass[11pt,a4paper]{article}
\usepackage[T1]{fontenc}
\usepackage{lmodern}
\usepackage[margin=25mm]{geometry}
\usepackage{microtype}
\usepackage{amsmath,amssymb}
\usepackage{booktabs,longtable,array,calc}
\usepackage{needspace}

\newenvironment{caseenglish}{%
  \begin{list}{}{%
    \setlength{\leftmargin}{1.4em}%
    \setlength{\rightmargin}{0pt}%
    \setlength{\listparindent}{0pt}%
    \setlength{\parsep}{.35em}%
    \setlength{\topsep}{.30em}%
    \setlength{\partopsep}{0pt}%
  }%
  \item\itshape
}{\end{list}}
\usepackage[numbers,sort&compress]{natbib}
\usepackage{xurl,float}
\usepackage{hyperref}
\usepackage{bookmark}
\hypersetup{hidelinks,pdftitle={Readability of Mathematics Papers Written with AI Assistance},
  pdfauthor={Masahito Hayashi},pdfsubject={Readability of mathematics manuscripts and the ReadabilityKit revision method}}
\title{Readability of Mathematics Papers Written with AI Assistance\\
\large An Analysis of Obstacles to Understanding and a Revision Method Using ReadabilityKit}
\author{Masahito Hayashi\\[0.5em]
  {\small School of Data Science, The Chinese University of Hong Kong, Shenzhen,}\\
  {\small Longgang District, Shenzhen, 518172, China}\\
  {\small International Quantum Academy, Futian District, Shenzhen 518048, China}\\
  {\small Graduate School of Mathematics, Nagoya University, Nagoya, 464-8602, Japan}
}
\date{}

\usepackage{xcolor}
\usepackage{etoolbox}
\providecommand{\tightlist}{\setlength{\itemsep}{0pt}\setlength{\parskip}{0pt}}

\newcounter{bookcase}
\newcommand{\casecaptionprefix}{Case~}
\def\caseprefixfor#1#2\relax{\ifx A#1Appendix~\fi Case~}
\DeclareRobustCommand{\caseref}[1]{%
  \hyperref[#1]{\begingroup
    \edef\casenumber{\getrefnumber{#1}}%
    \expandafter\caseprefixfor\casenumber\relax\ref*{#1}%
  \endgroup}}
\newcommand{\startappendixcases}{%
  \setcounter{bookcase}{0}%
  \renewcommand{\thebookcase}{A\arabic{bookcase}}%
  \renewcommand{\theHbookcase}{appendix.\arabic{bookcase}}%
  \renewcommand{\casecaptionprefix}{Appendix Case~}}
\DeclareRobustCommand{\passageref}[1]{\hyperlink{passage:#1}{Passage~#1}}
\newcommand{\caseexcerpt}[1]{%
  \par\addvspace{.35\baselineskip}%
  \Needspace{4\baselineskip}%
  \noindent\hypertarget{passage:#1}{}{\small Passage~(#1)}\par\nobreak\smallskip
}
\newcommand{\caseheading}[2][]{%
  \par\addvspace{.45\baselineskip}%
  \Needspace{4\baselineskip}%
  \noindent\textbf{#2\ifstrempty{#1}{}{\quad\hypertarget{passage:#1}{}(#1)}}\par\nobreak\smallskip
}
\newenvironment{bookcase}[2][]{%
  \par\addvspace{.55\baselineskip}%
  \Needspace{5\baselineskip}%
  \refstepcounter{bookcase}%
  \noindent\textcolor{black!60}{\rule{\linewidth}{.45pt}}\par\nobreak
  \noindent\textbf{\casecaptionprefix\thebookcase\quad #2}\par\nobreak\smallskip
}{%
  \par\smallskip\noindent\textcolor{black!60}{\rule{\linewidth}{.45pt}}%
  \par\addvspace{.4\baselineskip}%
}

\newcommand{\caseenglishfont}{\normalfont}
\newenvironment{casecontinuation}[2][]{%
  \par\addvspace{.55\baselineskip}%
  \Needspace{5\baselineskip}%
  \noindent\textcolor{black!60}{\rule{\linewidth}{.45pt}}\par\nobreak
  \noindent\textbf{\caseref{#2} (continued)\ifstrempty{#1}{}{\quad #1}}\par\nobreak\smallskip
}{%
  \par\smallskip\noindent\textcolor{black!60}{\rule{\linewidth}{.45pt}}%
  \par\addvspace{.4\baselineskip}%
}

\usepackage{tikz}
\usetikzlibrary{arrows.meta}

\AtBeginDocument{\lefthyphenmin=2\relax\righthyphenmin=3\relax}

\newcommand{\appendixcaseref}[2]{%
  \ifcsname r@#1\endcsname\caseref{#1}\else Appendix Case~#2\fi
}

\newcommand{\appendixref}[2]{%
  \ifcsname r@#1\endcsname\hyperref[#1]{Appendix~#2}\else Appendix~#2\fi
}

\newcommand{\appendixpassageref}[2]{%
  \ifcsname r@#1\endcsname\passageref{#2}\else Passage~#2\fi}

\newcommand{\sectionlink}[2]{%
  \ifcsname r@#1\endcsname\hyperref[#1]{Section~#2}\else Section~#2\fi}

\begin{document}
\maketitle

\setcounter{tocdepth}{2}
\tableofcontents

\phantomsection\label{ux8981ux65e8}\addcontentsline{toc}{section}{Abstract}
\begin{abstract}
In mathematics manuscripts written with the help of AI, readers may have difficulty telling what a term refers to, which object a condition applies to, or how statements that are clear on their own fit together. We propose a method that records where readers encounter these obstacles and what they cannot determine, then checks the revised text and its mathematical justification to see whether the obstacles have been resolved.

We formulate two working hypotheses about how obstacles to understanding arise and why AI may miss them during an audit. First, AI may handle several conditions and relationships together during mathematical reasoning. This grouping may carry over into the manuscript as short expressions that convey several pieces of information. Second, AI auditing a manuscript may supply an unstated explanation from context and thereby overlook an omission that matters to readers.

With these hypotheses in mind, we introduce ten perspectives for characterizing obstacles to understanding. We use this framework in a method for improving readability in three stages: Audit, Plan, and Revise. In Audit, the AI locates obstacles and records what readers cannot determine at each point, together with the grounds for that judgment. In Plan, it uses the relevant perspectives to characterize each issue and decides what to change, where, and how. In Revise, it uses the plan and relevant examples to revise the manuscript, then checks whether readers can follow the explanations they need and whether the original mathematical assumptions and claims are preserved.

To help the AI miss fewer obstacles during Audit, we examined a practice procedure it can use before auditing a manuscript. ReadabilityKit brings together the instructions for each stage, explanations of the ten perspectives, examples to guide revision, and the practice materials.
\end{abstract}

\section{Introduction}\label{sec:introduction}

Artificial intelligence (AI) is now used to explore mathematical problems and construct proofs as well as to polish the English of mathematics papers. A researcher may pose a problem, have AI devise the necessary lemmas or proofs, and evaluate the results before incorporating them into the paper. AI may also add a new explanation or proof to a paper originally written by a human author. In such work, the author and reader do not necessarily share the reasoning that led to the proof. Existing research examines the relationship between mathematical reasoning and proofs expressed in language~\citep{MeadowsFreitas2023MLP,WeberMejiaRamos2011ProofReading}. We know less about how readers understand manuscripts that AI writes after developing a mathematical argument.

Assessing readability raises a question distinct from checking mathematical correctness. Formal proof checking and checking the assumptions and conclusions of theorems are essential. Even when the equations are correct and the lemmas yield the required conclusions, readers may still be unable to tell why an object was introduced, which conditions the argument at hand requires, or what each stage of the proof accomplishes. Mathematics papers need not spell out every inference, and they can draw on facts their intended specialists already know. A readability problem arises when, in addition to doing the work needed to understand the mathematics, \emph{readers have to reconstruct explanations absent from the manuscript}.

While using AI in his field of quantum information, the author encountered this difficulty in turning arguments into research papers. Quantum information research uses sophisticated mathematics to establish rigorously what is possible in an information-processing task. To communicate a result, the author needs to explain the proof in natural language and make clear why the task is posed, what is given, which operations are allowed, and what the conclusion tells us about the task. Even when AI constructs the argument, gaps in these explanations leave authors and readers to work out the aim of the argument and the meaning of the result from the formulas and surrounding text. This study began with the question of whether AI could also help audit manuscripts and revise their explanations, reducing the work involved in reconstructing what the text leaves implicit.

When AI-generated mathematical results are made public, one challenge is to present proofs so that specialists can read them and use the arguments to address other problems. In October 2026, for example, OpenAI released mathematical manuscripts generated by an internal model and announced plans to improve the mathematical explanations and the way the results are presented~\citep{OpenAI2026MathRelease}. The Advisory Group on Mathematics and Artificial Intelligence, whose advice OpenAI drew on for the release, also recommends presenting theorems and proofs clearly and following the conventions of mathematical papers~\citep{AGMAI2026ResponsibleRelease}. Making such manuscripts readable requires examining the overall organization of the paper and the course of its proofs, as well as the explanations readers need at particular points.

When authors supply an argument and ask AI to write it up, they know the original reasoning. Some explanations readers need may still be absent from the manuscript. When AI develops a solution or works out a difficult subproblem, authors themselves may not know how the solution was found. They may then need to examine the finished manuscript to determine why an object was introduced and which conclusion it helps establish.

In such manuscripts, authors and readers may have to supply unstated explanations to follow the argument. We therefore also use AI to read the manuscript, identify where readers cannot determine what they need to know, and reorganize the explanations so readers can follow the argument.

This paper asks whether AI can find obstacles to understanding on a first reading without the author pointing out the passages in advance, and whether it can use its recorded findings to supply the explanations readers need in the text.

To address these questions, we formulate two working hypotheses based on our experience of writing and auditing mathematics manuscripts with AI. First, conditions and relationships that AI handles together while reasoning may appear in the manuscript as short expressions that convey several pieces of information. For example, to understand the sentence “This estimate allows us to pass to the limit,” readers need to know what quantity is bounded, how it is bounded, and why that bound justifies passing to the limit. Second, when AI supplies an omitted calculation on its own while auditing a manuscript, it may assume that readers can follow the same step and overlook the missing explanation. During Audit, we check whether readers can follow the step using the text, references they can consult, and standard knowledge in the field.

The first hypothesis motivates asking what information a compressed expression leaves out for readers. The second motivates checking which explanations readers can trace in the manuscript when the AI has supplied some of the reasoning itself. To characterize the obstacles we examine, we organized problems from manuscript audits and revisions into ten perspectives, according to what readers need to establish. For example, readers may have difficulty following a step between two formulas because they cannot tell what a symbol means or because they cannot see what justifies the transformation. These difficulties call for different explanations. The ten perspectives examine what readers can learn from the manuscript about the meaning of the objects, the grounds for inferences, the scope of assumptions, and the order and placement of explanations. Our method uses this framework to improve readability in three stages.

In \textbf{Audit}, AI locates obstacles to understanding and records what readers cannot determine at each point, together with the evidence for that judgment. In \textbf{Plan}, it uses the relevant perspectives to identify what information readers need and decides what to change, where, and how. In \textbf{Revise}, it uses the plan and relevant examples to rewrite the prose and formulas, then checks whether readers can follow the explanations they need and whether the original mathematical claims and assumptions are preserved. To enable AI to carry out these three stages, ReadabilityKit provides instructions for each stage, descriptions of the ten perspectives, and examples to guide revision.

ReadabilityKit is a natural language system that states the purpose of each stage and the criteria for judgment in natural language. AI applies those criteria in the context of the manuscript. Section~8 explains how the shared criteria are established, which judgments are made at each stage, and how pre-audit practice with concrete examples supports those judgments.

Finding a proof that reaches the same conclusion more directly and deciding how to explain an existing argument to readers are distinct tasks. When the proof itself needs reconsideration, we first use a relatively concise prompt to explore the mathematics. We check that the original assumptions and conclusions are preserved and that the argument still establishes any intermediate results used later. Once we have chosen the argument, we consider what order will make the purpose of the proof clear and where to put the explanations so readers can determine what the notation means and what justifies the formulas~\citep{GopenSwan1990Science}.

The criteria for identifying obstacles to understanding and the method for revising manuscripts are explained without assuming expertise in any particular branch of mathematics. Where we show how research manuscripts were actually audited or revised, however, we draw on cases from quantum information, the author's field. These cases appear in some of the trials in Section~9, in the structural revision in Section~10, and in the related appendices. We explain the setting and terminology of the original manuscript to the extent needed for readers to see what was hard to understand and what the revision made clearer.

\phantomsection\label{sec:principle-contribution}
Section~2 gives criteria for identifying obstacles to understanding and explains the two working hypotheses in detail. Section~3 discusses related work. Section~4 presents the ten perspectives for characterizing obstacles to understanding. Section~5 distinguishes mathematical structure from discourse structure and considers how explanations can be reordered or moved. Section~6 explains why Audit, Plan, and Revise are separate and describes the roles of Audit and Plan. Section~7 shows how to use the ten perspectives and examples to revise the text and check both the explanations and the mathematics. Section~8 describes the design and use of ReadabilityKit. Section~9 draws on trials conducted during the development of the ten perspectives to examine how AI finds obstacles and how it addresses them after being told where they are. Section~10 traces a structural revision of a publicly available paper on quantum channels using the drafts before and after revision and the saved work records. Section~11 describes the methods of the external comparison and the evaluation of the final drafts. Appendix~A contains examples, Appendix~B gives detailed derivations, and Appendix~C provides an index of the examples and materials. Appendix~D describes checks of how the kit carries out requests and how the AI decides whether a passage needs revision.

\section{Basic Principles for Analyzing Obstacles to Understanding}\label{sec:principles}
\label{ux554fux984cux8a2dux5b9aux3068ux57faux672cux539fux7406}

\subsection{How to Identify Obstacles to Understanding}\label{sec:principles-scope}\label{sec:principle-reader}

When auditing a manuscript, how much explanation is enough? In a mathematics paper, readers may be able to see what justifies a calculation even when some steps are omitted. Conversely, even with a reference to a lemma, readers may lose track of the argument if they cannot tell what the lemma is being applied to. Identifying an obstacle to understanding requires considering what readers already know and what they need to learn from the manuscript itself.

We audit mathematics manuscripts written with the aid of AI. This includes manuscripts written entirely by AI and manuscripts written by humans to which AI has added explanations or proofs. Here, readers are the intended readers of the manuscript being assessed. The manuscript need not explain theorems or methods of calculation that these readers can be expected to know.

During an audit, we check whether readers can tell, at the point where they need to, what a term or formula refers to, under what conditions a claim holds, and what justifies the next conclusion. Readers can draw on the text up to that point and on references they can follow from there. A reference may point to an earlier or later part of the manuscript. If readers can find the information they need there and see how it applies to the argument at hand, the explanation need not be repeated at the point of use.

For example, suppose a proof says, “Applying Lemma 2 gives this upper bound.” This sentence is sufficient if the preceding text establishes what the lemma is applied to and why its hypotheses hold. If there are several possible objects and the manuscript gives readers no way to tell which one is meant, reading Lemma 2 does not let them follow the derivation of the bound. The author and AI may have established the object in a conversation while preparing the manuscript. Readers have no access to that information if it is absent from the manuscript and its references. The intended application may be mathematically correct. The obstacle to understanding is that readers cannot trace that application.

Obstacles of this kind can also arise in passages written by humans. We now focus on cases in which AI helps write and audit a manuscript. The following two working hypotheses address why necessary information can be hard to recover from AI-written text and why the AI performing the audit can miss that difficulty.

\subsection{First Working Hypothesis: Compression in Mathematical Reasoning and Generated Prose}\label{sec:principle-first}

A mathematics manuscript can avoid repeating explanations by using short phrases to refer to objects or assumptions already introduced. Combining such phrases can also make an argument that draws on several assumptions more concise. We call this \textbf{compression in prose}. Short phrases stand for objects or assumptions, and the reasoning that uses them is also expressed briefly. Whether readers can follow the compressed argument depends on whether the surrounding text and references let them determine what the phrases mean and what justifies the inference.

\Needspace{7\baselineskip}
To see what information can be packed into one sentence, consider an example in which two methods compute the same result. Each method takes a continuous function on \([0,1]\) as input and returns a real number. Suppose that the manuscript gives the following sentence at the point where it shows that the methods agree on every input.

\begin{caseenglish}
Agreement on the test class extends to all continuous inputs by the uniform stability bound.
\end{caseenglish}

If the class of piecewise-linear functions and the uniform stability bound have already been introduced, this sentence may suffice for readers familiar with interpolation. Without that information, readers cannot determine which functions the two methods agree on initially or which bound justifies the conclusion. Here is the same argument with the assumptions and reasoning given in order.

\begin{caseenglish}
The two methods give the same result for every piecewise-linear function on \([0,1]\). For either method, the absolute difference between its outputs for any two input functions is at most a fixed constant times the maximum absolute difference between the input functions on \([0,1]\).

Let \(f\) be any continuous function on \([0,1]\). To approximate \(f\), choose equally spaced points in the interval, including both endpoints, and join consecutive points on the graph of \(f\) by straight line segments. Since \(f\) is uniformly continuous, its values within each grid interval are arbitrarily close to one another when the spacing is sufficiently small. Each line segment stays between the two endpoint values, so the maximum error of the approximation tends to zero as the spacing tends to zero.

The two methods give the same result for each of these approximations. The bound in the first paragraph implies that, for each method, the result for the approximation tends to the result for \(f\). Since the results agree for every approximation, their limits agree. Thus the two methods give the same result for \(f\).
\end{caseenglish}

The table shows how the phrases in the first sentence correspond to passages in the expanded argument.

\begin{longtable}{@{}>{\raggedright\arraybackslash}p{.24\linewidth}>{\raggedright\arraybackslash}p{\dimexpr.76\linewidth-2\tabcolsep\relax}@{}}
\toprule
Phrase in the short sentence & Corresponding passage in the expanded argument \\
\midrule
\endhead
\bottomrule
\endlastfoot
\emph{Agreement on the test class} &
The first sentence of paragraph~1. The \emph{test class} consists of piecewise-linear functions. \emph{Agreement} means that for each of these functions the two methods return the same value. \\
\emph{extends} &
From “To approximate \(f\), \ldots” in paragraph~2 to “their limits agree” in paragraph~3. This one word covers the use of piecewise-linear approximations and the passage to the limit in the equalities for those approximations. \\
\emph{to all continuous inputs} &
The opening of paragraph~2, “Let \(f\) be any continuous function \ldots”, and the conclusion at the end of paragraph~3. Since \(f\) was arbitrary, the conclusion holds for all continuous functions. \\
\emph{by the uniform stability bound} &
The second sentence of paragraph~1 states the bound. Paragraph~3 shows how to use it in the sentence beginning “The bound in the first paragraph implies \ldots”. The bound ensures that the error in the output of each method tends to zero as the input approximation error tends to zero. \\
\end{longtable}

The sentence compresses different kinds of information. For example, the single word \emph{extends} stands for a derivation that approximates an arbitrary continuous function by piecewise-linear functions and uses the uniform stability bound to pass from agreement on the approximations to agreement in the limit. The phrase \emph{the test class}, by contrast, refers briefly to a collection of functions. If readers cannot tell from the surrounding explanation that this is the class of piecewise-linear functions, they cannot identify the functions on which the argument initially establishes agreement.

To characterize an obstacle caused by compression, we need to specify which information has been left out and what readers consequently cannot determine. In this example, readers may be unable to identify the class of functions from which the argument starts. Even if they know the class, they may be unable to follow the derivation that takes them from agreement on that class to the conclusion. The first difficulty calls for identifying the class of functions. The second calls for explaining the reasoning that connects the approximations to the limit. If both difficulties occur in the same sentence, characterizing each one clarifies what the revision needs to supply.

Our interest in compression arose from the author's experience of preparing mathematics manuscripts with AI. When asked to find a solution and write it up, AI sometimes packed several relationships into short phrases. When the author specified what readers needed to understand and asked AI to reconstruct the explanation in the resulting draft, AI produced a passage that explained those relationships in sequence.

The general-purpose AI that many people now use every day can hold a conversation or answer a simple question. For a task such as a mathematics problem, it can also explore ways of arriving at an answer before responding. We call AI that can reason before answering when needed \textbf{reasoning AI}~\citep{OpenAI2024O1SystemCard}.

Mahowald et al.\ distinguish the ability to handle linguistic form from the ability to use language to solve tasks that require capacities such as mathematical reasoning~\citep{MahowaldEtAl2024LanguageThought}. Drawing on this distinction, we use the word layer to describe two functions in producing a response. These functions help explain why compressed expressions can appear in mathematics manuscripts written with AI. We call the function that interprets the input in context and expresses the response in natural language the \textbf{language model layer}. We call the function that explores routes to an answer, compares candidates, and uses intermediate results to support further inferences the \textbf{reasoning layer}. The same language model can perform both functions. Some implementations already allow the same model to respond in the usual way or to spend more time reasoning before it answers~\citep{Anthropic2025Claude37}.

In ordinary conversation, improvements in the language model layer often affect the quality of a response directly. This is the case, for example, when the AI relays information it has already been given or responds to what another person has said. Better interpretation of the question in context, better word choices, and more natural transitions between sentences can all make the response easier to read. Thoppilan et al.\ reported better dialogue quality after modifying the model. Human raters assessed features such as how well responses fit the conversational context and how specific they were~\citep{ThoppilanEtAl2022LaMDA}.

When AI is asked for a mathematical proof, the reasoning layer explores possible arguments before the result is written up. It needs to determine which lemmas are available, how to check their assumptions, and which intermediate results would lead to the conclusion. To communicate the argument, the manuscript needs natural phrasing and must show readers where each condition is used and how each result follows from what precedes it. These explanations need to appear where readers need them. Fluent prose alone does not ensure that the text supplies the conditions and grounds for the inferences used during the search. If readers cannot determine which objects the phrases refer to or how the phrases are related, they may be unable to tell what the sentence says.

The earlier example shows that a short phrase can stand for several steps of an argument. We propose the \textbf{first working hypothesis} to explain how AI might use such phrases during reasoning. During reasoning, AI may group several objects, conditions, and the steps that connect them into a short natural-language expression. It can then use that expression in further reasoning to refer to an established result or an available argument. Such grouping may make the search for a solution more efficient. It may also carry over from the search to the write-up, appearing as compressed expressions in the generated manuscript.

In the earlier example, we started with agreement on piecewise-linear functions, approximated an arbitrary continuous function by functions in that class, and used the uniform stability bound to pass to the limit in the outputs of the two methods. Once we have established the argument, a short expression such as “pass from agreement on piecewise-linear functions to the limit using uniform stability” can stand for it. If we consider starting from a different class of functions, for example, we can focus on whether the methods agree on that class and whether it approximates every input sufficiently well. If the same stability bound applies, we can reuse the argument that the outputs converge and their limits agree.

There are two possible gains in efficiency. First, a short phrase that refers to an established argument reduces the amount of detail that needs to be written out repeatedly during reasoning. Second, treating that argument as a unit clarifies which parts can be reused and which conditions must be checked when testing a new candidate. The first gain concerns the time spent expressing intermediate steps. The second concerns the search for a solution itself. Prior studies have examined both the use of short descriptions of intermediate steps to reduce response time and the use of short natural-language descriptions of procedures or knowledge to guide subsequent search (\hyperref[sec:related-proof-reading]{Section~3.1}).

When the same short expression appears in a manuscript, what matters is what readers have learned by the time they encounter it. In the example, if the manuscript has already identified the test class as piecewise-linear functions and stated the uniform stability bound, some readers can follow the argument from a single sentence. If readers cannot tell which functions the methods agree on or which quantities are being compared in the bound, the English may read naturally even though the inference remains unclear. \textbf{A short expression that helps the AI reason can also help readers if, at that point in the manuscript, they can identify the objects it refers to and recover the steps it summarizes.}

Compression in prose thus becomes an obstacle to understanding when the conditions or reasoning that a short expression stands for cannot be traced from its point of use.

\phantomsection\label{sec:principle-special-language}We use the term \textbf{hard-to-follow AI language} for natural language used by AI whose content or logical connections are difficult for human readers to follow. The compression discussed here is one source of that difficulty. If the first working hypothesis is correct, the information that AI compresses may differ between an explanation of a given argument and a manuscript it writes after searching for a proof. Similar features may occur in system specifications or technical explanations produced after substantial design work or reasoning. What information is grouped during reasoning and how that grouping relates to search efficiency and to the resulting prose are questions for future comparisons.

\subsection{Second Working Hypothesis: How Filling In Gaps from Context Can Hide Omissions During an Audit}\label{sec:principle-second}

In some audits of mathematics manuscripts, the AI did not report a missing explanation when given a general request to audit. When the author pointed to the passage and stated what readers needed to know there, the AI proposed an explanation. One possible reason for the missed finding is that AI auditing the manuscript can construct an unstated explanation on its own and assume that readers could obtain the same information from the manuscript. Reconstructing an unstated derivation can thus lead the auditor to miss an omission. This is our \textbf{second working hypothesis}.

\Needspace{4\baselineskip}
Suppose that the passage meant to explain how to compute a sum consists only of the following statement. “For a positive integer $n$, let $S_n=\sum_{k=1}^n 1/[k(k+2)]$. Then $S_n=3/4-1/[2(n+1)]-1/[2(n+2)]$.”

AI auditing the manuscript can verify the result by writing each term as $1/[k(k+2)]=(1/k-1/(k+2))/2$ and observing that the intermediate terms cancel in the sum. The AI supplies that rewriting and cancellation itself. If it treats its ability to reproduce the calculation as evidence that the explanation is sufficient, it may overlook that the manuscript fails to indicate what operation takes the reader from the definition to the result.

The example distinguishes verifying a conclusion from checking whether the intended reader can follow its justification from the manuscript. Section~\ref{sec:principles-scope} gives the criteria for deciding how much of a familiar calculation or of a derivation available through a reference may be omitted. Section~9.2 examines differences in the findings and proposed revisions, and Section~9.3 describes an instance in which the judgment changed after consultation of the source manuscript. Our account of which explanation AI supplied as it read is a hypothesis intended to explain these responses.

\subsection{Obstacles to Understanding and Discourse Structure}\label{sec:principle-discourse}

The structure of the exposition, which we call \textbf{discourse structure}, concerns what each sentence, paragraph, and section conveys, how those parts connect, and how they are ordered and grouped for the reader. One paragraph may define an object and the next explain why it is chosen. A lemma justifies a calculation, and a comparison of examples shows how a result changes when the conditions change. Thus we consider both what a part of the text explains and what information it provides to other parts.

Suppose two calculations use the same lemma. Which calculations require the lemma and whether its assumptions are met there are matters of logical dependency within the argument. One way to present it is to place the lemma near the calculation that first uses it and refer back to it from the second calculation. Another is to present it before both as shared groundwork and explain how it will be used. Both presentations preserve the dependencies within the argument, while changing when the reader learns what the lemma does and under what conditions it applies.

An inadequate explanation in a single sentence may prompt a review of the discourse structure. For example, to explain a symbol when it first appears in a calculation, we check where it is defined and in how many later passages it is used. If all the necessary definitions are together in one place, a pointer from the point of use may be enough. If the definitions and conditions for applying them are scattered, we also need to decide how to group them for the reader. Section~5.3 shows how to trace the explanation a reader needs from the point where they get stuck and how to decide how much of the manuscript to revise.

\subsection{Obstacles Beyond Compression}\label{sec:principle-other-factors}

Readability problems can also arise from the order of explanations and from the accumulation of local revisions. In the following four situations, we again ask what readers need to know at the point in question.

Suppose we want to apply a lemma stating that if two random variables with finite expectations are independent, the expectation of their product equals the product of their expectations. If the text says “By the lemma, the expectation of the product equals the product of the expectations” and explains only in a later paragraph that the two variables are independent, readers cannot verify at that point that the lemma applies. Using a conclusion before stating a premise needed to understand it is a form of \textbf{premature use}. Using a premise or explanation before supplying it where the reader needs it is another feature of \hyperref[sec:principle-special-language]{hard-to-follow AI language}.

A comment exchanged between the author and AI, such as “This paragraph was added in response to finding 3,” may remain in the revised manuscript. The comment tells the people doing the revision why the change was made. Readers need to know how the paragraph connects to the argument around it and what it establishes. We refer to such passages as \textbf{internal notes left in the manuscript}.

Suppose a section changes the range of a variable from $x\geq 0$ to $x>0$, but a later section still applies the same result at $x=0$. Both passages state their conditions explicitly, yet the condition in the definition conflicts with the condition at the point of use, leaving readers unable to tell on which range the conclusion holds. We call this conflict between passages \textbf{inconsistency}.

When authors add caveats to prevent misunderstandings about the scope of a result, they may list several excluded cases before stating what they have shown. Readers must then work out why each caveat matters before they know the claim. Conditions that determine where a claim holds should appear with that claim. We call this \textbf{overly defensive writing} when the caveats go beyond what readers need at that point and obscure the main claim.

\section{Related Work and the Place of Our Method}\label{ux95a2ux9023ux7814ux7a76ux3068ux65b9ux6cd5ux306eux4f4dux7f6eux3065ux3051}

\subsection{Proof Evaluation and Obstacles to Understanding}\label{sec:related-proof-reading}

Weber and Mejía-Ramos report that research mathematicians may read a proof line by line or divide the argument into larger units~\citep{WeberMejiaRamos2011ProofReading}. Drawing on these two modes of reading, we look for passages where the justification for an individual formula is hard to trace and for places where the role of a section or lemma in the overall argument is unclear. We then decide whether to add an explanation at the point of use or reconsider the placement of paragraphs or sections (Sections~6.2 and~5.3). The organization of information in scientific writing and the hierarchical presentation of proofs also concern what information readers are given, in what order, and in what groups. Mathematical language processing and work on generating natural-language explanations from formal proofs are relevant to how mathematical relationships can be expressed in prose~\citep{GopenSwan1990Science,Lamport1995Proof,MeadowsFreitas2023MLP,Huang1994Planning}.

Studies of proof search and of how intermediate reasoning is expressed are relevant to our first working hypothesis. Yao et al.\ propose Tree of Thoughts, which explores alternative paths in units of intermediate reasoning, evaluates candidates, and selects how to proceed~\citep{YaoEtAl2023TreeOfThoughts}. For expressing intermediate reasoning, Xu et al.\ propose Chain of Draft, which prompts the model to write each step briefly. Compared with prompting for detailed intermediate explanations, this reduced the number of tokens the model generated (words or parts of words, for example) and the response time on arithmetic, commonsense, and symbolic reasoning tasks. The effect on accuracy varied with the task~\citep{Xu2025CoD}. Qu et al.'s RLAD trains models to express useful procedures or knowledge in concise natural language and to use those expressions for subsequent search. On harder test problems, the model trained with RLAD performed better than a model trained by reinforcement learning without abstractions, even when the solver received only the problem and no accompanying description of a procedure or useful fact. The authors also evaluated runs that supplied several candidate abstractions for each test problem~\citep{QuEtAl2026RLAD}. Hao et al.'s Coconut continues reasoning by feeding an internal model state directly into the next input before converting it into words~\citep{Hao2024Coconut}. We focus on grouping information in natural language and hypothesize that short expressions used during mathematical reasoning may also appear in the research manuscript written for readers (\hyperref[sec:principle-first]{Section~2.2}).

Kirchner et al.\ report that on elementary mathematics tasks, optimizing for correctness alone can make the generated solutions harder for humans to check within a limited time~\citep{KirchnerEtAl2024Legibility}. We ask whether readers of a research manuscript can identify the objects and assumptions supporting a conclusion and check the intermediate reasoning at the points where they need it.

For work on the placement of information, studies using long inputs have examined how performance varies with the position of the information a task requires~\citep{Liu2024Lost}. When auditing a manuscript, we ask which parts of the information used by the AI the intended reader can obtain at that point in the text (Section~2.3).

Approaches to evaluating mathematical solutions include ProcessBench, which measures whether a model can locate the first error in a solution, and ProofGrader, which scores proofs in line with expert grading~\citep{Zheng2025ProcessBench,Ma2026ProofGrader}. ProofRank captures differences in quality that can arise even among correct proofs of the same contest problem, including differences in concision, computational ease, and the accessibility of the techniques used~\citep{PetrovEtAl2026ProofRank}. Our unit of analysis is a relationship that a reader cannot establish at a specific point in a research manuscript. For example, even if the purpose of a change of variables is clear, a reader needs the correspondence between the old and new variables to verify the rewritten constraint. Recording where that correspondence is needed guides both the placement of the revision and the check that the minimization problem has been preserved (Section~4.2 and Sections~6 and~7).

\subsection{Placement of Explanations and Preservation of Mathematical Content}\label{sec:related-structure}

Grosz and Sidner discuss the purposes of the parts of a discourse and the relations among them~\citep{GroszSidner1986Discourse}. Even when two passages concern the same mathematical object, readers come to a definition with a different question from the one they bring to an explanation of why that object is used. Mann and Thompson's Rhetorical Structure Theory (RST) describes relations in which one passage provides background or evidence for another. It also describes contrast, a symmetric relation between two passages~\citep{MannThompson1988RST,RSTRelations}. We identify the question each part answers and the information it needs from other parts. This helps us decide whether a short explanation or reference at the point of use is enough, or whether several paragraphs should be reorganized into a single explanation (Section~5.3).

Zinn presented a framework that combines discourse representation and proof planning to recover premises and implications left implicit in mathematical texts~\citep{Zinn2003MathematicalDiscourse}. When an inference can be reconstructed, we also check whether the intended reader can obtain the information used in the reconstruction from the text, usable references, and standard background knowledge. If the justification is already in one place, we check whether the text can point readers to it from where it is used. If the relationship becomes clear only after combining information from several places, we consider how to group those explanations (Sections~6.2 and~5.3). Work on continuity of reference, connections between sentences or sections, and discourse planning in text generation also informs how we organize such explanations~\citep{GroszJoshiWeinstein1995Centering,BarzilayLapata2008Coherence,PrasadEtAl2008PDTB,ReiterDale1997NLG}.

Drawing on Toulmin's model of argument, Gupta and colleagues used large language models (LLMs) without further training to make explicit the claims, reasons, and warrants connecting those reasons to claims in posts on a public forum~\citep{GuptaEtAl2024Toulmin}. Using Toulmin's model of argument, Shi and Cocarascu proposed a method that generates the components of an argument, the relations between them, and an explanation of the judgment together~\citep{ShiCocarascu2026Toulmin}. Our design likewise asks AI to apply concepts expressed in language to individual passages. We also record where readers of the original manuscript cannot trace a relationship and use the perspectives and examples to decide where to add an explanation and how to reorganize the surrounding text (Sections~6 and~7).

Faigley and Witte analyzed revisions according to their effects on meaning~\citep{FaigleyWitte1981Revision}. Moving a paragraph can preserve the original hypotheses and conclusions, while replacing one word can change the scope of a claim. We therefore examine both the extent of the revision and its effect on the mathematical content. As in work on aligning texts across versions~\citep{JiangEtAl2022ArXivEdits}, we match revised passages to their earlier versions and also check the related formulas and the places where the revised material is used (Section~7.4).

ProofOptimizer addresses the simplification of formal proofs. Proof-Refactor extracts parts of a formal proof and designs supporting results, such as lemmas. It checks the resulting proofs in Lean and uses the verified results to reorganize the original proof~\citep{GuEtAl2026ProofOptimizer,FuEtAl2026ProofRefactor}. In mathematics manuscripts, we examine both how to revise the argument itself, for example by introducing a common lemma, and how to reposition existing explanations so readers can follow the same argument. As an example of the latter, we discuss a revision that places the definition of a shared optimization problem in its own section and explains how the two criteria use that problem (Section~5 and Section~10.1).

\subsection{Natural Language Systems and Manuscript Revision}\label{sec:related-revision}

To use natural-language instructions to assign several stages of work to AI, we need to specify the purpose of each stage, what the AI will read, what judgments it will make, and how its results will be passed on. Cheng et al.'s Nightjar allows natural-language instructions to access variables in a Python program and share that state with later operations~\citep{ChengEtAl2026SharingState}. Scotti et al.\ propose a dedicated specification language for stating what information the model receives, under what conditions the interaction proceeds, and what requirements the output must meet~\citep{ScottiEtAl2026TamedInteractions}. These studies show ways to combine natural-language instructions with other operations to specify a workflow.

Wu et al.'s AI Chains passes the output of one stage to the next and allows users to inspect intermediate results and change them when necessary~\citep{WuTerryCai2022AIChains}. Khattab et al.'s DSPy describes operations involving language models as declarative modules and optimizes a sequence of operations against a specified metric~\citep{KhattabEtAl2024DSPy}. Our design addresses the possibility that AI may supply a missing explanation in a mathematics manuscript and consequently overlook its absence. We record what readers cannot follow and why, then consider how to address the omission in a later stage that receives that record (\hyperref[sec:three-operations]{Section~6.1}).

Repeating or resuming a task requires carrying forward earlier judgments and their grounds. Self-Refine iterates on an output using feedback generated by the model, and Reflexion records lessons from past attempts in language for use in later attempts~\citep{SelfRefine2023,ShinnEtAl2023ReflexionV4}. Generative Agents incorporates memory, reflection, and planning into the design of agents~\citep{ParkEtAl2023GenerativeAgents}. Magentic-One is also relevant to recording plans and progress, and the LangGraph documentation describes resuming work from a saved state~\citep{FourneyEtAl2024MagenticOne,LangGraphPersistence2026}. We link each set of findings, plan, and revision to the manuscript version it concerns. This lets us return to the original passage and the evidence for an earlier judgment when resuming work (\sectionlink{sec:recording-and-handoff}{8.4}).

Natural language can also specify the criteria for judgments at each stage. Bai et al.'s Constitutional AI uses written principles to critique and revise responses and uses the resulting material to train models. Within that framework, Kundu et al.\ compare general principles with specific ones~\citep{BaiEtAl2022ConstitutionalAI,KunduEtAl2023ConstitutionalAI}. Starting from individual obstacles to understanding, we identify common questions about what readers need to be able to check at a particular point. For example, the question of whether readers can tell why a lemma is used and why it applies is useful even across papers with different lemmas and proof structures. We organize these questions into ten perspectives and give them to an existing model alongside examples when it performs the task, so it can apply them to the manuscript at hand (Sections~4.1 and~7.1).

Anthropic's Agent Skills packages instructions and reference materials for reuse~\citep{Anthropic2025AgentSkills}. In Li et al.'s SkillsBench, providing skills that package specialized procedures and materials at task time improved the average task completion rate, with gains varying across combinations of models and execution environments~\citep{LiEtAl2026SkillsBench}. ReadabilityKit likewise packages stage-specific instructions, perspectives, cases requiring revision, and cases whose explanations already suffice. Findings and plans link the stages, and authors can choose which stages to use for a manuscript. The kit also uses examples from the package for practice before the audit of the target manuscript (\sectionlink{sec:natural-language-system}{8.1}, Section~8.2, and \hyperref[sec:related-audit-practice]{Section~3.4}).

Among procedures designed specifically for mathematics manuscripts, Enomoto's \emph{Mathematics paper skills} gives common criteria for drafting and revising explanations and calls for a first reading independent of the writing process. The reader proceeds through the draft in order and checks whether the explanations given so far suffice to continue~\citep{Enomoto2026MathPaperSkills}. Loher's \emph{Mathematics Paper Skills} starts from a manuscript whose mathematical content has been checked and revises the order of the proofs and individual explanations one proposition at a time. Placing a lemma near its first major use is one example of its advice on placement~\citep{Loher2026MathPaperSkills}.

For reviewing scholarly manuscripts, Ericsson Research's Academic Writing Review examines matters such as mathematical notation and readability under different criteria and assigns importance levels to its findings~\citep{EricssonResearch2026AcademicWritingReview}. AcaWriter identifies the function of a passage, such as contrasting it with previous work or presenting a contribution, and gives the author feedback. Other work classifies comments on English-language research manuscripts prepared for publication~\citep{KnightEtAl2020AcaWriter,ZhangEtAl2026ERPP}. PaperDoctor diagnoses manuscripts before submission and points to supporting material, such as a sentence or formula, and proposes a revision for each finding~\citep{LinEtAl2026PaperDoctor}. XtraGPT revises selected passages in light of both the context of the whole manuscript and the author's intent~\citep{ChenEtAl2026XtraGPT}.

When we start by looking for obstacles to understanding, we record the relationships that specialists cannot follow on a first reading, along with their locations and the evidence for each finding. During planning, the relevant perspectives help characterize the issue and determine whether a change is needed and where to place the explanation. During revision, AI uses this characterization and relevant examples to decide how to change the prose, formulas, and references in the context of the manuscript. After implementing the adopted plan, we check the original finding against the actual prose and formulas in the final draft. Sections~6 and~7 illustrate these handoffs. A lemma used in multiple proofs, for example, might be explained near its first use or presented earlier as a common preliminary. We compare the two placements to decide where readers can follow the lemma's role and conditions from each point of use (Section~5.3).

When the structure of the argument needs reconsideration first, recent improvements in AI's mathematical reasoning allow us to use a relatively concise prompt for an initial revision that covers both the proofs, including possible simplifications, and the organization of the paper. The instructions state what mathematics to preserve and what to check. AI examines the whole manuscript and proposes specific changes to its organization (Section~5.2).

Checking AI judgments requires explicit criteria and evidence. Prior work decomposes criteria into specific questions or examines whether models follow the criteria they are given~\citep{Ye2024FLASK,Lee2025CheckEval,Murugadoss2025Evaluator}. RULERS expresses evaluation criteria as procedures that ground judgments in the source text and align them with human rating scales~\citep{HongEtAl2026Rulers}. Pagnoni et al.\ developed a linguistically grounded classification of factual errors. They used it to collect human annotations of model-generated summaries and create the FRANK benchmark~\citep{Pagnoni2021FRANK}. Martin-Boyle et al.\ developed a classification by analyzing feedback that experts gave on answers to scholarly questions~\citep{MartinBoyleEtAl2026ExpertSchema}. We use concrete cases to organize information and relationships that readers cannot establish from the manuscript into ten perspectives. We record the evidence from the manuscript in the audit report so the revision plan can address the obstacles (Sections~4, 6, and~9.1).

Miletić and Falk use participant assessments to study how LLM revisions of scientific writing affect the reading experience of specialists~\citep{MileticFalk2026ScientificCommunication}. In our comparison, the participants likewise read and compared final drafts produced under five conditions. For each major obstacle in the common starting draft, we also examined how far each final draft addressed it (\sectionlink{sec:external-trial-methods}{11.1}). Evaluating revisions in relation to specific obstacles therefore begins with identifying those obstacles in the manuscript. The next subsection discusses work related to practice before an audit.

\subsection{Detecting Obstacles to Understanding and Pre-Audit Practice}\label{sec:related-audit-practice}

One difficulty in using AI to improve the readability of mathematics manuscripts is locating the points where readers cannot determine something and identifying what they cannot determine there. Even audits of the same mathematics manuscript have sometimes yielded widely different numbers of findings across runs (\sectionlink{sec:pre-audit-practice}{8.5}). The aim here is to improve detection, particularly when AI misses many obstacles.

Several studies have examined ways for AI to draw on its own attempts when performing later tasks. In Shinn et al.'s Reflexion, AI records lessons in prose based on feedback from its attempts and consults them in later attempts~\citep{ShinnEtAl2023ReflexionV4}. In Zhao et al.'s ExpeL, the AI draws lessons from successes and failures across tasks and uses them on new tasks. In a question-answering experiment, it performed better on later tasks when it drew on its own attempts than when it extracted lessons from a small set of examples provided in advance~\citep[Section~5.6]{ZhaoEtAl2024ExpeL}.

In Zhang et al.'s LEAP, models work on examples, extract task-specific principles from their mistakes, and use the principles on unseen problems~\citep{ZhangEtAl2024LEAP}. In our procedure, AI likewise records its own judgments before reading the answer key and uses that record in the subsequent comparison. We evaluate findings that are absent from the answer key by checking them against the source passage. The developer adds valid new findings to answer keys for later exercises (\sectionlink{sec:pre-audit-practice}{8.5}).

In Choi et al.'s PREPING, AI constructs and performs practice tasks involving tools and verifies the results before compiling procedures for later use. On AppWorld, a collection of tasks involving tools, the practice procedure without verification scored below the no-practice baseline. Adding verification alone improved the score over that unverified procedure~\citep[Tables~1 and~2]{ChoiEtAl2026PREPING}. Zhang et al.'s Agentic Context Engineering (ACE) uses the results of attempts to update instructions and procedures for later tasks. In financial analysis experiments, they also report that performance varies with the quality of the available feedback~\citep{ZhangEtAl2026ACE}. Zhang, Ruan, et al.\ examine how the choice and order of practice tasks affect subsequent performance even with the same learning procedure~\citep{ZhangRuanEtAl2026LearningWhatToLearn}.

In work on AI in education, SocraticLM trains a dialogue model to use questions to encourage human learners to reason~\citep{LiuEtAl2024SocraticLM}. In our procedure, AI itself does the exercise and then compares its judgments, grounded in the source text, with the feedback.

Publicly available kits also support audit practice and the adjustment of AI evaluators. The UI/UX Audit Skill from Women Defining AI provides a procedure for reading good and poor examples and case studies of failures, then using a prescribed format to practice auditing user interfaces~\citep{WomenDefiningAI2025UIUXAudit}. Calibre's AI Evals Toolkit compares the decisions of AI evaluators with human labels and uses the results to adjust instructions for the evaluators~\citep{Calibre2026AIEvalsToolkit}.

We incorporate practice for AI before it audits the readability of a mathematics manuscript. The AI audits excerpts before viewing the answer key and records what readers cannot determine, where the obstacle occurs, and what evidence the source text provides. The feedback identifies obstacles in the answer key that the AI missed. If AI also finds an obstacle absent from the key, we check its grounds against the source text and evaluate the finding. After receiving feedback, the AI proceeds to audit another manuscript in the same conversation. This sequence is included in ReadabilityKit. \sectionlink{sec:pre-audit-practice}{8.5} describes the design of the practice material and feedback.

\section{Ten Perspectives for Examining Obstacles to Understanding in Mathematics Papers}\label{ux6570ux5b66ux8ad6ux6587ux306eux8aadux89e3ux4e0aux306eux554fux984cux3092ux8abfux3079ux308bux5341ux306eux89b3ux70b9}

\subsection{Overview of the Ten Perspectives}\label{ux5bfeux8c61ux3068ux610fux5473ux306eux540cux5b9a}

The first working hypothesis in \hyperref[sec:principle-first]{Section~2.2} is that AI may group several pieces of information during reasoning and that this grouping may carry over into the manuscript. Its example distinguishes two kinds of information compressed into a single sentence. One lets readers identify the objects, and the other lets them follow what justifies the inference. This distinction matters for revision. If readers cannot identify the object, the revision needs to give its name or point to a definition. If they know the object but cannot follow the reasoning to the conclusion, they need the missing steps. If the same sentence presents both obstacles, we examine what to supply for each one.

During development, we compiled a list of 47 specific problems and points to check that had arisen in manuscript audits and revisions (\appendixref{sec:former-47}{C.2}). Many concern compression in a broad sense, such as grouping necessary assumptions under a single name, using a short referring expression for an object, or describing several inferences in one phrase. Others concern the placement of explanations or discrepancies between passages after revision.

We used those 47 items to develop the ten perspectives by asking what readers need to check at the point where each problem arises. For instance, a term may denote different quantities, or a short referring expression may have an unclear referent. In both cases we ask whether readers can identify the object meant here. Similarly, both a short name for a set of applicability conditions and an unspecified set over which a claim is asserted prompt the same question. Can readers determine which objects the conclusion applies to and under what conditions? A question framed in terms of what the reader needs to know can be applied to a passage even when its wording falls outside the patterns listed in the 47 items. Section~9.1 traces how the ten perspectives were developed from the 47 items.

The ten perspectives organize what readers need to establish as they read the manuscript. They cover the identification of objects, the verification of conditions and grounds for inferences, the purpose of an explanation, and the placement that lets readers find it when needed. A single passage can leave readers unable to check several things, including the object, the applicable conditions, and the grounds for an inference. We characterize each difficulty under the relevant perspectives.

\begin{enumerate}
\def\labelenumi{\arabic{enumi}.}
\tightlist
\item
  Identifying the Objects
\item
  Definitions, Conditions, and Dependence on Choices
\item
  Attributing Properties and Relations
\item
  Grounds for Constructions, Counts, and Inferences
\item
  Matching Claims to Proof Steps
\item
  Purpose and Connections of Explanations
\item
  Hierarchy and Placement
\item
  Syntax, Formulas, and Presentation
\item
  Benefits of Naming and Abstraction
\item
  Roles of Negation, Internal Notes, and Repetition
\end{enumerate}

An audit begins by identifying the paper's intended readers. They can draw on standard knowledge in the field, earlier explanations in the manuscript, and references that supply the information they need. Objects and conditions specific to the manuscript, and background shared only among the authors and their collaborators, require explanation. At each use of a term or formula, we check whether the reader can obtain the information needed to understand it.

Even when an auditor can reconstruct the meaning using the entire manuscript or background knowledge, it matters which information the auditor supplied. If the relationship between two objects becomes clear only after piecing together several passages in later sections, that reconstruction does not establish that the relationship was explained where it was used. If the auditor missed an earlier explanation or a usable reference, the finding that the explanation was insufficient should be corrected. The same standard applies to audits conducted by humans and to audits delegated to AI.

The ten perspectives also address obstacles beyond compression, discussed in Section~2.5. The premature use of a formula before readers have the necessary definitions or conditions falls under the seventh perspective, which considers the placement of the explanation. Internal notes left in the manuscript and overly defensive writing fall under the tenth perspective, which asks what a sentence conveys to readers. An inconsistency between the conditions imposed on the same object in its definition and at its point of use falls under the second perspective.

For each perspective, we explain what impedes understanding, where to look for the problem, and when an explanation is sufficient. We then consider how an analysis that starts with a single sentence relates to one that examines the organization of paragraphs or sections.

\subsection{Perspective 1: Identifying the Objects}\label{sec:perspective-1}

We ask whether readers can determine what the terms and symbols in the text refer to. Identification here means determining the object a term denotes in the present argument. Familiarity with the term alone is insufficient.

One problem is undefined terminology. A manuscript may name an object specific to the paper without specifying what it is. It may also introduce an abbreviation without explaining what it stands for.

A definition may appear somewhere in the manuscript even though readers cannot determine its meaning when they encounter the object. At that point, they need either the explanation itself or a usable reference to the definition. In an audit, we check earlier explanations and references and identify any information still missing. A definition in an appendix or a later section is accessible if the reference makes clear where readers can learn what the current object is.

The same care is needed with referring expressions. When the text says “this map” or “that state,” readers who cannot determine which earlier object is meant cannot follow the properties or calculations that come next. The earlier word or object that a referring expression picks up is its antecedent. English noun phrases with the definite article can raise the same problem. For example, if two upper bounds have been stated and either could apply, writing only \emph{the bound} leaves the choice unclear. Giving the name of the bound or its equation number identifies the referent.

With a compound name, readers may know each word yet still be unable to tell what set, operation, or condition the combination denotes.

Abstract terms such as “structure,” “correspondence,” and “consistency” can leave unclear which object is at issue and which relationship or property is being described. We identify the objects and relationships the term is meant to express, since the term alone may only suggest what is intended.

We also check how names are used. If several names denote the same object, readers need to be able to connect them. If one term has several referents or meanings, the text should show where the meaning changes. Two related objects can also be mistaken for a single object with two names.

When a revision changes the object a symbol denotes, we check every later use against the new definition. A use that retains the earlier meaning creates an \textbf{inconsistency} between the definition and that passage.

To detect these problems, we start at the point where a term or symbol is used and trace its definition, antecedent, or reference to determine what the original text makes it denote. For a map, we check its inputs, outputs, and role in the current argument.

Two cases need different treatment. If several objects remain plausible after checking the definitions and references, the referent is unresolved. In another case, the full manuscript singles out one object, but readers must piece together from separate passages the space on which it acts or how it relates to other objects. In this case, we consider whether naming the object again is enough or whether readers also need a paragraph explaining the relationship.

Standard technical terms and referring expressions with clear antecedents in the immediately preceding text can stand if their meaning is available at the point of use. A word can also have several meanings without causing difficulty. We distinguish the meaning supplied during the audit from the meaning available in the manuscript and identify what readers are still missing.

\Needspace{12\baselineskip}
\caseref{case:transformed-weights} uses a minimization problem in two real variables to show what readers need when a proof changes variables. If the new variables are undefined, readers cannot verify how the transformed constraint follows from the original one. Sections~6 and~7 use the English passages in this case to show how to detect the omission, decide what to add, and draft and verify the revision.

\begin{bookcase}{Rewriting a Constraint by a Change of Variables}\label{case:transformed-weights}\label{ux5909ux63dbux5f8cux306eux5909ux6570ux3068ux5236ux7d04ux306eux5bfeux5fdcux3092ux793aux3059}

Choose two real numbers $x,y$ whose sum is $1$. We seek a pair that minimizes $4x^2+y^2$ among such pairs. We call the value of this objective function the cost. The case asks whether, when a change of variables turns the cost into a sum of squares, readers can trace the definitions of the new variables and the rewriting of the constraint.

\caseheading[1.1]{Passage Stating the Assumptions}

\begin{caseenglish}
Let \(x,y\) be real variables. We seek a pair that minimizes
\(C(x,y)=4x^2+y^2\) subject to \(x+y=1\).
\end{caseenglish}

Consider the following passage as the next part of the explanation.

\caseheading[1.2]{Passage under Review}

\begin{caseenglish}
We change variables to write the cost as an ordinary sum of squares.
The cost becomes \(u^2+v^2\). We minimize this expression under
the transformed constraint.
\end{caseenglish}

\passageref{1.2} explains the purpose of the transformation. Readers are left to work out how \(u,v\) are defined in terms of the original variables \(x,y\). They therefore cannot verify which condition on the new variables corresponds to the original constraint \(x+y=1\). Even readers who can infer a transformation from the form of the cost need a way to check which transformation was actually used.

The proposed revision defines the new variables in terms of the original ones and shows how the cost is rewritten. It then substitutes the inverse transformation into the original constraint to derive the condition on the new variables.

\caseheading[1.3]{Proposed Revision}

\begin{caseenglish}
To write the cost as an ordinary sum of squares, set \[
u=2x,\qquad v=y.
\] Then \[
4x^2+y^2=u^2+v^2.
\] Substituting \(x=u/2\) and \(y=v\) into \(x+y=1\)
gives the corresponding constraint \[
u/2+v=1.
\] We therefore minimize \(u^2+v^2\) under this constraint. The
inverse transformation takes every feasible pair \(u,v\) back to a
feasible pair \(x,y\) with the same cost.
\end{caseenglish}

Once the transformation and its inverse are given, readers can verify that the feasible pairs in the two sets of variables correspond one-to-one and that corresponding pairs have equal costs. Imposing \(u+v=1\) in the transformed problem, for example, would produce a different problem.

\Needspace{8\baselineskip}
If the transformation and the relationship between the constraints have already been explained, a brief sentence can draw on that explanation at the point of minimization. Consider the following two English passages in this order.

\caseheading[1.4]{Change of Variables Given Earlier}

\begin{caseenglish}
Define \(u=2x\) and \(v=y\), so the inverse is
\(x=u/2\), \(y=v\). The cost \(4x^2+y^2\) then equals
\(u^2+v^2\), and \(x+y=1\) is equivalent to \(u/2+v=1\).
\end{caseenglish}

\caseheading[1.5]{Passage Using the Preceding Change of Variables}

\begin{caseenglish}
Using this change of variables, minimize \(u^2+v^2\) subject to
\(u/2+v=1\).
\end{caseenglish}

Readers of \passageref{1.5} can obtain the definitions of the new variables and the justification for rewriting the original constraint from \passageref{1.4}. In \passageref{1.2}, the transformation is absent and readers have no reference to it.
\end{bookcase}

Sections~6 and~7 use \passageref{1.2} to formulate a finding and \passageref{1.3} to verify what the revision accomplishes.

\subsection{Perspective 2: Definitions, Conditions, and Dependence on Choices}\label{ux5b9aux7fa9ux6761ux4ef6ux9078ux629eux4f9dux5b58}

Once readers know what an object is, we ask under what conditions it can be used. Knowing its name may still leave readers unable to decide whether it belongs in the argument, because the conditions it must satisfy are unclear. The conditions defining the object also need to be distinguished from the extra assumptions used to apply a particular theorem.

Readers need to know the scope of a claim. A claim that holds for every object differs from one that holds for at least one object. We also need to specify the set from which the objects are chosen. We call the omission of that set or of requirements on the objects an omission of the domain of quantification when it leaves the scope of the claim unresolved.

The order of choices affects meaning. Choosing one thing in advance for all cases differs from choosing separately once each case is known. We check what information is available when a choice may be made and which variables the choice may depend on. The order of averaging, optimization, and taking limits needs the same attention.

For constants and error terms, we distinguish what is fixed first from what can then vary. If the same upper bound or error estimate is said to hold as an object varies, the range of variation needs to be specified. The constant or error estimate may depend on the conditions fixed in advance. We check which variables a “uniform” estimate is uniform over.

We also examine short adjectives that stand for conditions. For “admissible,” we check which conditions an object must satisfy to be included. For “canonical,” we distinguish the criterion used to make a choice from a claim that the result is independent of certain choices. For “terminal,” we check which process has ended and what constitutes its end. The question is whether readers can trace the meaning of the adjective through a definition or reference.

To detect these problems, we identify the sets from which objects are chosen, the required conditions, what is fixed first, and what is chosen later, then check the prose against the formulas. At each use of a lemma, we check separately where its conditions are stated and what establishes that the current object satisfies them. A similarly named condition or a weaker condition established elsewhere cannot substitute for the one required.

We also check whether the admissible range for an object differs between its definition and its point of use. Such a difference is an \textbf{inconsistency} in the stated conditions. In cases of \textbf{premature use} where a condition for applying a lemma is given only after the lemma is used, we examine the condition and its justification here, and examine the placement of that explanation under the seventh perspective.

A usable reference can identify a set or condition already defined without restating it each time. When adding an explanation, we preserve the originally admissible objects and retain any requirement to make one choice for all cases.

\subsection{Perspective 3: Attributing Properties and Relations}\label{ux6027ux8ceaux3068ux95a2ux4fc2ux306eux5e30ux5c5e}

We ask whether the text assigns properties or conditions to the correct objects. Attribution here concerns what a property or condition is asserted of. Even when the object is identifiable, assigning it an inappropriate property still produces a mismatch in meaning.

An optimization problem specifies an objective function and constraints, and the optimal value is a number obtained from that problem. A set and its cardinality, and a space and its dimension, are likewise distinct. If a reader can recover the intent by substituting one object for another, we record the substitution. Even when that substitution makes the intended meaning clear, the original wording still attributes the property to a different object.

We examine both the relationship of the subject and predicate and the structure within noun phrases. Even after correcting the subject, we check which object each condition modifies.

When the text says “equal,” “equivalent,” or “unique,” we check the scope and strength of the relation. Sets with the same cardinality need not be equal, and a property that holds on the image of a map need not hold on the entire set being compared with it. A correspondence between two representations only supports the transfer of a property when the correspondence preserves it.

To detect these problems, we identify the referent of the subject, the property asserted by the predicate, and the noun described by each modifier. We then check whether the definitions and later calculations support a statement about the same object and relation. Standard identifications and customary omissions are acceptable when their meaning and scope are clear to readers. The form of a word alone is insufficient to identify a problem.

When stating an equality, we make clear what equals what. When stating a condition, we make clear what satisfies it. Even if the quantities in a comparison are correctly identified, the sentence remains inaccurate if a condition still modifies the wrong object.

\subsection{Perspective 4: Grounds for Constructions, Counts, and Inferences}\label{ux69cbux6210ux8a08ux6570ux63a8ux8ad6ux306eux6839ux62e0}

We ask whether readers can follow the grounds for moving from what has been established to the next formula or conclusion. Readers may understand the input and the conclusion and still have to supply an inference if an intervening operation or calculation is omitted.

An explanation of how an object is constructed specifies the input, the operation, and what it produces. An existence statement about a map alone leaves open how the map acts on the current object. When stating a bound for a constructed object, check both that the stated operation produces the object and that the bound's assumptions hold. If applying the bound involves substituting an expression for that object, identify the expression and show why it follows from the original definition. Compare the name of the operation and the final equality with the definitions already given to see whether readers can trace that relationship.

In counting, we specify what is fixed, what is chosen, and which set is counted. We check for double counting and explain any correction for it. When converting a count to a probability, we explain what constitutes the whole and what to divide by. A factor in a formula cannot justify the count unless the reader can tell which choices it counts.

Packing several estimates or substitutions into a short phrase can make a step look immediate even when it requires a separate lemma or a check of its conditions. For compressed explanations, this perspective asks whether readers can trace the justification for the inference. Even one missing step warrants attention if readers need its justification to understand the conclusion.

When examining the grounds for an inference, we identify the formula or claim from which the argument proceeds and the conclusion it reaches. We then check whether the text or a usable reference gives readers the operations and conditions needed for the step. If a justification is stated, we also check how it applies to the current object. If following the text still leaves the step unclear and verification would require substantial rederivation or a lengthy calculation, we record the step and move to the next passage. Where possible, we also identify the missing operation or intermediate step. We examine any necessary derivation when considering how to address the issue.

An explanation is sufficient if the intended readers can follow the step at that point using the formulas or conditions provided. When a standard formula is used, readers still need to be able to tell which quantities are substituted and under what conditions it applies. If the detailed justification is in an appendix or another part of the paper, a reference connects it to the point of use.

\subsection{Perspective 5: Matching Claims to Proof Steps}\label{ux4e3bux5f35ux3068ux8a3cux660eux6bb5ux968eux306eux5bfeux5fdc}

We examine what each part of a proof establishes and how much of the stated claim it supports. Even when the necessary calculation is present, readers may struggle to follow the proof as a whole if they cannot tell which conclusion the calculation establishes.

When a lengthy proof appears some distance from the theorem, readers need to be able to recover its assumptions and goal as they begin reading the preliminary material. For a necessary and sufficient condition, the proof should spell out what is assumed and what is proved in each direction. The labels “sufficiency” and “necessity” alone may leave the endpoints unclear. A short proof that can be read together with the claim immediately above it may already give enough orientation.

When a theorem has several conclusions, readers need to tell which part of the proof has been completed. When a definition, a formal claim, an interpretation, and an extension under additional conditions appear in sequence, the text needs to distinguish what is defined, what is established, and what is an additional conclusion.

A heading such as “Step” may not describe the work actually done there. One step may already perform a transformation that the next announces as if it were new. Conversely, a step called a substitution may be the first place where a new object is identified or a nontrivial calculation carried out.

A minimization proof needs to distinguish constructing a feasible candidate, showing that no feasible candidate has a smaller value, and realizing the computed value with the variables of the original problem. A lower bound shows that the objective value for every feasible candidate is at least the stated value. Computing the cost of one candidate is only part of that comparison.

Constructing a sequence whose values come arbitrarily close to a given value differs from showing that some object takes that value. We call the latter attainment. Claiming attainment after giving only an approximating sequence strengthens the conclusion beyond what the proof establishes. We use the actual calculations to check what each step shows and what remains to be done.

To detect these problems, we identify what is known at the start of each step, the operation performed, the result obtained, and what remains. We match these to each conclusion of the theorem and check for outstanding cases, directions of proof, or conditions of application. We also check whether a later step uses a result that has yet to be established.

A single calculation can support several conclusions, so the numbers of conclusions and proof steps need not agree. A note at the end of a proof does not by itself imply that the proof is unfinished, and a customary closing line does not by itself establish the conclusion. We judge completion from the formulas and the argument.

\subsection{Perspective 6: Purpose and Connections of Explanations}\label{ux8aacux660eux306eux76eeux7684ux3068ux63a5ux7d9a}

Along with the meaning of each object or operation, we check whether readers can tell why it is being introduced here. A correct definition tells readers what the object is. An explanation of its purpose tells them why the argument needs it. Even if two quantities are compared, readers may be unable to tell why the argument proceeds that way if the text leaves open what the comparison is meant to reveal.

An explanation needs to say what the preceding step established, what the argument still needs to show, and how the next definition or operation helps establish it. Readers may follow the calculations in order yet be unable to tell why they are performed in that order. In this case, we examine the links between the steps as well as supplying any missing objects or formulas. When introducing an auxiliary operation, explain how it uses the conditions already established and what it is meant to find.

When several phrases or sentences appear together, we ask whether readers can explain in their own words what that group is meant to show. If the text gives several usages, it should explain which difference the examples are meant to bring out. For a proof or calculation, we check whether readers can outline what is used to establish what, and how the result is used next, leaving out the details. This tells us what the group conveys as an explanation and what it contributes to the next part of the argument.

For example, “show the correspondence between the variables and the constraints” leaves unclear what corresponds to what. “Define the new variables in terms of the original ones, then substitute the inverse transformation into the original constraint” shows the role of the definition in the next calculation.

A change in the object under discussion or the question being answered is a shift in focus. Even when the notation stays the same, an argument may shift from constructing objects to comparing their properties. If the shift is unclear, readers may be unable to tell whether the preceding task continues or a new one has begun.

To detect these problems, we read the surrounding paragraphs and later uses. We check where the original text explains the purpose of an introduction or comparison, or the relationship between the preceding conclusion and the next task. The ability to infer a plausible purpose is separate from evidence that the text explains it.

A short pointer and the discussion that follows can make the purpose clear. In that case, there is no need to add the same statement of purpose to every paragraph. Putting formulas in the order in which they are defined may still leave their purpose unexplained.

\subsection{Perspective 7: Hierarchy and Placement}\label{ux968eux5c64ux3068ux914dux7f6e}

We check whether the explanations readers need appear in places and groups they can follow. Individual sentences may be clear while the placement of definitions, preliminaries, justifications, and applications makes the argument as a whole hard to understand.

An object or condition may be used without the explanation or usable reference needed to understand it at that point. Its meaning may become clear only later, forcing readers to go back and reread the earlier argument. For example, the \textbf{premature use} of a lemma's conclusion before its conditions are given (Section~2.5) is a problem of placement. Can readers find the premises when they need to follow the inference?

When preliminaries are separated from their applications, we check whether readers can tell why they are needed and where they will be used. Without such guidance, readers may understand the calculations individually and still lose sight of why they are reading them. If a purpose stated later explains why the preliminaries were chosen, we consider moving that purpose ahead of the preliminaries or explaining the preliminaries and their use together.

The hierarchy of headings shows which question each part answers. Suppose a section contains several subsections, but the paragraphs between the section heading and its first subsection both introduce the section and develop part of the proof. Readers may find it hard to tell which part of the proof belongs with the material in the subsections. Headings at the same level can likewise be hard to interpret if some name the results and others name the steps of a proof.

To detect these problems, we read the material between a parent heading and its first subheading, adjacent subsections, later uses, and the division of material between the main text and the appendix. We check what readers need to read, and in what order, to answer a single question. This structural check can be made even when no individual term is ambiguous.

The length of a subsection or the number of subheadings is insufficient by itself to diagnose a problem. A section built around a table may serve the distinct purpose of making a comparison. Stating the main theorem before proving it and putting technical details in an appendix can also work if readers have the explanations and references they need at each point. We judge changes in placement by whether readers can trace the necessary explanation.

If a definition or calculation used in several proofs appears inside just one proof, readers may take it to be preliminary work for that proof alone. Presenting the shared groundwork earlier and pointing out which proofs will use it makes the connection to the later arguments easier to see.

\subsection{Perspective 8: Syntax, Formulas, and Presentation}\label{ux69cbux6587ux6570ux5f0fux8868ux793a}

We check whether the presentation of prose and formulas makes their content hard to determine. A conditional phrase or connective may stand alone, leaving readers unsure what the sentence asserts. Around a formula, readers may be unable to tell whether the text is defining an object, proving the formula, or reporting a result already obtained.

Even when the relationships between objects are stated, the wording can obscure them. For example, calling a sentence an “example requiring no revision” conveys that judgment more directly than calling it an “English passage that can be kept.”

Packing several distinct logical tasks into one sentence can cause problems. If a sentence introduces an object, gives conditions that are held fixed, describes an operation, explains a comparison, gives a justification, and states a conclusion, readers have to keep track of long modifiers while working out how the pieces relate. Even a grammatical sentence can make it hard to tell which claims fall within the scope of a condition.

Sentence length alone is insufficient to judge readability. A long sentence can state one claim while making it clear what each phrase modifies and where each condition applies. Splitting it into shorter sentences can make it harder to understand if the causal links or the scopes of the conditions are lost.

To detect these problems, we read the whole sentence, including its formulas, and check the subject, predicate, modifiers, conditions, and how they relate to each formula. A formula can express the predicate, so the absence of an English verb alone does not make the sentence incomplete. Likewise, when the role of a definition or proof is clear, its form alone is insufficient to identify a problem.

For presentation, we check the role of displayed formulas, what comparisons a table makes, and how the prose takes readers to the material it references. Even when there is a reference number, we check whether its destination supplies the necessary content and whether expressions of relative position match the actual placement. Problems involving the placement of formulas and tables are also checked in the compiled PDF.

Even when an equation number is correct, readers will have to look for the equation if it precedes a sentence that says it comes later. When an equation is moved, check both the number and words describing where it appears (see \appendixcaseref{case:reference-direction}{A24} for an example).

\subsection{Perspective 9: Benefits of Naming and Abstraction}\label{ux547dux540dux3068ux62bdux8c61ux5316ux306eux4fbfux76ca}

We ask both whether readers can determine what a name means and whether introducing it helps them understand. Undefined terms present a problem of insufficient explanation. Here, even a clearly defined term can merit examination.

A new name requires readers to remember what it denotes. Naming a condition that is easy to state directly may only give readers one more thing to remember if the name is seldom used again. A name can help organize the exposition when it brings together a construction used repeatedly or singles out a property shared by several results.

We also ask what using an abstraction helps readers see. It may reveal a common relationship, or it may obscure the concrete operations involved. The presence of technical terms and the length of a name cannot by themselves settle the question.

To detect these problems, we trace the definition and uses of a name and check what distinction it marks and which calculations or comparisons it aids. When considering a revision, we compare the explanation that uses the name with one that states the objects, operations, and conditions directly. We check whether both preserve the mathematical content and the necessary distinctions.

Standard terminology and names for nontrivial constructions that recur can be useful. When considering an explanation without a name, preserve the condition or relationship that the name conveyed. Replacing it with another abstract term can leave the original difficulty unresolved.

\subsection{Perspective 10: Roles of Negation, Internal Notes, and Repetition}\label{ux5426ux5b9aux5185ux90e8ux4f5cux696dux6587ux53cdux5fa9ux306eux5f79ux5272}

We examine what negations, reports of work done, and restatements convey to readers at that point. Because they serve different functions, decisions about removing them depend on what each passage does.

When checking for \textbf{overly defensive writing}, as described in Section~2.5, we ask what specific misunderstanding a caveat prevents and where it belongs. When authors begin by listing theories outside the scope or methods they did not use, readers have to interpret each caveat before they know the claim. Place qualifications that prevent readers from overstating a result alongside the claim they qualify.

Internal notes include messages used to coordinate work between the author and the AI. \hyperref[sec:principle-other-factors]{Section~2.5} describes how such notes can enter the text intended for readers. We check whether internal identifiers, messages about transferring files, or reports of completed work take the place of an explanation for readers. Readers need to know what was examined, what was done to it, and what the work established. Keep information about the work when it explains a method needed for replication or makes clear what the evidence covers.

In examining repetition, we ask what repeated material does. An introductory overview, a theorem's assumptions, a proof's goal, and a restatement in a later application can serve different functions even if they convey the same content. We consider consolidating passages that do the same work along the same reading path, with no new comparison, interpretation, or information needed later.

An overview that states the role of a section can tell readers what will be examined before they read the proof. When an explanation needed for an inference comes after that inference, we examine it under the seventh perspective as premature use.

To detect these problems, we check separately what misunderstanding a negation prevents, what operation or evidence an account of the work conveys, and how repetition helps readers at that point. We ask whether removing a sentence would make readers interpret the result too broadly, misunderstand the method, or lose the connection to the next part of the argument. If a sentence contains both a necessary qualification and a dispensable account of how the work proceeded, keep the qualification and streamline the account.

\subsection{Where to Look Under Each Perspective}\label{ux5341ux306eux89b3ux70b9ux3068ux5c40ux6240ux306eux554fux984cux304bux3089ux5168ux4f53ux69cbux6210ux3078ux306eux5e83ux304cux308a}

Where to start depends on the perspective. For object identification, attribution, and syntax, a term or a single sentence is often a useful starting point. To check conditions, the grounds for inferences, and how proof steps correspond to claims, it may be necessary to read before and after the choice or calculation. The purpose and placement of explanations concern relationships between paragraphs or sections. The value of a name and the roles of negation and repetition may require comparisons with other uses of the same name or explanation. The table gives a starting point for each perspective and the questions to ask when reading further across paragraphs or sections.

\begin{longtable}{@{}>{\raggedright\arraybackslash}p{.23\linewidth}>{\raggedright\arraybackslash}p{.31\linewidth}>{\raggedright\arraybackslash}p{.40\linewidth}@{}}
\toprule
Perspective & Where to Start & What to Check Across Paragraphs or Sections \\
\midrule
\endhead
\bottomrule
\endlastfoot
1. Identifying the Objects &
Uses of a term or referring expression, definitions, antecedents, and links between names. &
Even if readers know the object's name, do they have to piece together its relationship to other objects from several places? \\
2. Definitions, Conditions, and Dependence on Choices &
Statements of conditions, sets from which objects are chosen, and what is fixed in advance. &
Do theorem applications, the order of acquiring information and making choices, and the order of averaging or optimization follow the same conditions throughout the argument? \\
3. Attributing Properties and Relations &
Subject, predicate, what modifiers in a noun phrase refer to, and the meaning of equality. &
Do definitions and later calculations support the property for the same object or the relation of the same strength as in the prose? \\
4. Grounds for Constructions, Counts, and Inferences &
The operation that constructs an object and the step to the next formula or conclusion. &
Are the lemmas, normalizations, substitutions, and conditions of application explained in the order that leads to the conclusion? \\
5. Matching Claims to Proof Steps &
The result of each step and the work still to be done. &
Does the proof establish each part of the claim, cover all cases, and prove the required directions? \\
6. Purpose and Connections of Explanations &
Questions answered by the surrounding paragraphs and changes in the object of attention. &
Can readers restate what question the phrases or sentences answer together and how the previous result is used in the next explanation? \\
7. Hierarchy and Placement &
Headings and subheadings, neighboring subsections, and the positions of preliminaries and applications. &
Is an explanation answering a single question split across locations? Do shared tools and the division between the main text and appendix match how the material is used? \\
8. Syntax, Formulas, and Presentation &
The claim in a sentence, the scope of its conditions, and the roles of formulas and tables. &
If a sentence is split or a display is reformatted, can readers still tell which conditions govern each claim, what is being compared, and what justifies the formulas? \\
9. Benefits of Naming and Abstraction &
The definition of the name and the distinction it makes at that point. &
Does it help readers make necessary distinctions or reuse material elsewhere? Does stating the content directly preserve the same relationships? \\
10. Roles of Negation, Internal Notes, and Repetition &
The misreading a sentence prevents, the operation or evidence it conveys, or the material it restates. &
Compared with other qualifications, pointers, and restatements, what necessary scope or function does it have? If passages are consolidated, will readers still have the information they need later? \\
\end{longtable}

For example, readers may know the antecedent of a referring expression and still be unable to tell why the object is introduced at that point. We then examine the purpose of the explanation as well as object identification. Even for the same passage, what to read depends on which relationship readers are trying to verify. Each perspective describes what readers have difficulty with. The connections between the explanations causing the difficulty determine both how much to read to diagnose the problem and how much to revise (Section~5.3). For instance, starting from one referring expression, we may check how the object is used throughout a section and find that it is enough to revise a single sentence to give the object's name at the point of use. Appendix~A gives detailed examples for each perspective. The index in \appendixref{sec:case-materials}{C.1} points to the corresponding cases and to detailed derivations where included.

\section{Reconsidering Mathematical and Discourse Structure}\label{ux5341ux306eux89b3ux70b9ux306bux57faux3065ux304fux5177ux4f53ux7684ux306aux5bfeux51e6ux4f8b}

\subsection{The Structure of the Proof and the Order of Explanations}\label{ux8aadux8005ux304cux8ffdux3048ux306aux3044ux5185ux5bb9ux3092ux5177ux4f53ux7684ux306aux554fux3044ux306bux3059ux308b}

The structure of the proof concerns how a mathematics paper derives its conclusions. The structure of the exposition concerns how it presents that reasoning to readers. When revising the structure of the proof, we ask whether an auxiliary object is needed, whether a different lemma would reduce the number of cases, or whether an intermediate construction can be bypassed to obtain the required bound directly. Which approach is available depends on what follows from the assumptions. When revising the structure of the exposition, we order the existing definitions, justifications, and conclusions so that readers can follow them and understand the role of each. The ten perspectives in Section~4 help us examine what readers can follow, from the referent of a term or the grounds for one inference to the purpose of a paragraph or the placement of a section. Whether the explanations need to be reordered or regrouped depends on the relationship that readers cannot follow.

For example, to use a lemma in the proof of a theorem, the object must satisfy the lemma's assumptions and the lemma's conclusion must supply the next claim needed in the proof. This is a mathematical dependency. In presenting the proof, we can state the theorem, open the proof by saying what bound would suffice, and then give the lemma. Even when the lemma is stated after the theorem, we can make it clear at the point of use where readers can find the justification. If we adopt a new argument that obtains the bound without the original lemma, we need to verify that it yields the bound under the same assumptions.

A single revision can involve both decisions. When extracting a lemma common to two proofs, we first check which assumptions hold at both points of use and what conclusion they require. We then decide where to place the lemma so that readers can recognize it as a tool shared by both proofs.

\subsection{Mathematical Exploration Before a Readability Audit}\label{sec:mathematical-search}

This subsection shows how to reconsider the course of a proof by looking for another proof or derivation under the same assumptions. The prompts below begin the search with Review. When using the kit's instructions for the same purpose, the entry point is Proof-structural Audit (\sectionlink{sec:workflow-handoff}{8.2}). The readability audit follows once an argument has been chosen. Given recent improvements in AI's mathematical reasoning, relatively concise instructions can ask AI to examine the whole manuscript and consider structural changes, including proof simplification, while preserving the original assumptions, claims, and results used later. If the argument to be used has already been chosen, the work begins by considering how to present it and checking whether readers can follow the explanations they need. \sectionlink{sec:workflow-handoff}{8.2} explains how these starting points relate to switching between author-directed and AI-led revision.

In Review, we ask AI whether it can reach the conclusion more directly under the same conditions. As in mathematical problem solving, the AI searches the whole manuscript for lemmas, transformations, and constructions that might help it find a more direct argument. This search takes place before the readability audit. For example, when considering the organization of the manuscript as a whole, we can ask, “Can the main result be derived more directly under the same assumptions? Can we also obtain the intermediate results used later?” This makes clear what must be preserved while leaving room to explore different approaches to the proof.

Making readability the main concern while searching for a solution can direct the work toward polishing the explanation of the existing proof and delay the search for another argument. We therefore retain the original assumptions and first look for a way to derive both the main result and the intermediate results used later. Before adopting a new proof, we check that the original claims follow and that the intermediate results required later are obtained under the conditions needed at their points of use. We then examine the readability of the chosen argument, including its discourse structure.

The following example gives instructions for revising the proofs and the organization of the paper, including simplifying proofs where possible. Review examines the whole manuscript and proposes changes. Plan checks the mathematical justification and the effects on the organization, then decides which changes to adopt. Revise implements those changes in the manuscript. The prompt asks the AI to consider simplifying proofs or derivations within the same Review, Plan, and Revise sequence used to prepare the common starting draft for the comparative trial (\sectionlink{sec:external-trial-methods}{11.1}).

\Needspace{8\baselineskip}
\par\medskip\noindent\textbf{Conditions for All Three Operations}\par\nobreak
\begin{quote}
\caseenglishfont
Preserve the original mathematical claims and assumptions. If you find a mathematical concern, record its location and explain the concern in the review report. If a proposed change cannot be justified under the original assumptions or requires a mathematical decision by the author, defer it and any changes that depend on it. Continue with revisions that are independent of the unresolved issue.
\end{quote}

\par\medskip\noindent\textbf{Review: Structural revision, including proof simplification}\par\nobreak
\begin{quote}
\caseenglishfont
Read the attached LaTeX manuscript as a researcher in the field reading it for the first time. Identify places where changes to the order or grouping of lemmas, proofs, or sections would help readers follow the argument.

As part of this review, consider whether a different lemma, a shorter derivation, or a common argument for several results would improve the organization of the paper. For each promising proposal, identify the affected passages, explain how the change would improve the organization, and give enough of the mathematical argument to assess it. Identify any intermediate results used later and explain how they would be retained or re-established under the assumptions needed at each use. State which steps still need verification before the proposal can be adopted.

Save your findings in a review report and leave the manuscript unchanged.
\end{quote}

\par\medskip\noindent\textbf{Plan: Decide which changes to adopt}\par\nobreak
\begin{quote}
\caseenglishfont
Read the review report and the manuscript it refers to. Identify the issues to prioritize, the passages affected, and the mathematical content that must be preserved. For each proposed structural change, compare it with a local revision. Explain what the new structure would make easier to follow and which definitions, assumptions, explanations, or references would need to move or be made explicit.

Before adopting a change to a proof or derivation, check its mathematical justification and determine where each intermediate result needed later would be established under the required assumptions. State whether a substantial structural revision is warranted. Record the changes you adopt, the source manuscript, and the checks to carry out after revision. If no substantial structural revision is warranted, record that decision and why. Save the plan or decision and leave the manuscript unchanged.
\end{quote}

\par\medskip\noindent\textbf{Revise: Implement the adopted plan and check affected passages}\par\nobreak
\begin{quote}
\caseenglishfont
Read the source manuscript named in the adopted plan and revise it accordingly. If you consolidate or replace a derivation, write out the necessary reasoning and retain or re-establish any intermediate results used later. Make the adopted changes to the order or grouping of lemmas, proofs, or sections, and update the relevant explanations and cross-references.

Check the revised arguments and each affected later use, including the assumptions under which a result is applied and the reference that leads the reader to its justification. Save the revised LaTeX manuscript and a report stating what changed, what you checked, and what remains unresolved.
\end{quote}

These instructions ask AI to look for opportunities to simplify proofs as it reconsiders the structure. Before revising the text, it checks where the results needed later will be established. Section~5.3 considers the order and placement of the exposition and also examines when related work calls for reconsidering the question in the introduction and the placement of the main results.

\subsection{How Much of the Exposition Should We Revise?}\label{ux5c40ux6240ux88dcux8db3ux3068ux518dux914dux7f6eux5927ux304dux3055}\label{ux5c40ux6240ux88dcux8db3ux3068ux518dux914dux7f6eux3092ux5b9fux969bux306eux8aacux660eux3067ux6bd4ux8f03ux3059ux308b}\label{sec:diagnosis-and-range}

The point where a reader has a question, the amount of text needed to diagnose its cause, and the amount that needs revision can all differ. If readers cannot tell what a symbol means at the point of use, we first look for its definition. If that definition supplies the necessary information and makes clear which object the symbol denotes here, a reference can make the passage readable. If the object is defined but readers cannot tell why it was chosen, we explain the alternatives and the reason for the choice where readers encounter it. If readers have to piece together the comparison and its purpose from several locations, we consider bringing the explanation together.

To examine discourse structure in the sense of Section~2.4, we ask what question each paragraph answers and which later explanation uses that answer. In deciding how much to revise, we also distinguish between a relationship that has yet to be explained and an existing definition or justification that readers cannot reach from the point of use. Grosz and Sidner's account of discourse purposes, discussed in Section~3.2, draws attention to how the reader's question changes when a paragraph defining an object is followed by a paragraph explaining why it was chosen, even though both paragraphs concern the same object~\citep{GroszSidner1986Discourse}. The relations studied in Rhetorical Structure Theory (RST), including background, evidence, and contrast, also help identify what each paragraph contributes~\citep{MannThompson1988RST,RSTRelations}. A definition can provide the background for the next calculation, a lemma can justify an inference, and contrasting examples can show how the assumptions affect the result.

If one paragraph contains all the information needed at the point of use, a reference to that paragraph can let readers proceed. If the reason for a choice is missing near the definition and the conditions for comparison are elsewhere, we consider rearranging the material so that the definition, comparison, and application can be read together. A connective such as “therefore” can mark an inference, but readers still need access to the formula or conditions that justify it. When citing a lemma as justification, we check its assumptions and conclusion against the formula at the point where it is used.

In \caseref{case:transformed-weights} in Section~4.2, we rewrote the cost and constraint so that the transformed problem represented the same minimization problem. We now ask how to recover a pair $(x,y)$ attaining the minimum in the original variables from a solution of the transformed problem. The forward transformation is needed at the start of the minimization, and the inverse is needed when recovering the original pair. We therefore compare giving the formulas at their respective points of use with presenting the common groundwork first.

\begin{casecontinuation}[Order of Explanation When the Transformation Is Used Twice]{case:transformed-weights}

\caseheading[1.6]{Option A: Give the Formulas at Each Point of Use}

\begin{caseenglish}
At the minimization step, define $u=2x$ and $v=y$. The cost
$4x^2+y^2$ becomes $u^2+v^2$, and the constraint
$x+y=1$ is equivalent to $u/2+v=1$. Minimize the transformed cost
over this constraint.

If $(u,v)$ minimizes the transformed cost, use the inverse formulas
$x=u/2$ and $y=v$ to recover $(x,y)=(u/2,v)$. Since $u/2+v=1$, the
recovered pair satisfies $x+y=1$. Its cost equals the transformed
minimum, so it minimizes the original cost.
\end{caseenglish}

Option A defines the transformation at the start of the minimization and gives the inverse when recovering the original pair. The next option gives the formulas shared by those two steps together in advance.

\caseheading[1.7]{Option B: Give the Transformation and Its Inverse Together First}

\begin{caseenglish}
Before the minimization, define $u=2x$ and $v=y$, with inverse
$x=u/2$ and $y=v$. The cost $4x^2+y^2$ is
$u^2+v^2$, and $x+y=1$ is equivalent to $u/2+v=1$.
These formulas will be used to minimize the transformed cost and to
recover a minimizing pair in the original variables.

At the minimization step, use this correspondence to minimize
$u^2+v^2$ under $u/2+v=1$.

If $(u,v)$ minimizes the transformed cost, the stated inverse gives
$(x,y)=(u/2,v)$. By the same correspondence, this pair is feasible and
attains the minimum in the original problem.
\end{caseenglish}

Both versions give the transformation and its inverse, show that the costs agree and the constraints are equivalent, and explain how to recover a minimizing pair in the original variables. Option A provides each formula where it is needed. With Option B, readers learn as they read the preliminaries that the same correspondence is used for minimization and for recovering the original pair.

At the minimization step, readers need to know why the cost becomes a sum of squares and what constraint applies to the new variables. When returning to the original variables, they need to know how to transform the solution back and why the resulting pair satisfies the original constraint and has the same cost. If the formulas are used only once, giving them at the point of use suffices. If two calculations use the same correspondence and we want readers to see that in advance, we can put the transformation and inverse together in the preliminaries, as in Option B, and refer to them from each point of use. When the preliminaries and uses are far apart, the reference should let readers identify which formula they need. For example, changing the transformed constraint to $u+v=1$ would give a different problem. After choosing how to place the material, we check that both points of use preserve the correspondence between the original and transformed constraints and costs (Section~7.4).
\end{casecontinuation}

Readers may understand each sentence yet still have trouble seeing how the sections answer the paper's central question. We first check the question posed in the introduction and the main result. We then trace which definitions or results each section draws on, what it establishes, and where its results are used later. In Case~1, the minimization and the recovery of the solution rely on the same correspondence between the variables, so we considered presenting it in shared preliminaries. If two proofs far apart use the same definition, we can likewise identify what they share and place it where readers can find it from both points of use. Section~10.1 applies this approach to an actual manuscript.

When revising the organization of the paper as a whole, we examine how much of the question previous work answers and use that comparison to decide which question to put at the center of the introduction. For each conclusion in the main results, we compare assumptions, conclusions, and proofs to distinguish what prior work establishes directly, what follows by applying that result under the conditions of the present manuscript, and what requires a further argument. If an application or extension takes substantial work, we also make clear what it newly establishes. We then reframe the question in the introduction so readers can tell which parts prior work answers and which parts the paper answers.

Once the central question is clear, we identify the conclusions that answer it and the results needed as groundwork. If a bound obtained by applying a prior result supports a later proof, one option is to state the bound as a preliminary result or auxiliary proposition, with its source and conditions of application, and put the answer to the central question in the main theorem. If several results are needed together to answer the question, we state the answer as the main result and show in the proof how each result contributes to it. For example, if an existing upper bound agrees with a lower bound proved in the manuscript, the main result can identify the best constant, and the proof can give the grounds for both bounds. If the current structure already makes each result's role clear, it may suffice to add the source and explain the relationship where needed. \sectionlink{sec:workflow-handoff}{8.2} describes how to plan a structural revision informed by prior work.

Choose the smallest unit of text that lets readers follow the necessary explanation as a whole. If they need to see how a definition, a comparison, and an application are related, revise the unit that contains all three. Checking an entire section may show that changing a brief pointer suffices. An apparently local problem with a word can call for reorganization if readers must piece together its definition, conditions, and uses from different sections. Assess the extent of a revision and its effect on the mathematics separately. Moving a paragraph can preserve the claim and its justification, whereas replacing a single word can change a condition or a conclusion~\citep{FaigleyWitte1981Revision}.

\section{Design of the Three Stages and the Roles of Audit and Plan}\label{ux8aacux660eux306eux95a2ux4fc2ux3092ux8abfux3079ux6bb5ux843dux3068ux7bc0ux306eux69cbux6210ux3092ux6539ux3081ux308b}

\subsection{Why Audit, Plan, and Revise Are Separate}\label{sec:three-operations}\label{sec:principle-switch}

When language models are given many instructions at once, they may skip some of them. Jaroslawicz et al.\ asked models to include specified words in a report. As the list grew, models left out more of those words. For most models, the reports remained largely coherent~\citep{JaroslawiczEtAl2025IFScale}. Smyth et al.\ also report that, on tasks involving several files, AI sometimes skipped some files and left that omission unreported in the final report~\citep{SmythEtAl2026OverclaimBench}.

For a mathematics manuscript, too, asking AI to detect obstacles, design fixes, and revise the text in one request can make it hard to tell from the returned draft how much of the manuscript it checked. For example, a careful revision of problems found in the first half does not show whether AI examined the proofs in the second half. We therefore limit the work assigned in a single request and separate the search for obstacles across the manuscript from deciding how to address particular findings. Audit first records the locations of obstacles and the evidence for the findings, then passes the findings to Plan in the next request. After a plan is adopted, Revise changes the text. Wu et al.'s AI Chains also passes the output of one stage to the next so that users can inspect intermediate results~\citep{WuTerryCai2022AIChains}.

\Needspace{4\baselineskip}
Sections~6 and~7 use \caseref{case:transformed-weights} from Section~4.2 to show how an audit finding leads to revised prose. The original variables $x,y$ satisfy $x+y=1$, and the cost is $4x^2+y^2$. \passageref{1.2} describes a change of variables that expresses the cost as a sum of squares, but readers cannot trace the transformed constraint. We use Audit to locate the difficulty, Plan to determine the explanation needed, and Revise to produce the prose and formulas in \passageref{1.3}.

Detecting an obstacle to understanding means finding where and what a reader cannot follow and showing the grounds for that judgment. Characterizing a problem means identifying the information or relationships involved. The ten perspectives can guide the search, and mapping each finding to a perspective is optional during detection. The revision plan develops the characterization needed to address the problem.

We separate detection from planning so that work on a repair does not take time away from examining the rest of the manuscript. Audit records where the reader cannot follow the text, what the reader cannot follow, and the evidence in the manuscript. Plan checks the findings against the manuscript, identifies the relevant perspectives, and decides what to explain and where. Revise implements the plan in prose, formulas, and references, and checks the revised text.

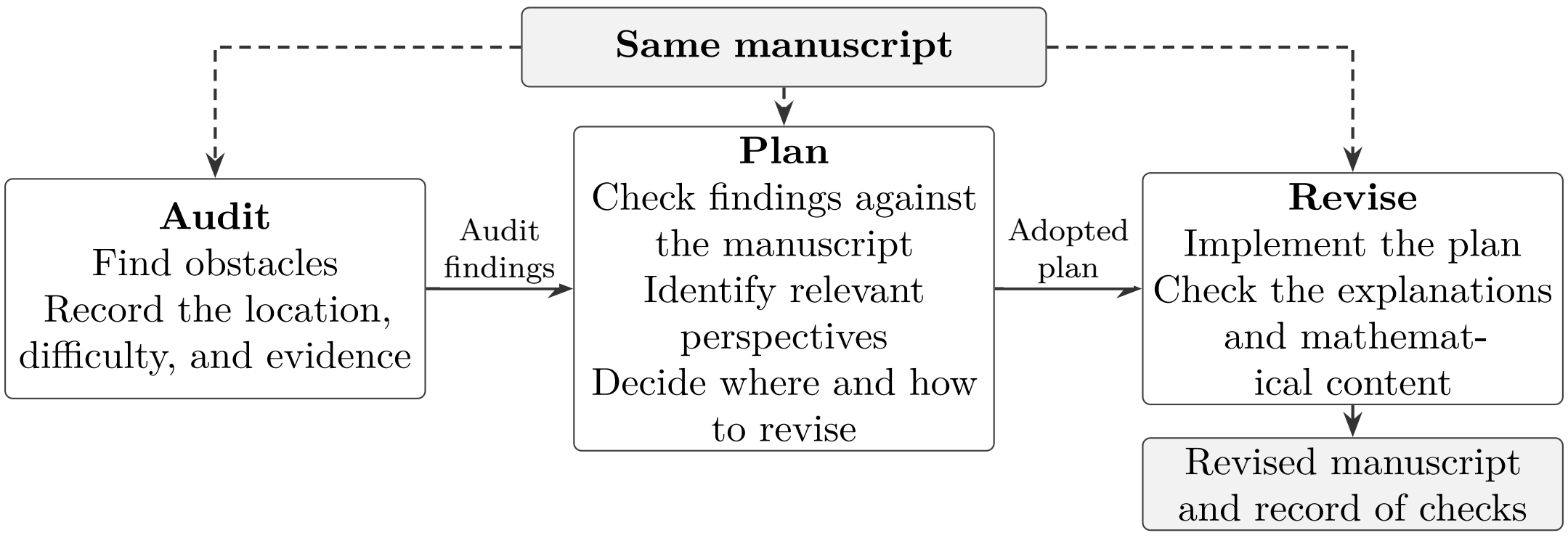
\begin{figure}[H]
\centering
\begin{tikzpicture}[
  >=Stealth,
  stage/.style={draw=black!75,rounded corners=2pt,align=center,
    text width=3.65cm,minimum height=2cm,inner sep=2.5pt,font=\small},
  source/.style={stage,text width=4.6cm,minimum height=.72cm,fill=black!5},
  result/.style={stage,text width=3.65cm,minimum height=.72cm,fill=black!5},
  flow/.style={->,thick,draw=black!80},
  consult/.style={flow,densely dashed},
  transfer/.style={font=\scriptsize,align=center,fill=white,inner sep=1pt}
]
  \node[stage] (audit) at (-5.18,0)
    {\textbf{Audit}\par Find obstacles\\Record the location,\\difficulty, and evidence};
  \node[stage] (plan) at (0,0)
    {\textbf{Plan}\par Check findings against\\the manuscript\\Identify relevant perspectives\\Decide where and how\\to revise};
  \node[stage] (revise) at (5.18,0)
    {\textbf{Revise}\par Implement the plan\\Check the explanations\\and mathematical content};
  \node[source] (source) at (0,2.2) {\textbf{Same manuscript}};
  \node[result] (result) at (5.18,-1.78) {Revised manuscript\\and record of checks};
  \draw[consult] (source.west) -| (audit.north);
  \draw[consult] (source.south) -- (plan.north);
  \draw[consult] (source.east) -| (revise.north);
  \draw[flow] (audit.east) -- node[transfer,above] {Audit\\findings} (plan.west);
  \draw[flow] (plan.east) -- node[transfer,above] {Adopted\\plan} (revise.west);
  \draw[flow] (revise.south) -- (result.north);
\end{tikzpicture}
\caption{The three stages of a readability revision that starts with Audit. They all refer to the same manuscript. Audit passes its findings to Plan, which passes the adopted revision plan to Revise.}
\label{fig:kit-workflow}
\end{figure}

\Needspace{13\baselineskip}
Figure~\ref{fig:kit-workflow} shows the roles and outputs of the stages when the workflow starts with Audit.

The working hypothesis in Section~2.3 is that AI may supply an inference on its own and then overlook that the manuscript leaves it unexplained. Even when the AI can supply the inference itself, Audit checks whether readers can trace the justification from the point of use and records any obstacle it finds. If readers cannot follow a nontrivial step between two formulas, for instance, Audit checks the starting formula, the formula reached, and the justification given in the manuscript. It then records the finding and moves on.

Plan reconstructs omitted derivations as needed, identifies the relevant perspectives, and compares possible revisions. This division keeps long rederivations and comparisons of possible changes out of the recording of each finding, allowing Audit to attend to other parts of the manuscript. Recording the relationships readers cannot establish and the evidence for that judgment first also makes it possible to check the finding against the proposed revision later.

\subsection{The Grounds Audit Checks and What a Finding Records}\label{ux6570ux5b66ux7684ux4f9dux5b58ux3068ux8aacux660eux4e0aux306eux95a2ux4fc2ux3092ux5206ux3051ux3066ux8aadux3080}\label{ux6570ux5b66ux7684ux306aux4f9dux5b58ux3068ux8aacux660eux4e0aux306eux95a2ux4fc2ux3092ux5206ux3051ux3066ux8aadux3080}
\label{sec:omission-boundary}\label{sec:reader-evidence}

Mathematics papers can keep explanations concise by drawing on calculations familiar to specialists or on definitions and lemmas already stated. For example, there is no need to reproduce a proof of a standard inequality. Its application to the current formula can be brief if the preceding definitions or a usable reference make clear which quantities to substitute and why the assumptions hold. If several substitutions are plausible, or if verifying the assumptions requires a nontrivial argument specific to the manuscript, readers may be unable to follow the inference even when the resulting formula is correct.

Zinn proposes a framework combining discourse representation and proof planning to reconstruct implicit premises and implications in mathematical texts~\citep{Zinn2003MathematicalDiscourse}. In Audit, if we can reconstruct the meaning, we check which of the information we used the intended reader can obtain from the text up to that point, from clear references, or from standard knowledge in the field. If reconstructing an inference requires putting together later proofs, we check whether readers have a path to the justification from the point of use. A reference that supplies the necessary justification counts in the assessment.

Audit can begin with the use of a term or formula and trace its justification. It can also begin with the paper's question or main result and trace the role of each section or lemma. Studies of mathematicians describe both line-by-line reading of proofs and reading in larger units~\citep{WeberMejiaRamos2011ProofReading}. Either way, a finding gives the location, the relationship readers cannot establish, and the passage that supports that judgment. Each finding concerns a specific relationship that readers cannot check. If one missing explanation raises several questions, a single finding can record how they are connected. If an explanation would answer one question raised by a sentence and leave another open, record the distinction. The comprehensive audit (V1, \sectionlink{sec:audit-method-selection}{8.3}) uses the ten perspectives to guide detection. Findings can be recorded without assigning them to perspectives. During Plan, we identify the perspectives relevant to resolving the recorded findings. If checking the justification calls for a long rederivation, record how far readers can follow the manuscript and which step they cannot follow, then move on. If a reference is unavailable, record how it bears on the judgment and what could not be checked. Record unverified questions of mathematical validity separately from findings about the exposition. A concise record of each obstacle is compatible with giving each finding an identifier so it can be referred to later in a ledger. Section~8 explains how each audit reads the manuscript and how findings are recorded.

For \passageref{1.2} in \caseref{case:transformed-weights}, the finding is “At the point of minimization, the correspondence between the original and new variables is unstated, leaving readers unable to verify the transformed constraint.” \passageref{1.1} gives the original constraint $x+y=1$ and cost $4x^2+y^2$. \passageref{1.2} states that the new cost $u^2+v^2$ is to be minimized under the transformed constraint. Neither passage defines the change of variables or refers readers to its definition. The missing link between the original and new variables also makes the constraint impossible to trace. We record one finding about that relationship.

For example, AI may infer $u=2x$ and $v=y$ from the two formulas for the cost. It still needs to check whether the manuscript shows that correspondence. If intended readers cannot establish the correspondence between variables and constraints from the text, usable references, and standard knowledge in the field, Audit records the omission and excludes the formula reconstructed by AI from the evidence in the manuscript. If the only reference is unavailable, note its location and what remains unchecked. Plan can then determine whether that reference supplies the justification. In this example, once $u=2x$ and $v=y$ are stated, readers can substitute $x=u/2$ and $y=v$ into $x+y=1$ to obtain $u/2+v=1$. In \passageref{1.2}, the transformation itself is unstated, so readers cannot tell what the new variables denote or how the transformed constraint follows. Audit records this as one finding: the missing definition prevents readers from tracing how the constraint is rewritten.

\subsection{Using Plan to Determine What to Explain and How to Revise}\label{sec:joint-views}\label{ux8ad6ux6587ux306eux554fux3044ux304bux3089ux5168ux4f53ux306eux69cbux6210ux3092ux76f4ux63a5ux8abfux3079ux308b}

In Plan, we return to the passages identified by the findings. We examine the premises, points of use, and related examples as needed. We identify the corresponding perspectives among the ten and record their numbers and names in the plan. If we cannot determine the correspondence, we record why. When several perspectives apply, we use each to determine what readers need to know. A single passage can leave several questions open. Readers may be unsure what an object is, where a condition applies, or what justifies an inference. We check whether one explanation can answer several questions or whether they require different information. If rereading the text or a reference shows that readers can already obtain the necessary explanation, we record why no revision is needed. If the same definition or paragraph can resolve several findings, we combine their repairs and record which findings the change addresses.

At the start of a standard Plan, count the confirmed findings in each selected, completed Audit report separately. A count of zero to two is a practical threshold for revisiting a passage when that report gives a concrete reason to suspect an oversight. If there are zero confirmed findings, look for clues in the report that identify a specific location. If there are one or two, examine clues to obstacles other than those already reported, for example a finding initially withdrawn or an inference judged sufficiently explained. In either case, keep to the original Audit's question and scope and check the indicated passages and references in the same version of the manuscript. If this confirms an overlooked obstacle, record the original report and clue, the location, what readers cannot follow, and the evidence in the source text as an additional Plan finding. Incorporate it into the revision plan. Preserve the original Audit count and findings in the record. If there are no findings that warrant revision and no well-grounded clues, record that no revision is needed. With three or more confirmed findings, proceed as usual by planning from the findings obtained.

When a finding is first received, the cause and the appropriate revision may still be unclear. For example, if readers cannot determine a condition, we consult the definitions of the relevant perspectives and their examples. We distinguish between a condition that is unstated, one that is stated but cannot be reached from the point of use, and one that can be read but lacks a justification for applying it to the object at hand. Adding a sentence that states the condition helps when knowing the condition is enough for readers to proceed. If the grounds for applying it are missing, we return to the manuscript to check how the object satisfies the assumptions and to examine any intermediate derivation. When necessary, we derive formulas that supply the missing explanation and compare available proofs to see which could show readers the justification under the original assumptions.

Returning to the change-of-variables example in \passageref{1.2}, the first perspective, “Identifying the Objects,” calls for the plan to define $u=2x$ and $v=y$. The second perspective, “Definitions, Conditions, and Dependence on Choices,” calls for stating the feasibility condition $u/2+v=1$ in the new variables. The fourth perspective, “Grounds for Constructions, Counts, and Inferences,” calls for deriving the new condition by substituting the inverse transformation $x=u/2$, $y=v$ into the original constraint and checking how feasible pairs in the two problems correspond. The plan records these three points as information readers need. After revision, we check that feasible pairs correspond one-to-one and that the cost is preserved. As in the original passage, the purpose of the transformation is to express the cost as a sum of squares.

In the passage under audit, \passageref{1.2}, the transformation is used for the minimization at that point, and there is no existing explanation that readers can use. We therefore put the transformation and the correspondence between constraints immediately before the minimization. If the same correspondence is used elsewhere, as when recovering the original solution, we also consider presenting it in one place and referring to it at each use, as in Section~5.3. If an earlier section already gives an adequate derivation, clarifying the reference may suffice. Here we choose among the placements considered in Section~5 in light of the finding and its mathematical grounds. When the choice is difficult, we compare short formulations or formulas for each option so that it is clear where readers would find each part of the explanation.

The plan passed to Revise records the numbers and names of the relevant perspectives, the passages to revise, the explanations or formulas to add, where to put them, the conditions and conclusions to preserve, the affected points of use, and what to check afterward. In this example, it can give the following directions. “Before the minimization, show the transformation and its inverse and state how the constraints correspond. Check in the revised manuscript that the constraints correspond in both directions and that the costs agree.” If a new result must be proved or an assumption or conclusion must change, specify where the argument needs additional justification and how the scope of each affected claim would change. The author decides whether to accept the change. Plan can still prepare repairs that can proceed independently. Revise uses the resulting plan to produce the prose that readers will see.

\section{Revising the Manuscript Using the Ten Perspectives and Examples}
\label{aiux306bux3088ux308bux6539ux8a02ux5f8cux306eux5185ux5bb9ux4fddux6301ux3068ux518dux78baux8a8d}

\subsection{Using Perspectives and Examples to Draft Revisions}\label{sec:revise-with-examples}

Plan characterizes each issue using the relevant perspectives and identifies what the readers cannot determine, such as the object, a condition, or the grounds for an inference. It also decides what explanation to add and which conditions or conclusions to preserve. The AI carrying out Revise uses this characterization and the adopted plan to find examples that address the same kind of question.

In the examples, the AI compares the original and revised passages to see what each sentence or formula makes clear and which definitions or assumptions support the explanation. In contrasting examples where a brief passage is already clear, it checks what definitions, preceding explanations, and references are available to the reader. The AI compares these cases with the definitions, assumptions, formulas, and surrounding argument in the target manuscript. It decides which points to explain first, which to express in formulas, and where to use references, then drafts the revised passage. The perspectives supply the questions to ask, and the examples illustrate ways of writing and the conditions under which they work. The method leaves these decisions to the AI without specifying detailed rules for rewriting each passage.

We first take the finding and plan from Section~6 and show the decisions that lead from \passageref{1.2} of \caseref{case:transformed-weights} to the prose and formulas in \passageref{1.3}. This example was constructed to illustrate the method. We then check the revised passage and consider where to place the explanation if the same correspondence is used in two distant passages. Finally, we examine wording that changes what a claim is about and show how to record the outcome of a revision.

\subsection{Turning the Change-of-Variables Plan into Prose and Formulas}\label{sec:revise-transformed-weights}

\passageref{1.2} explains that the goal is to write the cost as a sum of squares, but it leaves the new variables undefined and the transformed constraint unstated. The plan in Section~6.3 calls for giving readers three pieces of information before the minimization. Perspective~1, “Identifying the Objects,” calls for defining the new variables. Perspective~2, “Definitions, Conditions, and Dependence on Choices,” calls for stating the feasibility condition for the minimization. Perspective~4, “Grounds for Constructions, Counts, and Inferences,” calls for justifying the rewriting of the constraint. The AI carrying out the revision chooses how to convey this information by consulting the manuscript and relevant examples.

The AI compares \passageref{1.4}, which explains the transformation and its inverse, equality of the costs, and equivalence of the constraints in advance, with the shorter \passageref{1.5}, which relies on that explanation. The short passage can start with minimization because the reader already has those three pieces of information. The AI then checks whether the same information is available when readers reach \passageref{1.2}, the passage to revise. \passageref{1.1} establishes the original variables and the minimization problem. Writing a brief passage like \passageref{1.5} requires an explanation like the one in \passageref{1.4}. The plan in Section~6.3 places that explanation immediately before the minimization. The AI then considers in what order to present the purpose of the transformation, its formulas, and the operation that rewrites the constraint so that readers can see how they fit together.

\passageref{1.3} gives the English text that results from this decision. It carries forward the purpose stated in the original passage in the words \emph{To write the cost as an ordinary sum of squares}. To address Perspective~1, the passage immediately gives $u=2x$ and $v=y$, defining the new variables in terms of the original ones. Readers encounter the purpose of the change of variables and the definitions together.

The next equation, $4x^2+y^2=u^2+v^2$, shows directly what the transformation achieves. After rewriting the cost, the passage states in one sentence that the inverse transformation $x=u/2$, $y=v$ is substituted into the original constraint $x+y=1$. The transformed constraint $u/2+v=1$ then appears on a separate line. The display gives the feasibility condition called for by Perspective~2, and the preceding sentence explains where it comes from, as required under Perspective~4. The instruction to minimize follows once both the objective and the feasibility condition are in place. The final sentence explains that the inverse transformation takes every feasible pair in the new variables back to a feasible pair in the original variables with the same cost. Readers can thus follow both the rewriting of the cost and the correspondence between feasible pairs from a single passage.

\subsection{Checking the Revision Against Readers' Questions and the Mathematics}\label{ux5fc5ux8981ux306aux8aacux660eux304bux3089ux672cux6587ux3078ux8ffdux52a0ux3057ux305fux672cux6587ux304bux3089ux6839ux62e0ux3078ux7167ux5408ux3059ux308b}\label{ux5909ux66f4ux3057ux305fux3053ux3068ux3068ux554fux984cux304cux89e3ux6d88ux3057ux305fux3053ux3068ux3092ux5206ux3051ux308b}

We use two checks to examine \passageref{1.3}. First we go from the reader's question to the revised text. Then we trace the explanation added to the text back to its mathematical justification.

Under Perspectives~1 and~2, readers need to know what the transformed variables represent and under what constraint they are to minimize. The revised passage first defines the variables with $u=2x$ and $v=y$. It then explains the substitution of the inverse transformation into the original constraint, yielding $u/2+v=1$. Readers can check both the transformation and the constraint before reaching the sentence that states the minimization.

Under Perspective~4, we check that transforming a feasible pair in the original variables gives a pair satisfying the new constraint and that the inverse transformation sends every pair satisfying the new constraint back to a feasible pair in the original variables. For corresponding pairs, $4x^2+y^2=u^2+v^2$. It follows that the two minimization problems have the same minimum value and that the transformation gives a one-to-one correspondence between minimizing pairs.

For other revisions, we likewise first locate the prose or formula that answers the question the revision was meant to resolve. We check whether the intended reader can follow the relationship using the explanation up to that point and usable references. We then check which original definitions, assumptions, calculations, or observations support each added or changed statement.

The two checks catch different problems. Stating $u+v=1$ immediately before the minimization makes the constraint easy to find, but gives an incorrect rewriting of the original constraint. Conversely, the correct constraint $u/2+v=1$ might appear elsewhere. Readers can use it only if they can reach it from the minimization. Even if the AI explains the correct correspondence in the conversation about the revision, we need to check that the explanation or a usable reference to it appears in the final text.

For the revised passage and every affected point of use, check the assumptions, definitions, and derivations on which the added explanation depends. Record any part of that justification still to be checked and where to look for it. Defer proposed changes whose mathematical grounds remain unverified, along with changes that depend on them. Independent revisions can proceed where their grounds have been checked.

\subsection{Checking Additions, Moves, and Shortenings at the Points of Use}\label{ux8ffdux52a0ux79fbux52d5ux77edux7e2eux306eux5f71ux97ffux3092ux4f7fux7528ux5148ux307eux3067ux8abfux3079ux308b}\label{ux6570ux5b66ux7684ux5185ux5bb9ux3068ux8aacux660eux304cux62c5ux3046ux4ed5ux4e8bux3092ux4fddux6301ux3059ux308b}\label{ux65b0ux3057ux3044ux914dux7f6eux3067ux8aacux660eux306eux5165ux53e3ux3068ux4f7fux7528ux5148ux3092ux78baux304bux3081ux308b}

Section~5.3 also considered how to recover a minimizing pair in the original variables from a solution of the transformed problem. Under Perspective~7, “Hierarchy and Placement,” the AI compares \passageref{1.6}, which gives the formulas at their points of use, with \passageref{1.7}, which gives the shared correspondence first. In \passageref{1.6}, readers find the transformation and constraint at the minimization and first see the inverse transformation at the recovery step. An advantage of \passageref{1.7} is that readers learn from the preliminaries that the same correspondence will be used in both later calculations.

If the decision in Section~5.3 is to give the shared groundwork first, the AI uses \passageref{1.7} as a guide and groups the transformation and its inverse, the equality of costs, and the equivalence of constraints in the preliminaries. It explains there that both the minimization and the recovery will use these facts. At the minimization, it gives the transformed cost and constraint using the correspondence established in the preliminaries. At the recovery step, it gives the inverse transformation to apply to the minimizing pair and explains why the resulting pair satisfies the original constraint and has the same cost. After making this change in placement, we check that readers can trace the transformed constraint from the minimization and the inverse transformation and original constraint from the recovery step.

When changing the placement or wording of an explanation in another manuscript, we check the conditions needed at each point of use and the function the explanation served before revision. To preserve the mathematics, we first check which objects are under consideration and under what conditions. We also distinguish between claims about every object and claims that one object can be chosen. Moving a choice from before information is available to a point where it can depend on that information changes the problem, even if the formula looks the same.

When matrices are involved, we check on which subspace the computation is carried out and under what conditions inverses or logarithms can be taken there. For a positive semidefinite matrix, the support is the sum of the eigenspaces for positive eigenvalues, and its dimension is the rank. A calculation for the positive definite case requires further justification for objects with zero eigenvalues. We also preserve which variables constants can depend on, whether boundary values are included, and the order in which limits are taken. We check the formulas against the prose, including the stated scope of their application.

To preserve explanations, we check the question, the objects compared, the reason for introducing something, how an operation produces the object to be evaluated, the basis for the calculation, the result used in the next step, and any pointers readers need. Even if all the formulas remain, losing the reason for comparing two of them removes the function of that explanation. Shortening the prose can bring back the original problem if readers again have to piece together intermediate relationships from separate passages.

\begin{longtable}{@{}>{\raggedright\arraybackslash}p{.31\linewidth}>{\raggedright\arraybackslash}p{\dimexpr.69\linewidth-2\tabcolsep\relax}@{}}
\toprule
What to Preserve & What to Check in the Final Text \\
\midrule
\endhead
\bottomrule
\endlastfoot
Objects and conditions & Can readers trace the definitions and the admissible range from each point of use? \\
What each calculation proves & Which formulas or results support which parts of the conclusion? \\
Strength of the claim & Has the conclusion been strengthened, for instance from a candidate to optimality or from approximation to attainment? \\
Function of the explanation & Can readers still tell what is compared, why an operation is performed, and what the next step uses? \\
Citations and justification & Does what the reference actually establishes apply under the assumptions used here? \\
Scope of computations and observations & Can readers distinguish reevaluation, rerunning a computation, agreement between stored values and formulas, and a mathematical guarantee? \\
\end{longtable}

When consolidating repeated passages or moving a definition, we preserve the same assumptions, quantifiers, conclusions, and results needed later. For example, rewriting a bound for one chosen object so that it appears to apply to other objects changes the scope of the conclusion.

When adding an explanation, we check whether new nouns or adjectives change the range of objects or the strength of the conclusion. We check the manuscript's definitions to determine what a condition applies to, how a choice is made, and which choices the claim says the result is independent of. Even a word added to make a sentence read naturally can introduce a mathematical condition.

After moving premises or calculations earlier, we also check the function of the brief statements that rely on them. A sentence that previously lacked explanation may work as a summary of the result in the new arrangement.

When moving an explanation, we read the text in its new order from the explanation's first appearance to the theorems, proofs, applications, or overviews that use it. If a proof has moved to an appendix, for example, we check whether the main text leads readers to the necessary justification. Along with reference numbers, we check words such as \emph{above}, \emph{below}, and \emph{later} against the new order (Section~4.9). When redirecting references to a shared lemma, we check at each point of use that the object satisfies its assumptions and that its conclusion supplies what is needed there.

When shortening a passage, we examine the conditions, comparisons, and pointers supplied by the deleted text. We check whether the remaining text and its references convey the same information, and whether the function of the section and the scope over which conditions are fixed remain clear. A bound that holds after a condition has been fixed should retain that restriction.

When moving a condition into a shared setup, we consider both readers who read continuously and readers who consult the theorem on its own. A brief pointer can help the latter find the necessary assumptions. A distant point of use still needs a path to the condition, even if it has already been stated once.

Matching passages before and after revision helps with these checks. Work on aligning texts across manuscript versions gives a background for this task~\citep{JiangEtAl2022ArXivEdits}. A current omission can be identified and addressed without locating the version in which it first arose. If claiming that the revision introduced a new omission, compare the same claim and points of use before and after the revision. When checking the completed manuscript, give priority to whether the final text supplies the relationships readers need.

\subsection{Choosing Wording That Preserves the Mathematical Claim}\label{ux6570ux5024ux8a08ux7b97ux5f15ux7528ux6982ux8aacux306eux4e3bux5f35ux3082ux7167ux5408ux3059ux308b}\label{ux6570ux5b66ux7684ux306aux4feeux5fa9ux3068ux4e3bux5f35ux306eux7bc4ux56f2ux306eux5909ux66f4ux3092ux660eux793aux3059ux308b}\label{ux65e2ux51faux306eux4f8bux3067ux4f55ux3092ux78baux8a8dux3059ux308bux304b}

In Case~1, the pairs satisfying the constraints before and after the transformation correspond one-to-one, and corresponding pairs have equal costs. The statement “The two minimization problems are the same” leaves unclear what is equal and what corresponds under the transformation. The statement “The minimum values agree before and after the transformation, and the minimizing pairs correspond under the inverse transformation” lets readers check equality of the values and correspondence of the solutions separately.

This statement rests on two facts. The change of variables is a bijection between the original and transformed feasible sets, and corresponding feasible pairs have equal costs. When adding a statement about values or solutions, check whether the original claim guarantees equality of values, attainment of the minimum, or a correspondence between solutions.

\Needspace{17\baselineskip}
\subsection{Recording What Was Checked and What Remains Unresolved}\label{ux518dux78baux8a8dux306eux7bc4ux56f2ux3068ux6b8bux308bux554fux984cux3092ux5177ux4f53ux7684ux306bux5831ux544aux3059ux308b}

The table follows the same finding about the change of variables in \caseref{case:transformed-weights} from Audit through planning, revision, and verification.

\begin{longtable}{@{}p{.19\linewidth}p{.74\linewidth}@{}}
\toprule
Stage & Record for the change of variables \\
\midrule
\endhead
Audit\newline (Section~6.2) & \passageref{1.2} leaves the correspondence between the original and new variables unstated, so readers cannot verify how the original constraint is rewritten. \\
Plan\newline (Section~6.3) & Define the new variables, display the new constraint, and derive it by substitution before the minimization. \\
Revise\newline (Section~7.2) & \passageref{1.3} gives the transformation and its inverse, then substitutes the inverse into the original constraint. \\
Checks\newline (Section~7.3) & The reader can find the derivation before the minimization. The feasible sets correspond in both directions, and the cost agrees on corresponding pairs. \\
\bottomrule
\end{longtable}

For example, the finding in Section~6.2 concerns \passageref{1.2}. Readers cannot tell from that passage how the variables correspond or what constraint the transformed minimization problem imposes. Link the finding to the plan in Section~6.3 and the revision in \passageref{1.3}. To record implementation, identify where the transformation formulas and the constraint were added before the minimization. For the verification, record that substituting the inverse transformation into the original constraint gives $u/2+v=1$, that feasible pairs correspond in both directions, and that the cost is preserved. If the formulas have been added but the correspondence has yet to be checked in both directions, record that check as pending. When a revision restates both equality of the values and correspondence of the solutions, verify the explanation supporting each in the final text and record the result.

Verification is complete once the final text contains the necessary explanation and the original assumptions and grounds support it. We make this judgment by examining the text readers will see. The number of revision rounds and successful compilation are separate considerations.

The report distinguishes what changed, what evidence was actually examined, what was verified in the final text, and what remains unchecked. For each resolved readability question, identify the prose or formula that answers it. For each pending item, identify the conditions or references needed to check it. Record separately whether the necessary explanation has been restored and whether the mathematical conditions it relies on have been verified. The scope of verification is limited to what was checked.

Reviewing its own work in the same context, conducting a separate review without an account of how the revision was made, and evaluating readability with human readers are distinct checks. A claim of independent verification requires a separate review. Rereading from the intended reader's perspective alone is insufficient to establish that human understanding actually improved. Such a claim requires a separate evaluation with specified readers and tasks.

If omissions continue, repeating the same request is insufficient. Reconsider what the review asked about, what context was assumed available to the intended reader, how the passage differs from examples needing no revision, and what relationships were supplied without noticing. If parts of the necessary explanation are scattered across the manuscript, reconsider its structure.

\paragraph{Recording Verification for Other Manuscripts}
If reorganizing an explanation reveals that the original assumptions cannot support the claim without a new condition or lemma, record which step needs justification and leave the decision to change the manuscript to the author. Adding a condition may alter the admissible objects or the scope of the conclusion.

A manuscript can leave a conclusion unjustified even when the conclusion follows from the assumptions. To report an omission in the exposition, identify the step whose justification is missing. Claiming that the conclusion does not follow in general requires a counterexample under the stated conditions or other grounds. Keep the mathematical judgment within what the evidence establishes.

In a manuscript involving numerical computations, distinguish objects produced during the calculation from those actually used after normalization or correction to satisfy constraints. If the text claims that conditions hold, check which object the reported values were computed for. In particular, when assessing the distance of the smallest eigenvalue from zero or the deviation from a constraint, check those values for the object actually used in the end. Extending a guarantee obtained by checking finitely many candidates or discrete points to a whole continuous domain requires a result that justifies the extension and the conditions under which it applies.

If stored values were reevaluated, give the resulting values and the scope of their guarantee. If a sequence of updates was regenerated, give the procedure and the conditions used to decide when to stop. If a figure was reconstructed, distinguish the original computation from the processing used to produce the figure. A guarantee of a finite error interval requires a bound that justifies it (see \appendixcaseref{case:saved-checks}{A29}, \appendixcaseref{case:stopping-mirror}{A30}, and \appendixcaseref{case:numerical-limits}{A31}).

For each citation, check what claim it supports as well as whether the bibliography entry is still present. When consolidating a citation that indicates a historical source of an idea with one that supports a theorem used in the proof, preserve both functions. Check whether the cited result applies to the argument here, keeping its assumptions and conclusions at their original strength. Manuscripts and conversation records document what happened in the cases they cover. Claims about general performance require separate evidence.

Read the abstract, introduction, and conclusion alongside the main text. An abstract may still refer to an earlier object or make a stronger claim after the detailed account has been corrected. Conversely, a summary may drop a condition or result retained in the main text. Preserve the motivation, working hypotheses, and objective when reorganizing the manuscript. Match the overview of a procedure to the actual choices and dependencies in the technical sections. For example, previewing a result differs from reversing the stated order of a computational dependency. If the method chooses an auxiliary object and then determines the required size, preserve that dependency in the overview. For an argument involving limits, preserve the path to the truncation, the uniform bound, and the justification for the interchange.

\section{Implementing the Method with ReadabilityKit}\label{readabilitykitux306bux3088ux308bux65b9ux6cd5ux306eux5b9fux73fe}
\subsection{ReadabilityKit as a Natural Language System}\label{sec:natural-language-system}\label{ux5229ux7528ux8005ux304cux539fux7a3fux3068ux4f9dux983cux3092ux6e21ux3057ux3066ux304bux3089ux4f55ux304cux884cux308fux308cux308bux304b}\label{ux5b9aux7fa9ux96c6ux306eux6574ux7406ux3068ux518dux69cbux7bc9ux306eux7d4cux7def}

ReadabilityKit collects the instructions for auditing a mathematics manuscript, planning changes, and revising the text, together with detailed accounts of the ten perspectives and cases and exercises that guide judgment. For each stage it specifies in natural language what to do, which criteria and materials to use, and what to record. The author supplies these instructions and materials to a general-purpose AI along with the target manuscript.

We use the term \textbf{natural language system} for an arrangement in which the goals, criteria for judgment, and stages of a task are described in natural language and the AI reads them and makes judgments as it works on the material at hand. The designer can describe a task in a way that retains \textbf{the meaning, context dependence, and abstraction of natural language}. For example, a criterion can ask whether readers can follow the reasoning that leads to a conclusion. This question directs the AI to look for the assumptions, definitions, or earlier results that support the conclusion. It applies across manuscripts. For each proof, the AI uses the surrounding argument to identify which of those grounds matter, whether readers can find them, and what explanation would help.

\textbf{The cases show how the criteria apply to specific passages. They also explain what in each passage supports the judgment.} For example, the kit presents passages that need more explanation alongside passages where readers can trace the grounds even though the wording is brief. The AI compares the explanations available to readers in the two cases and uses that difference to decide what should be explained in the target manuscript. In this way, ReadabilityKit keeps the shared criteria abstract and uses cases and explanations to guide their application.

Consider where to place a lemma used in several proofs. A question the kit can ask is whether, at each use, readers can see why the lemma is invoked and how its assumptions are met. The same question applies to manuscripts with different numbers and orders of proofs. The AI examines which conclusion the lemma supports in each proof and where the necessary explanation appears. It then compares explaining the lemma near its first use with placing it earlier as shared preparation, and considers which arrangement lets readers find what they need at each use (\sectionlink{sec:diagnosis-and-range}{5.3}). A single criterion can thus lead to different decisions depending on the manuscript. The ten perspectives bring together such shared questions by drawing them out of specific audit items (Sections~4.1 and~9.1). The AI also compares original passages with their revised counterparts in the cases. It uses the changes that helped readers understand those passages to guide revisions to the prose, formulas, and references in the target manuscript (\sectionlink{sec:revise-with-examples}{7.1}).

Research on incorporating natural-language instructions into systems has proposed ways to share state with programs and to specify model inputs, how the interaction proceeds, and what requirements the output must meet~\citep{ChengEtAl2026SharingState,ScottiEtAl2026TamedInteractions}. In ReadabilityKit, the audit report passes information between stages. It tells the AI that prepares the revision plan where each obstacle occurs and what in the manuscript supports the finding.

The three stages in Figure~\ref{fig:kit-workflow} specify which judgments to make at each point. In Audit, the AI finds what readers cannot determine from the manuscript and records each location and the grounds for the finding. Plan takes these findings, characterizes the issues using the relevant perspectives, examines omitted derivations where necessary, and considers how to repair the text. Once the author passes on the adopted plan, the AI writes the revised text in Revise and checks the exposition against the mathematics. Even when the AI is asked to find the problems, the author can examine the plan and choose which changes to adopt.

Before auditing the target manuscript, the AI can practice finding obstacles in excerpts and comparing its findings with feedback. This lets it practice deciding what to record as an obstacle and which passage supports that judgment (\sectionlink{sec:pre-audit-practice}{8.5}).

OpenAI uses the term \emph{agent harness} for execution infrastructure that handles tasks such as invoking an AI model, using tools, and managing conversation state~\citep{BonamyChoi2026CodexHarness}. ReadabilityKit is a manuscript revision workflow for environments such as ChatGPT Work and Codex. The author selects a stage to run, and AI applies the kit's instructions and criteria to the manuscript. For example, in Plan the AI revisits the locations and grounds recorded during Audit and uses the relevant perspectives and cases to decide what explanation to add and where. The kit describes in natural language how the stages divide the work, what materials support the judgments, and what records are passed on. \sectionlink{sec:workflow-handoff}{8.2} explains how to choose stages for the intended revision.

The published instructions for the two \emph{Mathematics Paper Skills} discussed in Section~3.3 call for registering skills with the agent in use. Enomoto explains how to register them with Codex, Claude Code, and Gemini/Antigravity CLI. The skill that coordinates work across multiple models requires an environment that can launch subagents. A subagent is a separate AI worker to which the main agent assigns a task~\citep{Enomoto2026MathPaperSkills}. Loher instructs users to place four skills together in the skills directory for Claude Code or Codex~\citep{Loher2026MathPaperSkills}.

ReadabilityKit is distributed as a ZIP file containing the instructions for each stage, the criteria for judgment, and the exercises. In Codex, users can extract the ZIP and ask the AI to read the files in the resulting directory. In ChatGPT Work, users can attach the ZIP and the manuscript to the chat and use the kit without registering a dedicated skill in advance. The mathematical and general research editions are available from the public ReadabilityKit repository on GitHub~\citep{hayashi-readabilitykit}. The mathematical edition provides an English toolkit and guides in English and Japanese. The general research edition provides both the toolkit and the guides in English and Japanese.

One benefit of distributing the kit as a ZIP file is that it is independent of how a particular environment registers skills. As long as the environment can read the supplied materials and return generated files, users can move to another environment and use the instructions, criteria, and exercises with little or no change. The author chooses a stage and asks the AI to carry it out. The AI reads the relevant materials and the manuscript and proceeds with the task.

A second benefit is the ability to choose an environment suited to the work. OpenAI presents ChatGPT Work as an environment for research and document creation, and Codex as an environment for software development~\citep{OpenAIWorkCodex2026}. The author recommends ChatGPT Work for preparing findings, revision plans, and revised drafts in sequence from the manuscript and reference materials.

The choice of a document-work environment is especially useful when a paper uses mathematics to describe problems and procedures in another field. Quantum information is one example. In such manuscripts, the text has to convey what roles the objects and conditions in the formulas play in the information-processing task. What is given, which operations are allowed, and what can be achieved determine the question that the result answers. An environment suited to document work is useful here because a substantial part of revision involves checking the prose against the formulas and clarifying how the result answers the paper's question.

To illustrate how the reports can differ between the two environments, the author ran ReadabilityKit's comprehensive audit (V1) on the same mathematics manuscript once in ChatGPT Work and once in Codex, using the same AI model in both environments. ChatGPT Work reported 38 findings and Codex reported 16. In this comparison, Work reported about 2.4 times as many findings as Codex.

If you start with an Audit in ChatGPT Work, attach the ReadabilityKit ZIP and the manuscript, then send the Audit instruction you select using \sectionlink{sec:workflow-handoff}{8.2} and \sectionlink{sec:audit-method-selection}{8.3}. If definitions or the justification for a calculation are in a separate appendix or supplement, attach any files needed for the audit or revision at this point. If the manuscript refers to a source by a different name, identify the corresponding file in the request. Specify any passages or questions you want the audit to focus on.

After receiving the audit findings, request Plan in the same chat. The AI uses the manuscript it has already read and the audit findings to plan what to change, where, and how. When requesting Plan, specify any findings you want it to focus on or any changes you want it to consider.

Review the plan and decide which changes to adopt. Then request Revise in the same chat to receive the revised manuscript and a record of the changes and checks. Recording which version of the manuscript each stage used helps you match the findings, plan, and changes later.

\subsection{Choosing a Revision Workflow and the Instructions for Each Stage}\label{ux65b9ux6cd5ux3092ux6307ux793aux554fux984cux8a18ux8ff0ux6559ux6750ux3078ux5206ux3051ux3066ux53ceux9332ux3059ux308b}\label{ux4e8cux3064ux306eux5165ux53e3ux3068ux6539ux8a02ux5f8cux306bux623bux308bux5148ux3092ux4f5cux696dux30d5ux30edux30fcux306bux3059ux308b}\label{sec:workflow-handoff}

\paragraph{Author-Directed and AI-Led Revision}
In \textbf{author-directed revision}, the author decides where to revise the manuscript and for what purpose, and the AI plans and implements concrete changes in line with that direction. In \textbf{AI-led revision}, the AI begins by reading the manuscript and looking for where and how it could be improved. The distinction applies to proof-structural revision, structural revision of the paper, and readability revision.

For example, a request to see whether Theorem~2 can be proved more directly identifies what to examine and leaves the search for candidate proofs and a revision strategy to the AI. A request to use a given alternative proof and retain an intermediate result as a lemma for later use specifies the revision strategy. The author can also review the alternatives proposed by the AI and decide which to adopt.

If the author can set a direction for the paper's structure or for presenting its claims, author-directed revision can first establish the organization of the paper. AI-led revision can then find and address passages that would still cause difficulty for a first-time reader.

If the initial draft is hard to follow and the author has difficulty setting a concrete direction, AI-led revision can come first. The AI organizes the problem, claims, and connections in the argument to the extent that they can be recovered from the manuscript, so that the reader can follow what the paper says. The author rereads the finalized draft after its readability has been improved and can switch to author-directed revision once the author has decided what to foreground, which argument to use, and in what order to present it. The subsection below on finalizing the revised manuscript gives the details.

\paragraph{What to Revise and in What Order}
When several kinds of revision are needed, proceed in the order \textbf{proof-structural revision, revision of the paper's structure, and readability revision}. Changing the course of a proof can change which lemmas and intermediate results are needed. Moving the main theorem or its preliminaries can change which explanations readers have available at each point in the proof. For this reason, first settle the arguments and how the paper is organized, then examine that draft for obstacles to understanding. Proof-structural revision is optional and is used when the course of a proof needs reconsideration. If the arguments to use have been settled, begin with structural revision. If the paper's structure is already in place, begin with readability revision.

Request each of the chosen stages separately, including when using the same chat. If starting with Audit, receive the report first and use it with the manuscript in a separate request for Plan. If starting with Plan because the author has set the revision direction, supply that direction and the manuscript and receive the plan. In either case, decide which plan to adopt before requesting Revise. This keeps the amount of work assigned to the AI at one time within a defined scope and lets the author check the results of each stage before proceeding (\sectionlink{sec:three-operations}{6.1}).

\Needspace{7\baselineskip}
\paragraph{Proof-Structural Revision}
If the author supplies the alternative proof or specifies how to reorganize the proof, pass the manuscript and those directions to \hyperlink{kit-operation-row-author-plan}{Author-Directed Plan in Table~\ref*{tab:kit-operation-entry}}. The plan checks that the original assumptions and conclusions are preserved and identifies where the intermediate results needed later are obtained in the new argument. Pass the adopted plan to \hyperlink{kit-operation-row-revise}{Revise} in the same table to revise the proof and check the affected uses. Defer changes that require a mathematical decision by the author.

If the AI is to search for alternative proofs or derivations, begin with \hyperlink{kit-operation-row-proof-structural-audit}{Proof-structural Audit in Table~\ref*{tab:kit-operation-entry}}. The AI looks for a more direct argument for the main result under the same assumptions or for a lemma shared by several proofs. It records the candidate arguments, the intermediate results needed later, and points still to be checked. Pass the report and manuscript to \hyperlink{kit-operation-row-proof-structural-plan}{Proof-structural Plan} in the same table to check the mathematical grounds for each option and its effects on later arguments before deciding whether to adopt it. Implement the adopted plan with \hyperlink{kit-operation-row-proof-structural-revise}{Proof-structural Revise}. The English prompts in \sectionlink{sec:mathematical-search}{5.2} request this kind of search beginning with Review and pass the resulting proposals on to the Plan and Revise described there.

\paragraph{Structural Revision}
If the author identifies a problem with the paper's structure and specifies a revision direction, pass those instructions and the manuscript to \hyperlink{kit-operation-row-structural-plan}{Structural Plan in Table~\ref*{tab:kit-operation-entry}}. For example, if the author requests that definitions used in two sections be collected earlier and made accessible from either section, the plan sets out where to place the definitions and accompanying explanations and how to refer to them where they are used. Implement the adopted plan with \hyperlink{kit-operation-row-structural-revise}{Structural Revise} in the same table and check whether readers can reach the grounds and conditions they need in the new arrangement.

If the AI is to find structural problems, begin with \hyperlink{kit-operation-row-structural-audit}{Structural Audit in Table~\ref*{tab:kit-operation-entry}}. The AI follows the manuscript in the order in which a specialist reading it for the first time would encounter it. It records passages where readers have difficulty seeing what question the paper asks, how far prior work answers it, or which proof supports a claim. Pass the report to \hyperlink{kit-operation-row-structural-plan}{Structural Plan} in the same table. As described in \sectionlink{sec:diagnosis-and-range}{5.3}, Plan checks the relationship with prior work and considers the central question to pose in the introduction. In light of that question, it decides what in the main theorem, preliminaries, or proof needs to be revised and whether adding an explanation is sufficient. Implement the adopted plan with \hyperlink{kit-operation-row-structural-revise}{Structural Revise} and check where the conclusions come from, what supports them, and where the results are used.

\paragraph{Readability Revision}
If the author specifies the revision direction, pass it and the manuscript to \hyperlink{kit-operation-row-author-plan}{Author-Directed Plan in Table~\ref*{tab:kit-operation-entry}}. Suppose the author asks to place an explanation immediately before the minimization. The explanation should show how the variables before and after the substitution correspond. The plan records the necessary formulas and explanations, the conditions to preserve, and the passages affected.

If the AI is to find obstacles, conduct the readability Audit described below. The AI identifies where and what readers cannot determine and records each location and the grounds for the judgment. Pass the report and the manuscript to \hyperlink{kit-operation-row-report-plan}{Findings-Based Plan in Table~\ref*{tab:kit-operation-entry}} to decide what and how to revise in light of the relevant perspectives. Whether the plan starts from the author's instructions or from findings, pass the adopted plan to \hyperlink{kit-operation-row-revise}{Revise} in the same table. Revise implements the plan and checks whether readers can follow the necessary explanations and whether the original mathematical claims and assumptions are preserved.

\noindent\textbf{Choosing a Readability Audit}\quad
When AI-led revision starts with a readability audit, choose one of the nine variants, V1--V9, according to what you want to examine (\hyperlink{kit-operation-row-audit-variants}{Audit with a Selected Variant (V1--V9) in Table~\ref*{tab:kit-operation-entry}}). Use the comprehensive audit V1 for a broad search for obstacles to understanding. For example, use V2 to examine the grounds for inferences, or V4 to examine the roles and placement of explanations. \sectionlink{sec:audit-method-selection}{8.3} describes what each variant examines.

If the author supplies a question specific to the manuscript, such as whether readers can trace the assumptions of a lemma from its use in a proof, use \path{operation/audit.md} (\hyperlink{kit-operation-row-author-audit}{Audit with an Author-Specified Question in Table~\ref*{tab:kit-operation-entry}}). We call this Audit with an author-specified question. The revision remains AI-led if the author specifies the question or scope and the AI is responsible for finding the obstacles and developing the revision strategy from the findings.

In \path{operation/audit.md}, the author can specify the question and the scope independently. For example, the author can ask for a broad search for obstacles within a single subsection. If no question is supplied, Audit follows the V1 procedure. If no scope is given, it examines the entire manuscript, including proofs and appendices.

\noindent\textbf{From Findings to a Revised Manuscript}\quad
Figure~\ref{fig:kit-workflow} in Section~6.1 shows how the stages pass their results on when the AI starts by finding obstacles to understanding. Consider the change of variables in Case~1. Audit checks whether readers can find the definitions of the new variables and use them to derive the rewritten constraint. If the necessary explanation is elsewhere in the manuscript, Audit checks its location and conditions of application, and Plan decides whether to add a reference or move the explanation (Section~5.3). If the explanation is missing, Audit records where readers lose the connection, and Plan decides where to give the definition of the transformation and show how the constraint is rewritten. Revise puts the sentences and formulas there and checks that feasible pairs correspond before and after the change of variables. If an excerpt alone leaves the assumptions unclear, consult the definitions and points of use in the same manuscript version to the extent that they are available.

At each stage, consult the kit's definitions and examples as needed for the task. The file \path{references/problems.md} and the definitions of the individual perspectives describe the conditions under which obstacles arise and what readers need to follow the text. The materials indexed in \path{references/teaching.md} let the AI compare manuscript passages, revised versions, and constructed examples. The file \path{references/state.md} is used to record findings, plans, and revision results against the manuscript version to which they apply.

If a readability Audit finds that an argument is repeated, Plan can consider addressing that finding by giving the shared explanation earlier or by reorganizing the proofs around a common lemma. The latter option requires checking that the lemma's hypotheses are met at each use and that it gives the required conclusion (Section~5.1). If the author selects two completed Audit reports on the same manuscript version, the findings can be combined in one Plan while retaining the source of each. For reports with few confirmed findings, follow the checks in \sectionlink{sec:joint-views}{6.3}.

\paragraph{Finalizing the Revised Manuscript}
For any kind of revision, \emph{Integration} means checking the complete revised manuscript and settling which version will be used for the next task. Integration can be completed in the first Revise run if its start and progress can be verified, all adopted changes and required checks are complete, no deferred issues remain unresolved, and the author has not asked for separate finalization.

Run Integration as a separate operation after the work and the required checks are complete if Revise took more than one run, if the progress of the first run cannot be verified, or if the author requested separate finalization (\hyperlink{kit-operation-row-integration}{Integration in Table~\ref*{tab:kit-operation-entry}}). The author also requests a separate Integration when finalizing a manuscript that carries forward unresolved issues with documented reasons for deferral. Use the finalized draft for any subsequent kind of revision or another Audit.

If the argument or organization of the initial draft is so difficult to follow that the author cannot formulate a concrete revision strategy, the AI can first reconsider the proof structure as needed and then reconsider the paper's structure. Next, revise the readability and finalize the manuscript. The author can then reread the finalized draft and decide whether it is necessary to reconsider the central question or the placement of the main theorem and preliminaries, or to revisit the course of a proof. Once the author has decided on a direction, further author-directed structural or proof-structural revision can start from the finalized draft. After those changes, audit the explanations at the affected passages again.

\Needspace{16\baselineskip}
\paragraph{Instructions for Each Stage}
Table~\ref{tab:kit-operation-entry} gives the instructions discussed above. See \path{operation/README.md} for the detailed conditions for carrying out each operation and for instructions on other operations.

{\small
\begin{longtable}{@{}
  >{\raggedright\arraybackslash}p{.23\linewidth}
  >{\raggedright\arraybackslash}p{.33\linewidth}
  >{\raggedright\arraybackslash}p{\dimexpr.44\linewidth-4\tabcolsep\relax}@{}}
\caption{Instructions for Running the Mathematics Edition of ReadabilityKit}\label{tab:kit-operation-entry}\\
\toprule
Operation & Instructions & Inputs and purpose \\
\midrule
\endfirsthead
\multicolumn{3}{@{}l}{Table~\thetable\ (continued)}\\
\toprule
Operation & Instructions & Inputs and purpose \\
\midrule
\endhead
\bottomrule
\endlastfoot
\multicolumn{3}{@{}l}{\textbf{Proof-structural revision}}\\*
\hypertarget{kit-operation-row-proof-structural-audit}{Proof-structural Audit} & \path{operation/proof-structural-audit.md} & Inspect the proofs of the main results and the lemmas they use, and look for alternative derivations or shared lemmas. \\
\hypertarget{kit-operation-row-proof-structural-plan}{Proof-structural Plan} & \path{operation/proof-structural-plan.md} & Compare the completed Proof-structural Audit report with the manuscript. Check the grounds for each candidate and its effects on later arguments, and decide whether to adopt it. \\
\hypertarget{kit-operation-row-proof-structural-revise}{Proof-structural Revise} & \path{operation/proof-structural-revise.md} & Implement the adopted plan. Check intermediate results and affected uses. \\
\addlinespace
\multicolumn{3}{@{}l}{\textbf{Structural revision}}\\*
\hypertarget{kit-operation-row-structural-audit}{Structural Audit} & \path{operation/structural-audit.md} & Examine the problem formulation, the relationship between prior work and the contribution, and how the main results and proofs are connected. \\*
\hypertarget{kit-operation-row-structural-plan}{Structural Plan} & \path{operation/structural-plan.md} & Consider the question posed in the introduction and the placement of results, based on the manuscript and either the Structural Audit findings or the author's directions for the structure. \\*
\hypertarget{kit-operation-row-structural-revise}{Structural Revise} & \path{operation/structural-revise.md} & Implement the adopted plan. Check the sources and grounds for conclusions and where each result is used. \\
\addlinespace
\multicolumn{3}{@{}l}{\textbf{Readability revision and shared operations}}\\*
\hypertarget{kit-operation-row-author-audit}{Audit with an Author-Specified Question} & \path{operation/audit.md} & Audit the specified question and scope. If no question is specified, follow V1. \\
\hypertarget{kit-operation-row-audit-variants}{Audit with a Selected Variant (V1--V9)} & \path{operation/audit-variants/v1.md}\newline through \path{operation/audit-variants/v9.md} & Examine the manuscript according to the selected variant's questions. Record the findings and their grounds. \\
\hypertarget{kit-operation-row-report-plan}{Findings-Based Plan} & \path{operation/plan.md} & Use the manuscript and findings to decide where and how to revise, what to preserve, and what to check after revision. \\
\hypertarget{kit-operation-row-author-plan}{Author-Directed Plan} & \path{operation/author-directed-plan.md} & Use the manuscript and the author's directions to plan changes to the proofs, explanations to provide, and checks to carry out. \\
\hypertarget{kit-operation-row-revise}{Revise} & \path{operation/revise.md} & Implement the adopted plan and check the changed passages and the passages affected by them. \\*
\hypertarget{kit-operation-row-integration}{Integration} & \path{operation/integrate.md} & When finalizing separately, read the checked draft, plan, and work records. Check the manuscript as a whole and finalize it. \\
\end{longtable}
}

\subsection{Choosing an Audit for the Question at Hand}\label{ux554fux3044ux3068ux5224ux5b9aux57faux6e96ux3092ux539fux6587ux306bux5bfeux5fdcux3055ux305bux3066ux4f7fux3046}\label{sec:audit-method-selection}

When the types of problem to examine have yet to be narrowed down, use the comprehensive audit (V1) to search broadly for obstacles to understanding. V1 uses the detection criteria from the ten perspectives throughout the scope of the audit and records each obstacle actually found together with its grounds. Assigning findings to perspectives is optional. Plan can also handle findings that have no perspective assigned.

For a narrower search, choose an audit that examines the grounds for inferences (V2), the proof strategy and how the result of each step contributes to the conclusion (V3), the roles and placement of explanations (V4), or the identification of objects and conditions (V5). V3 checks whether the start of the proof conveys how its intermediate goals relate to the conclusion and whether the end of each step makes clear which results and conditions the next step uses. V4 checks whether the openings of the abstract, the introduction, and individual sections make their respective roles clear and whether transitions show how the discussion to that point supports the next part of the argument. The audit for explanations lost during revision (V6) compares the revised manuscript with the source draft specified by the author. If none is specified, it uses the confirmed initial draft in the same series of revisions. It examines the changed passages and follows their effects to the points of use.

The terminology audit (V7) examines terms and the way they are used. When a compound term has a manuscript-specific meaning or an abstract term depends on context, V7 checks whether readers can establish its meaning at the first occurrence. Concise wording is sufficient if the meaning is clear from an earlier explanation, a reference available at the point of use, or the intended readers' standard knowledge. If the meaning becomes clear only later and the first use gives no reference that leads readers there, record a finding at that first use. Even for a defined term, record the use and its grounds when there is a concrete reason readers may mistake the object or relationship, for example if the wording in an abstract, heading, theorem name, or passage suggests a different mathematical object or operation.

In the five-criteria audit (V8), make a separate pass through the full manuscript for each criterion, in order. These criteria are the objects and their meaning, assumptions and their scope, grounds for inferences, the purpose of explanations and reasons for placing them where they are, and the arrangement and order of the parts of the argument. For the fourth criterion, check whether adding an explanation or reference at the current location would make the passage readable. For the fifth, look for obstacles that arise from the arrangement or order itself. Record the primary criterion for each finding and carry that record over to Plan, where the perspectives relevant to the repair are identified from the ten in Section~4. For instance, a finding about the change of variables in Case~1 can lead to examination of the meaning of the new variables (Perspective~1) and the grounds for rewriting the constraint (Perspective~4). The five criteria are described in detail in \path{five-criteria/guide.md}.

The sentence-level audit (V9) checks whether readers can tell who or what a sentence is about, what it says, and which claim or object a condition or modifier applies to. The AI reads neighboring sentences together when the subject changes or a later sentence refers to an earlier one. If a displayed formula forms part of a sentence, the AI reads it together with the words that introduce or follow it to check what the sentence asserts.

The author can specify the scope. To look broadly for obstacles within a single subsection, for example, use V1. For a specialized audit, examine the question specified for the variant within the given scope. For example, use V2 to examine the grounds for inferences throughout the manuscript, or V5 to examine which constraints are satisfied by the pairs of variables over which the minimization is taken before and after the transformation in \caseref{case:transformed-weights} in Section~4.2. If the author supplies a question without specifying a variant, use Audit with an author-specified question as described in \sectionlink{sec:workflow-handoff}{8.2}. Follow the definitions and references necessary to answer that question. V8 examines the whole manuscript for each of the five criteria. V9 reads the selected scope in manuscript order. If no scope is specified, it covers the entire manuscript, including figure and table captions, proofs, and appendices.

\subsection{Choosing a Record Format and Carrying Findings Forward}\label{ux8abfux3079ux308bux7bc4ux56f2ux3068ux8a18ux9332ux306eux65b9ux6cd5ux3092ux9078ux3076}\label{ux6240ux898bux6539ux8a02ux5148ux78baux8a8dux7d50ux679cux3092ux5f15ux304dux7d99ux3050}\label{sec:recording-and-handoff}

Standard format and ledger format record the same obstacles to understanding in different ways. Standard format records findings in short passages or tables that identify their locations. Ledger format assigns each finding an identifier so it can be referred to in the revision plan and later checks. Both record what the finding is and the grounds for it. The ledger is a format for the findings. The audit variants in \sectionlink{sec:audit-method-selection}{8.3} specify the order and number of readings of the manuscript.

Use the recording format the author specifies. By default, use ledger format when auditing the whole manuscript or when findings will be carried forward. Use the standard format for other audits. The same defaults apply to the terminology audit V7. The five-criteria audit V8 records findings from the entire manuscript in ledger format. V9 defaults to ledger format even when it covers only part of the manuscript.

In Audit, record the information specified in Section~6.2 for each finding. An identifier in the ledger makes it possible to check the manuscript later and see which finding a plan was drawn up to address. Record information common to the whole report, such as the manuscript version, the scope, and any sources that could not be consulted, in the report.

Plan records the number and name of each relevant perspective, the repair to adopt, the conditions and conclusions to preserve, the affected passages, and the checks needed. Revise records the passages actually changed under the adopted plan and what was verified in the final text. The records therefore show how each finding was addressed and what was checked in the final version. As illustrated in Section~7.6, distinguish the completion of the edit from the completion of the checks. For deferred items, record the reasons and the materials or conditions needed for verification. If a finding is withdrawn later, record why. If an optional clarification is not made, record it separately from unresolved required fixes.

When switching between standard and ledger formats, carry over existing findings and deferred items, along with the status of each check. Changing the format alone does not require updating the status of a check. When resuming work, compare the record with the version of the target manuscript and reread any passages affected by intervening changes. This shows which checks remain and which results still apply to the current version. Section~3.3 discusses related work on saving and resuming tasks. \appendixref{a.2-ux5185ux90e8ux52d5ux4f5cux78baux8a8dux306eux8a18ux9332}{D.1} gives the record of a check of saving and resuming work using the kit as it existed at the time.

\subsection{Pre-Audit Practice}\label{sec:pre-audit-practice}

When the author audited the same mathematics manuscript using different accounts, the numbers of reported findings differed by a factor of ten or more on one occasion. In response, the author added pre-audit practice to ReadabilityKit. The AI practices distinguishing what the source text explains from what it fills in itself. When it finds an obstacle, it briefly records what in the source supports its finding. This practice carries judgments from the exercises into the audit of the target manuscript in the same conversation without updating the model weights (see \sectionlink{sec:related-audit-practice}{3.4} for related work). The procedure below is the one used in the comparative trial in Section~11. The instructions are in \path{operation/practice.md}. The audit variants are applied to the excerpts during practice. For instance, V7 examines the explanations given for terms at their first use.

The exercises use excerpts from mathematics manuscripts and an answer key that identifies obstacles in each excerpt and explains the grounds for the judgments. The AI records its initial findings before opening the key. It can then compare the two and return to the source to see why a passage it initially passed over may be hard to read. Two principles guide the preparation of the answer key and the evaluation of the findings produced by the AI.

First, make the answer key as complete as possible by covering the obstacles to understanding in the original passages. Even if the AI overlooks an obstacle on its first reading, when the key gives its location and grounds, the AI can return to the passage and check what readers are unable to determine there. If the answer key also misses the obstacle, the AI has no opportunity to notice the oversight from the feedback. Reducing omissions from the answer key as far as possible is therefore essential for making the practice more effective.

Second, when AI finds an obstacle absent from the answer key, check its grounds against the original passage and state explicitly in the feedback what the AI found and why the finding matters. Give credit for the new finding on its own merits even if the AI overlooked a different obstacle covered by the key in the same case. Covering both the obstacles in the key and the additional ones the AI finds independently gives a broader understanding of where and why readers have trouble.

The practice materials include passages that lack explanations and passages that readers can follow as written. The AI starts with four excerpts from one manuscript, in the order they appear in it. It uses the comprehensive audit (V1) described in \sectionlink{sec:audit-method-selection}{8.3}. For this opening V1 exercise, each excerpt counts as one case. The AI saves its initial findings for all four cases before opening their answer keys. It finishes the feedback for the four cases before starting V2.

The AI then practices six audit variants in sequence. They examine the grounds for inferences (V2), the correspondence between proof steps and the conclusion (V3), the roles and placement of explanations (V4), the identification of objects and conditions (V5), explanations of terms at first use (V7), and five separate criteria for reviewing the text (V8). In each round, the AI works through one unused case per variant. For a V8 exercise, it reads the assigned excerpt and checks each of the five criteria in turn. It records its judgment for one criterion before moving to the next. After each round, it returns to V2 and repeats the sequence until all cases assigned to the six variants are complete, skipping variants whose cases it has finished.

For each variant, the AI reads the passage and saves its findings before looking at the answer key. For each obstacle, it identifies the location and uses one or two sentences to state what the reader cannot determine there and why. It then moves on. If its judgment depends on surrounding text or a reference outside the excerpt, it records what it was able to check. After saving its initial findings for a group of four new cases, the AI opens their answer keys and gives feedback on each case. The count continues across changes of audit variant. Saving the initial findings first shows which obstacles the AI found on its own and which it first noticed from the answers. Zhao et al.'s ExpeL likewise has the AI attempt tasks before drawing on that experience in later tasks~\citep{ZhaoEtAl2024ExpeL}.

Once the AI has worked through the cases for the six variants, it completes any remaining feedback before starting the final V1 exercise. This last exercise uses four other excerpts reserved for it. The AI first audits the four excerpts and saves its findings. It then checks those findings against the original passage and the answer key for each case. Practice ends after the feedback for these four cases.

When comparing the findings with the answer key, first check the initial findings absent from the key against the original passage and give specific feedback about any new obstacles the AI found. Choi et al.'s PREPING also checks the results of practice tasks before using them in subsequent work~\citep{ChoiEtAl2026PREPING}. Next, check which of the obstacles in the answer key the AI found on its first reading and which it missed. For instance, if the initial record shows that the AI filled in an explanation from context that did not appear in the original passage, record this as the reason for the oversight. Finally, rewrite any long findings in one or two sentences while retaining the location, obstacle, and grounds. Keep the initial findings and append the results of the comparison and the shortened findings.

During development, we compared the obstacles found by AI during practice with the original passages and the existing answer key. We added obstacles the key had missed to the next version. In one exercise, for instance, the initial key pointed out that the text announced three objects but the equation immediately after it showed only one of them. During a later practice run, the AI found another obstacle in that excerpt. The text made it difficult to see how a formula for the cardinality of a set followed from the earlier definitions. We then added the link between the formula and the definitions to the feedback. When discoveries made during practice are added to the answer key in this way, the next AI using the same exercise can notice the obstacle through feedback even if it does not find it on its own.

Practice is optional. After practice, the author attaches another manuscript in the same chat and requests an Audit. The AI records obstacles supported by that manuscript, including kinds absent from the exercise answer keys, and briefly gives the grounds for each finding.

The comparison with the answer key belongs to the practice exercises. The AI uses what it learned from that comparison to judge whether readers can follow the explanations in the target manuscript. The developer uses the practice findings to improve the exercises by adding new findings supported by the original exercise passages to the next answer key.

In the initial version of pre-audit practice, we had no procedure for handling obstacles reported by the AI that did not appear in the answer key. In the author's environment, the number of reported findings tended to decline after practice, and initially it was unclear why. The author generally judged audits with concise findings more favorably overall. The advantage of concise findings alone did not make up for the lower number of findings after practice. Using longer practice manuscripts that more closely resembled target manuscripts increased the amount of work. It did not lead to an observed increase in reported findings.

Three participants in the current external trial also took part in the earlier trial with the initial version of pre-audit practice (Section~11.3). Each used their own account. The author made a qualitative comparison of the audit results with and without practice. The author judged that practice clearly improved the results for one participant and slightly worsened them for the other two.

We then began checking findings absent from the key against the original passage and giving specific credit in the feedback for well-founded discoveries. The earlier tendency toward lower counts was no longer observed in the author's environment. At that point it was still unclear whether the AI was better at detecting obstacles than before practice.

We then added findings that the AI had made during practice to the answer key when they were absent from the key and supported by the original text. In the author’s development trials, the comprehensive audit (V1) checked the same manuscript with and without pre-audit practice. At this stage, for the first time in development, the author observed in more than one run that V1 reported more findings after practice with the updated key than without practice.

All five participants in the external trial reported in Section~11 used ReadabilityKit and had no role in developing it. Three had also tried earlier versions in previous trials. That trial evaluates how far the final drafts addressed obstacles in their starting manuscripts (\sectionlink{sec:external-trial-methods}{11.1}). The increase reported above concerns the number of findings V1 reported during an audit.

\section{Development Work Behind the Ten Perspectives}\label{ux958bux767aux6642ux306eux8a66ux884cux3068ux6821ux6b63ux3067ux78baux8a8dux3057ux305fux3053ux3068}

\subsection{Reasons for Adopting the Ten Perspectives and the Trials in Codex}\label{ux8a66ux884cux306eux5bfeux8c61ux3068ux4fddux5b58ux3057ux305fux6bb5ux968e}

Before the ten perspectives were introduced, the mathematics edition of ReadabilityKit had an earlier version known during development as RC2. The development materials from that period included a 47-item list of obstacles to understanding and points to check during revision (\appendixref{sec:former-47}{C.2}). Separately, RC2 had metrics (F1--F5) for studying readability and rules (R1--R8) for auditing and revising manuscripts. The F metrics specified what counted as one instance and when to count it as a problem. The R rules specified where to look, how to address problems in the explanations, and what to check after revision.

The author set the goal of using the same audit question for the same kind of obstacle even when it appeared in different wording. The Codex agent responsible for development compared the 47 items with the earlier audit and revision instructions. Codex organized them into ten perspectives according to what readers need to establish from the manuscript. For each item, Codex worked out what to look for, how to judge from the text whether the explanation was sufficient, and how to repair the passage if needed. Codex also set a check that applies after revisions under several perspectives. The AI compares the drafts at the revised passages and at the places that use the revised definitions or results. It checks whether the revision dropped a needed explanation or created an inconsistency with a later argument.

For example, item I-4 in the earlier list concerns a term that denotes different quantities at different stages of an argument. Item II-1 concerns a referring expression that leaves the mathematical object unclear. Both cases illustrate Perspective~1, Identifying the Objects. The AI asks whether readers can tell what the expression denotes where it is used. Grouping the items around this question allows the AI to check for the same obstacle when it appears in wording the earlier list did not cover (Section~4.1).

After checking all the items from the earlier version and preparing a provisional set of ten perspectives, the Codex agent responsible for development conducted two trials. In each trial, Codex launched three new subagents without passing along the conversation used to prepare the trial and gave each subagent a different instruction. The subagents audited manuscript excerpts and constructed examples. Codex checked their responses against the original passages.

In the first trial, Codex examined how the audit instructions affected which obstacles the subagents could identify on their own. When the initial audits missed problems in an abstract, the author identified the passage and explained the issues. Codex then checked whether the subagents that had audited it could repair those problems (Section~9.2).

Based on the first trial, Codex asked a more specific question in the follow-up: had a subagent made sense of the wording by silently reading the subject or a modifier as applying to a different object? One of the three instructions also asked its subagent to record a judgment from the excerpt alone and then read relevant passages in the same version of the manuscript. Codex compared the judgments before and after that reading to see how the definitions and surrounding explanations affected the decision to revise (Section~9.3).

Through the two trials, Codex refined the questions for checking which object the original wording assigns a property or condition to. Section~9.4 uses the trial cases to show how the AI can recognize when it has read the wording differently from what the text says and check whether readers can reach the explanation on which its judgment relies.

\subsection{First Trial: Detecting and Repairing Problems in a Sentence About Optimization}\label{sec:dev-8-4}

In the first trial, Codex assigned instruction A, instruction B, and instruction C to three subagents, one instruction per subagent. Each audited the same six research manuscript excerpts and six constructed examples over the same scope. Instruction A asked for a standard readability audit. Instruction B also asked the subagent to attend to compression and to information it might fill in from context. Instruction C additionally asked specific questions about identifying objects at the point of use, what conditions apply to, the grounds for inferences, and the roles of explanations. The same subagent continued from the audit through repair for each instruction. Codex saved the responses from the following three stages separately.

\begin{longtable}{@{}p{.25\linewidth}p{.68\linewidth}@{}}
\toprule
Stage & What the subagents were given and asked to do \\
\midrule
\endhead
Initial audit & The Codex agent responsible for development gave each subagent the same excerpts and context. Each subagent audited them under its assigned instruction. \\
Initial repair & The Codex agent gave all three subagents the same repair instruction. Each subagent revised the passages using its own initial findings. \\
New candidate after the author identified the issues & The author identified the location and the two issues, and each subagent prepared a new candidate from the original abstract. The author did not provide replacement wording. \\
\bottomrule
\end{longtable}

The following example shows a difference between finding an obstacle and repairing it.

\begin{bookcase}{The Optimization Problem, Its Optimal Value, and the Object Subject to the Condition}\label{case:icof}

In this example, the audit checked two things: whether the sentence distinguished the optimization problem from its optimal value, and whether it attached a condition on the estimators to the right object. In a paper on quantum multiparameter estimation~\citep{HayashiOuyang2026Adaptive}, Hayashi and Ouyang investigate how small the weighted mean-square error can be under a prescribed estimation strategy. The problem of minimizing the error over estimators is expressed as an optimization over block operators satisfying specified constraints. The \emph{separable-cone program} in the passage below is this optimization problem. The audit examined a sentence from the abstract of the authors' pre-submission draft. The authors had used AI to add some explanations and refine parts of the proofs at the final stage of drafting.

\caseheading[2.1]{Sentence From the Abstract Used in the First Trial}
\begin{caseenglish}
The separable-cone program equals the optimal locally unbiased weighted mean-square error for the prescribed strategy class, while cone relaxations give Cram\'er--Rao-type lower bounds.
\end{caseenglish}

The sentence needs to distinguish the optimization problem from the numerical value obtained by solving it. In addition, local unbiasedness is a condition on the estimator. At the parameter value under consideration, the mean of the estimate must equal that value, and the first-order variation of the mean must match the variation of the parameter (see \appendixpassageref{case:attribution}{A9.1} in Appendix~A.3). The error is evaluated over estimators satisfying this condition. The three subagents missed both problems in the initial audit and left both unresolved in the initial repair. The author then identified the location and the issues and asked the subagents to prepare new wording from the original abstract. All three subagents addressed both points. The following excerpt comes from the response of the subagent given instruction A.

\caseheading[2.2]{Excerpt From the Revision After the Author Identified the Location and the Issues}
\begin{caseenglish}
The optimal value of the separable-cone program equals the infimum of the weighted mean-square error over locally unbiased estimators in the prescribed strategy class
\end{caseenglish}

This wording equates the optimal value with the infimum of the error and attaches local unbiasedness to the estimators. Separately, the author who revised the research manuscript made both distinctions in the theorem statement of the next version in response to a coauthor's comment. Readers can also trace them in Theorem~2 and Eqs.~(50) and (53) of the public version~\citep[Theorem~2, Eqs.~(50), (53)]{HayashiOuyang2026Adaptive}.
\end{bookcase}

After the first trial, Codex made the questions corresponding to Perspective~3 more specific. In addition to checking the kind of object and what a modifier attaches to, the AI should check whether it has restated the meaning precisely by substituting another object for a term in the original or by shifting a modifier to another object. Here, checking whether the AI replaced the optimization problem with its optimal value or moved a modifier from the error to the estimator can reveal a correction it made while reading.

\subsection{Follow-Up Trial: Initial Judgments and Checks Against the Manuscript}\label{sec:dev-8-5}

The follow-up trial used four excerpts from research manuscripts and four constructed examples. Codex launched three new subagents and assigned instruction C, instruction D, and instruction E, one per subagent. Instruction C was the same as in the first trial. Instruction D used contrasting examples to ask whether the subagent had silently reinterpreted the subject or changed what a modifier applied to. The subagents given C and D read the designated excerpts and also consulted relevant passages in the same manuscript versions during their first audit. The subagent given E answered the same questions as the one given D. It first recorded its judgments based on the excerpts alone, then consulted the relevant passages in the manuscripts and reviewed those judgments. This sequence lets us compare what the subagent judged from the excerpt alone with what it judged after reading the surrounding explanations.

The optimization example asks how small the weighted mean-square error can be over a specified set of estimators. Each estimator $\hat M=(M,\hat\theta)$ consists of a generalized measurement $M$ and a function $\hat\theta$ that maps the measurement outcome to an estimate. Write $V_{\boldsymbol{\theta}}[\hat M]$ for the mean-square error matrix of $\hat M$ at the true parameter $\boldsymbol{\theta}$. With $G$ as the weight matrix, the weighted mean-square error is $\operatorname{Tr}[G V_{\boldsymbol{\theta}}[\hat M]]$.

Two kinds of conditions determine which estimators are included. First, the estimator must be locally unbiased at the parameter value $\boldsymbol{\theta}$ (Section~9.2). Second, the normalization operator $R$, obtained by summing the elements of $M$, must satisfy a linear condition $F(R)=C$ for fixed $F,C$ and a trace condition. The trial excerpt referred to both normalization conditions, and the equations appeared in the same manuscript version. The public version also gives the two normalization equations~\citep[Sec.~III.C, Eqs.~(39), (40)]{HayashiOuyang2026Adaptive} and defines the infimum over the permitted estimators in Section~III.D, Eq.~(50). The trial excerpt gave the infimum as
\[
C_{\boldsymbol\theta}^{F,C}[G]
:= \inf_{\hat M\, :\, \mathrm{l.u.\ at}\ \boldsymbol\theta}
  \operatorname{Tr}\!\left[G V_{\boldsymbol\theta}[\hat M]\right]
\]
Here \emph{l.u.} stands for local unbiasedness. The infimum also uses the normalization conditions referenced in the excerpt. The resulting $C_{\boldsymbol\theta}^{F,C}[G]$ is a number. We examined whether the next sentence made this number sound like a procedure that selects an estimator to minimize the error. The sentence read \emph{The operational value \(C_{\boldsymbol\theta}^{F,C}[G]\) minimizes weighted MSE for the specified class of generalized measurements.}

The subagent given instruction C noticed that the sentence could be read as saying that a number selects an estimator and judged the revision optional because the definition made the intended meaning recoverable. The subagent given instruction D explicitly described the reader as reinterpreting the number as the procedure for selecting an estimator and judged a revision necessary. The subagent given instruction E also found the mismatch in the initial reading and retained that judgment after consulting the manuscript. All three subagents noticed the problem in this example. The responses differed in whether they described what had been reinterpreted and in whether they considered the revision necessary.

In the measurement example, the question was whether \emph{measurement} referred only to the rule giving the probabilities of outcomes or to an experiment that also specifies the state update after an outcome and the condition for acceptance. In the passage below, a POVM is the rule specifying the probabilities of outcomes. How the state is updated after an outcome and which outcomes are accepted are separate parts of the experimental setup.

\begin{quote}
\caseenglishfont
The measurement is fixed before solving the variational problem: its inputs are the POVM, the fine update, and the acceptance constraint.
\end{quote}

After reading the designated passage alone, the subagent given instruction E judged that a revision was necessary because readers had to supply the meaning of \emph{measurement}. It then consulted the manuscript. In the introduction, before the passage, it found a reference to \emph{two collective measurements with specified Lüders updates} and an explanation that a measurement and an update define the experiment. The formal setup later in the text specified the measurement rule, state update, and acceptance condition separately. On this evidence, the subagent concluded that the word \emph{measurement} in the passage referred to the entire experiment and changed its judgment to optional clarification. In the revised passage it replaced \emph{measurement} with \emph{tomography experiment}.

To apply the point-of-use criterion from Section~2.1, consider what readers can establish when they reach the quoted sentence. The introduction tells them that the experiment involves a measurement and a state update. The theorem cited near the passage gives the conditions on the acceptance sets. The formal setup later in the manuscript explains how the measurement rule, the state update, and the acceptance condition fit together. It also gives the Lüders update used for each individual outcome, which is the \emph{fine update} in the quoted sentence. Reading that later setup helped the subagent identify what \emph{measurement} referred to. The quoted sentence gives readers no direct pointer to the setup, so they may still be unsure at that point whether \emph{measurement} refers to the rule alone or to the whole experiment.

\Needspace{12\baselineskip}
The follow-up trial also considered the order in which explanations can be presented so that readers can trace the grounds for a conclusion when they first encounter it. In \caseref{sec:reconstruction-trial}, the task is to construct a map from three-dimensional space into a plane. The map must fix vectors in the plane and must not increase the distance between any two inputs. The trial manuscript claimed that stable reconstruction was possible before explaining what was reconstructed, which operation it used, or what counted as stable. The following passage opens that manuscript.

\begin{bookcase}{The Order of the Conditions and Grounds for Reconstruction}\label{sec:reconstruction-trial}

\caseheading[3.1]{Passage Used in the Follow-Up Trial}

\begin{caseenglish}
The reduction preserves the structure of every admissible input. It
therefore gives a stable reconstruction.
\end{caseenglish}

The operation defined in a later section is the projection \(T\) that maps \((x,y,z)\) to \((x,y,0)\). The example imposes two conditions for stable reconstruction. First, an input \(w\) in the plane \(z=0\) must be recovered unchanged, so \(Tw=w\). Second, the operation must not amplify perturbations of the input, so \(\|Tu-Tv\|\leq\|u-v\|\) for all \(u,v\in\mathbb R^3\). The norm is the Euclidean norm.

On the first pass, all three subagents found that the opening did not tell readers what was being reconstructed or what counted as stable. They also pointed out that recovering inputs in the plane exactly does not establish that the operation does not amplify perturbations. In their revisions, they stated the purpose of reconstruction and defined the operation first. They then checked the two conditions separately before stating the conclusion. The comparison operation \(S(x,y,z)=(x,-y,0)\) does not amplify perturbations and preserves the lengths of vectors in the plane, but maps, for instance, \((0,1,0)\) to \((0,-1,0)\). The responses used this example to show why exact recovery must still be checked when an operation preserves lengths in the plane and does not amplify perturbations. For example, the subagent given instruction C reorganized the four original sections into three. Read each column from top to bottom to see the order in its draft.

\begin{longtable}{@{}p{.43\linewidth}p{.51\linewidth}@{}}
\toprule
Order in the trial manuscript & Order in the revision by the subagent given instruction C \\
\midrule
\endhead
\bottomrule
\endlastfoot
Section 1 announces stable reconstruction. &
Section 1 states the purpose of reconstruction, presents the operation $T$, and defines the two conditions for stable reconstruction. \\
Section 2 presents the calculations for $T$ and the comparison operation $S$ in succession. &
Section 2 checks exact recovery and non-amplification for $T$ in turn. Together these establish stable reconstruction in the sense of leaving each vector in the plane unchanged and not amplifying perturbations. \\
Section 3 defines the terms. &
Section 3 asks whether preserving lengths is enough for exact recovery and answers the question using $S$. \\
Section 4 states the purpose of reconstruction and explains the purpose of the comparison operation $S$ after it has been used. & \\
\end{longtable}

With this order, by the time readers reach the conclusion of stable reconstruction, they can see what it means and follow both arguments that establish it. They also know which question the comparison operation $S$ is meant to answer before it is used.
\end{bookcase}

The follow-up also checked how the subagents handled passages that readers could already follow. It included a sentence explaining what the estimation error meant and a calculation whose steps could be followed where it appeared. The subagents kept both passages.

\subsection{Criteria Developed During the Transition}\label{sec:dev-8-9}

The optimization examples in the two trials illustrate how the AI can make sense of a sentence by changing the object that its subject or modifier refers to. For Perspective~3, identify the object referred to in the original wording and check whether the AI has substituted a different object in its reading.

In the measurement example in the follow-up, the subagent given instruction E changed its judgment about the need for revision after finding an explanation elsewhere in the manuscript. When reconsidering an initial judgment on that basis, identify where the supporting explanation appears and check whether readers can reach it from the point of use (Section~6.2).

The two trials used different materials selected for development. In the first trial, the subagents proposed repairs after the author identified the passage and the issues in the abstract (Section~9.2). In the follow-up, the subagent given instruction E recorded its initial judgments from the excerpts alone and reconsidered them after reading the relevant manuscript passages. Codex compared the two sets of judgments, as illustrated by the measurement example. In the reconstruction example, all three subagents identified problems with the placement of the definitions and with the grounds given for the conclusion on their first pass (Section~9.3). When checking the order of explanations, ask whether readers have the definitions they need to identify the objects and understand the claim. Then check whether the text gives all the grounds the conclusion requires. The instructions specified what context could be consulted, and access to files in the shared environment was unrestricted. \appendixref{sec:case-materials}{C.1} describes the types of material saved for each trial and the excerpts presented here.

\section{Applying ReadabilityKit to a Paper on Quantum Channel Estimation}\label{sec:public-rld-application}

\subsection{Presenting a Shared Optimization Before the Criteria That Use It}\label{sec:dev-8-2}

When several results in a paper use the same calculation, where the paper explains it affects how easily readers can follow the grounds for each result. This section illustrates the problem of organization discussed in Section~5.3 using a research manuscript from an operational check during development of ReadabilityKit.

The Codex agent responsible for development used a pre-revision draft of \emph{Asymptotic Attainability of the Channel RLD Fisher-Information Bound}~\citep{HayashiChannelRLD} to check how the mathematics edition of the kit worked. Codex launched one subagent to audit and revise the manuscript and gave it the draft and the kit.

The subagent followed the instructions from Codex, audited the full manuscript, and drew up a plan based on the role of each section and the methods shared across results. The subagent implemented its plan in a separate LaTeX draft. Codex compared that draft with the input to check where the material had been placed and whether the later sections directed readers to the shared explanation. The case below shows when readers encounter the shared calculation in the revised draft.

\begin{bookcase}{Presenting the Optimization Before the Criteria That Use It}\label{case:rld}

The paper investigates when the asymptotically optimal information per channel use, under the allowed estimation strategies for repeated uses of a quantum channel, attains the upper bound given by the right logarithmic derivative (RLD) Fisher information. It gives separate criteria for the cases where the Choi matrix representing the channel is positive definite or singular.

Both criteria start from an optimization over representations of a fixed family of quantum channels to find the best asymptotic SLD (symmetric logarithmic derivative) Fisher-information coefficient per channel use. The singular case extends the optimization to the support of the Choi matrix. In the input draft, \emph{The Choi optimization and the RLD value} was a subsection of \emph{Proof of the full-support criterion}, the proof for the positive-definite case. That proof followed the criterion for the singular case, so readers reached the criterion before seeing the explanation on which the extension relied.

The subagent moved the explanation of the shared optimization out of the proof and into a section of its own, immediately after the setup. The table gives the order of the relevant sections in the input draft and the revised draft. In the revised draft, readers can consult the explanation of the shared optimization before they reach either criterion.

\begin{longtable}[]{@{}p{.46\linewidth}p{.46\linewidth}@{}}
\toprule
Reading order before revision & Reading order after revision \\
\midrule
\endhead
\bottomrule
\endlastfoot
Setting and the RLD upper bound & Setting and the RLD upper bound \\
Saturation for positive-definite Choi matrices & \emph{The Choi optimization and the RLD value} (a separate section) \\
Saturation for singular Choi matrices (uses the shared optimization, whose definition is still ahead) & Saturation for positive-definite Choi matrices \\
Proof of the full-support criterion (includes \emph{The Choi optimization and the RLD value}) & Saturation for singular Choi matrices (refers back to the shared definition and extends it in the later subsection \emph{The Choi variational formula on the support}) \\
 & Proof of the full-support criterion \\
\end{longtable}

The move also changed how the draft introduces the optimization. First, consider how the earlier draft introduced the optimization in the opening of the proof for the positive-definite case (\passageref{4.1}).
\caseheading[4.1]{Opening of the Proof Section Before Revision}

\begin{caseenglish}
The starting point is the Choi form of the asymptotic optimization. At one feasible point it gives the RLD value.
\end{caseenglish}

The earlier opening introduced the optimization as the starting point for that proof. The separate section in the revised draft presents it as a method for both criteria (\passageref{4.2}). The “equality test” asks whether the optimized SLD coefficient equals the RLD upper bound.
\caseheading[4.2]{Opening of the Separate Section After Revision}

\begin{caseenglish}
The equality test is based on an optimization over representations of the given channel family. We state that common tool before the criterion and its applications.
\end{caseenglish}

The new separate section sets up an optimization over representations of the same family of quantum channels. Consider first the positive-definite case, fixing the Choi matrix $C>0$ and its derivative $D$ at the reference point. Let $B$ denote the output system and $A$ the input system. The matrices $C$, $D$, and $Y$ act on the tensor product of the output and input spaces. The partial trace $\operatorname{Tr}_B$ traces out the output factor, leaving an operator on the input space. A Kraus representation and a Choi matrix describe the same channel in two different ways. Even with $C$ and $D$ fixed, the derivative of a Kraus representation can vary. The Hermitian matrix $Y$ describes that freedom in the optimization. It is varied subject to the partial-trace condition $\operatorname{Tr}_B Y=0$~\citep[Appendix~B.1, Lemma~29]{HayashiChannelRLD}.

The public version writes the matrix associated with each $Y$ as
\[
M_{C,D}(Y)=\operatorname{Tr}_B\!\left[(D-2iY)C^{-1}(D+2iY)\right]
\]
~\citep[Sec.~2.4, Eqs.~(15)--(17)]{HayashiChannelRLD}. In the estimation strategies considered here, intermediate operations may use outputs from earlier calls to the channel. Input preparation, intermediate operations, and final processing do not depend on the unknown parameter. For this class of causally ordered, parameter-independent strategies, the optimal asymptotic SLD Fisher-information coefficient is the minimum, over admissible $Y$, of the largest eigenvalue of $M_{C,D}(Y)$. The choice $Y=0$ is admissible, and $M_{C,D}(0)=R(C,D)=\operatorname{Tr}_B(DC^{-1}D)$. The largest eigenvalue of this matrix is the RLD Fisher information. Thus the minimum equals the RLD Fisher information if and only if $Y=0$ is a minimizer. The section on the positive-definite criterion and its proof refer back to this setup to derive the conditions for $Y=0$ to be a minimizer.

Both criteria use an optimization that minimizes the largest eigenvalue of the resulting matrix. In the singular case, the optimization is carried out on the support of the Choi matrix $C$. The section \emph{The Choi variational formula on the support} gives the setup for this case. Let $P$ be the orthogonal projection onto the support of $C$. Both the variational formula and the saturation criterion for singular $C$ assume that the derivative $D$ satisfies $D=PDP$. This section refers back to the matrix defined in the earlier separate section and replaces $C^{-1}$ with the pseudoinverse $C^+$, which acts as the inverse on the support of $C$. It retains the zero partial-trace condition and requires the optimization variable $Y$ to satisfy $Y=PYP$. These support conditions concern $D$ and $Y$. The partial trace is still over the output factor of the original output--input tensor product. The proof for the singular case uses this formula on the support. In the earlier draft, when readers reached this section, the corresponding definition for the positive-definite case was in a later proof section. In the revised draft, readers can look back to the shared definition to see what changes.

The subagent moved the explanation of the common optimization to the position immediately after the setup. In the revised draft, readers can see which optimization is used in the test for attaining the upper bound, in the examples, and in the extension to the support. In the relocated proposition for a differentiable family of finite-dimensional quantum channels (completely positive and trace-preserving), the subagent made explicit that $C=C_0$ and $D=\dot C_0$ are the Choi matrix and its derivative at the base point. The subagent stated $C>0$ as an assumption of the proposition. The subagent added pointers to the later proofs and examples. It reread the revised manuscript and checked the assumptions used in those proofs and examples and the reference from the singular case to the common optimization.

Placing the shared tool first applies the approach to ordering explanations in Section~5.3 to the structure of the whole manuscript. This was the task in which the Codex agent asked the subagent to audit the full manuscript, revise it, and keep a ledger. It was one of the five tasks described in \appendixref{a.2-ux5185ux90e8ux52d5ux4f5cux78baux8a8dux306eux8a18ux9332}{D.1}. That appendix gives the results of the subagent’s source preservation checks and specifies which checks the Codex agent responsible for development repeated. \sectionlink{sec:dev-8-3}{10.2} identifies the drafts before and after revision and the work records.
\end{bookcase}

\subsection{Tracing the Revision in the Public Materials}\label{sec:dev-8-3}

The research paper on quantum channel estimation is available as arXiv:2611.16578~\citep{HayashiChannelRLD}. The input draft, revised draft, and work records for this case are available on Zenodo~\citep{Hayashi2026RLDReadabilityData}. The DOI for the revision materials is \href{https://doi.org/10.5281/zenodo.24302675}{10.5281/zenodo.24302675}. The PDFs for reading were rebuilt from the saved LaTeX sources after the run.

In the Zenodo ZIP, the folder \path{historical_sources} contains the input draft \path{rld_stage5_input_original.tex}, the revised draft \path{rld_a4_full_ledger_original.tex}, and the diff \path{rld_a4_original.diff}. To check the change shown in Section~10.1, compare \emph{The Choi optimization and the RLD value} under \emph{Proof of the full-support criterion} in the input with the independent section of the same name in the revised draft. Then read \emph{Saturation for positive-definite Choi matrices} and \emph{The Choi variational formula on the support} in the revised draft to see how both criteria use the common setup.

The two drafts and the diff show where the explanation moved and how later sections refer to it. In the folder \path{historical_run_records}, \path{request.txt} contains the instruction that the Codex agent responsible for development gave the subagent. Codex instructed the subagent to start examining the paper's organization without waiting to finish the passage-by-passage checks. For the structural examination, Codex asked the subagent to consider the paper's question, main results, shared methods, and the role of each section.

In \path{structure-plan.md}, the subagent considered keeping the explanation in the proof and adding local clarifications, or moving the shared optimization to a section of its own. The second option lets readers see the setup before either criterion and refer back to it when reading the extension to the singular case. The subagent linked findings to revisions in \path{readability-record.md} and recorded what it read and checked again in \path{reads-and-actions.txt}.

The subagent recorded its string comparison of displayed equations and proof text, including material moved to a new location, and its checks of labels and references in \path{verification.txt}. \appendixref{a.2-ux5185ux90e8ux52d5ux4f5cux78baux8a8dux306eux8a18ux9332}{D.1} describes how the subagent and the Codex agent checked the relocated proposition's assumptions, the references, and the grounds for the added explanations.

\section{External Comparative Trial}\label{ux9069ux7528ux7bc4ux56f2ux3068ux4ecaux5f8cux306eux6bd4ux8f03ux8a66ux9a13}

\subsection{Manuscripts and Procedure}\label{sec:external-trial-methods}\label{ux5bfeux8c61ux3068ux9650ux754c}\label{ux65b9ux6cd5ux306eux5e83ux304cux308a}\label{ux72ecux7acbux3057ux305fux6bd4ux8f03ux8a66ux9a13ux306eux69cbux60f3}

Section~10 presented a case of structural revision during development of the kit. This section considers researchers who had no role in developing the kit and were revising the readability of their own research manuscripts. For each manuscript, the trial compared revisions from the same starting draft. It examined how the readability of the revised drafts and the extent to which they addressed obstacles varied with the use of the kit and with the addition of pre-audit practice when using the kit.

Five researchers participated. To allow each participant to compare the arguments before and after revision, the trial organizer asked each to choose a manuscript whose mathematics they understood. Each chose an English-language mathematics manuscript on quantum information that they had written with AI assistance. The organizer specified that the manuscript and its revisions had to compile as a single LaTeX file. In a chat separate from the one used to generate the manuscript, the AI had to judge that the manuscript needed no mathematical correction.

The participants used AI to review the proofs and organization of their chosen manuscripts. For each manuscript, the trial used the draft confirmed to need no substantial structural revision as the common starting draft A. This draft served as the basis for readability revisions under five conditions. The participants ranked the five final drafts by readability, and AI evaluated the extent to which each draft addressed the obstacles to understanding in A.

To prepare the common starting draft A, participants first sent the Review and Plan instructions in that order. Review considered simplifying proofs and rearranging lemmas, proofs, and sections. Plan determined whether a structural revision was needed. If it was, participants sent the Revise instruction to implement the adopted plan. The two available sets of instructions both covered revision of the proofs and the paper's structure. One asked the AI to improve the proofs first. Once the AI found no need for substantial changes to the proofs or the organization of the paper, participants moved the current draft to a new chat and requested Review and Plan again. The draft became A if the first Plan in the new chat also found that no substantial structural revision was needed. If the draft still required revision, participants made the changes and checked it again in a new chat. There was no limit on the number of revisions used to prepare A.

Table~\ref{tab:external-trial-conditions} shows the five conditions for revising the readability of A. The participants produced drafts B--E. For comparison with each participant’s run under C, the trial organizer used the same starting draft, model, and revision procedure on the organizer’s own account to produce draft F. For B--E, each participant was instructed to use the same ChatGPT model across conditions, with the mode set to Chat and the reasoning setting set to High. Participants were instructed to open a separate chat for each condition. For B--D, they were to use new regular chats with their usual personalization settings. For E, they were to select \emph{Temporary Chat} and turn off personalization. The attached trial instructions specified r15.5 of the English-language mathematics edition of ReadabilityKit for C--F.

\begin{table}[H]
\centering
\small
\caption{Five Conditions for Readability Revision Starting from Draft A}
\label{tab:external-trial-conditions}
\begin{tabular}{@{}l >{\raggedright\arraybackslash}p{.31\linewidth} >{\raggedright\arraybackslash}p{.53\linewidth}@{}}
\toprule
Draft & Operator and chat & Readability revision instructions \\
\midrule
B & Participant, new regular chat & Audit and revise using the trial instructions without the kit. \\
C & Participant, new regular chat & Use the kit without pre-audit practice. \\
D & Participant, new regular chat & Use the kit. Complete pre-audit practice and feedback (Section~8.5) before providing draft A. Begin auditing in the same chat. \\
E & Participant, Temporary Chat without personalization & Use the kit without pre-audit practice. \\
F & Trial organizer, own account & Use the same AI model and revision procedure as in C, starting from the participant's draft A. \\
\bottomrule
\end{tabular}
\end{table}

For B, the instructions called for five readability audits of the entire manuscript, including proofs and appendices. For C--E, they called for five audits in the following order: a comprehensive audit, an audit of explanations of terms at first use, an audit of the connections between the steps of a proof and the conclusions obtained in those steps, an audit of the grounds for nontrivial inferences, and an audit of the full manuscript using the five criteria (Section~8.3). In B--E, participants requested Plan in a separate instruction after each audit, whether or not the audit had yielded any findings. If a report contained few or no findings and gave a concrete indication of a possible oversight, Plan rechecked the passages in question. If Plan adopted a revision, the revised draft was used in the next audit. If no revision was needed, the same draft was used. At most five revisions could be made during this part of the procedure.

After the fifth audit, its Plan, and any resulting revision, the same version of the manuscript was checked separately for preservation of the mathematics and for readability. Once both reports were available, the necessary corrections were made, and the changed passages and affected uses were checked again. At most two rounds of final correction were allowed. Edits could be deferred if the manuscript alone was insufficient to resolve a mathematical question or if a change required the author's judgment.

Once the final drafts were ready, the participants ranked B--F by readability with knowledge of how each draft had been produced. They were asked to assign ties where they judged drafts equally readable and to identify one or two passages that influenced their judgment and explain why.

The author ran the AI evaluation in his own account. The AI first read draft A to identify major obstacles. It recorded an obstacle when readers had to supply a substantial part of the explanation to follow the central question or claims, their conditions, the main line of a proof, the grounds for inferences, or the connections between sections. For each obstacle, it identified where in the argument readers needed to supply information and what they needed to supply, then used the same items to evaluate B--F. If the comparison of B--F suggested that the first reading of A had missed a major obstacle, the AI reread A to check. When it confirmed the obstacle in A, it assessed all five final drafts on that obstacle as well.

An obstacle received 0 if the revision did not materially reduce the work readers had to do to get past it. It received 1 if an added clue or explanation materially reduced the work readers had to do, while still leaving most of that work to them. It received 2 if readers could follow the main line of the argument but still had to supply an important connection. An obstacle received 3 if readers could find the necessary information and grounds where they were needed. It received 4 if the obstacle was resolved and the same change also considerably reduced the additional work needed to follow a substantial part of the argument. If an obstacle disappeared in a revised draft because that draft changed the claim or dropped a necessary assumption, we did not count it as an improvement for that draft. The AI deferred judgment if the evidence was insufficient or if a change to the mathematics prevented a comparison on the same basis. New obstacles and changes to the mathematics were recorded separately. The attached evaluation guide calls for anonymized filenames. In the AI evaluation reported here, the filenames identified the conditions under which the drafts had been produced.

The English instructions for the external trial, the revision prompts for each condition, and the AI evaluation guide are included as ancillary files with the arXiv submission. The trial instructions stated that only aggregate counts would be made public. All five participants subsequently consented to publication of their rankings and a summary of their reasons in Section~11.2 and to being named in the acknowledgments.

\subsection{Trial Results}\label{sec:external-trial-results}

For each of the five research manuscripts, the five final drafts B--F were prepared from the same starting draft A. Participants read the five final drafts of their own manuscripts and ranked their overall readability. For each obstacle to understanding in the starting draft, the AI assessed how far each final draft reduced the work the reader needed to do to get past it.

\newif\iftrialparticipantdetails
\trialparticipantdetailstrue
\iftrialparticipantdetails
\begin{table}[H]
\centering
\small
\caption{Participant Rankings of the Final Drafts and Reasons for the Rankings}
\label{tab:external-trial-rankings}
\begin{tabular}{@{}l l >{\raggedright\arraybackslash}p{.59\linewidth}@{}}
\toprule
Participant No. & Readability ranking & Summary of reasons \\
\midrule
1 & \(F>D=E>C>B\) & D shows where the argument is going before the mathematical details. Headings in C help guide the reader, but some explanations of transitions are so detailed that they distract. F combines an advance explanation of the approach with guidance from headings. \\
2 & \(F>D>E=C>B\) & D separates two contributions in a proof early, making the argument easier to follow. F makes the central question clear before the technical preliminaries, making the subsequent discussion easier to read. \\
3 & \(F=D>C=E>B\) & D makes the course of the proofs and the conditions used in the arguments clearer. The appendix also became easier to follow. F supplies intermediate inferences in another appendix and was rated as highly as D. \\
4 & \(F>D>B=C>E\) & D shows early how an intermediate reduction leads to a later construction. F describes intermediate constructions in several appendices, reducing the work readers need to do themselves. \\
5 & \(F>C=D>E>B\) & D explains what the operation does before giving its algebra. F divides the lower-bound proof into stages and makes results needed later easy to find. B removed individual obstacles, but the participant felt little gain in the readability of the draft as a whole. \\
\bottomrule
\end{tabular}
\end{table}
\fi

Four participants ranked C, which used the kit without pre-audit practice, above B, which did not use the kit. One ranked them equally. Four ranked D, which added pre-audit practice, above C. One ranked them equally. All participants ranked F first, with one assigning D and F equal first rank.

The submitted manuscripts, work records, and original participant reports are treated as internal materials.

The AI results were aggregated over the 45 major obstacles recorded when the AI read the five starting drafts on their own. The AI also returned to the starting drafts to verify obstacles it noticed during draft comparison. Restricting the totals to the initial set allows B--F to be compared on the same obstacles within each manuscript, regardless of which revision prompted the discovery of an additional obstacle.

\begin{table}[H]
\centering
\small
\caption{Improvements to the 45 Major Obstacles Recorded in the Initial Reading}
\label{tab:external-trial-counts}
\begin{tabular}{@{}>{\raggedright\arraybackslash}p{.65\linewidth}rrrrr@{}}
\toprule
Evaluation & B & C & D & E & F \\
\midrule
At least partly addressed (scores 1--4) & 27 & 35 & 37 & 33 & 42 \\
\quad Of which, resolved (scores 3 and 4) & 16 & 21 & 22 & 19 & 32 \\
\quad Of which, the same revision also made the wider argument substantially easier to follow (score 4) & 7 & 10 & 10 & 13 & 22 \\
\bottomrule
\end{tabular}
\end{table}

To account for the extent of improvement, we summed the scores from 0 to 4 defined in Section~11.1 for each draft and expressed the total as a percentage of the maximum possible score for that manuscript. For example, the maximum for an initial set of 15 obstacles is 60 points. In the mean across the five manuscripts, each manuscript received equal weight. To show the relative change after adding pre-audit practice, we also calculated the score ratio D/C for each manuscript using the unrounded scores.
\iftrialparticipantdetails
The participant numbers in Table~\ref{tab:external-trial-weighted} are the same as those in Table~\ref{tab:external-trial-rankings}.
\fi

\begin{table}[H]
\centering
\small
\caption{Weighted Improvement Scores and Score Ratios With and Without Pre-Audit Practice}
\label{tab:external-trial-weighted}
\begin{tabular}{@{}lrrrrrrr@{}}
\toprule
Participant No. & Initial obstacles & B & C & D & E & F & D/C \\
\midrule
1 & 5 & 50.0 & 90.0 & 80.0 & 100.0 & 90.0 & 0.89 \\
2 & 9 & 33.3 & 58.3 & 47.2 & 11.1 & 80.6 & 0.81 \\
3 & 11 & 27.3 & 43.2 & 68.2 & 68.2 & 72.7 & 1.58 \\
4 & 5 & 0.0 & 5.0 & 20.0 & 5.0 & 75.0 & 4.00 \\
5 & 15 & 60.0 & 56.7 & 55.0 & 60.0 & 71.7 & 0.97 \\
\midrule
\multicolumn{2}{@{}l}{Equally weighted mean across manuscripts} & 34.1 & 50.6 & 54.1 & 48.9 & 78.0 & --- \\
\bottomrule
\end{tabular}
\end{table}

C had a higher weighted improvement score than B for four of the five manuscripts. The D/C ratios were 1.58 and 4.00 for two manuscripts and ranged from 0.81 to 0.97 for the remaining three. Across the five manuscripts, F had the highest counts of obstacles at least partly addressed, obstacles resolved, and obstacles rated 4. It also had the highest mean weighted improvement score.

\subsection{Interpreting the Results}\label{sec:external-trial-discussion}

In condition B, each starting draft went through repeated audits and revisions under the trial instructions. Across the five manuscripts, the AI found that the resulting drafts addressed 27 of the 45 obstacles at least in part. In the comparison with B, C had both a higher improvement count and a higher weighted improvement score on four of the five manuscripts. Four participants also found C easier to read than B. The comparison evaluates the revision procedure as a whole, including the ten perspectives, cases, audit variants, and stage-specific instructions.

With pre-audit practice, some manuscripts showed substantial gains in the quantitative evaluation, while others showed no clear gain. Relative to C, D's weighted improvement scores were 1.58 and 4.00 times as high on two manuscripts and ranged from 0.81 to 0.97 times as high on the other three. The three manuscripts with ratios below one showed smaller relative changes than the two with gains. In the case with a fourfold ratio, the score rose from 5.0 to 20.0. Each condition produced one final draft per manuscript, so the comparison does not establish how much of these differences could be explained by variation in the runs or in the scoring.

The participants' qualitative assessments followed a different pattern. Four ranked D above C, and one ranked them equally. On two of the three manuscripts with a D/C ratio between 0.81 and 0.97, the participant found D easier to read. For example, Participant~2 reported that separating two contributions early in the proof made the later argument easier to follow. Such a change helps readers see in advance what will matter in the later argument. The divergence suggests that aggregating improvements to individual obstacles can miss gains in overall readability that participants notice in revisions made with pre-audit practice. The present comparison concerns improvements in the final drafts. Section~8.5 concerns the detection of obstacles during an audit.

\iftrialparticipantdetails
Participant~5's reasons for ranking B last show this limitation in more detail. The participant recognized that B, which was revised without the kit, removed individual obstacles, but felt little further improvement in the readability of the draft as a whole. The AI judged that B had resolved eight of the fifteen initial obstacles. It assigned a score of 4 to five of those eight because the same changes also made a substantial part of the argument considerably easier to follow. B's weighted improvement score was higher than those of C and D and equal to E's. Even with higher scores for greater gains, the resulting scores did not reflect the participant's judgment that B was the least readable of the five drafts.

The same participant ranked F first because it was easier to find the result needed to move from one stage of the lower-bound proof to the next. F stated the query-budget result as a separate proposition. The proof drew on that result at a later stage. F also gave the stages of the proof their own headings. The AI rated both C and F at 4 on one obstacle that concerned seeing the course of that proof. The participant appreciated C's guidance and found F's organization decisive when choosing a final draft. Scores on individual obstacles show which explanations improved and how. The passages cited by participants help explain which changes made the greatest difference to their reading of the manuscript as a whole.
\fi

The instructions for C specified a regular chat with each participant's usual personalization settings. For E, participants were to use Temporary Chat with personalization disabled. Participants did not agree on the relative rankings of C and E. F ranked first for every participant and had the highest mean weighted improvement score. C and F used the same starting draft, model, and revision procedure. Both the operator and the account differed, so the comparison cannot identify the contribution of either factor separately.

Before pre-audit practice was incorporated into ReadabilityKit, we conducted a separate external trial. In that trial we compared procedures with and without the kit and found little difference between them. This led us to introduce pre-audit practice and, in the present trial, to examine a procedure that combined the kit with practice. The three participants considered in the following comparison took part in both the trial before practice was introduced and a subsequent trial with an early form of practice that showed limited benefit.

We re-evaluated the drafts that these three participants had revised in the trial conducted before the introduction of pre-audit practice. Using the current trial’s scoring criteria, we assessed how far each revised draft addressed the obstacles in its own starting draft. For these three participants, even when the drafts in both trials were revised without the kit, the AI evaluation found more obstacles addressed overall in drafts from the current trial than in drafts from the earlier trial. The increase was greater for drafts revised with the kit and without pre-audit practice. This pattern suggests that previous use of the kit may have contributed to later revision outcomes. The AI models used to produce the revised drafts differed between the two trials, and the starting drafts were not always the same.

\section{Conclusion}\label{ux7d50ux8ad6}

Even when the prose of an AI-assisted mathematics manuscript is fluent, readers may struggle to tell what an expression denotes, which object a condition applies to, or how a conclusion follows. This paper proposed two working hypotheses about why these obstacles arise and why an audit may miss them. First, when AI groups conditions or relations during mathematical reasoning, that grouping can appear in the manuscript as a compressed expression. If readers cannot tell what the expression refers to or retrace the steps it summarizes, it can become an obstacle. Second, the AI auditing the manuscript may infer a missing explanation from context and thereby overlook the fact that the text does not provide it. We therefore ask whether the intended specialist reader can use the manuscript and its references to identify the objects, conditions, and grounds for an inference at the point where they are needed.

Finding the obstacle gives the AI a place to start. To plan a revision, the AI needs to specify what readers cannot determine there. For instance, an explanation may need to state a condition, or it may need to show why a condition that has already been stated applies. To make distinctions like this, we organized the questions readers need to answer into ten perspectives. A shared question can reveal the same obstacle in wording that the earlier list did not cover. During Audit, the AI records the location and grounds for each finding. Reserving decisions about repairs for Plan allows the AI to continue checking the manuscript before working out how to repair individual passages. In Plan, it uses the relevant perspectives to characterize the problem and decide what to explain and where. In Revise, it uses the plan and cases to write the changes and checks that readers can find the explanation they need and that the original mathematical assumptions and claims are preserved.

Where an explanation belongs depends on where the argument uses it. If two results use the same calculation, explaining it before both results lets readers consult it as they read either one. When the proof itself needs restructuring, we first consider whether a more direct argument can reach the conclusion under the same assumptions. Once the proof has been settled, the details readers need at each step are easier to identify, and the explanations can be placed accordingly.

ReadabilityKit is a natural language system that lets the AI make these judgments in the context of each manuscript. The same question can guide the audit of manuscripts written in different ways. For example, can readers determine what a condition says where it is used? To answer, the AI checks where the manuscript states the condition and whether readers can find that statement from the point of use. The cases show what evidence supports a judgment and what explanation can address the obstacle. Using those examples, the AI decides whether to point readers to an existing definition or to explain the condition or the grounds for applying it at the point of use. It can then write a revision suited to the manuscript. In this way, the cases help the AI apply criteria stated in natural language to each manuscript in context.

These revisions start with noticing where readers could get stuck. In pre-audit practice, an AI that misses an obstacle in an exercise can return to the passage and see what was missing if the answer key identifies the location and explains the problem. The key should therefore include as many of the obstacles in the exercises as possible. The key itself can have omissions, so when the AI finds an obstacle absent from it, the finding is checked against the source and assessed on its merits. Adding valid findings to the key gives the AI another way to notice such obstacles in later exercises if it misses them on its own. The two practices together broaden the range of obstacles the exercises can help the AI recognize.

A revision can help readers where an explanation is added and later where they need to use it. In the external trial, participants valued a revision that set out the approach before they reached the details of the proof. That explanation helps readers see what each of the later steps contributes to the proof. The aim of readability revision is to preserve the mathematical assumptions and claims while enabling readers to find the explanations they need in the manuscript and see how the steps lead to the conclusion.

\section*{Acknowledgments}
\addcontentsline{toc}{section}{Acknowledgments}

The author thanks \mbox{Professor Masakatsu Nishigaki} and \mbox{Professor Masaki Owari} for their valuable comments following his talk at the Faculty of
Informatics, Shizuoka University, where he presented his recent views
on AI-assisted mathematics. Their comments sparked his interest in the
line of research pursued in this paper.

The author also thanks \mbox{Professor Hao-Chung Cheng} (National Taiwan
University), \mbox{Dr. Jianchao Zhang} and \mbox{Mr. Geng Liu} (The Chinese University
of Hong Kong, Shenzhen), \mbox{Mr. Yimin Lu} (Tsinghua University), and
\mbox{Dr. Ranyiliu Chen} (Quantum Science Center of Guangdong-Hong Kong-Macao
Greater Bay Area) for
participating in the external comparative trial described in
Section~\ref{ux9069ux7528ux7bc4ux56f2ux3068ux4ecaux5f8cux306eux6bd4ux8f03ux8a66ux9a13}.

The author was supported in part by the General R\&D Projects of the
1+1+1 CUHK--CUHK(SZ)--GDST Joint Collaboration Fund
(Grant No.~GRDP2025-022) and by the Guangdong Provincial Quantum
Science Strategic Initiative (Grant No.~GDZX2505003).

The author developed the main ideas of this paper and used ChatGPT to
assist in drafting and revising the manuscript. The author reviewed the
text generated by ChatGPT and takes full responsibility for the content
of the manuscript.

\clearpage
\phantomsection\label{ux53c2ux8003ux6587ux732e}\addcontentsline{toc}{section}{References}
\bibliographystyle{unsrtnat}
\bibliography{references}

@article{BarzilayLapata2008Coherence,
 author={Barzilay, Regina and Lapata, Mirella},
 title={Modeling Local Coherence: An Entity-Based Approach},
 journal={Computational Linguistics},volume={34},number={1},pages={1--34},year={2008},
 doi={10.1162/coli.2008.34.1.1},url={https://aclanthology.org/J08-1001/}
}

@misc{FourneyEtAl2024MagenticOne,
 author={Fourney, Adam and Bansal, Gagan and Mozannar, Hussein and Tan, Cheng and Salinas, Eduardo and Zhu, Erkang (Eric) and Niedtner, Friederike and Proebsting, Grace and Bassman, Griffin and Gerrits, Jack and Alber, Jacob and Chang, Peter and Loynd, Ricky and West, Robert and Dibia, Victor and Awadallah, Ahmed and Kamar, Ece and Hosn, Rafah and Amershi, Saleema},
 title={{Magentic-One}: A Generalist Multi-Agent System for Solving Complex Tasks},
 year={2024},eprint={2411.04468},archivePrefix={arXiv},url={https://arxiv.org/abs/2411.04468v1},
 howpublished={arXiv preprint, version 2411.04468v1}
}

@misc{FuEtAl2026ProofRefactor,
 author={Fu, Yiming and Liu, Peixuan and Wang, Zichen and Yuan, Kun},
 title={{Proof-Refactor}: Refactoring Generated Formal Proofs into Modular Artifacts},
 year={2026},eprint={2606.03743},archivePrefix={arXiv},version={1},
 url={https://arxiv.org/abs/2606.03743v1},
 howpublished={arXiv preprint, version 2606.03743v1}
}

@article{GroszSidner1986Discourse,
 author={Grosz, Barbara J. and Sidner, Candace L.},
 title={Attention, Intentions, and the Structure of Discourse},
 journal={Computational Linguistics},volume={12},number={3},pages={175--204},year={1986},
 url={https://aclanthology.org/J86-3001/}
}

@inproceedings{GuEtAl2026ProofOptimizer,
 author={Gu, Alex and Piotrowski, Bartosz and Gloeckle, Fabian and Yang, Kaiyu and Markosyan, Aram},
 title={{ProofOptimizer}: Training Language Models to Simplify Proofs without Human Demonstrations},
 booktitle={International Conference on Learning Representations (ICLR)},year={2026},url={https://proceedings.iclr.cc/paper_files/paper/2026/hash/60917970c4257e50aff60d1d7bde2edf-Abstract-Conference.html}}

@misc{Hao2024Coconut,
  author = {Hao, Shibo and Sukhbaatar, Sainbayar and Su, DiJia and Li, Xian and Hu, Zhiting and Weston, Jason and Tian, Yuandong},
  title = {Training Large Language Models to Reason in a Continuous Latent Space},
  year = {2024},
  eprint={2412.06769},
  archivePrefix = {arXiv},
  url = {https://arxiv.org/abs/2412.06769v2},
 howpublished={arXiv preprint, version 2412.06769v2}
}

@misc{LangGraphPersistence2026,
 author={{LangChain}}, title={Persistence}, year={n.d.},
 howpublished={LangGraph official documentation},
 url={https://docs.langchain.com/oss/python/langgraph/persistence},
 note={Accessed 2026-11-04; live documentation, version not specified}}

@inproceedings{Lee2025CheckEval,
  author = {Lee, Yukyung and Kim, JoongHoon and Kim, Jaehee and Cho, Hyowon and Kang, Jaewook and Kang, Pilsung and Kim, Najoung},
  title = {{CheckEval}: A reliable {LLM}-as-a-Judge framework for evaluating text generation using checklists},
  year = {2025},
  booktitle = {Proceedings of the 2025 Conference on Empirical Methods in Natural Language Processing},
  pages = {15771--15798},
  doi = {10.18653/v1/2025.emnlp-main.796},
  url = {https://aclanthology.org/2025.emnlp-main.796/}
}

@article{Liu2024Lost,
 author={Liu, Nelson F. and Lin, Kevin and Hewitt, John and Paranjape, Ashwin and Bevilacqua, Michele and Petroni, Fabio and Liang, Percy},
 title={Lost in the Middle: How Language Models Use Long Contexts},
 journal={Transactions of the Association for Computational Linguistics},volume={12},pages={157--173},year={2024},
 doi={10.1162/tacl_a_00638},url={https://aclanthology.org/2024.tacl-1.9/}}

@inproceedings{Ma2026ProofGrader,
  author = {Ma, Wenjie and Cojocaru, Andrei and Kolhe, Neel and Zhang, Haihan and Zhuang, Vincent and Zaharia, Matei and Min, Sewon},
  title = {Reliable Fine-Grained Evaluation of Natural Language Math Proofs},
  year = {2026},
  booktitle = {International Conference on Learning Representations},
  url = {https://proceedings.iclr.cc/paper_files/paper/2026/hash/764d4fc73ab69289b1e10f15089274f3-Abstract-Conference.html}
}

@article{MannThompson1988RST,
 author={Mann, William C. and Thompson, Sandra A.},
 title={Rhetorical Structure Theory: Toward a functional theory of text organization},
 journal={Text},volume={8},number={3},pages={243--281},year={1988},
 doi={10.1515/text.1.1988.8.3.243}}

@article{MeadowsFreitas2023MLP,
  author = {Meadows, Jordan and Freitas, André},
  title = {Introduction to Mathematical Language Processing: Informal Proofs, Word Problems, and Supporting Tasks},
  journal = {Transactions of the Association for Computational Linguistics},
  volume = {11}, pages = {1162--1184}, year = {2023},
  doi = {10.1162/tacl_a_00594}
}

@inproceedings{MileticFalk2026ScientificCommunication,
 author={Mileti{\'c}, Filip and Falk, Neele},
 title={What Are {LLMs} Doing to Scientific Communication? Measuring Changes in Writing Practices and Reading Experience},
 booktitle={Proceedings of the Fifteenth Language Resources and Evaluation Conference},
 year={2026},doi={10.63317/3ai7wig4fhd8},pages={1811--1830},publisher={ELRA Language Resources Association},
 url={https://aclanthology.org/2026.lrec-1.142/}}

@article{Murugadoss2025Evaluator,
  author = {Murugadoss, Bhuvanashree and Poelitz, Christian and Drosos, Ian and Le, Vu and McKenna, Nick and Negreanu, Carina Suzana and Parnin, Chris and Sarkar, Advait},
  title = {Evaluating the Evaluator: Measuring {LLMs}' Adherence to Task Evaluation Instructions},
  journal = {Proceedings of the AAAI Conference on Artificial Intelligence},
  year = {2025},
  volume = {39},
  number = {18},
  pages = {19589--19597},
  doi = {10.1609/aaai.v39i18.34157},
  url = {https://ojs.aaai.org/index.php/AAAI/article/view/34157}
}

@inproceedings{Pagnoni2021FRANK,
  author = {Pagnoni, Artidoro and Balachandran, Vidhisha and Tsvetkov, Yulia},
  title = {Understanding Factuality in Abstractive Summarization with {FRANK}: A Benchmark for Factuality Metrics},
  year = {2021},
  booktitle = {Proceedings of NAACL-HLT},
  pages = {4812--4829},
  doi = {10.18653/v1/2021.naacl-main.383},
  url = {https://aclanthology.org/2021.naacl-main.383/}
}

@misc{PetrovEtAl2026ProofRank,
 author={Petrov, Ivo and Dekoninck, Jasper and Dimitrov, Dimitar I. and Vechev, Martin},
 title={Not All Proofs Are Equal: Evaluating {LLM} Proof Quality Beyond Correctness},
 year={2026},eprint={2605.10379},archivePrefix={arXiv},version={3},
 url={https://arxiv.org/abs/2605.10379v3},
 howpublished={arXiv preprint, version 2605.10379v3}
}

@misc{RSTRelations,
  author = {{RST Project}},
  title = {Relation Definitions},
  year = {n.d.},
  howpublished = {Official RST documentation},
  url = {https://www.sfu.ca/rst/01intro/definitions.html},
  note = {Documentation; accessed 2026-11-04}
}

@article{ReiterDale1997NLG,
 author={Reiter, Ehud and Dale, Robert},title={Building applied natural language generation systems},
 journal={Natural Language Engineering},volume={3},number={1},pages={57--87},
 year={1997},doi={10.1017/S1351324997001502}}

@inproceedings{SelfRefine2023,
 author={Madaan, Aman and Tandon, Niket and Gupta, Prakhar and Hallinan, Skyler and Gao, Luyu and Wiegreffe, Sarah and Alon, Uri and Dziri, Nouha and Prabhumoye, Shrimai and Yang, Yiming and Gupta, Shashank and Majumder, Bodhisattwa Prasad and Hermann, Katherine and Welleck, Sean and Yazdanbakhsh, Amir and Clark, Peter},
 title={{Self-Refine}: Iterative Refinement with Self-Feedback},
 booktitle={Advances in Neural Information Processing Systems},volume={36},year={2023},
 doi={10.52202/075280-2019},
 url={https://proceedings.neurips.cc/paper_files/paper/2023/hash/91edff07232fb1b55a505a9e9f6c0ff3-Abstract-Conference.html}}

@misc{ShinnEtAl2023ReflexionV4,
 author={Shinn, Noah and Cassano, Federico and Berman, Edward and Gopinath, Ashwin and Narasimhan, Karthik and Yao, Shunyu},
 title={{Reflexion}: Language Agents with Verbal Reinforcement Learning},
 year={2023},eprint={2303.11366},archivePrefix={arXiv},version={4},
 url={https://arxiv.org/abs/2303.11366v4},
 howpublished={arXiv preprint, version 2303.11366v4}
}

@misc{Xu2025CoD,
  author = {Xu, Silei and Xie, Wenhao and Zhao, Lingxiao and He, Pengcheng},
  title = {Chain of Draft: Thinking Faster by Writing Less},
  year = {2025},
  eprint={2502.18600},
  archivePrefix = {arXiv},
  url = {https://arxiv.org/abs/2502.18600v2},
 howpublished={arXiv preprint, version 2502.18600v2}
}

@inproceedings{Ye2024FLASK,
  author = {Ye, Seonghyeon and Kim, Doyoung and Kim, Sungdong and Hwang, Hyeonbin and Kim, Seungone and Jo, Yongrae and Thorne, James and Kim, Juho and Seo, Minjoon},
  title = {{FLASK}: Fine-grained Language Model Evaluation based on Alignment Skill Sets},
  year = {2024},
  booktitle = {International Conference on Learning Representations},
  url = {https://proceedings.iclr.cc/paper_files/paper/2024/hash/f41b4a6b202adcd8e150a9d4f124d8f6-Abstract-Conference.html}
}

@inproceedings{Zheng2025ProcessBench,
  author = {Zheng, Chujie and Zhang, Zhenru and Zhang, Beichen and Lin, Runji and Lu, Keming and Yu, Bowen and Liu, Dayiheng and Zhou, Jingren and Lin, Junyang},
  title = {{ProcessBench}: Identifying Process Errors in Mathematical Reasoning},
  year = {2025},
  booktitle = {Proceedings of the 63rd Annual Meeting of the Association for Computational Linguistics (Volume 1: Long Papers)},
  pages = {1009--1024},
  doi = {10.18653/v1/2025.acl-long.50},
  url = {https://aclanthology.org/2025.acl-long.50/}
}

@article{Zinn2003MathematicalDiscourse,
 author={Zinn, Claus},title={A Computational Framework For Understanding Mathematical Discourse},
 journal={Logic Journal of the IGPL},volume={11},number={4},pages={457--484},year={2003},
 doi={10.1093/jigpal/11.4.457}}

@article{GopenSwan1990Science,
 author={Gopen, George D. and Swan, Judith A.},
 title={The Science of Scientific Writing},
 journal={American Scientist},year={1990},volume={78},number={6},pages={550--558},
 url={https://courses.ems.psu.edu/styleforstudents/print/c10_p6.html}
}

@article{WeberMejiaRamos2011ProofReading,
 author={Weber, Keith and Mej{\'i}a-Ramos, Juan Pablo},
 title={Why and how mathematicians read proofs: An exploratory study},
 journal={Educational Studies in Mathematics},year={2011},volume={76},number={3},pages={329--344},
 doi={10.1007/s10649-010-9292-z},
 url={https://www.researchwithrutgers.org/en/publications/why-and-how-mathematicians-read-proofs-an-exploratory-study/}
}

@article{Lamport1995Proof,
 author={Lamport, Leslie},title={How to Write a Proof},
 journal={The American Mathematical Monthly},year={1995},volume={102},number={7},pages={600--608},
 doi={10.1080/00029890.1995.12004627},
 url={https://www.microsoft.com/en-us/research/publication/how-to-write-a-proof/}
}

@inproceedings{Huang1994Planning,
 author={Huang, Xiaorong},title={Planning Argumentative Texts},
 booktitle={COLING 1994 Volume 1: The 15th International Conference on Computational Linguistics},
 year={1994},pages={329--333},url={https://aclanthology.org/C94-1053/}
}

@article{GroszJoshiWeinstein1995Centering,
 author={Grosz, Barbara J. and Joshi, Aravind K. and Weinstein, Scott},
 title={Centering: A Framework for Modeling the Local Coherence of Discourse},
 journal={Computational Linguistics},year={1995},volume={21},number={2},pages={203--225},
 url={https://aclanthology.org/J95-2003/}
}

@inproceedings{PrasadEtAl2008PDTB,
 author={Prasad, Rashmi and Dinesh, Nikhil and Lee, Alan and Miltsakaki, Eleni and Robaldo, Livio and Joshi, Aravind and Webber, Bonnie},
 title={The Penn Discourse TreeBank 2.0.},
 booktitle={Proceedings of the Sixth International Conference on Language Resources and Evaluation (LREC'08)},
 year={2008},publisher={European Language Resources Association (ELRA)},
 url={https://aclanthology.org/L08-1093/}
}

@article{FaigleyWitte1981Revision,
 author={Faigley, Lester and Witte, Stephen},title={Analyzing Revision},
 journal={College Composition and Communication},year={1981},volume={32},number={4},pages={400--414},
 doi={10.58680/ccc198115887},url={https://publicationsncte.org/content/journals/10.58680/ccc198115887}
}

@inproceedings{JiangEtAl2022ArXivEdits,
 author={Jiang, Chao and Xu, Wei and Stevens, Samuel},
 title={arXivEdits: Understanding the Human Revision Process in Scientific Writing},
 booktitle={Proceedings of the 2022 Conference on Empirical Methods in Natural Language Processing},
 year={2022},pages={9420--9435},publisher={Association for Computational Linguistics},
 doi={10.18653/v1/2022.emnlp-main.641},url={https://aclanthology.org/2022.emnlp-main.641/}
}

@article{KnightEtAl2020AcaWriter,
 author={Knight, Simon and Shibani, Antonette and Abel, Sophie and Gibson, Andrew and Ryan, Philippa and Sutton, Nicole and Wight, Raechel and Lucas, Cherie and S{\'a}ndor, {\'A}gnes and Kitto, Kirsty and Liu, Ming and Vijay Mogarkar, Radhika and Buckingham Shum, Simon},
 title={AcaWriter: A learning analytics tool for formative feedback on academic writing},
 journal={Journal of Writing Research},year={2020},volume={12},number={1},pages={141--186},
 doi={10.17239/jowr-2020.12.01.06},url={https://www.jowr.org/jowr/article/view/578}
}

@article{ZhangEtAl2026ERPP,
 author={Zhang, Xingyu and Cui, Yaqiong and Jin, Hui and Gao, Yuan},
 title={Developing a feedback framework for English for Research and Publication Purposes (ERPP) in L2 writing},
 journal={Journal of Second Language Writing},year={2026},volume={71},pages={101265},
 doi={10.1016/j.jslw.2025.101265},url={https://www.sciencedirect.com/science/article/pii/S1060374325000906}
}

@misc{LinEtAl2026PaperDoctor,
 author={Lin, Kevin Qinghong and Hu, Siyuan and Lu, Pan and Chen, Yu and Chen, Yanzhe and Queen, Owen and Chen, Yupeng and Yu, Jialin and Yu, Junchi and Ding, Zifeng and Ji, Yuanfeng and Liu, Sheng and Gu, Jindong and Li, Linjie and Shou, Mike Zheng and Torr, Philip and Zou, James},
 title={PaperDoctor: Evidence-Grounded and Actionable Feedback for Scientific Papers in Progress},
 year={2026},eprint={2609.16995},archivePrefix={arXiv},
 howpublished={arXiv preprint, version 2609.16995v1},
 url={https://arxiv.org/abs/2609.16995v1}
}

@inproceedings{ChenEtAl2026XtraGPT,
 author={Chen, Nuo and HuiKai, Andre Lin and Wu, Jiaying and Hou, Junyi and Zhang, Zining and Wang, Qian and Wang, Xidong and He, Bingsheng},
 title={XtraGPT: Context-Aware and Controllable Academic Paper Revision via Human-AI Collaboration},
 booktitle={Proceedings of the 64th Annual Meeting of the Association for Computational Linguistics (Volume 1: Long Papers)},
 year={2026},pages={1045--1074},publisher={Association for Computational Linguistics},
 doi={10.18653/v1/2026.acl-long.47},url={https://aclanthology.org/2026.acl-long.47/}
}

@misc{HayashiChannelRLD,
 author={Hayashi, Masahito},
 title={{Asymptotic Attainability of the Channel RLD Fisher-Information Bound}},
 year={2026},
 howpublished={arXiv:2611.16578},
 url={https://arxiv.org/abs/2611.16578}
}

@misc{HayashiOuyang2026Adaptive,
 author={Hayashi, Masahito and Ouyang, Yingkai},
 title={Multiparameter quantum metrology for general and adaptive strategies},
 year={2026},
 howpublished={arXiv:2611.01027v1},
 url={https://arxiv.org/abs/2611.01027v1}
}

@misc{OpenAI2026MathRelease,
 author={{OpenAI}},
 title={Sharing {AI} Progress in Mathematics},
 year={2026},
 note={October 6, 2026},
 url={https://openai.com/index/sharing-ai-progress-in-mathematics/}
}

@misc{AGMAI2026ResponsibleRelease,
 author={{Advisory Group on Mathematics and Artificial Intelligence}},
 title={Responsible Release of {AI}-Generated Mathematics},
 year={2026},
 note={September 29, 2026},
 url={https://agmai.org/general-sep29/}
}

@misc{Enomoto2026MathPaperSkills,
  author = {Enomoto, Haruhisa},
  title = {Mathematics paper skills},
  year = {2026},
  howpublished = {GitHub software repository},
  note = {Commit \texttt{e76bf8c44f0d1b42120d3700abe87d86c6783d9b}},
  url = {https://github.com/haruhisa-enomoto/math-paper-skills/tree/e76bf8c44f0d1b42120d3700abe87d86c6783d9b}
}

@misc{Loher2026MathPaperSkills,
  author = {Loher, Am{\'e}lie},
  title = {Mathematics {P}aper {S}kills},
  year = {2026},
  howpublished = {GitHub software repository},
  note = {Commit \texttt{4ec9c7bf76f0bdf931a00134cefe1f8ab7548e02}},
  url = {https://github.com/amelieloher/math-paper-skills/tree/4ec9c7bf76f0bdf931a00134cefe1f8ab7548e02}
}

@inproceedings{HongEtAl2026Rulers,
  author = {Hong, Yihan and Yao, Huaiyuan and Shen, Bolin and Xu, Wanpeng and Wei, Hua and Dong, Yushun},
  title = {From {Rubrics} to {Reliable} {Scores}: {Evidence-Grounded} {Text} {Evaluation} with {LLM} {Judges}},
  booktitle = {Proceedings of the 2026 Conference on Empirical Methods in Natural Language Processing},
  year = {2026},
  pages = {13001--13021},
  publisher = {Association for Computational Linguistics},
  doi = {10.18653/2026.emnlp-main.566},
  url = {https://aclanthology.org/2026.emnlp-main.566/}
}

@inproceedings{MartinBoyleEtAl2026ExpertSchema,
  author = {Martin-Boyle, Anna and Humphreys, William and Brown, Martha and Leckey, Cara and Kaur, Harmanpreet},
  title = {An Expert Schema for Evaluating Large Language Model Errors in Scholarly Question-Answering Systems},
  booktitle = {Proceedings of the 2026 CHI Conference on Human Factors in Computing Systems},
  year = {2026},
  pages = {1--24},
  publisher = {Association for Computing Machinery},
  doi = {10.1145/3772318.3791843},
  url = {https://doi.org/10.1145/3772318.3791843},
  note = {Article 1431}
}

@misc{Hayashi2026RLDReadabilityData,
  author = {Hayashi, Masahito},
  title = {{ReadabilityKit} development case: full-manuscript restructuring of a channel {RLD} saturation manuscript},
  year = {2026},
  howpublished = {Dataset, Zenodo},
  note = {Version v1},
  url = {https://doi.org/10.5281/zenodo.24302675}
}

@misc{OpenAIWorkCodex2026,
  author = {{OpenAI}},
  title = {{ChatGPT Work} and {Codex}},
  year = {n.d.},
  howpublished = {OpenAI Help Center},
  url = {https://help.openai.com/en/articles/20001275-chatgpt-work-and-codex},
  note = {Accessed 2026-11-18}
}

@inproceedings{GuptaEtAl2024Toulmin,
  author = {Gupta, Ankita and Zuckerman, Ethan and O'Connor, Brendan},
  title = {Harnessing {Toulmin}'s Theory for Zero-Shot Argument Explication},
  booktitle = {Proceedings of the 62nd Annual Meeting of the Association for Computational Linguistics (Volume 1: Long Papers)},
  year = {2024},
  pages = {10259--10276},
  publisher = {Association for Computational Linguistics},
  doi = {10.18653/v1/2024.acl-long.552},
  url = {https://aclanthology.org/2024.acl-long.552/}
}

@inproceedings{ShiCocarascu2026Toulmin,
  author = {Shi, Zhiqiang and Cocarascu, Oana},
  title = {Explainable End-to-End Argument Mining with {Toulmin}-Structured Explanations},
  booktitle = {Proceedings of the 15th International Joint Conference on Natural Language Processing and the 5th Conference of the {A}sia-Pacific Chapter of the Association for Computational Linguistics (Volume 1: Long Papers)},
  year = {2026},
  pages = {3575--3591},
  publisher = {Association for Computational Linguistics},
  doi = {10.18653/2026.aacl-long.161},
  url = {https://aclanthology.org/2026.aacl-long.161/}
}

@misc{BaiEtAl2022ConstitutionalAI,
  author = {Bai, Yuntao and Kadavath, Saurav and Kundu, Sandipan and others},
  title = {Constitutional {AI}: Harmlessness from {AI} Feedback},
  year = {2022},
  howpublished = {arXiv:2212.08073},
  url = {https://arxiv.org/abs/2212.08073}
}

@misc{KunduEtAl2023ConstitutionalAI,
  author = {Kundu, Sandipan and Bai, Yuntao and Kadavath, Saurav and others},
  title = {Specific versus General Principles for Constitutional {AI}},
  year = {2023},
  howpublished = {arXiv:2310.13798},
  url = {https://arxiv.org/abs/2310.13798}
}

@inproceedings{ParkEtAl2023GenerativeAgents,
  author = {Park, Joon Sung and O'Brien, Joseph C. and Cai, Carrie J. and Morris, Meredith Ringel and Liang, Percy and Bernstein, Michael S.},
  title = {Generative Agents: Interactive Simulacra of Human Behavior},
  booktitle = {Proceedings of the 36th Annual ACM Symposium on User Interface Software and Technology},
  year = {2023},
  publisher = {ACM},
  doi = {10.1145/3586183.3606763},
  url = {https://doi.org/10.1145/3586183.3606763}
}

@inproceedings{LiuEtAl2024SocraticLM,
  author = {Liu, Jiayu and Huang, Zhenya and Xiao, Tong and Sha, Jing and Wu, Jinze and Liu, Qi and Wang, Shijin and Chen, Enhong},
  title = {{SocraticLM}: Exploring Socratic Personalized Teaching with Large Language Models},
  booktitle = {Advances in Neural Information Processing Systems},
  volume = {37},
  year = {2024},
  doi = {10.52202/079017-2721},
  url = {https://proceedings.neurips.cc/paper_files/paper/2024/hash/9bae399d1f34b8650351c1bd3692aeae-Abstract-Conference.html}
}

@misc{Anthropic2025AgentSkills,
  author = {{Anthropic}},
  title = {Equipping Agents for the Real World with {Agent Skills}},
  year = {2025},
  howpublished = {Anthropic Engineering},
  url = {https://www.anthropic.com/research/equipping-agents-for-the-real-world-with-agent-skills},
  note = {Published October 16, 2025}
}

@misc{LiEtAl2026SkillsBench,
  author = {Li, Xiangyi and Liu, Yimin and Chen, Wenbo and others},
  title = {{SkillsBench}: Benchmarking How Well Agent Skills Work Across Diverse Tasks},
  year = {2026},
  eprint = {2602.12670v4},
  archivePrefix = {arXiv},
  howpublished = {arXiv preprint, version 2602.12670v4},
  url = {https://arxiv.org/abs/2602.12670v4}
}

@article{ZhaoEtAl2024ExpeL,
  author = {Zhao, Andrew and Huang, Daniel and Xu, Quentin and Lin, Matthieu and Liu, Yong-Jin and Huang, Gao},
  title = {{ExpeL}: {LLM} Agents Are Experiential Learners},
  journal = {Proceedings of the AAAI Conference on Artificial Intelligence},
  year = {2024},
  volume = {38},
  number = {17},
  pages = {19632--19642},
  doi = {10.1609/aaai.v38i17.29936},
  url = {https://doi.org/10.1609/aaai.v38i17.29936}
}

@inproceedings{ChoiEtAl2026PREPING,
  author = {Choi, Yumin and Park, Sangwoo and Kang, Minki and Baek, Jinheon and Hwang, Sung Ju},
  title = {{PREPING}: Zero-Task Agent Memory Construction via Self-Practice},
  booktitle = {Conference on Neural Information Processing Systems (NeurIPS)},
  year = {2026},
  url = {https://arxiv.org/abs/2605.13880v2}
}

@inproceedings{ZhangEtAl2026ACE,
  author = {Zhang, Qizheng and Hu, Changran and Upasani, Shubhangi and Ma, Boyuan and Hong, Fenglu and Kamanuru, Vamsidhar and Rainton, Jay and Wu, Chen and Ji, Mengmeng and Li, Hanchen and Thakker, Urmish and Zou, James and Olukotun, Kunle},
  title = {Agentic Context Engineering: Evolving Contexts for Self-Improving Language Models},
  booktitle = {International Conference on Learning Representations (ICLR)},
  year = {2026},
  url = {https://openreview.net/forum?id=eC4ygDs02R}
}

@inproceedings{ZhangRuanEtAl2026LearningWhatToLearn,
  author = {Zhang, Qizheng and Ruan, Sherry and Upasani, Shubhangi and Hong, Fenglu and Ji, Changxiu and Hu, Changran and Li, Bo and Li, Hanchen and Olukotun, Kunle},
  title = {Learning What to Learn: Curriculum Curation for Test-Time Agent Learning},
  booktitle = {ICLR Workshop on Lifelong Agents: Learning, Aligning, Evolving},
  year = {2026},
  url = {https://openreview.net/pdf/b7a6f8e544ac60fe6b53a26cd39e4b8f07ff58cc.pdf}
}

@misc{EricssonResearch2026AcademicWritingReview,
  author = {{Ericsson Research}},
  title = {{Academic Writing Review}},
  year = {2026},
  howpublished = {GitHub repository documentation},
  url = {https://github.com/EricssonResearch/academic-writing-review/blob/1082254ce3a5c4e0309c617cc26d2376999bd2cf/README.md}
}

@misc{WomenDefiningAI2025UIUXAudit,
  author = {{Women Defining AI}},
  title = {{UI/UX Audit Skill}},
  year = {2025},
  howpublished = {GitHub skill documentation},
  url = {https://github.com/WomenDefiningAI/claude-code-skills/blob/13cd9f224b5082f96594523e66331cc1e0722fe5/skills/ui-ux-audit/SKILL.md}
}

@misc{Calibre2026AIEvalsToolkit,
  author = {{Calibre}},
  title = {{AI Evals Toolkit}},
  year = {2026},
  howpublished = {GitHub repository documentation},
  url = {https://github.com/Calibre-Labs/reforge-ai-evals/blob/ad2640ee2a7ec0b6c3da4285dbbee7850d6735fa/README.md}
}

@misc{Anthropic2025Claude37,
 author={{Anthropic}},
 title={{Claude 3.7 Sonnet} and {Claude Code}},
 year={2025}, month=feb,
 howpublished={Official model announcement},
 url={https://www.anthropic.com/news/claude-3-7-sonnet}
}

@techreport{OpenAI2024O1SystemCard,
 author={{OpenAI}},
 title={{OpenAI o1} System Card},
 institution={OpenAI},
 year={2024}, month=sep,
 url={https://cdn.openai.com/o1-system-card.pdf}
}

@misc{ThoppilanEtAl2022LaMDA,
 author={Thoppilan, Romal and others},
 title={{LaMDA}: Language Models for Dialog Applications},
 year={2022}, eprint={2201.08239}, archivePrefix={arXiv},
 howpublished={arXiv preprint, arXiv:2201.08239},
 url={https://arxiv.org/abs/2201.08239}
}

@inproceedings{QuEtAl2026RLAD,
 author={Qu, Yuxiao and Singh, Anikait and Lee, Yoonho and Setlur, Amrith and Salakhutdinov, Ruslan and Finn, Chelsea and Kumar, Aviral},
 title={{RLAD}: Training {LLMs} to Discover Abstractions for Solving Reasoning Problems},
 booktitle={International Conference on Learning Representations (ICLR)},
 year={2026},
 url={https://openreview.net/forum?id=fvJPjCioeR}
}

@misc{KirchnerEtAl2024Legibility,
 author={Kirchner, Jan Hendrik and Chen, Yining and Edwards, Harri and Leike, Jan and McAleese, Nat and Burda, Yuri},
 title={Prover-Verifier Games Improve Legibility of {LLM} Outputs},
 year={2024}, eprint={2407.13692}, archivePrefix={arXiv},
 howpublished={arXiv preprint, arXiv:2407.13692},
 url={https://arxiv.org/abs/2407.13692}
}

@article{MahowaldEtAl2024LanguageThought,
 author={Mahowald, Kyle and Ivanova, Anna A. and Blank, Idan A. and Kanwisher, Nancy and Tenenbaum, Joshua B. and Fedorenko, Evelina},
 title={Dissociating Language and Thought in Large Language Models},
 journal={Trends in Cognitive Sciences},
 year={2024}, volume={28}, number={6}, pages={517--540},
 doi={10.1016/j.tics.2024.01.011},
 url={https://doi.org/10.1016/j.tics.2024.01.011}
}

@inproceedings{YaoEtAl2023TreeOfThoughts,
 author={Yao, Shunyu and Yu, Dian and Zhao, Jeffrey and Shafran, Izhak and Griffiths, Thomas L. and Cao, Yuan and Narasimhan, Karthik},
 title={Tree of Thoughts: Deliberate Problem Solving with Large Language Models},
 booktitle={Advances in Neural Information Processing Systems},
 year={2023}, volume={36}, pages={11809--11822},
 doi={10.52202/075280-0517},
 url={https://proceedings.neurips.cc/paper_files/paper/2023/hash/271db9922b8d1f4dd7aaef84ed5ac703-Abstract-Conference.html}
}

@inproceedings{ChengEtAl2026SharingState,
 author={Cheng, Ellie Y. and Weber, Logan and Jin, Tian and Carbin, Michael},
 title={Sharing State Between Prompts and Programs},
 booktitle={International Conference on Learning Representations (ICLR)},
 year={2026},
 url={https://proceedings.iclr.cc/paper_files/paper/2026/hash/14391f8ff68b7c51314f7897c581af9c-Abstract-Conference.html}
}

@article{ScottiEtAl2026TamedInteractions,
 author={Scotti, Vincenzo and Keim, Jan and Hey, Tobias and Metzger, Andreas and Koziolek, Anne and Mirandola, Raffaela},
 title={A Road Map for Tamed Interactions with Large Language Models},
 journal={ACM Transactions on Software Engineering and Methodology},
 year={2026}, volume={35}, number={9}, eid={279}, pages={279:1--279:40},
 doi={10.1145/3832776},
 url={https://doi.org/10.1145/3832776}
}

@inproceedings{WuTerryCai2022AIChains,
 author={Wu, Tongshuang and Terry, Michael and Cai, Carrie J.},
 title={{AI Chains}: Transparent and Controllable Human-{AI} Interaction by Chaining Large Language Model Prompts},
 booktitle={Proceedings of the 2022 CHI Conference on Human Factors in Computing Systems},
 publisher={Association for Computing Machinery},
 year={2022}, pages={1--22},
 doi={10.1145/3491102.3517582},
 url={https://doi.org/10.1145/3491102.3517582}
}

@misc{JaroslawiczEtAl2025IFScale,
 author={Jaroslawicz, Daniel and Whiting, Brendan and Shah, Parth and Maamari, Karime},
 title={How Many Instructions Can {LLMs} Follow at Once?},
 year={2025},
 eprint={2507.11538},
 archivePrefix={arXiv},
 howpublished={arXiv preprint, version 2507.11538v1},
 url={https://arxiv.org/abs/2507.11538v1}
}

@misc{SmythEtAl2026OverclaimBench,
 author={Smyth, Nolan and Mantilla-Ramos, Yorguin-Jose and Tikeng Notsawo, Pascal Jr and Helbling, Saskia and Tosato, Alberto and Merzouk, Mohamed Amine and Dziri, Nouha and Gidel, Gauthier and Tosato, Tommaso},
 title={Quantifying Overclaiming Propensity in Frontier {LLM} Agents},
 year={2026},
 eprint={2609.20812},
 archivePrefix={arXiv},
 howpublished={arXiv preprint, version 2609.20812v3},
 url={https://arxiv.org/abs/2609.20812v3}
}

@inproceedings{KhattabEtAl2024DSPy,
 author={Khattab, Omar and Singhvi, Arnay and Maheshwari, Paridhi and Zhang, Zhiyuan and Santhanam, Keshav and Vardhamanan, Sri and Haq, Saiful and Sharma, Ashutosh and Joshi, Thomas T. and Moazam, Hanna and Miller, Heather and Zaharia, Matei and Potts, Christopher},
 title={{DSPy}: Compiling Declarative Language Model Calls into Self-Improving Pipelines},
 booktitle={International Conference on Learning Representations (ICLR)},
 year={2024},
 url={https://proceedings.iclr.cc/paper_files/paper/2024/file/f1cf02ce09757f57c3b93c0db83181e0-Paper-Conference.pdf}
}

@inproceedings{ZhangEtAl2024LEAP,
 author={Zhang, Tianjun and Madaan, Aman and Gao, Luyu and Zheng, Steven and Mishra, Swaroop and Yang, Yiming and Tandon, Niket and Alon, Uri},
 title={In-Context Principle Learning from Mistakes},
 booktitle={Proceedings of the 41st International Conference on Machine Learning},
 series={Proceedings of Machine Learning Research},
 publisher={PMLR},
 year={2024}, volume={235}, pages={59520--59558},
 url={https://proceedings.mlr.press/v235/zhang24at.html}
}

@misc{HayashiZhao2026DoubleMarkov,
  author = {Hayashi, Masahito and Zhao, Jinpei},
  title = {Sufficient Algebras for Conditional Double Markovity},
  year = {2026},
  howpublished = {arXiv:2611.37023},
  url = {https://arxiv.org/abs/2611.37023}
}

@misc{HayashiLu2026PartialStabilizer,
  author = {Hayashi, Masahito and Lu, Yimin},
  title = {Partial Stabilizer Learning under Fixed Commuting Constraints and the Absence of a Copy-Rate Discount},
  year = {2026},
  howpublished = {arXiv:2609.13923},
  url = {https://arxiv.org/abs/2609.13923}
}

@misc{ZhangHayashi2026SchurWeyl,
  author = {Zhang, Jianchao and Hayashi, Masahito},
  title = {{Schur--Weyl} Reduction of Finite-Copy Precision Bounds for Multiparameter Quantum Estimation},
  year = {2026},
  howpublished = {arXiv:2610.38299},
  url = {https://arxiv.org/abs/2610.38299}
}

@misc{hayashi-readabilitykit,
  author = {Hayashi, Masahito},
  title = {{ReadabilityKit}},
  year = {2026},
  howpublished = {GitHub repository, \url{https://github.com/hmasahito10/ReadabilityKit-Public}}
}

@misc{BonamyChoi2026CodexHarness,
  author = {Bonamy, Nicolas and Choi, Derrick},
  title = {{Codex} as a platform: build on the open agent harness},
  year = {2026},
  howpublished = {OpenAI Developers},
  note = {August 19, 2026},
  url = {https://developers.openai.com/blog/codex-as-a-platform}
}

\appendix
\section{Examples of Obstacles to Understanding and How to Repair Them}\label{sec:appendix-detailed-cases}

\startappendixcases

\subsection*{How to Read Appendix A}\phantomsection\label{sec:appendix-case-guide}

Appendices A.1--A.10 present examples in the order of the ten perspectives in Section~4. For the cases presented in Sections~9 and~10, the discussions under the relevant perspectives also explain which passages to examine and how to assess them. The examples let readers apply the perspectives in Section~4 and the judgments about detection and repair in Sections~6 and~7 to specific English passages, conditions, and calculations. Section~9 covers the trials conducted during the transition, and Section~10 covers the application to the publicly available RLD paper. Appendix~C lists the sources and materials for the cases in the main text and appendices.

The examples focus on passages in which the mathematics is correct but the objects, purposes, or relationships are insufficiently explained. They also include passages with errors in the statement itself, such as treating two different sets as equal, and passages that state correct conclusions without enough justification. In each case, we distinguish a claim that needs to be corrected from a correct claim that needs more justification or explanation for readers.

Read the constructed examples using the conditions, definitions, and calculations given before the quoted passage. Where the commentary introduces premises before a passage, take those premises into account. For passages used in trials, the judgments concern the information actually given to the AI. Commentary that follows a passage and explains its problems does not count as information given before that passage. A sentence can summarize a result already established or serve as part of the argument that establishes it. A brief summary need not repeat an explanation already given in full.

Where needed, a “Passage Stating the Assumptions” provides definitions or conditions, and a “Passage under Review” identifies the text to examine. The commentary before and after the passage explains what to check and what the check shows, and gives a proposed revision where one is needed. A “Passage That Needs No Revision” gives wording that can stand as written.

Example passages are indented and italicized. The number in parentheses gives the case number and the passage's position within the case. \passageref{1.2} is the second passage in Case~1 of the main text. Appendix case numbers start with A. Example passages in the derivations in Appendix~B use the numbers of the corresponding cases in Appendix~A. Appendix and equation numbers in an example may refer to the manuscript the passage comes from. Other references point to this paper. For example, \emph{Appendix B.4.2--B.4.3} in \passageref{A20.5} points to the derivation of the general bound in this paper.

\subsection{Perspective 1: Identifying the Objects}\label{ux8a9eux3084ux8a18ux53f7ux304cux6307ux3059ux5bfeux8c61ux3092ux660eux3089ux304bux306bux3059ux308b}

In \caseref{case:transformed-weights} in Section~4.2, readers can determine what a symbol means if they are given a definition or reference. Here we examine what happens when the objects have been defined but the same name makes it unclear which one is meant.

\begin{bookcase}{Distinguishing Objects Referred to by the Same Term}\label{case:terms}\label{ux540cux3058ux8a9eux304cux6307ux3059ux7570ux306aux308bux5bfeux8c61ux3092ux533aux5225ux3059ux308b}

A claim about a quantity can change when the same technical term refers to a different quantity. We give three short, independent comparisons for \emph{moment}, \emph{weight}, and \emph{fixed}. In each mathematical setting, we check what the term means there.

The first comparison distinguishes scalar and matrix second moments. The second moment $s=\mathbb{E}[Z_1^2]$ of the random variable $Z_1$ is a scalar. The second moment $M=\mathbb{E}[ZZ^{\mathsf T}]$ of the random vector $Z$ is a matrix. With both quantities defined, consider a sentence that says only \emph{second moment}.

\caseheading[A1.1]{Passage Stating the Assumptions}

\begin{caseenglish}
Let \(Z=(Z_1,Z_2)^T\) be a random vector with \(|Z_1|\leq1\) and
\(|Z_2|\leq1\). Define \[
s=E[Z_1^2],\qquad M=E[ZZ^T].
\] The scalar \(s\) is the second moment of \(Z_1\). The matrix \(M\) is
the second-moment matrix of the vector \(Z\). We do not assume that the
two coordinates are independent.
\end{caseenglish}

Both the scalar $s$ and the matrix $M$ can be called a second moment. Consider what happens when the next sentence uses the term without saying which object it means.

\caseheading[A1.2]{Passage under Review}

\begin{caseenglish}
The second moment is bounded.
\end{caseenglish}

In \passageref{A1.2}, \emph{second moment} could refer to the scalar $s$ or the matrix $M$. An upper bound on $s$ and a matrix upper bound on $M$ are different claims. The term can stand on its own when the context identifies the object. At a point where both quantities are being compared, specify which one is being bounded.

The assumptions in this example support both of the following statements.

\caseheading[A1.3]{Separate Statements for the Two Objects}

\begin{caseenglish}
The scalar second moment satisfies \(0\leq s\leq1\), because
\(0\leq Z_1^2\leq1\).

The second-moment matrix satisfies \(0\preceq M\preceq2I_2\). Here
\(A\preceq B\) means that \(v^T(B-A)v\geq0\) for every vector \(v\).
Indeed, \[
0\leq v^TMv=E[(v^TZ)^2]
\leq\|v\|^2E\|Z\|^2
\leq2\|v\|^2.
\]
\end{caseenglish}

These statements give an upper bound on the scalar $s$ and a separate upper bound on the matrix $M$. The scalar bound $1$ for $s$ cannot simply be transferred to $M$. For example, if \(Z\) takes the values \((1,1)\) and \((-1,-1)\) with equal probability, then \(s=1\), while the matrix
\[
M=\begin{pmatrix}1&1\\1&1\end{pmatrix}
\]
has eigenvalue \(2\). Thus \(M\preceq I_2\) does not hold. Check which object is being bounded before supplying a familiar estimate.

If $s$ has just been defined and the text clearly concerns $s$, the following short sentence can stand as written.

\caseheading[A1.4]{Passage That Needs No Revision}

\begin{caseenglish}
This second moment is nonnegative.
\end{caseenglish}

The appearance of $M$ elsewhere does not require expanding every short reference to the second moment.

The second comparison uses a new setting and considers three quantities called \emph{weights}. The Hamming weight counts the nonzero coordinates. The squared norm of the projection onto a coordinate measures the size of that coordinate's contribution. Dividing each squared norm by their sum gives the coefficients used in a weighted average. The calculation depends on which quantity is used, so we check whether the surrounding text identifies what \emph{weight} means.

\caseheading[A1.5]{Passage Stating the Assumptions}

\begin{caseenglish}
Let \(v=(2,0,1)^T\). Its Hamming weight is the number of nonzero
coordinates, so this weight is \(2\).

Let \(P_j\) be the coordinate projection that keeps only the \(j\)-th
coordinate. The squared projection weights are \[
a_j=\|P_jv\|^2,\qquad (a_1,a_2,a_3)=(4,0,1).
\] Their sum is \(\|v\|^2=5\). After normalization, define \[
p_j=\frac{\|P_jv\|^2}{\|v\|^2},
\qquad (p_1,p_2,p_3)=(4/5,0,1/5).
\] These weights sum to one. For \(A=\operatorname{diag}(1,2,3)\), \[
\frac{v^TAv}{v^Tv}
=\sum_{j=1}^3p_jA_{jj}
=\frac45\cdot1+\frac15\cdot3=\frac75.
\]
\end{caseenglish}

We have defined the three quantities. We now check whether the text identifies the one used in the bound. The following sentence uses only the term \emph{weight}.

\caseheading[A1.6]{Passage under Review}

\begin{caseenglish}
We use the weight of \(v\) in the bound.
\end{caseenglish}

The value used depends on what \emph{weight} means in \passageref{A1.6}. The number of nonzero coordinates is $2$. The squared coordinate magnitudes are $4,0,1$. Dividing them by their sum $5$ gives the weighted-average coefficients $4/5,0,1/5$. All three can be called weights, but they give different numbers and serve different roles in the calculation.

The passage under review illustrates a case in which the surrounding text also fails to say which quantity is used in which bound. The sentence alone gives no basis for choosing one of the three as the author's intended meaning. Once the quantity is confirmed, the wording can be made specific as follows.

\caseheading[A1.7]{Separate Statements for the Different Uses}

\begin{caseenglish}
The Hamming weight of \(v\) is \(2\): only two coordinates are nonzero.

The squared projection weight in the first coordinate is
\(\|P_1v\|^2=4\).

The normalized spectral weights are \(p_j=\|P_jv\|^2/\|v\|^2\). They
form a probability distribution and give the displayed weighted average
of the diagonal entries of \(A\).
\end{caseenglish}

Each of these statements is appropriate for a different quantity. They are three different claims. The preceding definition and normalization already show why the normalized weights form a probability distribution. The term \emph{weight} can still be used.

The third comparison takes a separate setting and asks what \emph{fixed} means. Changing the sign maps the set of real numbers onto itself but sends positive numbers to negative numbers. We distinguish preservation of a set from leaving each of its points unchanged. We then consider the use of \emph{fixed} for a parameter held constant while taking a limit.

\caseheading[A1.8]{Passage Stating the Assumptions}

\begin{caseenglish}
Let \(U=\mathbb R\), and let \(G=\{I,-I\}\) act by leaving a number
unchanged or changing its sign. Both operations map \(U\) onto itself.
\end{caseenglish}

Both operations map $U$ onto itself. Whether each number in the set stays unchanged is a separate question. We check whether the next sentence distinguishes the two.

\caseheading[A1.9]{Passage under Review}

\begin{caseenglish}
The subspace \(U\) is fixed under \(G\).
\end{caseenglish}

The claim in \passageref{A1.9} depends on whether \emph{fixed} means that the set is invariant or that each point is unchanged. Both operations map the set of all real numbers onto itself. Sign reversal, for example, takes \(1\) to \(-1\). The statement needs to distinguish invariance as a set from being fixed pointwise.

\caseheading[A1.10]{Proposed Revision Stating Invariance as a Set}

\begin{caseenglish}
The subspace \(U\) is invariant under \(G\): \(gU=U\) for every
\(g\in G\). It is not fixed pointwise. The only real number unchanged by
both operations is zero.
\end{caseenglish}

If the manuscript really claims that every point is fixed, the claim is false in this setting. Recasting it as invariance weakens the claim and requires more than a wording change. When conventional usage and a preceding definition already settle the meaning, use the meaning established by that definition.

In the next example, \emph{fixed} unambiguously means that a variable is held constant while the limit is taken.

\caseheading[A1.11]{Passage That Needs No Revision}

\begin{caseenglish}
With \(r\) fixed, let \(n\) tend to infinity.
\end{caseenglish}

When auditing \emph{moment}, \emph{weight}, or \emph{fixed}, check what is being evaluated or held fixed before deciding whether revision is needed. A short expression can stand when the preceding definition identifies its referent uniquely.
\end{bookcase}

In \caseref{case:terms}, we checked what object a term refers to. We now identify a particular map and ask what can be concluded about it.

\begin{bookcase}{Reproducing the Stored Entries and Recovering the Full Record}\label{case:recovery}\label{ux8a18ux9332ux3092ux623bux3059ux3053ux3068ux3068ux4ee3ux6570ux7684ux306aux95a2ux4fc2ux3092ux4fddux3064ux3053ux3068ux3092ux5206ux3051ux308b}

Suppose only two entries of a four-entry record are stored. We distinguish three properties: reproducing the two stored entries, recovering all four entries when the class of original records is specified, and preserving operations when the records are represented by matrices. We first compare two ways to reproduce the stored entries. We then ask what else is needed to recover all four entries and preserve operations.

\caseheading[A2.1]{Passage Stating the Assumptions}

\begin{caseenglish}
A full record has four real entries \(z=(z_1,z_2,z_3,z_4)\). We keep
only the first and third entries: \[
\pi(z_1,z_2,z_3,z_4)=(z_1,z_3).
\] Given the stored pair \(x=(x_1,x_2)\), consider two ways to fill the
four entries: \[
R(x)=(x_1,x_1,x_2,x_2),\qquad
S(x)=(x_1,x_1+x_2,x_2,x_2).
\] Both reproduce the stored pair: \[
\pi R(x)=x,\qquad \pi S(x)=x.
\] For \(x=(1,1)\), however, their full outputs are \((1,1,1,1)\) and
\((1,2,1,1)\).
\end{caseenglish}

Both $R$ and $S$ satisfy $\pi R=\pi S=I$ and reproduce the two stored entries. The same stored values produce different four-entry records under the two maps. In the following passage, assume \textit{recovery} refers to $R$. Does reproducing the stored entries alone establish that all four original entries can be recovered or that the product is preserved?

\caseheading[A2.2]{Passage under Review}

\begin{caseenglish}
The recovery reproduces the data and therefore gives a faithful
algebraic lift.
\end{caseenglish}

\passageref{A2.2} uses reproduction of the stored entries to infer an algebraic property. Reproduction of the two entries establishes that projecting the record completed by $R$ back to those entries returns the stored values. Whether the original four entries can be recovered depends on the class to which the original record belongs. We specify this class first, then represent the records as matrices and check whether the corresponding map preserves products.

\caseheading[A2.3]{Records That Can Be Recovered}

\begin{caseenglish}
Suppose the full records are known to lie in \[
E=\{(a,a,b,b):a,b\in\mathbb R\}.
\] For a stored pair \(x\), these equal-entry requirements force the
missing entries to be \(x_1\) and \(x_2\). Hence \(R(x)\) is the unique
record in \(E\) with stored pair \(x\). In particular, \[
R\pi(z)=z\qquad\text{for every }z\in E.
\] The map \(S\) does not generally take its values in \(E\).

This recovery statement is restricted to \(E\). For an arbitrary
four-entry record, it can fail: if \(z=(1,0,0,0)\), then
\(R\pi(z)=(1,1,0,0)\neq z\).

For a reconstruction \(T:\mathbb R^2\to\mathbb R^4\), the requirement
\(\pi T=I\) does not select a unique map: both \(R\) and \(S\) satisfy
it. Requiring every output to lie in \(E\) selects \(R\), because the
equal-entry conditions determine the two missing entries. For any such
\(T\), the left inverse \(\pi\) proves that \(T\) is injective: if
\(T(x)=T(x')\), applying \(\pi\) gives \(x=x'\). Preservation of
products requires a separate argument.
\end{caseenglish}

The condition that the original record belongs to $E$ justifies recovery of all four entries, $R\pi(z)=z$. Reproducing the two stored entries, $\pi R=I$, concerns a different object and applies the maps in the opposite order. For arbitrary four-entry records, $R\pi=I$ need not hold.

We have established recovery for records in $E$. We now represent those records by diagonal matrices and check whether the map defined by recovery preserves products. We compare mapping the product of two matrices with multiplying their images.

\caseheading[A2.4]{Matrix Representation of the Records and Preservation of Products}

\begin{caseenglish}
Let \[
D_2(x)=\operatorname{diag}(x_1,x_2),\qquad
D_4(z)=\operatorname{diag}(z_1,z_2,z_3,z_4).
\] Let \(A\) be the algebra of all real two-by-two diagonal matrices.
Define \[
B=\{\operatorname{diag}(a,a,b,b):a,b\in\mathbb R\}.
\] Both sets are closed under addition, multiplication, and transpose.
The recovery rule \(R\) defines the map \[
\kappa:A\longrightarrow B,\qquad
\kappa(\operatorname{diag}(a,b))
=\operatorname{diag}(a,a,b,b).
\] Equivalently, \(\kappa(D_2(x))=D_4(R(x))\).

For \(X=\operatorname{diag}(a,b)\) and \(Y=\operatorname{diag}(c,d)\),
\[
\kappa(XY)
=\operatorname{diag}(ac,ac,bd,bd)
=\kappa(X)\kappa(Y).
\] The map also preserves sums, transposes, and the identity, with
\(\kappa(I_2)=I_4\). The first and third diagonal entries of the output
matrix are \(a,b\), respectively. Therefore \(\kappa\) is injective. It is onto \(B\), since every matrix in \(B\)
has the displayed form. Thus it is a faithful algebraic lift, where
faithful means injective.

The image is \(B\), not the whole algebra of four-by-four diagonal
matrices. For example, \(\operatorname{diag}(1,0,0,0)\) is not in \(B\).
\end{caseenglish}

In \passageref{A2.4}, a \emph{faithful algebraic lift} is an injective map that preserves addition, multiplication, transpose, and the identity. This is a separate property from recovering the two stored entries. The passage verifies preservation of products by checking $\kappa(XY)=\kappa(X)\kappa(Y)$ for $\kappa$. Injectivity follows because the original values can be read off from the first and third entries. The defining formula also shows that the image is $B$. The image does not include every four-by-four diagonal matrix.

We checked preservation of products separately by computing the products of diagonal matrices in the preceding passage. To see why that calculation is needed, use the other candidate recovery map \(S\) to define \(\sigma\) from \(A\) to the algebra of all real four-by-four diagonal matrices.

In the next passage, the condition $\pi T=I$ on a reconstruction $T$ requires it to reproduce the two stored entries. The example uses $T=S$.

\caseheading[A2.5]{Reproducing the Stored Entries Does Not Guarantee Preservation of Products}

\begin{caseenglish}
To see why the recovery condition alone is insufficient, represent \(S\)
in the same way: \[
\sigma(\operatorname{diag}(a,b))
=\operatorname{diag}(a,a+b,b,b).
\] It still reproduces the first and third entries. However, \[
\sigma(I_2^2)=\operatorname{diag}(1,2,1,1),
\qquad
\sigma(I_2)^2=\operatorname{diag}(1,4,1,1).
\] Thus \(\sigma\) does not preserve products. Reproducing the stored
coordinates alone does not imply the algebraic properties proved for
\(\kappa\).
\end{caseenglish}

The map obtained from $S$ reproduces the two stored entries but fails to preserve products. This comparison shows why agreement on the observed entries does not suffice to conclude that the map “preserves structure.”

With these definitions and calculations in place, we can explain the class on which recovery holds and the algebraic property separately.

\caseheading[A2.6]{Proposed Explanation Based on the Definitions and Formulas}

\begin{caseenglish}
The map \(R\) reconstructs records in \(E\), because the equal-entry
conditions determine the missing entries. The condition \(\pi R=I\) also
proves injectivity. We then represent records by diagonal matrices and
define \(\kappa\). Its preservation of sums, products, transposes, and
the identity, and the identification of its image with \(B\), follow
from the displayed formula for \(\kappa\). Reproducing the two stored
entries, recovering all four entries of a record in \(E\), and
preserving the algebraic operations are distinct claims.
\end{caseenglish}

Earlier passages give the class of records, the formula for the map, and the two algebras. \passageref{A2.6} uses them to summarize the conclusions and their grounds. Reproducing the two entries gives injectivity, recovery of all four entries holds on $E$, and the matrix calculation gives preservation of products. The revision replaces the short claim that “recovery preserves structure” with an explanation that lets readers follow the three claims in turn.

Once these relationships have been given, short references such as “this recovery map” or “this correspondence between the algebras” can be used. Later passages need not repeat the definitions or calculations. Details of a separate proof can also be put elsewhere, with a reference that gives readers access to the justification they need.

\end{bookcase}

\subsection{Perspective 2: Definitions, Conditions, and Dependence on Choices}\label{ux9069ux7528ux6761ux4ef6ux3068ux60c5ux5831ux3092ux5f97ux3066ux9078ux3076ux9806ux5e8fux3092ux660eux3089ux304bux306bux3059ux308b}

Knowing how an object is defined does not always tell us which results apply to it. We may need to check whether a condition required by one theorem also applies to another, whether an action can be chosen after information is revealed, or what probability is assigned to each case in an average. Filling in such details without checking can change the problem that the manuscript addresses, even when the resulting prose seems easier to read.

Under this perspective, we examine two kinds of conditions. In \caseref{case:assumptions}, \caseref{case:rotating-support}, and \caseref{case:zero-correlation}, we check which assumptions each result needs. In \caseref{case:selection} and \caseref{case:verification}, we check how averages and optimal values depend on what is known at the time a choice is made and which choices are allowed.

\begin{bookcase}{Assumptions Needed for Different Conclusions}\label{case:assumptions}\label{ux7d50ux679cux3054ux3068ux306bux5fc5ux8981ux306aux6761ux4ef6ux3092ux5206ux3051ux308b}

First consider estimating an unknown real number $\theta$ from two observations with independent errors. Write the observations as $Y_i=\theta+Z_i$ for $i=1,2$. The errors $Z_1,Z_2$ are independent, their distributions do not depend on $\theta$, both means are $0$, and their variances are $4$ and $1$, respectively. For real weights $u_1,u_2$, define the estimator $T_u=u_1Y_1+u_2Y_2$. Writing $E_\theta$ for expectation at fixed $\theta$, we have $E_\theta[T_u]=(u_1+u_2)\theta$. Thus, under $u_1+u_2=1$, the estimator $T_u$ is unbiased for every $\theta$.

Under that constraint, $T_u-\theta=u_1Z_1+u_2Z_2$. Since the errors are independent with means $0$, the cross term vanishes when we take the expectation of the square. The mean squared error is $E_\theta[(T_u-\theta)^2]=4u_1^2+u_2^2$. We now allow a broader class of errors and ask which assumptions are needed for unbiasedness and which are needed for the mean squared error formula.

\caseheading[A3.1]{Passage Stating the Assumptions}

\begin{caseenglish}
Let \(Y_1=\theta+Z_1\), \(Y_2=\theta+Z_2\), and \(T_u=u_1Y_1+u_2Y_2\).
The error laws do not depend on \(\theta\). We compare the assumptions
needed for two claims: that \(T_u\) is unbiased, and that its
mean-square error is \(4u_1^2+u_2^2\).
\end{caseenglish}

The comparison concerns the conclusion about unbiasedness and the formula for the mean squared error. We check whether the next passage lets readers distinguish the assumptions needed for the two results.

\caseheading[A3.2]{Passage under Review}

\begin{caseenglish}
We use zero-mean integrable errors for mean calculations and errors with
variances \(4\) and \(1\) for costs. The independent subclass is used
for the later results.
\end{caseenglish}

\passageref{A3.2} does say that the conditions for the mean and the cost differ. Some information about the conditions is therefore present. The passage alone, however, does not identify the class of errors to which independence is added to form \emph{the independent subclass}, or the results meant by \emph{later results} in \passageref{A3.2}.

The calculation establishing unbiasedness does not require imposing independence throughout. Zero means alone, however, do not remove the cross term from the cost. The proposed revision first defines the original class of errors and specifies the additional condition. It then gives the formulas that apply to each class.

\caseheading[A3.3]{Proposed Revision}

\begin{caseenglish}
Let \(\mathcal A\) be the class of error pairs with \[
E|Z_i|<\infty,\qquad E[Z_i]=0,\qquad i=1,2.
\] For every pair in \(\mathcal A\), \[
E_\theta[T_u]=(u_1+u_2)\theta.
\] Thus \(u_1+u_2=1\) makes the estimator unbiased for every \(\theta\),
without requiring finite variances or independence.

Let \(\mathcal B\subset\mathcal A\) consist of the pairs that also
satisfy \[
E[Z_1^2]=4,\qquad E[Z_2^2]=1.
\] For a pair in \(\mathcal B\), put \(c=E[Z_1Z_2]\). This expectation
is finite by Cauchy--Schwarz. Under the constraint \(u_1+u_2=1\), the
mean-square error is \[
C(u_1,u_2)=4u_1^2+u_2^2+2u_1u_2c.
\] To remove the cross term for all weights, we additionally require
\(c=0\).

The independent subclass is \[
\mathcal B_{\mathrm{ind}}
=\{(Z_1,Z_2)\in\mathcal B:Z_1\text{ and }Z_2
  \text{ are independent}\}.
\] Independence and the zero means imply \(c=0\), so the simpler cost
formula holds on this subclass. Independence is sufficient; zero
covariance already suffices. It is not needed for the preceding
unbiasedness statement.
\end{caseenglish}

The proposed revision separates calculation of the mean, calculation of the quadratic cost, and elimination of the cross term. It states the assumptions that each step uses. Independence is sufficient to remove the cross term. The other results do not all require it. The mean can be calculated without finite variance, but the formula for a finite quadratic cost may then be unavailable.

We illustrate the difference in conditions with an example in which the mean is correct but the cost formula for independent errors does not apply.

\caseheading[A3.4]{Example Showing Why the Conditions Differ}

\begin{caseenglish}
Let \(Z\) be \(+1\) or \(-1\), with equal probabilities, and take
\(Z_1=2Z\), \(Z_2=Z\). This pair belongs to \(\mathcal B\), but it is
not independent and has \(c=2\). For \(u_1=u_2=1/2\), the estimator
remains unbiased. Its actual mean-square error is \[
E[(u_1Z_1+u_2Z_2)^2]=(3/2)^2=9/4.
\] Omitting the cross term would instead give \(4(1/2)^2+(1/2)^2=5/4\).
\end{caseenglish}

In this example, unbiasedness is preserved, but the cross term remains, so the cost differs from that given by the formula for independent errors. A correct mean does not justify using that cost formula. Conversely, the independence used for the cost formula need not be imposed on the calculation of the mean.

For the same weights, calculating the mean of the estimator and eliminating the cross term from the quadratic cost use different assumptions. Check whether the revised explanation identifies the formula that uses independence and whether it imposes that condition on the conclusion about the mean.

If the conditions are already given precisely in a theorem or definition that readers can consult, retain that reference. There is no need to reproduce all the conditions in every paragraph.
\end{bookcase}

As \caseref{case:assumptions} shows, changing the conditions can change which conclusions apply. Next we use the timing of information as a condition, distinguishing which reports can be chosen from which probabilities are used in the average.

\begin{bookcase}{How the Average Depends on the Timing of Disclosure and the Sampling Rule}\label{case:selection}\label{ux60c5ux5831ux3092ux77e5ux308bux6642ux70b9ux3068ux5e73ux5747ux3059ux308bux5206ux5e03ux3092ux533aux5225ux3059ux308b}

This case examines two questions. First, for equally likely possibilities, does the reporter have to choose one answer before learning the information, or can the answer depend on what is learned? Second, how do the probabilities used in the average depend on what was sampled uniformly?

We first ask how the possible choices of a report differ before and after the hidden bit is revealed.

\caseheading[A4.1]{Passage Stating the Assumptions}

\begin{caseenglish}
A hidden bit \(\theta\) is chosen uniformly from \(\{0,1\}\). We must
report a bit \(\delta\in\{0,1\}\). The loss \(L(\theta,\delta)\) is zero
for a correct report and one for an incorrect report. Compare two rules
for making the report: choose one \(\delta\) before seeing \(\theta\),
or choose \(\delta\) after \(\theta\) is revealed.
\end{caseenglish}

The difference is whether the hidden value is known at the time the report is chosen. Does the next short passage specify when the choice is made?

\caseheading[A4.2]{Passage under Review}

\begin{caseenglish}
We reveal the bit and average the loss.
\end{caseenglish}

\passageref{A4.2} leaves it unclear whether a new report can be chosen after the value is revealed. If the report is chosen in advance, later disclosure leaves an incorrect report unchanged. If the report can be chosen after the value is revealed, the value itself can be reported. This difference must be stated to compare the two scores.

\caseheading[A4.3]{Proposed Revision}

\begin{caseenglish}
Before seeing \(\theta\), we must choose one report \(\delta\) for both
possible values of the bit. Either choice is wrong with probability
\(1/2\), so the minimum expected loss is \(1/2\). If \(\theta\) is
revealed before we choose the report, we may set \(\delta=\theta\). The
loss is then zero for either value. The distribution of \(\theta\) is
uniform in both cases; only the information available when choosing the
report has changed.
\end{caseenglish}

The two ways of choosing a report distinguished in the revision can also be compared in formulas. The comparison is \[
\min_{\delta\in\{0,1\}}\frac12\sum_{\theta=0}^1 L(\theta,\delta)
=\frac12,\qquad
\frac12\sum_{\theta=0}^1\min_{\delta\in\{0,1\}}L(\theta,\delta)
=0
\]
On the left, one report is used for both values. On the right, a report can be chosen separately for each value. The two sides allow different choices of reports. Their difference goes beyond the order in which the calculation is performed.

In this comparison, we average over the same two values with the same probabilities, varying only the time at which the report can be chosen. To attribute a difference in score to disclosure, the probabilities used in the average must also agree in the two cases. We therefore use a separate short example to check whether choosing a pair uniformly gives equal probabilities to the inputs that occur as one component of the pair.

\caseheading[A4.4]{Passage Stating the Assumptions}

\begin{caseenglish}
Let \(G=\{a,b\}\), \(S_1=\{a\}\), and \(S_2=\{a,b\}\). A compatible pair
is a pair \((x,t)\) with \(x\in S_t\). Choose uniformly from \[
\mathcal I=\{(a,1),(a,2),(b,2)\}.
\] Write \(X\) for the first coordinate and \(T\) for the second.
\end{caseenglish}

The three pairs are sampled with equal probability. The following passage considers whether the input $X$, obtained by taking just one component of the pair, is also uniform.

\caseheading[A4.5]{Passage under Review}

\begin{caseenglish}
We sample uniformly, so \(X\) is uniform on \(G\).
\end{caseenglish}

\passageref{A4.5} concludes that the input is uniform solely because the pairs are sampled uniformly. The three pairs have equal probabilities. The two inputs occur with different frequencies: $a$ appears in two pairs and $b$ in one. Consequently, $a$ and $b$ have different probabilities, and the word \emph{uniform} cannot simply be applied to the inputs.

\caseheading[A4.6]{Proposed Revision}

\begin{caseenglish}
Each of the three compatible pairs has probability \(1/3\). The input
\(a\) occurs in two pairs, whereas \(b\) occurs in one. Thus \[
\Pr(X=a)=2/3,\qquad \Pr(X=b)=1/3.
\] Also, \(\Pr(T=1)=1/3\) and \(\Pr(T=2)=2/3\). Conditional on \(T=t\),
the input is uniform on \(S_t\). These conditional distributions do not
make the unconditional distribution of \(X\) uniform on \(G\).
\end{caseenglish}

\passageref{A4.6} uses counts of the three pairs to find the input probabilities and the label probabilities separately. The counts contradict the claim that the input is also uniform.

The first comparison varied the information available when choosing the report. The second checked how the distribution used in the average follows from the way pairs are sampled. To compare the effect of disclosure, keep the sampling rule and scoring rule the same and vary only whether the report can depend on the information disclosed. Drawing a new label with different probabilities after disclosure would also change the sampling procedure.

\end{bookcase}

We now return to the scope of assumptions. The next two examples examine differences between similar conditions and show how wording added to an explanation can narrow the cases it covers.

\begin{bookcase}{Matrix Entries Lost in Compression to One Coordinate Axis}\label{case:rotating-support}\label{ux53f3ux4e0bux306eux6210ux5206ux304cux30bcux30edux3067ux3082ux4e8cux3064ux306eux5ea7ux6a19ux3092ux7d50ux3076ux6210ux5206ux306fux6b8bux308b}

To compress a matrix to one coordinate axis, take inputs on that axis and project the outputs back onto it. This example asks which entries must vanish for that compression to preserve the action of the full matrix.

\caseheading[A5.1]{Passage Stating the Assumptions}

\begin{caseenglish}
Let \[
\psi(t)=(\cos t,\sin t)^T,\qquad A(t)=\psi(t)\psi(t)^T.
\] For every real \(t\), \(A(t)\) is a real positive semidefinite matrix
of rank one. At \(t=0\), its range is the first coordinate axis and its
kernel is the second coordinate axis. Let \(P\) project onto the range
and let \(Q=I_2-P\). Put \(D=A'(0)\). Then \[
P=\begin{pmatrix}1&0\\0&0\end{pmatrix},\qquad
Q=\begin{pmatrix}0&0\\0&1\end{pmatrix},\qquad
D=\begin{pmatrix}0&1\\1&0\end{pmatrix}.
\] For the positive semidefinite matrix \(A(0)\), its range is also
called its support. The matrix \(D\) is its derivative, not another
assumed positive matrix.
\end{caseenglish}

The compression of $D$ to the first axis is $PDP$. The lower-right entry of $D$ is zero, but the entries coupling the two axes remain. The next passage shows which entries must vanish in each of two conditions.

\caseheading[A5.2]{Meaning of the Two Conditions}

\begin{caseenglish}
The condition \(QDQ=0\) says that the lower-right block vanishes. The
stronger condition \(D=PDP\) says that the whole matrix is supported on
the first coordinate axis: its upper-right, lower-left, and lower-right
entries must all vanish.
\end{caseenglish}

Vanishing of the lower-right entry and the ability to represent the entire matrix on a single axis are different properties. With that distinction in view, consider the next sentence, which uses the weaker condition to justify the compression.

\caseheading[A5.3]{Passage under Review}

\begin{caseenglish}
Since the kernel block vanishes, the derivative is supported on the
first coordinate axis and can be replaced by its compression to that
axis.
\end{caseenglish}

\passageref{A5.3} uses the vanishing lower-right entry to justify replacing $D$ by its compression $PDP$. In this matrix, the upper-right and lower-left entries still equal $1$. The action of $D$ therefore cannot be represented on one coordinate axis alone. To compare the two conditions, identify which entries each condition constrains.

\caseheading[A5.4]{Proposed Revision}

\begin{caseenglish}
Here \(QDQ=0\), but \(PDP=0\neq D\). The kernel block vanishes, while
the off-diagonal entries connect the two axes. In particular, \[
D(1,0)^T=(0,1)^T,
\qquad
PDP(1,0)^T=(0,0)^T.
\] Compressing to the first axis would lose this derivative. Thus a
reduction requiring \(D=PDP\) cannot be justified by \(QDQ=0\). The full
derivative must be retained unless another valid reduction is
established.
\end{caseenglish}

The revision compares the actions of $D$ and $PDP$ and shows which entries the compression loses. This difference can occur even for a positive semidefinite matrix family. The matrix $A(t)$ is positive semidefinite for either sign of $t$, and its rank stays equal to $1$. The line that forms the range of $A(t)$ still rotates with $t$. Thus, positive semidefiniteness of the family or constancy of rank alone does not imply that $D=PDP$ at the reference point.

To repair the explanation, give grounds for the stronger condition on the current object or find a different justification that works under the weaker condition. The stronger condition is false in this example, so an explanation alone cannot establish it. Adding \(D=PDP\) as an assumption would exclude the example and change the scope of the claim. Recheck whether the revision has treated that change as a mere clarification.
\end{bookcase}

\Needspace{10\baselineskip}
\caseref{case:rotating-support} distinguished the condition a step requires from a weaker condition. In \caseref{case:zero-correlation}, we examine an added qualifier that excludes a case the formula was meant to cover.

\begin{bookcase}{How an Added Qualifier Narrows the Scope}\label{case:zero-correlation}\label{ux8aacux660eux306bux52a0ux3048ux305fux4e00ux8a9eux304cux8a31ux3055ux308cux308bux5834ux5408ux3092ux9664ux5916ux3059ux308b}

We consider the quadratic cost of a weighted sum of two quantities with a specified correlation coefficient. The formula allows zero correlation. Adding \emph{nonzero} to the introduction can lead readers to conclude that the zero-correlation case is excluded.

\caseheading[A6.1]{Passage Stating the Assumptions}

\begin{caseenglish}
Let \(X,Y\) have mean zero and variance one, and let \[
r=E[XY]\in[-1,1].
\] The value \(r=0\) is allowed. For a real coefficient \(t\), consider
the mean-square cost \[
C(r,t)=E[(X+tY)^2]=1+t^2+2rt.
\] We ask when this cost equals the reference expression \(1+t^2\). This
expression is a reference for comparison, not a claimed lower bound for
all \(r,t\).
\end{caseenglish}

Rescaling the independent errors at the beginning of \caseref{case:assumptions} to $X=Z_1/2$ and $Y=Z_2$ gives the case $r=0$ by independence. Here $X$ and $Y$ both have variance $1$, and we compare the costs as the correlation coefficient $r$ varies.

We check whether the next introductory sentence gives the same range of allowed correlation coefficients.

\caseheading[A6.2]{Passage under Review}

\begin{caseenglish}
The following family combines a nonzero correlation \(r\) with an
adjustable coefficient \(t\).
\end{caseenglish}

The word \emph{nonzero} in \passageref{A6.2} requires \(r\ne0\), but the setup allows \(r=0\). The cost equals the reference expression when \(rt=0\), and \(r=0\) is one way to satisfy that condition. A word added to make the explanation easier to read has excluded a case allowed by the formula.

\caseheading[A6.3]{Proposed Revision}

\begin{caseenglish}
The correlation \(r\) may take any value in \([-1,1]\), including zero.
For every real coefficient \(t\), \[
C(r,t)=1+t^2
\quad\text{if and only if}\quad rt=0.
\] This includes all coefficients \(t\) when \(r=0\), and all
correlations \(r\) when \(t=0\).
\end{caseenglish}

The revision states both cases, $r=0$ and $t=0$. We use specific values to check that both cases remain in the original range. For example, for \(r=0\) and \(t=2\), the cost is \(5\) and equals the reference expression. Calling \(r\) nonzero in the introduction would hide this allowed case from readers. Equality also holds for \(t=0\) and \(r=1/2\), which the nonzero qualifier still allows. Check both cases before concluding that both have been preserved.

When rechecking the revision, compare changes to the formulas, the adjectives used, the ranges of variables, and the cases covered by the conclusion. The word \emph{nonzero} can be necessary. For example, \(r\ne0\) is required where \(1/r\) is used. Keep that local condition from extending to another result that also covers \(r=0\).

If the manuscript deliberately treats only the nonzero case, retain that condition. In this example, the setup and the equality condition explicitly allow \(r=0\), which justifies revising \emph{nonzero} in the introduction.

\end{bookcase}

\caseref{case:assumptions} concerns keeping the assumptions of one result from being imposed indiscriminately on others.
\caseref{case:rotating-support} concerns the risk of supplying the stronger condition a step requires after establishing only a weaker one.
\caseref{case:zero-correlation} concerns keeping the opening wording from excluding cases allowed by the formulas and conclusion.
In each case, the prose and formulas should show what a condition applies to, what it is used for, and over what range it is imposed.

The next example uses both the time of choice and the averaging distribution distinguished in \caseref{case:selection} in a single verification problem. We average over the randomization in selecting a report and over the verification outcome, then compare the optimal scores with and without access to a revealed label.

\begin{bookcase}{Comparison Before and After Disclosure Under the Same Scoring Rule}\label{case:verification}\label{ux5831ux544aux3068ux691cux8a3cux306eux5e73ux5747ux60c5ux5831ux516cux958bux306bux3088ux308bux9078ux629eux3092ux533aux5225ux3059ux308b}

How much does revealing a label improve the average score when the test-result distributions and acceptance rule stay fixed? We first fix one input, choose a report, obtain a verification outcome, and average the score over both sources of randomness. We then specify a distribution for the input--label pair and compare which reporting strategies are available before and after the label is revealed. The English passage at the end summarizes this comparison.

The input set is $G=\{a,b\}$, and the set of reports is $\mathcal R=\{a,b,\bot\}$. The symbol $\bot$ denotes a report that does not identify the input. The reporter does not know the input $x$ and chooses a report according to the reporting strategy $p=(p_a,p_b,p_\bot)$. Here $p$ is a probability distribution.

For fixed input $x$, assume that the choice of report and the verification outcome are independent. The verification outcome $\nu\in\{0,1\}$ has distribution $q_x$. The score is the acceptance probability $g(r,\nu)$ given report $r$ and outcome $\nu$. Averaging over the report and the verification outcome gives
\[
F_p(x)=\sum_{r\in\mathcal R}p_r\sum_{\nu=0}^1q_x(\nu)g(r,\nu).
\]
Use the test-result probabilities $q_a(0)=q_b(1)=3/4$, $q_a(1)=q_b(0)=1/4$ and the acceptance probabilities $g(a,0)=g(b,1)=1$, $g(a,1)=g(b,0)=0$, and $g(\bot,\nu)=1/2$. Substituting these values gives
\[
F_p(a)=\tfrac34p_a+\tfrac14p_b+\tfrac12p_\bot,\qquad
F_p(b)=\tfrac14p_a+\tfrac34p_b+\tfrac12p_\bot.
\]
The branches for the possible outcomes and the calculation are shown in \appendixref{sec:verification-derivation}{B.1}.

With the score specified for one input, we introduce the label that will be revealed. Sample the input--label pair $(X,T)$ uniformly from
\[
\mathcal I=\{(a,1),(b,2),(a,3),(b,3)\}
\]
The label probabilities are $\mu(1)=\mu(2)=1/4$ and $\mu(3)=1/2$. Uniform sampling of pairs gives unequal probabilities to the three labels. For a fixed input \(x\), the test outcome follows \(q_x\) regardless of the label \(T\) or the random choices made by the reporter.

Let $f_t(p)$ be the conditional average score given label $t$. Before disclosure, one $p$ must be used for all labels. After disclosure, $p_t$ can be chosen separately for each $t$. Thus the comparison of the optimal average scores is given by
\[
\max_p\sum_t\mu(t)f_t(p)
\leq \sum_t\mu(t)\max_{p_t}f_t(p_t)
\]
The calculation in Appendix~B.1 gives $1/2$ on the left and $5/8$ on the right. The input--label distribution, the test-result distributions, and the acceptance rule are the same in both cases. The difference is that after disclosure the reporter can choose the reporting strategy based on the label.

The comparison can now be summarized in one sentence.

\caseheading[A7.1]{Passage That Needs No Revision}

\begin{caseenglish}
Revealing the label improves the average
score.
\end{caseenglish}

\passageref{A7.1} can be read as a summary of the preceding comparison. Readers already know what is revealed, when the reporting strategy is chosen, and which sampling, testing, and acceptance rules are used, so the sentence need not repeat that explanation.

The short sentence can remain as written because the preceding comparison explains its content. Appendix~B.1 derives the average over the report and verification outcome in detail. It also distinguishes choosing the worst-case score as the objective from changing the scoring rule itself.

\end{bookcase}

\subsection{Perspective 3: Attributing Properties and Relations}\label{ux6027ux8ceaux3092ux8ff0ux3079ux308bux5bfeux8c61ux3068ux7b49ux3057ux3055ux306eux610fux5473ux3092ux5408ux308fux305bux308b}

Even when readers know what a term refers to, the stated property may be attributed to the wrong object. A sentence may equate a numerical quantity with the problem itself, attach a condition on an estimator to an error measure, or call sets with the same cardinality the same set. In addition to checking what should be the subject of a sentence, we check what each modifier describes and what relation an equality expresses.

\begin{bookcase}{Distinguishing Equality of Sets From Equality of Their Cardinalities}\label{case:fibers}\label{ux540cux3058ux96c6ux5408ux3067ux3042ux308bux3053ux3068ux3068ux8981ux7d20ux6570ux304cux540cux3058ux3053ux3068ux3092ux5206ux3051ux308b}

We assign the same label to several inputs and use counting to find the probability of that label. The set of inputs mapped to a label is its \emph{fiber}. For the probability calculations in this case, assume that the input is sampled uniformly from the input set. The probability of a label then depends on the cardinality of its fiber. Distinct fibers can have the same cardinality. We first illustrate this distinction with a small set.

\caseheading[A8.1]{Passage Stating the Assumptions}

\begin{caseenglish}
Let \(G=\{0,1,2,3\}\), with addition modulo \(4\). The map
\(q:G\to\{0,1\}\) records parity: \[
q(0)=q(2)=0,\qquad q(1)=q(3)=1.
\] Addition in the label set is modulo \(2\), so \(q\) preserves
addition. Its kernel is the set mapped to zero, \[
H=\{0,2\}.
\] The fiber over a label is the set of all inputs mapped to that label.
Thus \[
q^{-1}(0)=\{0,2\},\qquad q^{-1}(1)=\{1,3\}.
\] This is a quotient map: it identifies the two inputs in each set.
\end{caseenglish}

With the two fibers given explicitly, we can check whether each equals the kernel or has only the same cardinality. The next sentence uses this distinction to explain the probability of a label.

\caseheading[A8.2]{Passage under Review}

\begin{caseenglish}
The fibers are equal to the kernel, so the labels are uniform.
\end{caseenglish}

We check the asserted equality in \passageref{A8.2} against the two fibers. The fiber over zero is the kernel, and the fiber over one is a different set. Adding one gives a bijection between them, so they have the same cardinality. That equality of cardinalities is what the probability calculation requires, and it can be stated directly.

\caseheading[A8.3]{Proposed Revision}

\begin{caseenglish}
The fiber over zero is \(H\), while the fiber over one is \[
1+H=\{1+0,\ 1+2\}=\{1,3\}.
\] Adding \(1\) gives a bijection from \(H\) to this second fiber. The
fibers are different sets, but both have two elements. If an input is
chosen uniformly from the four elements of \(G\), each label therefore
has probability \(2/4=1/2\).
\end{caseenglish}

The revision shows that the two fibers are different sets of equal cardinality, with a translation giving the bijection. The same argument illustrates a general property of group quotient maps. A set obtained by adding the same element to every element of $H$ is called a \emph{coset}. For a group quotient map, each fiber is a coset of the kernel, and translation gives a bijection. The conclusion is specific to this setting and need not hold for an arbitrary map.

\caseheading[A8.4]{Revised Statement for the General Case}

\begin{caseenglish}
Each fiber of the quotient map is a coset of its kernel and therefore
has the same cardinality as the kernel.
\end{caseenglish}

We have established that different sets can have the same cardinality. We still need to specify which probability is calculated from that cardinality. The probability of getting a given label and the probability of an input conditional on that label have different denominators. The next passage illustrates the difference.

\caseheading[A8.5]{Label Probability and Conditional Input Probability}

\begin{caseenglish}
The probability of a label is the size of its fiber divided by \(|G|\).
Conditional on that label, each input in its fiber has probability
\(1/|H|\). In this example both numbers happen to be \(1/2\), but the
first describes a label and the second describes an input conditional on
the label.
\end{caseenglish}

For uniform input and fibers of size $|H|$, the two probabilities compared in \passageref{A8.5} are $|H|/|G|$ for the label and $1/|H|$ for an input in its fiber given the label. For example, divide six equally likely inputs into three fibers of two inputs each. The probability of a label is $1/3$, and the conditional probability of each input given its label is $1/2$. The first denominator counts all inputs. The second counts the inputs in that fiber.

An explicit identification of the sets or a definition of a different object given earlier can support the wording. In this example, the error to fix is the assertion that two different sets are equal when the calculation needs only their cardinalities.
\end{bookcase}

\Needspace{10\baselineskip}
\caseref{case:fibers} distinguished equality of sets from equality of their cardinalities. In \caseref{case:attribution}, we consider a similar question: does the text conflate an optimization problem with the numerical value obtained by solving it?

\begin{bookcase}{Comparing Optimal Values and Attaching the Condition of Local Unbiasedness}\label{case:attribution}\label{ux6700ux9069ux5316ux554fux984cux6700ux9069ux5024ux63a8ux5b9aux91cfux3092ux533aux5225ux3059ux308b}

Section~9.2 reports two problems found in a research manuscript. Here we revisit those problems in the estimation example with independent errors introduced at the beginning of \caseref{case:assumptions}. We check which numerical quantities are being compared and which object the words expressing a condition modify. Here \emph{program} means an optimization problem. The same word also has a distinct use in computing.

\caseheading[A9.1]{Passage Stating Additional Assumptions}

\begin{caseenglish}
Return to the independent-error model at the beginning of Case \ref{case:assumptions}. The observations
are \(Y_i=\theta+Z_i\), where the errors have mean zero, have variances
\(4\) and \(1\), and are independent. For real weights satisfying
\(u_1+u_2=1\), the estimator \(T_u=u_1Y_1+u_2Y_2\) is unbiased and has
mean-square error \(4u_1^2+u_2^2\). We minimize this error over the
specified class of linear estimators. The optimization program is \[
\text{minimize }4u_1^2+u_2^2
\quad\text{over real }u_1,u_2
\quad\text{subject to }u_1+u_2=1.
\]

An estimator \(T\) is locally unbiased at \(\theta=0\) if \[
E_0[T]=0,\qquad
\left.\frac{d}{d\theta}E_\theta[T]\right|_{\theta=0}=1.
\] Its mean is therefore correct at zero, and its mean changes at the
same rate as \(\theta\) at that point. For the specified linear
estimators, \(E_\theta[T_u]=(u_1+u_2)\theta\), so local unbiasedness at
zero is equivalent to \(u_1+u_2=1\).
\end{caseenglish}

The passage establishes what the optimization problem is and what object is locally unbiased. We check whether putting both points in one sentence leads to a mix-up.

\caseheading[A9.2]{Passage under Review}

\begin{caseenglish}
The program equals the minimum locally unbiased mean-square error.
\end{caseenglish}

\passageref{A9.2} confuses two pairs of objects. First, a \emph{program} is a problem consisting of variables, an objective function, and constraints. The quantity that can be compared with the numerical error is the optimal value obtained by solving that problem. Second, \emph{locally
unbiased} describes a property of the estimator's mean and how that mean changes, as specified in the setup. It does not describe the numerical error.

To repair the sentence, name the quantity being compared as the \emph{optimal value} and attach \emph{locally
unbiased} to \emph{estimators}. The estimators under consideration are the linear estimators specified in this example. Dropping that restriction would extend the claim to other estimation methods.

\caseheading[A9.3]{Proposed Revision}

\begin{caseenglish}
The optimal value of this program equals the minimum mean-square error
at \(\theta=0\) among the specified linear estimators that are locally
unbiased at \(\theta=0\).
\end{caseenglish}

The revision makes explicit both the comparison of optimal values and the class of locally unbiased estimators. If the subject alone were changed to \emph{optimal value} and the phrase \emph{minimum locally unbiased mean-square
error} were kept, the second problem would remain. When rechecking the revision, inspect the subject and predicate and also identify what a condition modifies inside a noun phrase.

We can write \emph{minimum} here because there are weights that attain it. The calculation is given in \caseref{case:quadratic-minimum}, where the weights $u_1,u_2$ are written as $x,y$. In revisions generally, replace \emph{infimum} with \emph{minimum} only when attainment has been established.

The word \emph{program} is appropriate when it refers to the role of the problem. In the next sentence, “the specified linear estimators” means the locally unbiased linear estimators of \passageref{A9.1}, whose weights satisfy $u_1+u_2=1$.

\caseheading[A9.4]{Passage That Needs No Revision}

\begin{caseenglish}
This optimization program determines the smallest mean-square error
among the specified linear estimators.
\end{caseenglish}

This sentence can stand as written because it describes the role of solving the optimization problem. It does not equate the problem with a number. If $P$ is defined to be the optimal value, $P$ can be compared with a number. The check concerns the relation expressed at that point and the object to which the condition applies.

The following two passages are revisions by the subagent given instruction C in the five-passage comparison in \appendixref{sec:development-five-passages}{D.2.1}. That comparison was separate from the first trial in Section~9.2. On its first pass, the subagent identified the confusion between the optimization problem and its optimal value in the passage quoted in \caseref{case:icof}. The Codex agent responsible for development took the requested definitions and surrounding explanations from the same version of the manuscript and gave them to the subagent. The first excerpt below shows the subagent’s subsequent revision. Perspective~3 asks what is being compared and which object is subject to local unbiasedness.

\caseheading[A9.5]{Revision by the Subagent Given Instruction C After It Received the Surrounding Explanation}

\begin{caseenglish}
the optimal value of the separable-cone program equals the optimal locally unbiased weighted mean-square error
\end{caseenglish}

In \passageref{A9.5}, the left-hand side is now the optimal value, but the wording still attaches local unbiasedness to the mean-square error.

The Codex agent then gave the same subagent criteria requiring it to distinguish the optimization problem from its optimal value and the estimator from the error. In the next response, we check how both distinctions appear in the wording.

\caseheading[A9.6]{Revision by the Subagent Given Instruction C After It Received the Additional Criterion}

\begin{caseenglish}
First, among locally unbiased estimators based on generalized measurements satisfying prescribed linear normalization conditions, the infimum of the weighted mean-square error equals the optimal value of the separable-cone program.
\end{caseenglish}

This response imposes local unbiasedness on the estimators. It equates the infimum of the weighted mean-square error over that set with the optimal value of the cone program.

\end{bookcase}

\Needspace{10\baselineskip}
In \caseref{case:attribution}, we checked which object a condition applies to. In \caseref{case:dimension}, we check the object and scope of a property, including which quantity increases and how far a map reaches.

\begin{bookcase}{The Object and Scope of a Stated Property}\label{case:dimension}\label{ux4f55ux304cux5897ux3048ux308bux304bux3092ux660eux793aux3057ux50cfux3068ux7a7aux9593ux5168ux4f53ux3082ux533aux5225ux3059ux308b}

Even when a name is abbreviated, readers can sometimes tell from context which quantity the claim concerns. Referring to a different object by a similar name can change the claim. We first check what grows in a space associated with binary strings, then compare how the wording locates a probability law and specifies the range of a map.

\caseheading[A10.1]{Passage Stating the Assumptions}

\begin{caseenglish}
Let \(\Omega_m=\{0,1\}^m\), for an integer \(m\geq1\). A vector in
\(V_m=\mathbb R^{\Omega_m}\) assigns one real coordinate to each binary
string. There are \(2^m\) strings, so \[
\dim V_m=2^m.
\] For example, the dimensions at \(m=1,2,3\) are \(2,4,8\).

For independent coins with a common probability \(0<p<1\) of one, let
\(\alpha_p(x)\) be the probability of string \(x\). If \(s(x)\) is the
number of ones in \(x\), then \[
\alpha_p(x)=p^{s(x)}(1-p)^{m-s(x)}.
\] Reordering the positions does not change \(s(x)\), and therefore does
not change the probability.
\end{caseenglish}

The space $V_m$ has one coordinate for each binary string and hence dimension $2^m$. The probability formula shows that permuting the positions of the string leaves its probability unchanged. These two facts supply the context for the next sentence.

\caseheading[A10.2]{Passage That Needs No Revision}

\begin{caseenglish}
Although the space grows exponentially with \(m\), the model has
permutation symmetry.
\end{caseenglish}

The dimension $2^m$ and the probability formula precede \passageref{A10.2}, so the reader can tell which quantity grows and which symmetry is used. The passage can stand in this context. One optional way to state the meaning more directly is as follows.

\caseheading[A10.3]{Optional Revision Making the Meaning Explicit}

\begin{caseenglish}
The dimension of \(V_m\) grows as \(2^m\). However, strings with the
same number of ones have the same probability under this model,
regardless of the positions of those ones.
\end{caseenglish}

This version states explicitly that the dimension is the quantity that grows. The earlier definitions already make the original sentence understandable, so the revision is optional. The same symmetry has a further consequence. One direction suffices to represent the equal probabilities within each group of strings with the same number of ones. There are $m+1$ possible counts, so all these probability vectors lie in the subspace spanned by those $m+1$ directions. \caseref{case:equal-weight-direction} describes these directions in detail. We next examine a sentence that confuses a probability law with the proposition in which it is stated.

\caseheading[A10.4]{Proposition Used in the Example}

\begin{caseenglish}
Proposition (Coin-string law). For \(m\) independent coins with common
probability \(p\) of one, a particular string with \(s\) ones has
probability \(p^s(1-p)^{m-s}\).
\end{caseenglish}

The proposition gives a formula for the probability law. We check whether the following sentence refers to the law itself or tells readers where to find it.

\caseheading[A10.5]{Reference to the Proposition Stating the Probability Law}

\begin{caseenglish}
The output law is the proposition above.
\end{caseenglish}

The intended relation is that the proposition states the probability law. The following revision makes that relationship explicit.

\caseheading[A10.6]{Proposed Revision Stating What the Proposition Provides}

\begin{caseenglish}
The preceding proposition gives the output law.
\end{caseenglish}

\passageref{A10.5} treats the probability law and the proposition in which it appears as the same object. \passageref{A10.6} tells readers that they can find the probability law in the proposition.

We next examine a case in which the scope of a property can easily be misstated. When a line is embedded in a plane, the map reaches only part of the plane. Only that part can be identified with the line.

\caseheading[A10.7]{Another Example Distinguishing an Image From the Whole Space}

\begin{caseenglish}
A separate example is the map \[
f:\mathbb R\to\mathbb R^2,\qquad f(x)=(x,0).
\] It preserves distances, since \(\|f(x)-f(y)\|=|x-y|\). Its image is
the horizontal axis. It identifies \(\mathbb R\) with that axis, not
with the whole plane: \((0,1)\) is not in the image.
\end{caseenglish}

The map preserves distances and identifies the line with the horizontal axis. The map into the plane is not surjective, so it does not identify the line with the whole plane. Across the three comparisons, wording about growth can stand when the context makes clear that the dimension grows. Equating a probability law with the proposition that states it, or equating the horizontal axis reached by the map with the whole plane, changes the object of the claim. Check which object each sentence attributes the property to.

\end{bookcase}

\paragraph{Case 2 in the Main Text and Perspective 3}
The original sentence in \caseref{case:icof} (Section~9.2) could be read as equating the optimization problem with the numerical error and applying local unbiasedness to that error. Under Perspective~3, compare the original and revised sentences. Check that the quantities being compared are the optimal value and the infimum of the error, and that the condition is imposed on the estimators. When the claim concerns an infimum, check whether it is attained before revising the wording to imply a minimum.

\subsection{Perspective 4: Grounds for Constructions, Counts, and Inferences}\label{ux69cbux6210ux3068ux8a08ux7b97ux306eux9014ux4e2dux3092ux7d50ux8ad6ux307eux3067ux3064ux306aux3052ux3066ux793aux3059}

Even when the objects and conditions are clear, readers may have to reconstruct a step needed to reach the conclusion. They may have to determine the denominator that turns a count into a probability, how a sequence of operations produces the object to evaluate, or why an acceptance condition yields an upper bound. In detection, identify the step from the premises to the conclusion that the reader cannot follow using the manuscript and its references.

\begin{bookcase}{Counting Pairs, Calculating Probabilities, and Counting Distinct Means}\label{case:counting}\label{ux500bux6570ux304bux3089ux78baux7387ux3078ux9032ux3080ux5206ux6bcdux3068ux7570ux306aux308bux5024ux306eux6570ux3092ux793aux3059}

We count the pairs satisfying a condition and calculate the probability that the condition holds. We also count how many distinct sample means those pairs give. The two counts concern different objects.

\caseheading[A11.1]{Passage Stating the Assumptions}

\begin{caseenglish}
Choose a pair \((a,b)\) uniformly from \(\{0,1,2\}^2\). There are nine
possible pairs. Consider the event \[
E=\{(a,b): b=0\text{ or }b=1\}.
\] Let \(T\) be the number of pairs in \(E\). For each pair, define its
first sample moment, or sample mean, by \[
m(a,b)=(a+b)/2.
\] Let \(d\) be the number of distinct values of \(m\) attained within
\(E\).
\end{caseenglish}

There are nine pairs in all. The number of pairs satisfying the condition is $T$, and the number of distinct sample means they give is $d$. We check whether the next passage makes the two roles of these counts clear.

\caseheading[A11.2]{Passage under Review}

\begin{caseenglish}
The count \(T\) becomes the probability of the event, and \(d\) counts
the moment values.
\end{caseenglish}

\passageref{A11.2} presents the count $T$ as if it were the probability. The premises make the nine pairs equally likely, so the probability is $T/9$. Stating this normalization distinguishes the count from the probability. The second part of the passage refers to $d$, which has already been defined as the number of distinct sample means. Its wording therefore need not be expanded. The revision states $T/9$, then lists the pairs with their means in a table and counts $T$ and $d$ explicitly.

\caseheading[A11.3]{Proposed Revision}

\begin{caseenglish}
The six pairs in \(E\) and their sample means are \[
\begin{array}{c|cccccc}
(a,b)&(0,0)&(1,0)&(2,0)&(0,1)&(1,1)&(2,1)\\ \hline
m(a,b)&0&1/2&1&1/2&1&3/2
\end{array}
\] Hence \(T=6\). Since all nine input pairs are equally likely, \[
\Pr(E)=T/9=6/9=2/3.
\] The distinct sample means within \(E\) are \(0,1/2,1,3/2\), so
\(d=4\). This count is not the number of pairs and does not give the
probability of \(E\).
\end{caseenglish}

The revision divides the count of six pairs by the total of nine to obtain the probability of the condition. It counts four distinct sample means. The same table also gives their distribution if needed. Conditional on $E$, each of the six pairs has probability $1/6$. This gives the following conditional distribution of the sample mean.

\caseheading[A11.4]{Conditional Distribution of the Sample Mean}

\begin{caseenglish}
Conditional on \(E\), the probabilities of the four moment values are \[
\begin{array}{c|cccc}
m&0&1/2&1&3/2\\ \hline
\Pr(m\mid E)&1/6&2/6&2/6&1/6
\end{array}
\] The moment values are not equally likely: two different pairs give
\(1/2\), and two give \(1\).
\end{caseenglish}

In the conditional distribution, a mean produced by two pairs is more probable. To preserve that difference, check the number of pairs $T$, the probability $T/9$ of the condition, and the number $d$ of distinct means as separate quantities after revision. Dividing by the number of distinct values to assign each probability $1/4$, or reporting $T$ as a probability without a denominator, loses the distinction. If the original manuscript gives the normalization and readers can follow it from a usable reference, the explanation can stand.

Checking only that \(0\le\Pr(E)\le1\) does not verify the denominator. Here the denominator is nine because the nine pairs are equally likely. Under a different input distribution, a ratio of counts alone need not give the probability.
\end{bookcase}

\Needspace{10\baselineskip}
In \caseref{case:counting}, we checked what must be counted to compute a probability. In \caseref{case:operation-order}, we check when to apply the matrices, when to take the squared norm of the output, and when to average.

\begin{bookcase}{Order of Matrix Application and Averaging Squared Output Norms}\label{case:operation-order}\label{ux64cdux4f5cux3092ux5408ux6210ux3057ux3066ux304bux3089ux4f55ux3092ux5e73ux5747ux3059ux308bux304bux3092ux793aux3059}

We apply randomly chosen matrices in sequence and average the squared norm of the output. We distinguish averaging each matrix first, averaging the output after applying the matrices, and taking the squared norm of the output before averaging. We give the steps from sampling one tuple of matrices to calculating the target average.

\caseheading[A12.1]{Passage Stating the Assumptions}

\begin{caseenglish}
Let \(V_1,\ldots,V_L\) be random real \(d\)-by-\(d\) matrices with a
specified finite joint distribution \(\mu(v_1,\ldots,v_L)\). Do not
assume independence. For a fixed input \(x\in\mathbb R^d\), apply
\(V_1\) first and \(V_L\) last. Define \[
W=V_L\cdots V_1.
\] Our goal is the mean-square size of the output, \[
F(x)=E\|Wx\|^2.
\] This is an output-size criterion, not an unstated error from another
target.
\end{caseenglish}

The definitions of $W$ and $F(x)$ specify the quantity to calculate and the order in which the matrices are applied. We check whether the next passage gives the correct procedure for finding that quantity.

\caseheading[A12.2]{Passage under Review}

\begin{caseenglish}
Average the operations and then evaluate the squared output.
\end{caseenglish}

The instruction in \passageref{A12.2} to average the operations before squaring the output does not describe how to calculate $E\|Wx\|^2$ as defined in the premises. Averaging the matrices or the outputs first generally gives a different result from averaging the squared norms. The product of the mean matrices can also differ from the mean of the product. The proposed revision gives the prescribed order of matrix application and makes averaging the squared output norm the last step.

\caseheading[A12.3]{Proposed Revision}

\begin{caseenglish}
For a sampled tuple \((v_1,\ldots,v_L)\), first compute the output
\(v_L\cdots v_1x\). Square its Euclidean norm and then average over the
given joint distribution: \[
F(x)=\sum_{v_1,\ldots,v_L}
\mu(v_1,\ldots,v_L)\,
\|v_L\cdots v_1x\|^2.
\] The order of the matrices follows their order of application, with
the first operation on the right. The average uses the joint law,
including any dependence between operations.
\end{caseenglish}

\passageref{A12.3} specifies the output obtained by applying a given tuple of matrices in order. It then averages the squared norm of the output over the given joint distribution of tuples. The next example first calculates the result of that procedure. It then uses the same sample space to compare averaging the outputs first, averaging the matrices first, and reversing the order of application.

\caseheading[A12.4]{Comparing Application Orders and Averages With the Same Samples}

\begin{caseenglish}
Let \[
A=\begin{pmatrix}0&1\\1&0\end{pmatrix},\qquad
B=\begin{pmatrix}2&0\\0&3\end{pmatrix},\qquad
x=(1,0)^T.
\] Choose signs \(\xi,\eta\in\{-1,+1\}\) with joint probabilities \[
\begin{array}{c|cc}
 &\eta=+1&\eta=-1\\ \hline
\xi=+1&3/8&1/8\\
\xi=-1&1/8&3/8
\end{array}
\] and take \(V_1=\xi A\), \(V_2=\eta B\). Each sign has mean zero, but
\(E[\xi\eta]=1/2\).

The composed output is \[
Wx=\xi\eta BAx=\xi\eta(0,3)^T,
\] so \[
E\|Wx\|^2=9.
\] In contrast, \[
E[Wx]=(0,3/2)^T,\qquad \|E[Wx]\|^2=9/4.
\] Also, \[
E[W]=\frac12BA,\qquad (E[V_2])(E[V_1])=0.
\] Thus neither taking the squared norm after averaging nor replacing
the mean product by the product of means gives the specified quantity.

Reversing the order of application would give \[
V_1V_2x=\xi\eta ABx=\xi\eta(0,2)^T,
\] whose squared norm is \(4\), not \(9\).
\end{caseenglish}

The specified procedure gives a mean square of $9$. Averaging the outputs before taking the squared norm gives $9/4$. Reversing the order of application gives a squared norm of $4$. The calculation also gives $E[W]=\tfrac12 BA$, a nonzero matrix, while $(E[V_2])(E[V_1])=0$. Averaging the product and multiplying the averages therefore give different matrices in this example. Linearity for fixed $x$ still gives the equality $E[Wx]=(E[W])x$.

The difference between averaging before and after taking the squared norm can be seen in the identity
\[
E\|Wx\|^2=\|(E[W])x\|^2+
E\|(W-E[W])x\|^2
\]
The last term measures variation about the mean output. The explanation must therefore preserve the order in which the operations are applied and specify the quantity being averaged. If another document defines only a mean operator, that definition does not establish that samples were actually generated.

\end{bookcase}

\Needspace{10\baselineskip}
\caseref{case:operation-order} focused on the order of operations. In \caseref{case:acceptance}, we consider which substitution a reader needs to see to follow the inference from a stated condition to an upper bound.

\begin{bookcase}{Bounding a Penalty Using an Acceptance Threshold}\label{case:acceptance}\label{ux53d7ux7406ux6761ux4ef6ux304bux3089ux5f8cux3067ux4f7fux3046ux8a55ux4fa1ux306eux4e0aux754cux3092ux5c0eux304f}

We consider how a threshold on squared error bounds the penalty $A_n(x)$ of each accepted candidate $x$ by $2\log n$. This pointwise bound can then be used in a conditional estimate if a random candidate is introduced. We compare a concise statement that follows from a short substitution with a version that displays the calculation.

\caseheading[A13.1]{Passage Stating the Assumptions}

\begin{caseenglish}
Let \(t\) be a fixed real target and \(x\) a candidate value. For an
integer \(n\geq2\), a later estimate uses the penalty \[
A_n(x)=n(x-t)^2+\delta_n(x),
\] where the remainder satisfies \(0\leq\delta_n(x)\leq\log n\) for
every candidate. We want every accepted candidate to satisfy
\(A_n(x)\leq2\log n\).

Define the squared discrepancy \(r_t(x)=(x-t)^2\). Accept the candidate
if \[
r_t(x)\leq r_n,\qquad r_n=\frac{\log n}{n}.
\] This acceptance window is equivalently \(|x-t|\leq\sqrt{\log n/n}\).
\end{caseenglish}

Substituting the threshold into $n(x-t)^2$ and adding the bound on the remainder gives the desired upper bound on $A_n$. The next sentence summarizes the role of the threshold.

\caseheading[A13.2]{Passage That Needs No Revision}

\begin{caseenglish}
A small acceptance window controls the penalty in the later estimate.
\end{caseenglish}

\passageref{A13.2} can be read as a summary of the definitions and condition immediately above it. The sentence illustrates how compression can work: specialist readers can identify what the window bounds and carry out the short substitution using the preceding information.

The next passage makes the calculation explicit to show how the order of the threshold determines the order of the upper bound on the penalty. The threshold $r_n$ applies to the squared error, so the distance radius is its square root.

\caseheading[A13.3]{Optional Revision Deriving the Upper Bound}

\begin{caseenglish}
For an accepted candidate, the threshold bounds the first term by \[
n(x-t)^2\leq nr_n=\log n.
\] The remainder contributes at most another \(\log n\). Therefore \[
A_n(x)\leq nr_n+\log n=2\log n.
\] Thus the threshold \(r_n=\log n/n\) bounds the penalty by
\(2\log n\) for each accepted candidate.

If a random candidate \(X\) is later introduced and the acceptance
event has positive probability, then \[
E[A_n(X)\mid X\text{ is accepted}]\leq2\log n.
\]
\end{caseenglish}

The first part of \passageref{A13.3} combines the squared-error term and the remainder to obtain $A_n(x)\leq2\log n$ for each accepted candidate. The second part adds a probabilistic model and gives a further bound when the acceptance event has positive probability. Establishing the bound on the numerical function does not require a model of how candidates are observed.

The bound gives no guarantee that a candidate is likely to be accepted. For instance, if the candidate is always $t+1$, its squared error $1$ exceeds $\log n/n$ for $n\geq2$, so it is never accepted. Explain the bound for accepted candidates separately from the probability of acceptance.

\end{bookcase}

\Needspace{10\baselineskip}
\caseref{case:acceptance} showed how a condition yields an upper bound. In \caseref{case:quotient-trace}, we check whether solutions remain after changing the equation and how their count enters a calculation.

\begin{bookcase}{Counting Solutions That Remain When the Original Equation Has None}\label{case:quotient-trace}\label{ux5546ux306eux53efux89e3ux6027ux5224ux5b9aux304bux3089ux8a08ux6570ux3068traceux5deeux307eux3067ux3092ux3064ux306aux3050}

Solvability of the original equation and the number of solutions to the modified system are separate questions. Here two solutions remain in the modified system even when the original equation has none. Omitting them would give the wrong trace in the calculation that uses their count.

The field $\mathbb F_2$ has elements $0$ and $1$, with addition and multiplication modulo two. Thus $\mathbb F_2^2$ consists of pairs of bits. We use the map $M(r_1,r_2)=(r_1,0)$ and the right-hand side $\eta=(\eta_1,b)$. The original equation $Mw=\eta$ is solvable exactly when $b=0$, since the second components must match.

Now multiply the right-hand side by a bit $s$ and impose a condition on another bit $t$. With $w=(w_1,h)$, count the choices satisfying $Mw=s\eta$ and $bt=0$. Then $w_1=s\eta_1$, and the allowed triples of remaining bits form the set
\[
E_b=\{(h,s,t)\in\{0,1\}^3:bs=bt=0\}
\]
When $b=0$, the bits $h,s,t$ are free, so $|E_0|=8$. When $b=1$, we have $s=t=0$, but $h$ is free, so $|E_1|=2$. The modified system has a nonzero count even when the original equation has no solution.

We represent the count as the trace of a diagonal matrix. Set the diagonal entry for each allowed triple of bits to $1$, so that the trace counts these triples. Let $T_b$ be the indicator matrix of $E_b$, and let $P$ be the indicator matrix with $1$ on the four diagonal entries for which $t=0$. Use the same $b$ at all $n$ positions to compute the count, then take the equally weighted average over its two possible values.

To see how much the two solutions for \(b=1\) contribute to the trace difference, compare the calculation that counts them with one that omits them. Both calculations subtract the same contribution from tuples with \(t=0\) at every position. Define
\[
B_n=\tfrac12T_0^{\otimes n}+\tfrac12T_1^{\otimes n},\quad
C_n=P^{\otimes n},\quad D_n=B_n-2^{-n}C_n
\]
The matrix $B_n$ represents the average above, and $C_n$ counts the tuples with $t=0$ at all positions. In $D_n$, the latter term is subtracted with the specified coefficient $2^{-n}$. This coefficient is distinct from the probability $1/2$ of choosing either value of $b$. The trace is therefore
\[
\operatorname{Tr}D_n
=\tfrac12\,8^n+\tfrac12\,2^n-2^{-n}4^n
=2^{n-1}(4^n-1).
\]
If we omit the two solutions remaining for $b=1$ while keeping the weight for $b=0$ and the subtracted term unchanged, the trace difference decreases by $2^n/2$ in this setting with a common $b$ at all $n$ positions. Once the calculation has been shown, the relation between the count and the trace can be summarized as follows.

\caseheading[A14.1]{Passage That Needs No Revision}

\begin{caseenglish}
The count gives the trace. Subtracting
the second contribution yields the required expression.
\end{caseenglish}

\passageref{A14.1} summarizes the count and the trace difference just established. The manuscript already shows what was counted and which term was subtracted, so the sentence need not repeat the calculation.

The count includes the two solutions that remain when the original equation has none. The same $b$ is used at all positions. In a different model that draws it again at each position, $\operatorname{Tr}B_n=5^n$, a different result. \appendixref{sec:quotient-trace-derivation}{B.2} derives the same count and trace difference in detail, starting from a solvability test using quotients and pairings.

\end{bookcase}

\subsection{Perspective 5: Matching Claims to Proof Steps}\label{ux5019ux88dcux306eux69cbux6210ux4e0bux754cux9054ux6210ux3092ux5206ux3051ux3066ux8aacux660eux3059ux308b}

In an optimization argument, defining the expression, constructing a feasible candidate, and proving that the candidate is optimal are distinct steps. Approaching a value arbitrarily closely and finding a candidate that attains it are also different. The examples below show what each calculation establishes.

\begin{bookcase}{Evaluating a Candidate and Proving the Minimum}\label{case:quadratic-minimum}\label{ux5019ux88dcux306eux8a08ux7b97ux4e0bux754cux9054ux6210ux3092ux533aux5225ux3059ux308b}

We minimize the cost \(C(x,y)=4x^2+y^2\) from \caseref{case:transformed-weights} under the constraint \(x+y=1\). Evaluating the cost at one pair of weights and proving that no pair gives a smaller cost are separate tasks.

\caseheading[A15.1]{Passage under Review}

\begin{caseenglish}
Set \(x=1/5\) and \(y=4/5\). The cost is \(4/5\), so these are the
optimal weights.
\end{caseenglish}

The weights chosen in \passageref{A15.1} satisfy the constraint, and substitution gives the cost $4/5$. This calculation leaves open whether other weights give a smaller cost. To establish the minimum, show that every feasible pair has cost at least $4/5$. Then exhibit weights that attain $4/5$.

\caseheading[A15.2]{Proposed Revision}

\begin{caseenglish}
Every feasible pair satisfies \(y=1-x\). Substituting this relation
into the cost gives \[
C(x,y)
=4x^2+(1-x)^2
=5(x-1/5)^2+4/5.
\] The squared term is nonnegative for every real \(x\), so every
feasible pair has cost at least \(4/5\). The pair \(x=1/5,\ y=4/5\)
is feasible and makes the squared term zero. Thus the minimum is
\(4/5\), attained uniquely at this pair.
\end{caseenglish}

The revision first substitutes using the constraint, then gives a lower bound for all candidates, and finally exhibits a candidate that attains the bound. Check the validity of the original candidate separately from the adequacy of the proof that it is optimal.

The candidate was feasible because the weights could be real. We now check whether it remains feasible when the domain changes.

\caseheading[A15.3]{Candidate When the Weights Are Restricted to Integers}

\begin{caseenglish}
Now require the weights to be integers, while retaining \(x+y=1\).
The pair \((1/5,4/5)\) is no longer feasible. Among integer \(x\), the
square \((x-1/5)^2\) is smallest at \(x=0\). Hence the integer
problem has minimum \(1\), attained at \((0,1)\).
\end{caseenglish}

The optimal real weights fail to satisfy the integer constraint, and the minimum changes. Even when an optimization formula is familiar, check whether its candidate satisfies the manuscript's constraints. The integer restriction illustrates the effect of changing the feasible set in this comparison. The original minimization problem uses real weights.

Alongside feasibility of a proposed candidate, check whether any feasible point attains the infimum. In the next example, the values come arbitrarily close to the infimum and no point attains it.

\caseheading[A15.4]{Example With an Unattained Infimum}

\begin{caseenglish}
Consider a separate problem: minimize \(f(x)=x\) over \(0<x\leq1\).
Every feasible value is positive, but \(f(1/N)=1/N\) tends to zero as
\(N\) increases. The infimum is therefore zero, although no feasible
point attains it. Each finite set \(\{1,1/2,\ldots,1/N\}\) has a
minimum. The limit of those minimum values need not be attained in the
original problem.
\end{caseenglish}

Here the values approach zero and no feasible point has value zero. The existence of a minimizer in each finite approximation does not establish that the limit of the minimum values is attained in the original problem.

A lower bound is a claim about all candidates. Attainment requires showing that one candidate takes that value. The next example isolates the difference in quantifiers. Both sentences concern \(x^2=0\) on the same interval. One claims that it holds at every point, and the other claims that it holds at some point.

\caseheading[A15.5]{A Claim About Every Point and a Claim That Some Point Exists}

\begin{caseenglish}
For every \(x\in[-1,1]\), \(x^2=0\).

There exists \(x\in[-1,1]\) such that \(x^2=0\).
\end{caseenglish}

The first sentence in \passageref{A15.5} is false because the square is not zero at every point. The second is true because there is a point where the square is zero. By contrast, \(x^2\le1\) holds for every \(x\) in the same interval. When replacing \emph{any} with \emph{for
every} or \emph{there
exists}, check which claim the manuscript establishes.

To claim that a candidate gives the minimum, show that it satisfies the constraints and that every feasible candidate has cost at least as large. Check which of these facts each calculation supports. This also helps reveal an inference of attainment from mere approximation.
\end{bookcase}

\Needspace{10\baselineskip}
In \caseref{case:quadratic-minimum}, we distinguished evaluating a candidate from proving that its cost is minimal. In \caseref{case:lifted-optimization}, we show how a minimum obtained for the weights can also be attained in the original matrix problem.

\begin{bookcase}{Optimization After a Change of Variables and Attainment by the Original Matrix Variable}\label{case:lifted-optimization}\label{ux5909ux63dbux3057ux305fux554fux984cux3092ux89e3ux304dux5143ux306eux5909ux6570ux3078ux623bux3059}

We use the quadratic-cost problem solved in \caseref{case:quadratic-minimum} to minimize the cost of a matrix. Here the matrix entries $u_1,u_2$ play the roles of the weights $x,y$ in that case. The cost of a feasible matrix is at least that of the corresponding weights. For every feasible choice of weights, a matrix can be constructed with exactly that cost. Once both facts are established, we can solve the problem in the weights and construct a matrix that attains the minimum of the original problem.

We first show that the quadratic cost of the weights is a lower bound on the matrix cost and that a matrix can attain the same value.

\caseheading[A16.1]{Passage Stating the Assumptions}

\begin{caseenglish}
Consider a real symmetric matrix \[
X=\begin{pmatrix}
1&u_1&u_2\\
u_1&y_{11}&y_{12}\\
u_2&y_{12}&y_{22}
\end{pmatrix}
=\begin{pmatrix}1&u^T\\u&Y\end{pmatrix}.
\] We require \(X\) to be positive semidefinite, meaning that
\(z^TXz\geq0\) for every real vector \(z\), and impose \(u_1+u_2=1\).
The objective is to minimize \(4y_{11}+y_{22}\).

For a scalar \(a\) and a two-component vector \(z\), \[
\begin{pmatrix}a\\z\end{pmatrix}^{T}
X\begin{pmatrix}a\\z\end{pmatrix}
=(a+u^Tz)^2+z^T(Y-uu^T)z.
\] Thus \(X\) is positive semidefinite exactly when \(S=Y-uu^T\) is
positive semidefinite. This matrix \(S\) is the Schur complement of the
upper-left entry.

In that case, \[
4y_{11}+y_{22}
=4u_1^2+u_2^2+4s_{11}+s_{22}
\geq4u_1^2+u_2^2.
\] For every \(u\), we can set \(Y=uu^T\), making \(S=0\) and attaining
equality. Hence the matrix problem has the same value as minimizing
\(4u_1^2+u_2^2\) under \(u_1+u_2=1\).
\end{caseenglish}

\passageref{A16.1} shows that for each feasible pair of weights, the matrix cost has a lower bound and that a matrix can attain that bound for the given pair. What remains is to find the pair of weights minimizing the quadratic cost $4u_1^2+u_2^2$. Using the minimizing pair in the earlier construction gives a matrix that satisfies the original constraints and attains the minimum. The next sentence compresses the calculation into a reference to a Gram matrix. We distinguish the original optimization variable $X$ from the Gram matrix formed from inner products of the vectors describing the constraints, then explain how the candidate is constructed and why it is optimal.

\caseheading[A16.2]{Passage under Review}

\begin{caseenglish}
The Gram matrix gives the optimizer and the value \(4/5\).
\end{caseenglish}

In \passageref{A16.2}, readers cannot see which vectors define the Gram matrix, why its inverse exists, or why the resulting candidate is optimal. At this point the task is to find the pair of weights. Start with the change of variables that converts $4u_1^2+u_2^2$ into an ordinary sum of squares, then give the steps in order.

\caseheading[A16.3]{Proposed Revision}

\begin{caseenglish}
Set \(v_1=2u_1\) and \(v_2=u_2\). The objective for the weights,
\(4u_1^2+u_2^2\), becomes \(\|v\|^2\), and the constraint becomes \[
e^Tv=1,\qquad e=(1/2,1)^T.
\] The Gram matrix of this one-vector family is the one-by-one matrix \[
H=[e^Te]=[5/4].
\] Because \(e\neq0\), \(H\) is positive definite and invertible. Define
the candidate \[
v_*=\frac{e}{e^Te}=(2/5,4/5)^T.
\] It is feasible because \(e^Tv_*=1\), and its cost is
\(\|v_*\|^2=4/5\).

To compare it with every feasible vector, write \(v=v_*+z\). Subtracting
the two constraint equations gives \(e^Tz=0\). Since \(v_*\) is a
multiple of \(e\), we also have \(v_*^Tz=0\). Therefore \[
\|v\|^2=\|v_*\|^2+\|z\|^2=4/5+\|z\|^2\geq4/5.
\] Thus the candidate attains the lower bound.
\end{caseenglish}

The Gram matrix $H$ in this example has a single entry, the inner product $e^Te$ of the constraint vector $e$ with itself. Since $e\ne0$, that entry is positive, and $e^Te$ can appear in the denominator of the candidate formula. Optimality then follows from orthogonality to the residual $z$. Naming the matrix or evaluating the candidate is insufficient to establish optimality. A general Gram matrix may be singular. For a family of several vectors, their linear independence ensures invertibility.

For the problem in the weights, we now have a lower bound and a candidate attaining it. To solve the matrix problem as well, we must use those weights to construct a matrix and check that it satisfies the original constraints.

\caseheading[A16.4]{Constructing a Matrix From the Optimal Weights}

\begin{caseenglish}
The inverse change of variables gives \[
u_*=(v_{*,1}/2,v_{*,2})=(1/5,4/5).
\] Choose \[
X_*=
\begin{pmatrix}1\\1/5\\4/5\end{pmatrix}
\begin{pmatrix}1&1/5&4/5\end{pmatrix}.
\] This matrix is positive semidefinite, has the required upper-left
entry and constraint, and has objective value \[
4(1/5)^2+(4/5)^2=4/5.
\] It therefore attains the same lower bound in the original matrix
problem.
\end{caseenglish}

\passageref{A16.4} uses the optimal weights to construct a matrix. It then verifies that the matrix satisfies the original constraints and has cost $4/5$. The lower bound holds for every feasible matrix, and this matrix attains it. The minimum in the original matrix problem is therefore also $4/5$.

In a separate problem with three variables, we now check whether eliminating a variable preserves the constraints. A component absent from the cost may still be needed to satisfy a constraint. Dropping it may change the problem.

\caseheading[A16.5]{Removing a Component Absent From the Cost}

\begin{caseenglish}
Consider the cost \(4x_1^2+x_2^2\) on \(\mathbb R^3\). It does not
penalize \(x_3\). If the constraint is \(x_1+x_2=1\), replacing \(x_3\)
by zero changes neither the cost nor the constraint. The problem may
therefore be restricted to the first two coordinates.

If the constraint is instead \(x_1+x_2+x_3=1\), the same restriction is
not valid. The point \((0,0,1)\) is feasible with cost zero, but its
projection \((0,0,0)\) is infeasible. Restricting to \(x_3=0\) would
give minimum \(4/5\), a different problem.
\end{caseenglish}

Under the first constraint in \passageref{A16.5}, setting the third component to zero preserves the cost and the constraint. Under the second constraint, the projected point is infeasible even though its cost is unchanged, and the minimum changes as well.

The support of the cost matrix $\operatorname{diag}(4,1,0)$ is the plane spanned by the first two coordinates. The restriction to this plane works when the constraint, as well as the cost, depends only on those coordinates. As in the earlier construction of the matrix from the weights, check that the transformed candidate satisfies the original constraints.

\end{bookcase}

\Needspace{10\baselineskip}
In \caseref{case:lifted-optimization}, the matrix constructed from the optimal weights satisfied the original constraints and attained the minimum of the transformed problem. In \caseref{case:finite-outputs}, we restore constraints disrupted by approximating the outputs and then check convergence of the costs.

\begin{bookcase}{Approximation by Finite-Valued Outputs and Restoration of the Constraints}\label{case:finite-outputs}\label{ux6709ux9650ux51faux529bux306eux8fd1ux4f3cux3068ux5236ux7d04ux306eux6b63ux78baux306aux56deux5fa9ux3092ux533aux5225ux3059ux308b}

Rounding the outputs to nearby values can change the mean or the response to the parameter. We find the discrepancies introduced by approximating with a finite set of values, restore the equality constraints by a correction, and then check convergence of the costs.

Let $P_0$ be the distribution of the observations at parameter zero, and let $E_0$ be expectation under that distribution. The two-component observation $Z$ satisfies $E_0[Z]=0$ and $|Z_i|\leq1$. In the model in Appendix~B.3, the $(i,j)$ entry of $E_0[ZU^T]$ is the rate of change of the mean of the $j$th component of the output $U$ with respect to the $i$th component of the parameter. The constraints requiring a zero mean and an identity response matrix are
\[
E_0[U]=0,\qquad E_0[ZU^T]=I_2
\]
As in Appendix~B.3, we consider square-integrable outputs $U$ that satisfy these constraints, so $E_0\|U\|^2<\infty$. The cost is $C(U)=E_0[U^TWU]$, with $W$ a fixed positive definite matrix.

Construct finite-valued outputs $V_m$ such that $E_0\|V_m-U\|^2\to0$. Approximation in this mean-square sense is called $L^2$ approximation. Define the mean and response of the approximation by
\[
a_m=E_0[V_m],\qquad R_m=E_0[ZV_m^T]
\]
Then $a_m\to0$ and $R_m\to I_2$. At a finite stage, the exact equalities $a_m=0$ and $R_m=I_2$ need not hold. This is why an additional correction is needed.

For sufficiently large $m$, the matrix $R_m$ is invertible, so we correct the output by setting
\[
\widetilde U_m=R_m^{-T}(V_m-a_m)
\]
The corrected mean is $E_0[\widetilde U_m]=0$. For the response, using $E_0[Z]=0$ gives
\[
E_0[Z\widetilde U_m^T]
=E_0[Z(V_m-a_m)^T]R_m^{-1}
=R_mR_m^{-1}=I_2.
\]
Right-multiplying the transpose of the output by $R_m^{-1}$ means multiplying the output itself by the inverse transpose $R_m^{-T}=(R_m^{-1})^T$. The equality constraints hold \textbf{exactly} at every sufficiently large $m$ for which the correction is defined.

After correction, $\widetilde U_m\to U$ still holds in $L^2$, and $C(\widetilde U_m)\to C(U)$. Thus the \textbf{infima} of the costs over all feasible outputs and over finite-valued feasible outputs agree. The finite-valued class need not have a minimizer.

Skipping the arguments for correction and convergence and concluding directly that approximation preserves the constraints would lead to the following gap.

\caseheading[A17.1]{Passage under Review}

\begin{caseenglish}
Approximate \(U\) by finite-valued outputs.
The constraints are preserved, so the two problems have the same
optimum.
\end{caseenglish}

\passageref{A17.1} claims that approximation itself preserves the constraints. The approximating outputs $V_m$ can violate the constraints, so we corrected them separately using $a_m$ and $R_m$. Equality of the infima also requires the costs after correction to approach the original cost. The explanation should distinguish those two steps.

\appendixref{sec:finite-outputs-derivation}{B.3} gives a probability model with an explicit density, the response and cost after rounding to four values, a detailed construction of the approximating sequence, and an example in which the minimum is not attained. The correction $\widetilde U_m=R_m^{-T}(V_m-a_m)$ used here corresponds to \ifcsname r@sec:finite-outputs-derivation\endcsname\passageref{A17.7}\else Passage~A17.7\fi{} in Appendix~B.3. The numerical values and convergence argument there show what the correction does.

\end{bookcase}

\subsection{Perspective 6: Purpose and Connections of Explanations}\label{ux5bfeux8c61ux3084ux64cdux4f5cux3092ux5c0eux5165ux3059ux308bux7406ux7531ux3092ux8aacux660eux3059ux308b}

The definitions can be correct and the calculations easy to follow, yet the reader may still be unable to tell why an object is used. Renaming the defined object or expanding a formula will not by itself answer that question. State what we want to determine, what difficulty arises with the original object, and how the new object addresses it.

\begin{bookcase}{Why Restrict the Input and Output to the Horizontal Axis?}\label{case:compression}\label{ux5165ux529bux3068ux51faux529bux3092ux6a2aux8ef8ux306bux9650ux308bux7406ux7531ux3092ux8aacux660eux3059ux308b}

We want to apply a transformation of the plane to a point on the horizontal axis and read only the horizontal component of the output. Because the output may lie off the axis, we project it back onto the axis after the transformation. With that purpose in view, we give a formula for the map that represents one step.

\caseheading[A18.1]{Passage Stating the Assumptions}

\begin{caseenglish}
Let \(V=\mathbb R^2\), and let \(U=\{(a,0):a\in\mathbb R\}\) be the
horizontal axis. Let \(i:U\to V\) be inclusion and \(P:V\to U\) be the
projection \(P(a,b)=(a,0)\). Let \(A:V\to V\) be linear.
\end{caseenglish}

The domains and codomains are now specified. The following formula defines the operation described at the start, which transforms an input on the horizontal axis and retains only the horizontal component of the output.

\caseheading[A18.2]{Passage That Needs No Revision}

\begin{caseenglish}
Define \(C_A=PAi:U\to U\).
\end{caseenglish}

\passageref{A18.2} is a concise definition that follows from the preceding maps and the purpose stated at the start. The purpose is already clear, so the definition can stand without repeating it. If the passage itself is to include the purpose, it can be written as follows.

\caseheading[A18.3]{Optional Revision Stating the Purpose}

\begin{caseenglish}
We want to describe inputs from the horizontal axis and read only the
horizontal component of the output. The map \(A\) may send such an input
outside \(U\), so we project its output back to \(U\). This gives \[
C_A=PAi:U\to U.
\] The operation describes one application of \(A\) followed by
projection.
\end{caseenglish}

\passageref{A18.3} connects the formula to the purpose already given in the preceding discussion. So far we have considered reading the horizontal component after one transformation. We now consider repeating the operation twice. The vertical component of the first output can contribute to the horizontal component after the next transformation. The next example checks whether we can discard the vertical component after each application.

\caseheading[A18.4]{Projecting at Each Step Versus Projecting After Two Transformations}

\begin{caseenglish}
For the coordinate swap \(A(a,b)=(b,a)\), the projected one-step output
is zero for every input from \(U\). Thus \(C_A=0\) and \(C_A^2=0\). But
\(A^2=I_V\), so \[
C_{A^2}=PA^2i=I_U.
\] Therefore \(C_A^2\neq C_{A^2}\). Projecting after every step discards
the vertical component that would return to the horizontal axis at the
next step.

For comparison, \(B(a,b)=(2a,3b)\) preserves \(U\). Its projected
restriction multiplies the horizontal coordinate by two, so \[
C_B^2=C_{B^2}.
\] More generally, preserving \(U\) is a sufficient condition for
agreement of these iterated restrictions.
\end{caseenglish}

In \passageref{A18.4}, projecting at the intermediate step changes the result for the coordinate swap. The two procedures agree for the transformation that preserves the horizontal axis. The counterexample establishes that such a projection can change the result of iteration. Distinguish the purpose of reading the horizontal component after one step from that of reproducing repeated applications of the original operation. Here, \emph{compression} means applying the operator to an input from the subspace and projecting the output back onto that subspace. The discussion of compression in prose concerns omitted explanations.

The formula and its purpose are connected once the text makes clear that the map is introduced to read the horizontal component after one transformation. If the map is also to be used for repeated applications, we need an additional argument that discarding a vertical component at an intermediate step does not affect a later horizontal component.
\end{bookcase}

\Needspace{10\baselineskip}
\caseref{case:compression} explained why a formula involving projection was introduced. In \caseref{case:equal-weight-direction}, we explain how choosing one direction for a group of binary strings lets us represent their probabilities together.

\begin{bookcase}{One Direction for the Probabilities of Strings With the Same Number of $1$s}\label{case:equal-weight-direction}\label{ux540cux3058ux5e73ux5747ux5024ux306bux5c5eux3059ux308bux5168ux7a7aux9593ux304bux3089ux7b49ux91cdux307fux306eux65b9ux5411ux3092ux9078ux3076ux7406ux7531ux3092ux793aux3059}

As in \caseref{case:dimension}, use one vector component for each binary string's probability. For independent coins with the same success probability, strings with the same number of $1$s have the same probability. The probabilities within each group can therefore be represented using a single common coefficient and one direction whose components within that group are equal.

\caseheading[A19.1]{Passage Stating the Assumptions}

\begin{caseenglish}
Let \(\Omega_m=\{0,1\}^m\), \(m\geq1\), and let \(b_x\) be the standard
basis vector for string \(x\) in \(V_m=\mathbb R^{\Omega_m}\). Define
its sample mean, the first sample moment, by \[
\Phi_m(x)=\frac1m\sum_{j=1}^m x_j.
\] For an occurring value \(z\), let \[
F_z=\{x:\Phi_m(x)=z\},\qquad N_z=|F_z|>0.
\] Define \[
v_z=\sum_{x\in F_z}b_x,\qquad
e_z=\frac{v_z}{\sqrt{N_z}},\qquad
K_z=\operatorname{span}\{e_z\}.
\] Call \(K_z\) the moment sector at \(z\).
\end{caseenglish}

The space $K_z$ is defined as the span of a single nonzero vector $e_z$. The next sentence gives the dimension that follows from this definition.

\caseheading[A19.2]{Passage That Needs No Revision}

\begin{caseenglish}
The moment sector \(K_z\) is one-dimensional.
\end{caseenglish}

\passageref{A19.2} follows from the definition and can stand as written. The space spanned by all basis vectors in a fiber has dimension $N_z$. That difference is no reason to redefine the chosen space to have dimension $N_z$.

At the start, we used equality of string probabilities within each group to explain the choice of one direction. The following expansion shows why that choice works and leaves the claim of one-dimensionality intact.

\caseheading[A19.3]{Why One Direction Suffices}

\begin{caseenglish}
The full span of the basis vectors in \(F_z\) has dimension \(N_z\). We
select only its equal-weight direction because the vectors under study
have the same coefficient at every string in a fiber. If that common
coefficient is \(a_z\), then \[
\begin{aligned}
\sum_{x\in\Omega_m}a_{\Phi_m(x)}b_x
&=\sum_z a_z\sum_{x\in F_z}b_x\\
&=\sum_z a_z\sqrt{N_z}\,e_z.
\end{aligned}
\] Thus one direction per fiber suffices for these vectors. The factor
\(\sqrt{N_z}\) comes from normalization and must be retained.
\end{caseenglish}

\passageref{A19.3} shows that when the coefficients agree throughout a fiber, the contribution of that fiber can be expressed by a single coefficient multiplying $e_z$. This connects the choice of direction explained at the start to the expansion of the vector. The normalization factor $\sqrt{N_z}$ must be kept.

For two coins, first note that $01$ and $10$ have the same probability. Looking only at these two strings shows why their two components can be represented by one direction.

\caseheading[A19.4]{Example With Two Coins}

\begin{caseenglish}
For \(m=2\), the fibers are \[
F_0=\{00\},\qquad F_{1/2}=\{01,10\},\qquad F_1=\{11\}.
\] In particular, \[
e_{1/2}=(b_{01}+b_{10})/\sqrt2.
\] The full fiber span at \(1/2\) is two-dimensional, while \(K_{1/2}\)
is a line.

For independent coins with probability \(0<p<1\) of one, the probability
vector is \[
\alpha_p
=(1-p)^2b_{00}+p(1-p)b_{01}
+p(1-p)b_{10}+p^2b_{11}.
\] The two middle coefficients are equal, so \[
\alpha_p
=(1-p)^2e_0+\sqrt2\,p(1-p)e_{1/2}+p^2e_1.
\] This is why the equal-weight direction suffices for this family.

The probability that the sample mean equals \(1/2\) is \(2p(1-p)\). This
is different from the coefficient \(\sqrt2\,p(1-p)\) in the
orthonormal-basis expansion.
\end{caseenglish}

The two components for $01$ and $10$ have been combined along one direction. The coefficient along that direction differs from the probability that the sample mean takes the corresponding value. Here the normalization of \(e_z\) gives it Euclidean norm \(1\). The components of the probability vector \(\alpha_p\) sum to \(1\). This normalization leaves its Euclidean norm unspecified. Keep the two kinds of normalization distinct.

One direction is enough for each group. We now find the dimension of the space obtained by combining those directions. The groups have no strings in common, so the directions $e_z$ are mutually orthogonal. Thus \[
K=\bigoplus_z K_z
\]
Since every sample mean $0,1/m,\ldots,1$ occurs, this space has dimension \(m+1\). For \(m\ge2\), it is smaller than the full space of dimension \(2^m\). For \(m=1\), every fiber has a single element, so \(K\) is the whole space.

We next ask whether the chosen directions can also represent vectors with unequal coefficients at strings with the same sample mean. The following passage checks this using a vector with a nonzero component only at \(01\).

\caseheading[A19.5]{How General Vectors Differ}

\begin{caseenglish}
The reduction applies only to vectors with coefficients constant on each
fiber. For \(F_{1/2}=\{01,10\}\), the vectors \(b_{01}\) and \(b_{10}\)
span a plane. The vector \(b_{01}\) lies in that plane, outside the
equal-weight line spanned by \(b_{01}+b_{10}\). If \(N_z=1\), the full
fiber span and the selected line coincide.
\end{caseenglish}

In \passageref{A19.5}, $F_{1/2}$ is the set of strings $01$ and $10$. The basis vectors $b_{01}$ and $b_{10}$ span a plane, while the equal-weight line consists of vectors with the same coefficient on both. Thus $b_{01}$ lies in the plane but outside that line. What we have shown is that the probability vectors of independent coins with a common success probability belong to $K$. To show that the linear span of this family equals all of $K$ would require a further proof.

One direction suffices because strings in the same group have equal probabilities. Orthogonality gives the dimension of the space obtained by combining the directions from different groups. Check that the explanation connects these two points and distinguishes the sum of the probability vector's components from the norm of the direction vector. The same explanation applies to a group with only one string.

\end{bookcase}

\subsection{Perspective 7: Hierarchy and Placement}\label{ux4e00ux3064ux306eux554fux3044ux306bux7b54ux3048ux308bux8aacux660eux3092ux307eux3068ux3081ux308b}

Even when all the necessary definitions and proofs are present, readers may have to reconstruct the argument if the path through them is broken. To improve the arrangement, first identify the question the explanation answers. Read together the preparations, estimates, and applications needed to answer that question, then decide where to put the details of any self-contained proofs.

\begin{bookcase}{Approximation by Independent Fair Coins as the Sequence Length Grows}\label{case:coin-mixture}\label{ux5217ux3092ux9577ux304fux3059ux308bux3068ux304dux4f55ux3092ux4e00ux7dd2ux306bux8a55ux4fa1ux3059ux308bux5fc5ux8981ux304cux3042ux308bux304b}

We generate a binary sequence of length $n$ and ask whether the joint law of its first $k$ coordinates can be approximated by the law of independent fair coin tosses. In particular, we allow $k$ to grow with $n$. We separately bound the dependence between coordinates caused by copying a coin outcome at a fixed label and the discrepancy of each label's coin probability from $1/2$. We then give a condition under which both bounds become small.

In this case, we combine the two estimates to obtain the conclusion. \caseref{case:distribution-layout} generalizes the reference distribution and considers the order of the derivation and application. Appendix~B gives the calculation in detail. We begin with an example where fair marginals leave the independence of the full sequence undecided.

\caseheading[A20.1]{Passage Stating the Assumptions}

\begin{caseenglish}
For each integer \(n\geq2\), generate a sequence of \(n\) binary
outcomes. First choose a label \(y\in\{-1,+1\}\), with equal
probabilities, and set \[
q_{n,y}=\frac12+\frac{y}{4\sqrt n}.
\] Conditional on this label, generate the sequence in one of two ways.
With probability \(1-1/n\), use independent coins, each giving one with
probability \(q_{n,y}\). With probability \(1/n\), draw one coin with
that probability and copy its outcome to all \(n\) positions. Inspect
only the first \(k\) positions, where \(1\leq k\leq n\).

Let \(Q_q^{(k)}\) be the distribution of \(k\) independent coins with
probability \(q\) of one. Let \(J_q^{(k)}\) assign probability \(q\) to
the all-one sequence and probability \(1-q\) to the all-zero sequence.
For a fixed label, the inspected sequence has law \[
P_{n,y}^{(k)}
=(1-1/n)Q_{q_{n,y}}^{(k)}+(1/n)J_{q_{n,y}}^{(k)}.
\] Each coordinate still has probability \(q_{n,y}\) of being one.
Average the two labels to obtain \[
\overline P_n^{(k)}
=\frac12P_{n,-1}^{(k)}+\frac12P_{n,+1}^{(k)}.
\] We compare this law with \(Q_{1/2}^{(k)}\), the distribution of
independent fair coins.

Every one-coordinate marginal of \(\overline P_n^{(k)}\) is already
fair. The joint law need not be a product, because the label and the
shared-coin choice apply to all positions.
\end{caseenglish}

Here $n$ is the length of the generated sequence, and $k$ is the length of the segment under study. The same label and the same choice of generation method are shared across all positions.

To see how these shared choices can leave the coordinates dependent, calculate the probability that two coordinates are both $1$.

\caseheading[A20.2]{Fair Marginals and Dependence Between Coordinates}

\begin{caseenglish}
Even though averaging the two labels makes each single coin fair, two
retained coins need not be independent. Put \(\delta=1/(4\sqrt n)\).
Fix a label and write \(q=1/2\pm\delta\) for the probability of outcome
\(1\) for a single coin under that label. The probability that both coins
give \(1\) under that label is \[
(1-1/n)q^2+(1/n)q.
\] Averaging the two labels gives \[
\Pr(11)=\frac14+\frac{5}{16n}-\frac{1}{16n^2}.
\] Independent fair coins would give \(1/4\). There are two
contributions to the difference: the shared label contributes
\(\delta^2=1/(16n)\), and the branch that copies one coin contributes
\(1/(4n)-1/(16n^2)\). Having fair one-coordinate marginals therefore
does not settle the comparison of the whole retained sequence.
\end{caseenglish}

In \passageref{A20.2}, each coordinate is fair, yet the probability that two coordinates are both $1$ differs from the independent case. For two coordinates, the formula shows the difference directly. When retaining $k$ coordinates, we need an estimate for how the discrepancy scales with the number of coordinates. We measure the discrepancy between the joint distributions by relative entropy $D$ and separately bound dependence within each label and the discrepancy of each label's coin probability from $1/2$.

\caseheading[A20.3]{Quantity Used for the Comparison}

\begin{caseenglish}
For finite distributions, define the relative entropy by \[
D(P\|Q)=\sum_xP(x)\log\frac{P(x)}{Q(x)}.
\] Use natural logarithms and assign value zero to terms with
\(P(x)=0\). All product reference laws used below have strictly positive
probabilities. Relative entropy is nonnegative and equals zero when the
two laws coincide; we will use its convergence to zero as the
approximation criterion.
\end{caseenglish}

We use convergence of this relative entropy to zero as the criterion for approximating the joint law of the first $k$ coordinates by that of $k$ independent fair coins. Does the following explanation, which discusses convergence at individual coordinates, establish the conclusion when $k$ grows as well?

\caseheading[A20.4]{Passage under Review}

\begin{caseenglish}
The copy probability tends to zero, and each conditional marginal
probability tends to \(1/2\). Therefore the retained sequence approaches
independent fair coins.
\end{caseenglish}

The two convergence statements in \passageref{A20.4} do not establish the conclusion when $k$ grows. If the estimate for dependence within a label, the discrepancy of the coin probabilities from $1/2$, and the condition on $k$ are given in different places, the reader has to assemble them and draw the conclusion. A rephrasing alone leaves that work to the reader. Put both estimates and the condition together in one explanation.

\Needspace{9\baselineskip}
The upper bound for a general reference distribution is derived in Appendix~B.4.2--B.4.3. \passageref{A21.7} in Appendix~B.4.4 shows how to substitute the fair-coin probability $t=1/2$ into that bound.

\caseheading[A20.5]{Proposed Revision}

\begin{caseenglish}
Applying the general bound from Appendix~B.4.2--B.4.3 with \(t=1/2\),
as in \hyperlink{passage:A21.7}{Passage~A21.7}, gives \[
D(\overline P_n^{(k)}\|Q_{1/2}^{(k)})
\leq\frac{(k-1)\log2}{n}+\frac{k}{4n}.
\] The first term bounds dependence caused by copying a coin outcome at
a fixed label. For each label, take the relative entropy from its
one-coordinate law to the fair-coin law. The second term bounds the
average of these relative entropies, weighted by the label probabilities
and multiplied by \(k\). Both terms vanish when \(k/n\to0\). This is a
sufficient condition supplied by the bound.
\end{caseenglish}

The first term in \passageref{A20.5} bounds dependence caused by copying at a given label. The second bounds $k$ times the weighted average of the relative entropies from each label's one-coordinate law to the fair-coin law. The weights are the label probabilities. When $k=o(n)$, that is, when $k/n\to0$, both terms on the right-hand side tend to zero. This gives a sufficient condition for convergence. The bound does not identify the largest possible growth rate of $k$ or give a necessary condition.

The explanation goes beyond fairness of a single coordinate by giving both estimates and the condition on $k$ needed to compare the joint law of the first $k$ coordinates. Appendix~B.4.4 considers the additional estimates needed when the reference distribution or the acceptance condition changes.

\end{bookcase}

\Needspace{10\baselineskip}
In \caseref{case:coin-mixture}, we compared with independent fair coins. In \caseref{case:distribution-layout}, we allow a more general reference distribution and compare two orders for presenting the common derivation and a particular application.

\begin{bookcase}{Derivation for a General Reference Distribution and Application to a Particular One}\label{case:distribution-layout}

We compare two ways of presenting a bound that uses the relative entropy of each label's coin law from a reference coin law. \appendixpassageref{sec:comparison-estimate-derivation}{A21.2} first presents the bound for $t_*$, the reference probability used in the application, without specifying its numerical value. The proof in Appendix~B.4.2--B.4.3 uses an arbitrary reference probability $t$. Here we first derive the same bound for an arbitrary $t$ and then apply a version with a squared-difference bound to a concrete reference probability.

First specify the distributions to be compared and the coin probability used for the comparison.\phantomsection\label{ux6bd4ux8f03ux306eux8a2dux5b9a}

For each of finitely many labels \(y\), let \(q_y\in(0,1)\) be the coin probability and \(w_y\) a nonnegative weight, with \(\sum_y w_y=1\). Let \(Q_q^{(k)}\) be the joint law of $k$ independent binary variables with probability $q$ of $1$. Let \(J_q^{(k)}\) be the law obtained by copying a single Bernoulli outcome to \(k\) positions. For \(n\geq2\) and \(1\leq k\leq n\), set
\[
P_y=(1-n^{-1})Q_{q_y}^{(k)}+n^{-1}J_{q_y}^{(k)},\qquad
\overline P=\sum_yw_yP_y
\]
Write $\operatorname{Ber}(q)$ for the binary law that takes the value $1$ with probability $q$, and $D(P\|Q)$ for relative entropy with natural logarithms. For now, use an arbitrary \(t\in(0,1)\) for the reference law.

Having defined the distributions, we proceed from a bound for a single label to a bound for the mixture over labels.\phantomsection\label{ux4e00ux3064ux306eux30e9ux30d9ux30ebux3068ux6df7ux5408ux5206ux5e03ux3092ux9806ux306bux8a55ux4fa1ux3059ux308b}

For a law \(P\) with one-coordinate marginal \(\operatorname{Ber}(q)\) at every position, splitting the logarithm of the product law into its coordinate terms gives
\[
D(P\|Q_t^{(k)})
=D(P\|Q_q^{(k)})+kD(\operatorname{Ber}(q)\|\operatorname{Ber}(t))
\]
The identity holds without independence of the coordinates under \(P\). Apply it to \(P_y\) and use convexity of relative entropy to average over the labels. This gives
\[
D(\overline P\|Q_t^{(k)})\leq
\sum_yw_yD(P_y\|Q_{q_y}^{(k)})
+k\sum_yw_yD(\operatorname{Ber}(q_y)\|\operatorname{Ber}(t))
\]
The mixture's relative entropy is bounded by the average of the label-wise values. Convexity gives an inequality here, and \textbf{equality} need not hold.

The mixture bound has two terms. To bound the first term, return to one fixed label $y$ and use convexity of relative entropy on the two components of $P_y$. One component of $P_y$ is the reference law $Q_{q_y}^{(k)}$ itself and contributes zero. Hence
\[
D(P_y\|Q_{q_y}^{(k)})\le n^{-1}D(J_{q_y}^{(k)}\|Q_{q_y}^{(k)}).
\]
We use the following two formulas for this estimate and for the second term. Here $H(q)=-q\log q-(1-q)\log(1-q)$ is the entropy of the binary distribution. \[
\begin{aligned}
D(J_q^{(k)}\|Q_q^{(k)})&=(k-1)H(q)\leq(k-1)\log2,\\
D(\operatorname{Ber}(q)\|\operatorname{Ber}(t))&\leq\frac{(q-t)^2}{t(1-t)}.
\end{aligned}
\] These estimates give
the following upper bound.
\begin{equation}\label{eq:comparison-upper-bound}
D(\overline P\|Q_t^{(k)})
\leq \frac{(k-1)\log 2}{n}
+\frac{k}{t(1-t)}\sum_y w_y(q_y-t)^2
\end{equation}
The first term controls dependence due to copying at a fixed label. The second controls the discrepancy of the coin probabilities $q_y$ from the reference probability $t$. The derivation makes no assumption that \(t\) is optimal. Appendix B.4.2--B.4.3 gives the intermediate convexity and logarithm calculations.

The bound holds for the reference distribution \(Q_t^{(k)}\) for every \(t\in(0,1)\). We now choose one suited to the application and examine what follows for that choice.\phantomsection\label{ux5fdcux7528ux306eux6bd4ux8f03ux5148ux3092ux9078ux3076}

For example, for the two labels \(y=\pm1\) in \caseref{case:coin-mixture}, take \(w_{-1}=w_{+1}=1/2\) and \(q_{n,y}=1/2+y/(4\sqrt n)\). Substituting \(t_*=1/2\) in the general bound gives
\[
D(\overline P_n^{(k)}\|Q_{1/2}^{(k)})
\leq \frac{(k-1)\log2}{n}+\frac{k}{4n}
\] The right-hand side tends to zero when \(k=o(n)\).

For this application, we chose $t_*=1/2$ and estimated how close each label's coin probability is to $1/2$. Other applications also require showing that the weighted average $\sum_yw_y(q_y-t_*)^2$ is small enough after substituting the reference probability. If acceptance depends only on the label and has positive probability, the law $P_y$ within each accepted label is unchanged. Replace the mixture weights by the normalized label probabilities conditional on acceptance. Appendix~B.4.4 explains what else to check when the reference probability varies with $n$ or only some labels are accepted. For example, \appendixpassageref{sec:comparison-estimate-derivation}{A21.10} shows that an acceptance condition of $(q_y-1/2)^2\leq\log n/n$ does not ensure that the mean square discrepancy after acceptance is $O(1/n)$.

Deriving the general bound first lets us reuse the dependence estimate when the reference changes. Each application then estimates the second term for its chosen reference. \appendixpassageref{sec:comparison-estimate-derivation}{A21.2} presents the full upper bound before its derivation. The second term uses the relative entropies for the individual label-specific coin laws. In Appendix~B.4.3, the paragraph after \passageref{A21.5} gives the same bound as a result of the derivation. \passageref{A21.6} then bounds the second term by squared differences. Each application substitutes its reference probability separately.

\appendixref{sec:comparison-estimate-derivation}{B.4} gives the detailed derivation and an English example that presents the bound first.

\end{bookcase}

\Needspace{10\baselineskip}
In \caseref{case:distribution-layout}, we compared two ways to order a derivation and its application. In \caseref{case:moved-proof}, we check whether readers can still find the assumptions and the proof from the point of application after a proof has been moved.

\begin{bookcase}{Checking Assumptions and References After Moving a Proof}\label{case:moved-proof}\label{ux79fbux52d5ux5f8cux3082ux4eeeux5b9aux3068ux6839ux62e0ux3078ux305fux3069ux308cux308bux6848ux5185ux306bux3059ux308b}

When moving an explanation, preserve the formulas and the names used in references, and check that readers can reach the assumptions and proof. Here we move a short proof from the main text to an appendix and identify which directions to the reader need revision.

\caseheading[A22.1]{Full Text Before the Move}

\begin{caseenglish}
Assumptions A. The weights \(u_1,u_2\) are real and satisfy
\(u_1+u_2=1\).

Lemma L. Under Assumptions A, the cost \(C=4u_1^2+u_2^2\) satisfies
\(C\geq4/5\), with equality exactly at \((u_1,u_2)=(1/5,4/5)\).

Proof. Substituting \(u_2=1-u_1\) gives \(C=5(u_1-1/5)^2+4/5\). The
square is nonnegative and is zero exactly at \(u_1=1/5\).

Application. By the proof above, the minimum cost is \(4/5\), attained
at \((1/5,4/5)\).
\end{caseenglish}

In \passageref{A22.1}, the assumptions, lemma, proof, and application appear in order, so \emph{proof above} points to the right place. The next version moves the proof to the appendix and states the value $u_2=4/5$ explicitly at the end of the proof. The application sentence remains in its original position and uses the original wording.

\caseheading[A22.2]{Full Text After Moving the Proof, Before Updating the Reference}

\begin{caseenglish}
Main text.

Assumptions A. The weights \(u_1,u_2\) are real and satisfy
\(u_1+u_2=1\).

Lemma L. Under Assumptions A, the cost \(C=4u_1^2+u_2^2\) satisfies
\(C\geq4/5\), with equality exactly at \((u_1,u_2)=(1/5,4/5)\).

Application. By the proof above, the minimum cost is \(4/5\), attained
at \((1/5,4/5)\).

Appendix A. Proof of Lemma L.

Substituting \(u_2=1-u_1\) gives \(C=5(u_1-1/5)^2+4/5\). The square is
nonnegative and is zero exactly at \(u_1=1/5\), which determines
\(u_2=4/5\).
\end{caseenglish}

\passageref{A22.2} still contains both the lemma and its proof, but the proof no longer precedes the application sentence. In the new arrangement, \emph{proof
above} points to the wrong place. Revise the reference so that readers can identify the result being applied and locate its proof.

\caseheading[A22.3]{Proposed Revision of the Application Sentence}

\begin{caseenglish}
Apply Lemma L to real weights satisfying \(u_1+u_2=1\). The minimum cost
is \(4/5\), attained at \((1/5,4/5)\). The proof of the lemma is given
in Appendix A.
\end{caseenglish}

The revision names the lemma being applied and gives the location of its proof. Lemma L and Appendix A refer to the lemma and proof in the preceding example. Moving the proof made \emph{proof above} inaccurate even though the result and its assumptions stayed the same.

This example shows how to check whether the conditions of application and the proof can both be traced from each point of use after a move.

To recheck a move, match the old and new locations and check what each reference points to, the conditions under which the result applies, and the accuracy of directions such as \emph{above} and \emph{below}. If assumptions are collected elsewhere, preserve a route back to them from the application. A brief statement of the conditions needed at the point of use can suffice in place of repeating the whole proof.

\end{bookcase}

\paragraph{Cases in the Main Text and Perspective 7}
In \caseref{sec:reconstruction-trial} (Section~9.3), the original passage concluded stable reconstruction before explaining the setup. To assess that conclusion, readers need to know what is to be reconstructed, which operation is used, and what counts as stability. The revision puts those definitions before the conclusion, changing the order in which readers receive the information they need.

In \caseref{case:rld} (Section~10.1), the optimization used in two criteria was originally placed under the proof of one of them. Placing the optimization before both criteria as shared preparation lets readers trace its use from both the headings and the text. Perspective~7 checks when readers encounter a definition, where it sits in the hierarchy of headings, and which arguments it appears to apply to.

\subsection{Perspective 8: Syntax, Formulas, and Presentation}\label{ux6587ux6570ux5f0fux53c2ux7167ux306eux3064ux306aux304cux308aux3092ux76f4ux3059}

When developing an explanation, also check the form of its sentences and how its references guide readers. The presence of an English verb or a reference number is only part of the check. Determine whether readers can tell what is asserted under the conditions, what role each formula plays, and what information the reference supplies.

\begin{bookcase}{A Formula That States a Conclusion and a Sentence That Omits It}\label{case:sentence-math}\label{ux6570ux5f0fux304cux6587ux3092ux5b8cux6210ux3059ux308bux5834ux5408ux3068ux7d50ux8ad6ux304cux629cux3051ux308bux5834ux5408ux3092ux5206ux3051ux308b}

An English verb by itself is an unreliable test of whether a sentence containing a formula is complete. Check what the sentence asserts under its stated conditions.

\caseheading[A23.1]{Passage Stating the Assumptions}

\begin{caseenglish}
Let \(f:\mathbb R\to\mathbb R\) be real-linear and satisfy \(f(1)=2\).
We want to find \(f(x)\) for every real \(x\).
\end{caseenglish}

We have identified the function whose values are sought and the linearity condition we can use. First consider a sentence in which the formula itself states the conclusion.

\caseheading[A23.2]{Passage That Needs No Revision}

\begin{caseenglish}
For every \(x\in\mathbb R\), \(f(x)=2x\).
\end{caseenglish}

In \passageref{A23.2}, the formula states the value of $f(x)$. The sentence is complete even though it contains no ordinary English verb.

Like \passageref{A23.2}, the next English passage begins by quantifying over all real numbers. Check whether it also states what holds for them.

\caseheading[A23.3]{Passage under Review}

\begin{caseenglish}
For every \(x\in\mathbb R\), by linearity.
\end{caseenglish}

\passageref{A23.3} specifies that the statement is to hold for all real numbers and includes a phrase suggesting a justification. It leaves out what actually holds. To repair the passage, use linearity and $f(1)=2$ from the setup to state the conclusion. Those premises provide the grounds for the added conclusion.

\caseheading[A23.4]{Proposed Revision}

\begin{caseenglish}
For every \(x\in\mathbb R\), linearity gives \[
f(x)=f(x\cdot1)=xf(1)=2x.
\]
\end{caseenglish}

The revision shows the calculation using linearity and concludes that $f(x)=2x$. If an excerpt gives neither the meaning of $f$ nor the value of $f(1)$, the result $2x$ cannot be supplied from that excerpt alone. The definition “Let
\(f(x)=2x\)” serves a different purpose from a sentence calculating the value of a linear map already given.

So far we have checked whether a sentence states a conclusion. Even when the conclusions are present, splitting a sentence can make it unclear which conditions apply to one of them. The next example states a lower bound and an upper bound in separate sentences.

\caseheading[A23.5]{Bounds and Conditions After Splitting a Sentence}

\begin{caseenglish}
Fix \(a>0\) and \(b\in[0,1]\). Set \(u=b/a\). Since \(b\geq0\) and
\(a>0\), we have \(u\geq0\). Since \(b\leq1\) and \(a>0\), we also have
\(u\leq1/a\).
\end{caseenglish}

In \passageref{A23.5}, \(a>0\) and \(b\in[0,1]\) remain the setting for both conclusions after the sentence is split. Shortening the sentences still requires preserving \(b\le1\) for the claim \(u\le1/a\). The purpose of the repair is to make the conditions, operation, reasoning, and conclusion easy to follow. Increasing the number of sentences alone does not accomplish that.
\end{bookcase}

\Needspace{10\baselineskip}
In \caseref{case:sentence-math}, we checked what a sentence containing a formula asserts. In \caseref{case:reference-direction}, we check whether a sentence's directions agree with the actual location of the formula it cites.

\begin{bookcase}{What a Reference Points to and Where It Appears}\label{case:reference-direction}\label{ux53c2ux7167ux5148ux304cux6b63ux3057ux304fux3066ux3082ux524dux5f8cux306eux6848ux5185ux304cux8aa4ux308bux5834ux5408ux304cux3042ux308b}

We give two formulas and check whether the later reference to them uses \emph{later} correctly. The equation numbers are local to this case.

\caseheading[A24.1]{Passage Stating the Assumptions}

\begin{caseenglish}
Let \(x,y\) be real weights satisfying \(x+y=1\). The cost is \[
C=4x^2+y^2. \tag{C1}
\] Set \(u=2x\), \(v=y\). Then \[
C=u^2+v^2. \tag{C2}
\] The constraint becomes \(u/2+v=1\).
\end{caseenglish}

Both cost formulas have now been given. Consider what happens when the following sentence comes after them.

\caseheading[A24.2]{Passage under Review}

\begin{caseenglish}
The original and transformed costs are given later in Eqs. (C1) and
(C2).
\end{caseenglish}

\passageref{A24.2} gives the correct numbers and refers to the intended formulas, Eqs.~(C1) and~(C2). Both equations precede the sentence, so only \emph{later} is inaccurate. Removing that word retains the same references.

\caseheading[A24.3]{Proposed Revision}

\begin{caseenglish}
The original and transformed costs are given in Eqs. (C1) and (C2).
\end{caseenglish}

The revision cites the same two equations and removes the incorrect \emph{later}. Check separately that the equation numbers display correctly, that each reference gives the needed formula, and that any direction accurately describes its position. Displaying two short formulas together can be useful when comparing them is the point of the discussion.

\end{bookcase}

\subsection{Perspective 9: Benefits of Naming and Abstraction}\label{ux540dux79f0ux3068ux62bdux8c61ux7684ux306aux8868ux73feux3092ux4f7fux3046ux4fbfux76caux3092ux78baux304bux3081ux308b}

Even when a term is defined, ask whether its role justifies the effort readers spend remembering it. Removing a name merely because it is abstract can also remove a concept needed for comparison or reuse. We compare explanations that use names with explanations that state the operations or identities directly.

\begin{bookcase}{Naming a Condition Versus Stating It Directly}\label{case:naming}\label{ux540dux79f0ux3092ux899aux3048ux308bux4fbfux76caux3068ux76f4ux63a5ux6761ux4ef6ux3092ux8ff0ux3079ux308bux6848ux3092ux6bd4ux3079ux308b}

A defined name does not always serve a purpose that justifies the effort of remembering it. Here we give a temporary name to a nonnegativity condition used in just one inequality.

\caseheading[A25.1]{Passage Stating the Assumptions}

\begin{caseenglish}
Let \(f:[0,1]\to\mathbb R\) satisfy \(f(x)\geq0\) for every
\(x\in[0,1]\). We want to bound \(1/(1+f(x))\) on this interval.
\end{caseenglish}

To obtain the upper bound, we use the fact that the denominator is at least $1$. We compare two explanations, beginning with one that gives the nonnegativity condition a new name.

\caseheading[A25.2]{Explanation Using a Name}

\begin{caseenglish}
Call this nonnegativity property Condition P. By Condition P, the
denominator \(1+f(x)\) is at least one for \(x\in[0,1]\). Hence \[
\frac1{1+f(x)}\leq1\qquad(x\in[0,1]).
\]
\end{caseenglish}

In \passageref{A25.2}, \emph{Condition P} is defined immediately before it is used. The question is whether the name helps readers compare the condition with another assumption or use it again. If it serves only this one inequality, stating the condition directly can save readers a step.

\caseheading[A25.3]{Direct Statement}

\begin{caseenglish}
Because \(f(x)\geq0\) on \([0,1]\), the denominator \(1+f(x)\) is at
least one. Hence \[
\frac1{1+f(x)}\leq1\qquad(x\in[0,1]).
\]
\end{caseenglish}

Both explanations use nonnegativity of $f$ to show that the denominator is at least $1$ and obtain an upper bound on the same domain. The direct statement gives the nonnegativity condition where it is used. The named version requires readers to consult the definition of Condition P to obtain the same condition. A name used only once can still identify a long list of assumptions or help readers compare the result with another one. Concepts such as a Lagrangian or a Gram matrix also warrant separate consideration when they support a construction or can be reused.
\end{bookcase}

\Needspace{10\baselineskip}
In \caseref{case:naming}, we asked whether a name makes an explanation more concise. In \caseref{case:lagrangian}, we compare introducing an auxiliary function to derive a lower bound with deriving the bound directly from the constraint.

\begin{bookcase}{Deriving a Bound With a Lagrangian or Directly From the Constraint}\label{case:lagrangian}\label{lagrangianux3092ux4f7fux3046ux8aacux660eux3068ux5236ux7d04ux304bux3089ux76f4ux63a5ux5c0eux304fux8aacux660eux3092ux6bd4ux8f03ux3059ux308b}

We use the same quadratic optimization problem to examine what a defined concept contributes to an explanation. In \caseref{case:quadratic-minimum}, we obtained the minimum by completing the square. Here we write its weights $x,y$ as $u_1,u_2$. We compare deriving a lower bound by defining an auxiliary function with deriving the same bound from the objective and constraint. Here the Lagrangian illustrates a defined auxiliary function, and both accounts give the grounds for the calculation.

\caseheading[A26.1]{Derivation of a Lower Bound by Defining the Lagrangian}

\begin{caseenglish}
For the problem of minimizing \(C=4u_1^2+u_2^2\) subject to
\(u_1+u_2=1\), define the Lagrangian \[
\mathcal L(u_1,u_2,\lambda)
=4u_1^2+u_2^2+\lambda(1-u_1-u_2),
\qquad \lambda\in\mathbb R.
\] The multiplier term vanishes at every feasible pair, so
\(\mathcal L=C\) there. For a fixed \(\lambda\), let \[
g(\lambda)=\inf_{u_1,u_2\in\mathbb R}\mathcal L(u_1,u_2,\lambda).
\] The infimum here is taken over all real pairs, without imposing the
original constraint. Therefore every feasible pair has
\(C\geq g(\lambda)\).

Completing the squares gives \[
\mathcal L
=4(u_1-\lambda/8)^2+(u_2-\lambda/2)^2
+\lambda-\frac{5\lambda^2}{16}.
\] Both squares can be zero simultaneously, so \[
g(\lambda)=\lambda-\frac{5\lambda^2}{16}.
\] For \(\lambda=8/5\), this gives the lower bound \(C\geq4/5\). The
feasible pair \((1/5,4/5)\) attains the bound.
\end{caseenglish}

\passageref{A26.1} first defines the auxiliary function called the Lagrangian and then defines \(g\) by taking its infimum. Since $\mathcal L=C$ at feasible points of the original problem, the infimum of $\mathcal L$ over the unconstrained domain is a lower bound for the original problem. The explanation needs both the definitions and the relationship between the two problems.

The same calculation can be given directly from the original cost expression without naming an auxiliary function.

\caseheading[A26.2]{Derivation of the Lower Bound Directly From the Constraint}

\begin{caseenglish}
For any feasible pair, \(1-u_1-u_2=0\). Hence, for every real
\(\lambda\), \[
\begin{aligned}
C
&=4u_1^2+u_2^2+\lambda(1-u_1-u_2)\\
&=4(u_1-\lambda/8)^2+(u_2-\lambda/2)^2
+\lambda-\frac{5\lambda^2}{16}\\
&\geq\lambda-\frac{5\lambda^2}{16}.
\end{aligned}
\] Taking \(\lambda=8/5\) gives \(C\geq4/5\). The feasible weights
\(u_1=1/5,\ u_2=4/5\) make both squares zero, so the minimum is \(4/5\).
\end{caseenglish}

The direct derivation in \passageref{A26.2} preserves the bound for general \(\lambda\), the bound at \(\lambda=8/5\), and its attainment. The calculation also works the same way in both versions. Each adds a multiplier times an expression that vanishes under the constraint. Both versions establish the same mathematical result.

The two explanations ask readers to follow different objects in a different order. The first defines $\mathcal L$, defines its unconstrained infimum $g$, and relates it back to the original cost $C$. The direct version starts with the formula for $C$ and shows in succession where the constraint and nonnegativity are used. If the lower bound is the only goal, the direct version spares readers from tracking an auxiliary function. If a later argument maximizes $g$ or compares dual relationships across different problems, defining the Lagrangian and $g$ is useful.

To detect a problem, check what distinctions the concept makes and where it is used later. To repair the explanation, compare giving the definition and its purpose with starting directly from the original objects. To check a direct rewrite, verify that it preserves the bound for general \(\lambda\), where the constraint is used, the role of nonnegativity, and attainment.
\end{bookcase}

\Needspace{10\baselineskip}
In \caseref{case:lagrangian}, we used two presentations to derive the same lower bound. In \caseref{case:torsor}, we give the operation that generates the candidates and ask which relationships can be expressed together by naming the action.

\begin{bookcase}{Generating Every Candidate Exactly Once and the Torsor Structure}\label{case:torsor}\label{torsorux3092ux5168ux5019ux88dcux3092ux91cdux8907ux306aux304fux5f97ux308bux64cdux4f5cux3067ux8aacux660eux3059ux308b}

We fix the parity of each of two coordinates and choose their values modulo four. We first show which changes generate all candidates and then connect that relationship to the term \emph{torsor}. Finally we impose an additional constraint and count the remaining candidates.

\caseheading[A27.1]{Passage Stating the Assumptions}

\begin{caseenglish}
Work modulo four. Fix the parity of \(\alpha_1\) to be even and the
parity of \(\alpha_2\) to be odd. A lift of a parity bit means a value
modulo four with that parity. The even bit has lifts \(0,2\), and the
odd bit has lifts \(1,3\). Thus the possible pairs are \[
\mathcal L=\{(0,1),(2,1),(0,3),(2,3)\}.
\] Choose \(\alpha^0=(0,1)\) as a reference. A change is a bit pair
\(\eta=(\eta_1,\eta_2)\), acting by \[
\alpha\longmapsto\alpha+2\eta\pmod4.
\] The change pairs form the group \(\mathbb F_2^2\), where each bit is
added modulo two.
\end{caseenglish}

The formula specifies how the operation changes a candidate. We check how much the following abstract description tells the intended reader about reaching every candidate exactly once.

\caseheading[A27.2]{Passage under Review}

\begin{caseenglish}
The lifts form a free transitive torsor under the change group.
\end{caseenglish}

In \passageref{A27.2}, \emph{torsor} can correctly describe the group action. If the intended readers are unfamiliar with the term, show what changes and how each candidate is obtained uniquely.

\caseheading[A27.3]{Proposed Revision}

\begin{caseenglish}
Starting from \(\alpha^0=(0,1)\), the four changes give \[
\begin{array}{c|c}
\eta&\alpha^0+2\eta\pmod4\\ \hline
(0,0)&(0,1)\\
(1,0)&(2,1)\\
(0,1)&(0,3)\\
(1,1)&(2,3)
\end{array}
\] Every allowed pair occurs exactly once. More generally, from any
allowed pair to any other, there is exactly one change: in each
coordinate the difference is either zero or two. An action with this
property is called free and transitive, and the set with this action is
called a torsor. The set itself does not specify a preferred reference
pair; we chose one to list the candidates.
\end{caseenglish}

The explanation shows that a unique change takes any candidate to any other. It retains the abstract term while making clear which coordinates can change and why the change is unique. Only the two specified coordinates are variables, so there is no basis here for inferring further constraints from other coordinates.

We now impose another condition on the change \(\eta\), in addition to fixing the parities. The number of candidates decreases at this step.

\caseheading[A27.4]{Counting Candidates That Satisfy the Additional Condition}

\begin{caseenglish}
Now impose the additional condition \[
\eta_1+\eta_2=\delta\pmod2,\qquad\delta\in\{0,1\}.
\] For \(\delta=0\), the allowed changes are \((0,0)\) and \((1,1)\),
giving the records \((0,1)\) and \((2,3)\). For \(\delta=1\), the
allowed changes are \((1,0)\) and \((0,1)\), giving \((2,1)\) and
\((0,3)\). Thus either value of \(\delta\) leaves exactly two
candidates.

We can express this count as a restriction of linear forms. Define
\(B(x_1,x_2)=x_1+x_2\) over \(\mathbb F_2\), so
\(K=\ker B=\{(0,0),(1,1)\}\). Associate the change \(\eta\) with the
linear form \(\ell_\eta(x)=\eta_1x_1+\eta_2x_2\). Restricting it to
\(K\) records only the value \[
\ell_\eta(1,1)=\eta_1+\eta_2.
\] The condition above therefore prescribes the restricted linear form,
and counting its extensions recovers the same two candidates.

Since every linear form is zero at \((0,0)\), its value at \((1,1)\)
specifies the restriction to all of \(K\). This restriction condition is
additional to the fixed parities. Define \[
\mathrm{res}:(\mathbb F_2^2)^*\longrightarrow K^*,
\qquad \ell\longmapsto\ell|_K,
\] where \(V^*\) denotes the linear forms on a vector space \(V\). The
map is onto: for either \(\delta\), the form with coefficient pair
\((\delta,0)\) has the required restriction. Its kernel consists of
\(\ell_{(0,0)}\) and \(\ell_{(1,1)}\). Each fiber therefore has
\(2^1=2\) elements, recovering the two candidates already listed.

The kernel of \(B\) contains input vectors. The kernel of restriction
contains linear forms, here \(\ell_{(0,0)}\) and \(\ell_{(1,1)}\). Their
coefficient pairs happen to match the two vectors in \(K\), but the maps
and the roles of their kernels are different.

If the reference is changed to \(\alpha^0+2\beta\), the new change
coordinate is \(\eta'=\eta+\beta\). To specify the same candidate
records, the prescribed value must therefore change to
\(\delta'=\delta+\beta_1+\beta_2\pmod2\).
\end{caseenglish}

\passageref{A27.4} expresses the additional condition using a restriction map and counts two candidates satisfying it. If we explain the term \emph{torsor} by spelling out the coordinate changes, we still need to keep the restriction map, its surjectivity, and the count obtained from its kernel. The kernel $K$ of $B$ and the kernel of the restriction map are distinct objects. Each has two elements in this example. The constraint \(\delta\) applies to the change \(\eta\) from the chosen reference. To specify the same set of candidates after changing the reference, change the coordinate description \(\delta\) accordingly.

To detect a problem, identify the data held fixed, the coordinates that change, how each candidate is reached uniquely, and any constraint added later. In a repair, retain abstract terms that serve a purpose and show the action concretely with a list or formula. When rechecking, verify that the explanation still connects the additional condition to the count beyond simply listing the four candidates.

\end{bookcase}

\subsection{Perspective 10: Roles of Negation, Internal Notes, and Repetition}\label{ux5fc5ux8981ux306aux9650ux5b9aux3068ux6848ux5185ux3092ux6b8bux3057ux3066ux4ed8ux52a0ux7684ux306aux6587ux7ae0ux3092ux6574ux7406ux3059ux308b}

Negations, internal identifiers, reports of work, and repetition may look similar, yet they call for different checks. For a negation, ask what misreading it prevents. For wording intended for internal use, ask whether other readers can tell what was checked and what the evidence covers. For repetition, ask what purpose restating the same content serves at that point.

\begin{bookcase}{Presenting the Result First and Stating Its Scope}\label{case:scope}\label{ux6210ux679cux3092ux5148ux306bux8ff0ux3079ux6210ux7acbux7bc4ux56f2ux3068ux5fc5ux8981ux306aux4eeeux5b9aux3092ux6b8bux3059}

We summarize the result of the quadratic-cost calculation used above. If authors begin with a list of work outside the scope of the study, readers have to interpret that list before they learn what the study achieved. This can make it hard to see how the result fits into the discussion. Dropping qualifications can also lead readers to take a calculation for a particular problem as a general method.

\caseheading[A28.1]{Passage Stating the Assumptions}

\begin{caseenglish}
Consider the problem of minimizing \(C=4u_1^2+u_2^2\) over real weights
satisfying \(u_1+u_2=1\). Completing the square gives the minimum
\(4/5\), attained at \((1/5,4/5)\). Compare two summaries of this
elementary example.
\end{caseenglish}

The minimum and the calculation that gives it are already known. Consider the following summary, which lists negations before stating what the calculation achieved.

\caseheading[A28.2]{Passage under Review}

\begin{caseenglish}
This is not a general optimization algorithm and does not cover
arbitrary constraints. We compute one minimum.
\end{caseenglish}

The summary lists problems it does not address before telling the reader what it calculated. Compare it with a version that first states the result and its justification, then specifies the scope.

\caseheading[A28.3]{Proposed Revision}

\begin{caseenglish}
The minimum is \(4/5\), attained at \((1/5,4/5)\). The calculation uses
a square-completion identity for this quadratic cost under the specified
linear constraint. It does not provide a general optimization algorithm
or a result for arbitrary constraints.
\end{caseenglish}

The proposed revision gives the result and its grounds first and then states the same limits on its scope. The negations that qualify the result still serve a purpose.

Next consider how to state the assumptions and conclusion of a conditional claim. We first read a passage that only lists theories it does not use.

\caseheading[A28.4]{Passage under Review}

\begin{caseenglish}
We give a conditional statement without using existence, compactness, or
smoothing theory.
\end{caseenglish}

\passageref{A28.4} alone does not identify the assumptions or the conclusion. To illustrate how to state assumptions explicitly, we construct a separate conditional comparison. It assumes that a minimizer exists and that two points constructed from it belong to the feasible set. These are assumptions chosen for the illustration.

\caseheading[A28.5]{Conditional Comparison Stating Its Assumptions and Conclusion}

\begin{caseenglish}
Let \(F\subset\mathbb R^d\) be the feasible set and let
\(f:F\to\mathbb R\). Assume that a global minimizer \(x_*\) exists and
that two points constructed from it, \(x_*^{(1)},x_*^{(2)}\), both
belong to \(F\). Then \[
f(x_*)\leq f(x_*^{(i)}),\qquad i=1,2.
\] This comparison assumes the minimizer and feasibility of the two
constructed points; it does not establish their existence or
feasibility.
\end{caseenglish}

The passage assumes the existence of a minimizer and the feasibility of both points and gives the comparison that follows from the definition of a minimizer. Existence and feasibility enter as hypotheses. When revising an actual manuscript, state the assumptions and conclusion that can be confirmed from the manuscript or the author's instructions. If the original text does not establish which assumptions to use, confirm the necessary conditions before finalizing the revision.
\end{bookcase}

\Needspace{10\baselineskip}
In \caseref{case:scope}, placing several qualifications before the result made it hard to see what had been shown. In \caseref{case:saved-checks}, reporting a result using only an internal status label leaves readers unable to tell which computation was checked.

\begin{bookcase}{What Saved Records Establish About Calculations and Operations}\label{case:saved-checks}\label{ux5185ux90e8ux5224ux5b9aux8a9eux3092ux5b9fux969bux306bux691cux67fbux3057ux305fux5185ux5bb9ux3078ux623bux3059}

What do the saved records establish about what was done and what was checked? We compare checking one update from saved values, checking another condition after the update, and reconstructing a figure from saved values. The terms “check” and “reproduce” can refer to different objects in these settings. The numerical values are constructed for illustration.

\caseheading[A29.1]{Passage Stating the Assumptions}

\begin{caseenglish}
For \(f(x)=x^2\), consider the following constructed record: \[
x_0=2,\quad \eta_0=1/4,\quad x_1=1,\quad
f(x_0)=4,\quad f(x_1)=1.
\] The update rule is \(x_1=x_0-\eta_0f'(x_0)\). A post hoc check
recomputes the two costs and the residual \[
r=x_1-\bigl(x_0-\eta_0f'(x_0)\bigr)=0
\] from the saved numbers. It does not rerun the stepsize search or
produce a new trajectory.
\end{caseenglish}

The saved values allow us to recompute both costs and the residual of the update equation. We now compare ways to report that check to readers. The first report gives only the recipient of the data and the resulting status label.

Read the next sentence as part of a standalone report without the preceding calculation.

\caseheading[A29.2]{Passage under Review}

\begin{caseenglish}
The saved data were sent to the checker and returned PASS.
\end{caseenglish}

Readers who have just read \passageref{A29.1} can tell what was recalculated and checked. Here we consider \passageref{A29.2} as a work report read on its own. A PASS label gives the overall status but leaves out the values obtained and the scope of the check. The proposed report uses the record to state the recalculated values and the operations the check covered.

\caseheading[A29.3]{Proposed Report Stating What Was Checked}

\begin{caseenglish}
Using the saved inputs, we recomputed the costs \(f(x_0)=4\) and
\(f(x_1)=1\) and obtained an update residual of \(r=0\). The cost decreased by \(3\), and the recorded
update satisfies the specified equation. This was a check of the saved
data; the stepsize search was not rerun and no new trajectory was
generated.
\end{caseenglish}

The revision reports the costs and residual recomputed from the saved values and makes clear that the step-size search was not rerun. Here the values can be calculated exactly with rational arithmetic. A claim in an actual manuscript that the values were recomputed at high precision requires a record of that calculation. A small residual at high precision and a rigorous guarantee accounting for rounding error are distinct.

So far we have checked one saved update. We now consider what follows if a bound on the whole interval is checked after the update.

\caseheading[A29.4]{Checking the Entire Interval After the Update}

\begin{caseenglish}
Suppose a separate check after the update asks whether \(f(x)\leq4\)
throughout the interval \([0,2]\). In this elementary example the bound
follows analytically from \(0\leq x\leq2\). This later interval check
does not select or change the saved update. Its mathematical
justification is separate from the calculation of the update residual
from the saved inputs.
\end{caseenglish}

The later calculation in \passageref{A29.4} establishes an upper bound over the whole interval. The claim concerns a different object from the check of one update. Proving the interval bound afterward does not establish that it was checked when the recorded update was selected.

As a separate constructed record, consider a process that narrows an interval by imposing two bounds. This example is independent of the update record for \(x^2\).

\caseheading[A29.5]{Reconstructing a Figure From Saved Bounds}

\begin{caseenglish}
A second constructed record starts from \([0,2]\) and adds the two
bounds \(x\geq1/2\) and \(x\leq3/2\) in one batch, producing
\([1/2,3/2]\). For a figure, replaying the saved bounds one at a time
gives the intermediate interval \([1/2,2]\). This is an intermediate
state of the figure reconstruction, not of the original batch execution.
The bounds are replayed from storage, not regenerated at each plotted
stage.
\end{caseenglish}

The intermediate interval in the figure comes from applying the two saved bounds one at a time. The original batch run applied them together. Stating which operations were actually performed in checking the update equation, checking a different condition afterward, and reconstructing the figure lets readers distinguish what each record supports.

\end{bookcase}

\Needspace{10\baselineskip}
In \caseref{case:saved-checks}, we checked from saved values that one update satisfies the update equation. The first part of \caseref{case:stopping-mirror} considers the search after that update and asks whether exhausting the candidates establishes the theoretical stopping condition.

\begin{bookcase}{Why a Search Ends and What the Update Rule Implies for Acceptance}\label{case:stopping-mirror}\label{ux63a2ux7d22ux7d42ux4e86ux3068ux505cux6b62ux6761ux4ef6ux3092ux5206ux3051mirror-updateux306eux5f15ux6570ux9806ux5e8fux3092ux5c0eux304f}

In computing an update, distinguish ending the search from accepting a candidate. The first example checks whether exhausting a list of candidate step sizes establishes the theoretical stopping condition. The second uses a separate update of a coin probability to determine the order of the relative entropy arguments in an acceptance condition. Read the two examples separately and trace each decision to its supporting records or formulas.

\caseheading[A30.1]{Passage Stating the Assumptions}

\begin{caseenglish}
Use \(f(x)=x^2\). A previous step from \(x_0=2\) with stepsize \(1/4\)
was accepted, giving \(x_1=1\). At \(x_1\), the next search tries only
the stepsizes \(2,3,4\), with trial point \[
x_{\mathrm{trial}}=x_1-\eta f'(x_1)=1-2\eta.
\] Accept a trial only if its cost is smaller than \(f(x_1)=1\). The
theoretical stopping rule is \(|f'(x_1)|\leq1/10\).
\end{caseenglish}

The reason the run ends and the theoretical stopping condition are specified separately. We check whether the next sentence conflates them.

\caseheading[A30.2]{Passage under Review}

\begin{caseenglish}
The search terminated, so the stopping condition was satisfied.
\end{caseenglish}

To draw that conclusion, check both what happened to the tried candidates and the value on the left-hand side of the stopping condition. The saved values give the following account of why the run ended.

\caseheading[A30.3]{Proposed Revision}

\begin{caseenglish}
The next search tried stepsizes \(2,3,4\). They produced trial points
\(-3,-5,-7\), with costs \(9,25,49\), so none was accepted. The run
ended because this finite candidate list was exhausted. The stopping
rule was not satisfied: \(|f'(1)|=2>1/10\). The previously accepted step
remains valid.

The failure of these three candidates does not exclude untried
stepsizes. For example, \(\eta=1/2\) would give trial point zero and
cost zero.
\end{caseenglish}

The revision distinguishes checking why the search ended after three step sizes failed from checking whether the theoretical stopping condition held. Failure of the tried candidates, satisfaction of the theoretical stopping rule, and absence of other candidates are separate claims. An explicit untried candidate shows why the last claim is unwarranted.

We now examine a separate example of accepting a candidate update to a coin probability. The relative entropy is that for ordinary Bernoulli distributions, and we derive its argument order from the update equation.

\caseheading[A30.4]{Passage Stating the Assumptions}

\begin{caseenglish}
Let \(0<p,q<1\) be the current and proposed probabilities of one. Define
the negative binary entropy \[
h(x)=x\log x+(1-x)\log(1-x),\qquad
h'(x)=\log\frac{x}{1-x}.
\] Its Bregman divergence is \[
\begin{aligned}
D_h(a,b)
&=h(a)-h(b)-h'(b)(a-b)\\
&=a\log\frac ab+(1-a)\log\frac{1-a}{1-b}.
\end{aligned}
\] Thus \(D_h(a,b)\) is the ordinary relative entropy of
\(\operatorname{Ber}(a)\) from \(\operatorname{Ber}(b)\).

For a differentiable objective \(f\) and stepsize \(\eta>0\), define the
mirror update by \[
h'(q)=h'(p)-\eta f'(p).
\] This is a step in the log-odds coordinate. Equivalently, \[
\frac{q}{1-q}=\frac{p}{1-p}e^{-\eta f'(p)}.
\]
\end{caseenglish}

For the value $q$ from the mirror update, accept the step if the following inequality holds.
\[
f(q)\leq f(p)+f'(p)(q-p)+\eta^{-1}D_h(q,p).
\]
When deriving a lower bound on the decrease in the objective from the update equation and this acceptance condition, which argument of the relative entropy is the current value $p$? We examine whether the next sentence explains the order.

\caseheading[A30.5]{Passage under Review}

\begin{caseenglish}
Keep the old state first because relative entropy is asymmetric.
\end{caseenglish}

Asymmetry alone, as invoked in \passageref{A30.5}, does not determine which order follows from this acceptance condition. Link the update to the inequality and identify the term that cancels.

\caseheading[A30.6]{Update Identity}

\begin{caseenglish}
Adding the two Bregman divergences gives \[
\begin{aligned}
D_h(p,q)+D_h(q,p)
&=(h'(p)-h'(q))(p-q)\\
&=\eta f'(p)(p-q).
\end{aligned}
\]
\end{caseenglish}

The identity expresses the sum of $D_h(p,q)$ and $D_h(q,p)$ in terms of a quantity obtained from the update equation. The right-hand side of the acceptance condition contains $D_h(q,p)$. Rearrange the condition as a lower bound on the decrease, then substitute the identity.

\caseheading[A30.7]{Substitution Into the Acceptance Condition}

\begin{caseenglish}
Suppose the proposed step satisfies the relative-smoothness check \[
f(q)\leq f(p)+f'(p)(q-p)+\eta^{-1}D_h(q,p).
\] Rearranging and substituting the update identity gives \[
\begin{aligned}
\eta[f(p)-f(q)]
&\geq \eta f'(p)(p-q)-D_h(q,p)\\
&=D_h(p,q).
\end{aligned}
\] The \(D_h(q,p)\) term cancels. This is why the current probability
\(p\) appears as the first argument on the right. Reversing the
arguments would check a different inequality.
\end{caseenglish}

The $D_h(q,p)$ term from the original acceptance condition cancels, leaving $D_h(p,q)$ on the right-hand side of the equivalent lower bound for the decrease. The numerical example below reverses the arguments in this lower bound.

\caseheading[A30.8]{An Example Where Argument Order Changes the Decision}

\begin{caseenglish}
Take \(f=h\), \(p=1/4\), and \(\eta=1\). The mirror update gives
\(h'(q)=0\), so \(q=1/2\). The relative-smoothness check is an equality
for \(f=h\), and \[
\eta[f(p)-f(q)]
=D_h(1/4,1/2)
=\frac34\log3-\log2
\approx0.130812.
\] But \[
D_h(1/2,1/4)=\frac12\log(4/3)\approx0.143841.
\] The correctly ordered check holds with equality. Replacing its right
side by the reversed divergence would reject this valid step.
\end{caseenglish}

In \passageref{A30.8}, both the original acceptance condition and the lower bound with $D_h(p,q)$ on its right-hand side hold with equality. Replacing that term with $D_h(q,p)$ would reject this update. The update equation and the acceptance condition determine which argument comes first. The asymmetry of the divergence alone cannot determine the order.

\end{bookcase}

\Needspace{10\baselineskip}
In \caseref{case:stopping-mirror}, we distinguished the actual reason a search ended from the stopping condition defined by a formula. In \caseref{case:numerical-limits}, we examine what limits and error estimates the computed values can support.

\begin{bookcase}{Limits and Error Estimates Supported by Numerical Calculations}\label{case:numerical-limits}\label{ux5b89ux5b9aux3057ux305fux6570ux5024ux3068ux6975ux9650ux4e00ux69d8ux6027ux4fddux8a3cux3092ux5206ux3051ux308b}

What can we conclude from a computation whose values appear stable? The first example shows that stable values obtained by increasing two variables together can differ from the limit in a specified order. The next, independent example checks the range of variables over which the error bound is uniform. Finally, we distinguish computing the limit of a quantity from defining that quantity as a measure of experimental performance.

\caseheading[A31.1]{Passage Stating the Assumptions}

\begin{caseenglish}
For positive integers \(R,d\), let \[
a_{R,d}=\frac{d}{R+d}.
\] The specified order is to let \(d\to\infty\) at fixed \(R\), and only
then let \(R\to\infty\).
\end{caseenglish}

The target is the limit obtained by fixing $R$, taking the limit in $d$, and then taking the limit in $R$. We check whether the next explanation gives grounds for the limit in that order.

\caseheading[A31.2]{Passage under Review}

\begin{caseenglish}
The values are stable as both cutoffs increase, so they certify the
limiting value.
\end{caseenglish}

We compare the values obtained as the two cutoffs grow together along \(d=R\) with the limit taken in the specified order. The formula gives both directly.

\caseheading[A31.3]{Proposed Revision}

\begin{caseenglish}
For every fixed \(R\), \(a_{R,d}\to1\) as \(d\to\infty\), so the stated
iterated limit is \[
\lim_{R\to\infty}\lim_{d\to\infty}a_{R,d}=1.
\] Along the simultaneous choice \(d=R\), however, \(a_{R,R}=1/2\) for
every \(R\). These values are perfectly stable but do not approach the
stated iterated limit.
\end{caseenglish}

The revision finds that the limit in the specified order is $1$, while the simultaneous sequence in the example stays at $1/2$. Apparent numerical stability alone guarantees neither the target limit nor a rigorous error interval. In this example we can calculate the error \(1-a_{R,d}=R/(R+d)\) directly. For \(0<\varepsilon<1\), the error is at most \(\varepsilon\) if and only if \(d\ge R(1-\varepsilon)/\varepsilon\). This guarantee follows from the explicit formula.

The first example distinguished the order of the target limits from the choice of sequence used for the computation. We now use a different function to ask over which variable ranges a common bound applies as the error tends to zero. The following lemma states the scope of that uniformity.

\caseheading[A31.4]{Full Statement of the Lemma Giving the Uniformity Conditions}

\begin{caseenglish}
Lemma U. Fix \(c\geq0\), and let \[
e_n(c,x)=\frac{cx}{n},\qquad x\in[0,1].
\] Then \[
\sup_{x\in[0,1]}|e_n(c,x)|=\frac cn\longrightarrow0.
\] The convergence is uniform in \(x\) for this fixed \(c\). No bound
tending to zero is uniform over all unbounded choices \(c\geq0\): at
\(x=1\), the supremum over \(c\) is infinite for each \(n\). If \(c\) is
instead restricted to a fixed bounded interval \([0,C]\), the common
bound \(C/n\) is valid.
\end{caseenglish}

With $c$ fixed, the lemma gives a common bound $c/n$ for $x\in[0,1]$. Allowing $c$ to vary over a fixed bounded interval $[0,C]$ gives the bound $C/n$ for both $c$ and $x$. Over the full range $c\geq0$, the error at $x=1$ is arbitrarily large for each $n$. The next sentence states the conclusion for fixed $c$.

\caseheading[A31.5]{Stating the Qualification Directly}

\begin{caseenglish}
For each fixed \(c\), the error tends to zero uniformly over
\(x\in[0,1]\); no common remainder over all \(c\geq0\) is asserted.
\end{caseenglish}

If a reference to the lemma supplies the same conditions, the following wording can save repeating the full qualification each time.

\caseheading[A31.6]{Shorter Version Using a Reference}

\begin{caseenglish}
For the fixed \(c\) under consideration, apply the uniform bound in
Lemma U.
\end{caseenglish}

The lemma cited in \passageref{A31.6} actually specifies that $c$ is fixed and gives the range of uniformity. The shorter wording keeps the bound for the stated range. Extending it to all $c$ would strengthen the claim. If the reference is unavailable, the conditions and range still need to be verified.

So far we have checked the order of limits and the scope of an error bound. The last comparison concerns the purpose of the computed quantity itself. The normalized trace in \caseref{case:quotient-trace} can converge without defining the success rate of an experiment. Here we examine how the calculated quantity is described and leave the observational model unspecified.

\caseheading[A31.7]{Purpose of the Computed Auxiliary Quantity}

\begin{caseenglish}
In the diagonal-matrix example of Case \ref{case:quotient-trace}, the normalized trace is
\[
S_n=\operatorname{Tr}D_n/8^n
=\tfrac12(1-4^{-n}).
\] It is an auxiliary quantity whose limit is being computed. No
additional experimental success criterion is defined by this notation.
\end{caseenglish}

\passageref{A31.7} explains that the calculation gives the limit of the average of the $8^n$ diagonal entries of $D_n$. Appendix~B.2 shows how dividing the trace by $8^n$ gives that average. Being between $0$ and $1$ does not identify the value as a success rate determined by an experimental procedure. This qualification conveys both the purpose of the auxiliary quantity and the scope of the conclusion.

When reporting numerical results, establish how the computed sequence relates to the target limit, as in the first example. If a uniform estimate is used, retain the variable ranges on which it holds. Check also whether the text has reinterpreted the computed quantity as a different performance measure.

\end{bookcase}

\Needspace{10\baselineskip}
In \caseref{case:numerical-limits}, we checked which qualifications readers needed to know the scope of a conclusion. In \caseref{case:repetition}, we ask what restating an earlier condition or conclusion tells the reader at the new point.

\begin{bookcase}{What Previews and Restatements Contribute}\label{case:repetition}\label{ux4e88ux544aux3068ux518dux63b2ux304cux305dux306eux4f4dux7f6eux3067ux679cux305fux3059ux5f79ux5272ux3092ux8abfux3079ux308b}

The same content can serve different purposes in an introduction, a theorem, a proof, and a later application. We use the same quadratic-cost problem to distinguish a useful preview from postponing a definition the current calculation requires.

First consider a preview that simply tells readers what will be explained later.

\caseheading[A32.1]{Passage That Needs No Revision}

\begin{caseenglish}
We first describe the quadratic cost and its constraint. We then derive
the exact minimum and explain how the minimizing weights are recovered.
\end{caseenglish}

\passageref{A32.1} guides readers to the role of later sections. The preview makes no use of an as-yet undefined map in the current calculation. An outline in the introduction can use forward references.

In the next example, assume that $u$ and $v$ first appear here and that the reader has no reference that defines them.

\caseheading[A32.2]{Passage under Review}

\begin{caseenglish}
Use \(u\) and \(v\) to impose the transformed constraint. The definitions
of \(u\) and \(v\) will be given later.
\end{caseenglish}

The operation in \passageref{A32.2} requires readers to know what $u$ and $v$ denote. The preceding preview can be read without such a definition. For example, if the original variables $x,y$ satisfy \(x+y=1\), define the new variables before the calculation as follows.

\caseheading[A32.3]{Proposed Revision}

\begin{caseenglish}
Set \(u=2x\), \(v=y\). The constraint then becomes
\(u/2+v=1\). We will use these variables in the next calculation.
\end{caseenglish}

The revision gives the definition of the variables and the transformed constraint before the calculation that uses them. If readers already have a definition or usable reference, that is sufficient. A concise use at the current point can stand even if a fuller explanation appears elsewhere later.

So far we have considered sentences that preview later material. We now consider sentences that restate earlier material. In both cases, judge what the reader gains from the sentence where it appears.

\caseheading[A32.4]{Why State the Same Conclusion in a Theorem, Its Proof, and an Application?}

\begin{caseenglish}
Theorem. For real weights satisfying \(x+y=1\), the minimum of
\(4x^2+y^2\) is \(4/5\), attained at \((1/5,4/5)\).

Proof opening. We show that every feasible pair has cost at least
\(4/5\), and then exhibit a pair attaining that value.

Later application. The weights in this application are real and sum to
one, so the preceding bound applies.
\end{caseenglish}

In \passageref{A32.4}, the theorem states the conditions and conclusion, the opening of the proof tells the reader what will be shown, and the later application verifies that the conditions are met. The similar wording serves different functions in these three places.

Suppose \emph{minimum} and \emph{optimal value} have already been explained as referring to the same number. If the following two sentences then appear together solely to state the same conclusion, consider combining them.

\caseheading[A32.5]{Sentences to Consider Combining}

\begin{caseenglish}
The minimum is
\(4/5\). Equivalently, the optimal value is \(4/5\).
\end{caseenglish}

In the specified context, both statements give the same value for the same purpose. If the explanation introduces the meaning of a new term, it still serves a purpose.

Apply the same test to repeated displays. Suppose that immediately after giving \[
C=4/5+5(x-1/5)^2
\] the text displays \[
C-4/5=5(x-1/5)^2
\]
solely to state the same conclusion. Consider combining the two displays. If the second one defines a residual or is used in a later estimate, preserve that use.

When deleting a restatement of a theorem, ask what readers still need at that point. At the start of a proof they need its goal. At an application they need to know that the theorem's conditions hold. Read the revised text in order to verify that the retained wording and references still serve those functions.

\end{bookcase}

\section{Detailed Derivations for Representative Cases}\label{ux4ed8ux9332c-ux4ee3ux8868ux7684ux306aux9577ux3044ux4ebaux5de5ux4f8bux306eux5168ux5c0eux51fa}

\subsection{Details of Appendix Case A7}\label{c.1-ux5831ux544aux3068ux691cux8a3cux306eux5e73ux5747ux516cux958bux60c5ux5831ux306bux3088ux308bux6bd4ux8f03ux7b2c4.2.5ux7bc0ux306eux8a73ux7d30}\label{sec:verification-derivation}

In \caseref{case:verification}, we compared average scores before and after disclosure with the same input--label distribution, test-result distributions, and acceptance rule. Here we first average over the choice of report and the verifier's test result to obtain the score for a single input. We use that formula to compare the best average scores when a common reporting rule must be chosen before disclosure and when the rule can depend on the information disclosed.

We then use an average over inputs to bound the lowest expected score across individual inputs. Finally, we compare representing the same problem with different symbols and changing the scoring rule itself. The first passage specifies how the report is chosen, the probabilities of the test results, and the scoring rule.

\caseheading[A7.2]{Passage Stating the Assumptions}

\begin{caseenglish}
An input \(x\) is either \(a\) or \(b\). A reporter does not see \(x\)
and chooses a report from the fixed set \[
\mathcal R=\{a,b,\bot\}.
\] Here \(\bot\) means ``no identification.'' A reporting rule is a
probability vector \(p=(p_a,p_b,p_\bot)\): its entries are nonnegative
and sum to one. Let \(K\) be the set of all such vectors.

After the report is made, a verifier generates a test result
\(\nu\in\{0,1\}\). For a fixed input \(x\), this test is independent of
the randomization used to choose the report. Its probabilities are \[
q_a(0)=3/4,\quad q_a(1)=1/4,\qquad
q_b(0)=1/4,\quad q_b(1)=3/4.
\] The reporter does not see \(\nu\) before reporting. The acceptance
probability \(g(r,\nu)\) is given by \[
\begin{array}{c|ccc}
 &r=a&r=b&r=\bot\\ \hline
\nu=0&1&0&1/2\\
\nu=1&0&1&1/2
\end{array}
\] The symbol \(\bot\) is never a correct identification of \(x\), but
the verification rule can still accept it. The verification score is
therefore distinct from exact identification.
\end{caseenglish}

The probabilities of choosing a report and of obtaining a test result are specified separately. We check whether the following formula for the score shows how both averages were taken.

\caseheading[A7.3]{Formula for the Average Score}

\begin{caseenglish}
The expected verification score is \[
F_p(x)=p_aq_x(0)+p_bq_x(1)+\frac12p_\bot.
\]
\end{caseenglish}

The formula in \passageref{A7.3} follows from the probabilities of reports and test results and from the acceptance probabilities in the table. The next passage shows how the double sum over the report and the test result yields this valid formula.

\caseheading[A7.4]{Derivation From the Two Averages}

\begin{caseenglish}
For a fixed input \(x\), average the acceptance probability over both
the report and the test result: \[
F_p(x)=\sum_{r\in\mathcal R}p_r
       \sum_{\nu=0}^1 q_x(\nu)g(r,\nu).
\] The inner sum averages over the test result for a fixed report. From
the table, this sum is \(q_x(0)\) for report \(a\), \(q_x(1)\) for
report \(b\), and \(1/2\) for report \(\bot\). Therefore \[
F_p(x)=p_aq_x(0)+p_bq_x(1)+\frac12p_\bot.
\]

For \(x=a\) and report \(r=a\), the acceptance probability is one when
\(\nu=0\) and zero when \(\nu=1\). Averaging the two outcomes gives
\(3/4\).
\end{caseenglish}

The derivation substitutes the entries of the table into the double average to recover the original formula. The average acceptance probability differs from the acceptance probability conditional on a particular test result. An equality after averaging does not establish an equality for each result.

For each fixed input \(x\), the report and the test result are independent, so the double average can use \(p_rq_x(\nu)\). If the procedure makes them dependent, use joint or conditional probabilities. Both test results in this example have positive probability. In general, an outcome of probability zero can be omitted from the sum without defining a quantity conditional on that outcome.

With the two averages defined, we introduce a label that can be disclosed. We specify the probabilities for choosing the input and label separately from any change to the reporting rule.

\caseheading[A7.5]{Passage Stating Additional Assumptions}

\begin{caseenglish}
Let \[
G=\{a,b\},\qquad S_1=\{a\},\quad S_2=\{b\},\quad S_3=\{a,b\}.
\] Choose the pair \((X,T)\) uniformly from \[
\mathcal I=\{(a,1),(b,2),(a,3),(b,3)\}.
\] The label \(T\) may be revealed before the reporter chooses a
reporting rule. It does not reveal the verifier's later result \(\nu\).
The set of allowed reports remains \(\mathcal R=\{a,b,\bot\}\). For
every label, the verifier uses the same probabilities \(q_x\) and
acceptance table. Conditional on \(x\), the test result is independent
of the label and the reporter's randomization.
\end{caseenglish}

In \passageref{A7.5}, uniform sampling is over the four listed pairs. We derive the input and label probabilities from those pairs. The set of pairs differs from the one in \caseref{case:selection}, so the probabilities must be calculated for this setup.

\caseheading[A7.6]{Passage Stating the Distribution}

\begin{caseenglish}
The input is uniform on \(G\), because each input occurs in two of the
four pairs. The label probabilities are \[
\mu(1)=1/4,\qquad \mu(2)=1/4,\qquad \mu(3)=1/2.
\] Conditional on \(T=t\), the input is uniform on \(S_t\). In
particular, the three labels are not equally likely.
\end{caseenglish}

We first fix one reporting rule and calculate its average score separately for each value of the label. Averaging these conditional scores over the labels gives the overall score of that same rule. The next step will let the reporter see the label before choosing a rule.

\caseheading[A7.7]{Conditional Average for Each Label}

\begin{caseenglish}
For a rule \(p\in K\), let \(f_t(p)\) be its average score conditional
on \(T=t\): \[
f_t(p)=\frac1{|S_t|}\sum_{x\in S_t}F_p(x)
\] In this example, \[
f_1(p)=F_p(a),\quad f_2(p)=F_p(b),\quad
f_3(p)=\frac{F_p(a)+F_p(b)}2.
\] Therefore the overall score of a common rule is \[
\sum_t\mu(t)f_t(p)
=\frac14F_p(a)+\frac14F_p(b)
+\frac12\frac{F_p(a)+F_p(b)}2
=\frac{F_p(a)+F_p(b)}2.
\]
\end{caseenglish}

The equalities in \passageref{A7.7} follow from the probabilities of sampling the four pairs. They give the average for a common rule and leave the effect of disclosure to be determined. We now compare what happens when the reporting rule can be chosen at a different time.

\caseheading[A7.8]{Passage Stating the Conclusion of the Comparison}

\begin{caseenglish}
Revealing the label improves the average score.
\end{caseenglish}

\passageref{A7.5} allows disclosure of the label before the reporting rule is chosen. To check the conclusion in \passageref{A7.8}, calculate how much this option changes the best average score. Before disclosure, choose one common $p$ for all labels. After disclosure, choose rules \(p_1\), \(p_2\), and \(p_3\) for the individual labels. Use the same input sampling rule and the same set of allowed reports in both cases.

As defined in the setup, $K$ is the set of all probability vectors over $\mathcal R$. The same set $K$ is used in both cases.

\caseheading[A7.9]{Comparing Choices and Scores Before and After Disclosure}

\begin{caseenglish}
Before \(T\) is revealed, choose one reporting rule \(p\in K\) and use
it for every label. After \(T\) is revealed, a different rule
\(p_t\in K\) may be chosen for each label. In both cases, the pair
\((X,T)\) is drawn from the same four-pair distribution, and the report
set is still \(\mathcal R\).

For every common rule \(p\), we have \(f_t(p)\leq\max_{q\in K}f_t(q)\)
for each label. Multiplying by the nonnegative label probabilities and
adding gives \[
\max_{p\in K}\sum_t\mu(t)f_t(p)
\leq
\sum_t\mu(t)\max_{p_t\in K}f_t(p_t).
\] The left side uses one rule for all labels. The right side allows a
separate choice after each label is known.

For a fixed rule, the two input scores are \[
F_p(a)=\frac34p_a+\frac14p_b+\frac12p_\bot,\qquad
F_p(b)=\frac14p_a+\frac34p_b+\frac12p_\bot.
\]

Without the public label, the same report distribution \(p\) is used for
both inputs. Since the two inputs have equal probabilities, \[
\frac12 F_p(a)+\frac12 F_p(b)=\frac12
\] for every \(p\). If the label is revealed before the report rule is
selected, labels 1 and 2 identify the input as \(a\) and \(b\),
respectively. The best report then earns \(3/4\). Label 3 leaves the two
inputs equally likely, so the best conditional average is \(1/2\). The
three label probabilities are \(1/4,1/4,1/2\), and the best overall
average is \[
\frac14\frac34+\frac14\frac34+\frac12\frac12=\frac58.
\] The improvement from \(1/2\) to \(5/8\) comes from allowing the
choice to depend on the revealed label. It does not come from replacing
the stated label probabilities by uniform weights.
\end{caseenglish}

The calculation holds the distribution of inputs and labels fixed and allows a rule to depend on the label only after disclosure. The best average score then rises from $1/2$ to $5/8$. So far we have compared scores averaged over the sampling distribution. We now change the objective to the score for the least favorable input. In bounding that score above by an average, the formulas show how far the same reporting rule is used.

\caseheading[A7.10]{Bounding the Worst-Case Score by an Average}

\begin{caseenglish}
We now change the objective. Instead of asking for the average score
under the given input distribution, we ask for a score guaranteed for
every input. A minimum over inputs can be bounded above by an average
over those inputs. The following inequalities use that fact, while
retaining the prescribed probabilities at each averaging step.

Fix \(p\). Each nonempty set \(S_t\) is a subset of \(G\), so \[
\min_{x\in G}F_p(x)
\leq \min_{x\in S_t}F_p(x)
\leq \frac1{|S_t|}\sum_{x\in S_t}F_p(x)
=f_t(p).
\] The first inequality restricts the candidate inputs. The second
bounds a minimum by an average over the same set. The equality is the
definition of \(f_t\).

Let \(w(p)=\min_{x\in G}F_p(x)\) be the worst-case score of a fixed
rule. Since the preceding inequality holds for every label and
\(\sum_t\mu(t)=1\), \[
\begin{aligned}
w(p)
&\leq\sum_t\mu(t)\min_{x\in S_t}F_p(x)\\
&\leq\sum_t\mu(t)f_t(p)\\
&=\frac{F_p(a)+F_p(b)}2.
\end{aligned}
\] Maximizing over the common rule and then allowing a label-specific
choice gives \[
\begin{aligned}
\max_{p\in K}\min_{x\in G}F_p(x)
&\leq\max_{p\in K}\sum_t\mu(t)\min_{x\in S_t}F_p(x)\\
&\leq\max_{p\in K}\sum_t\mu(t)f_t(p)\\
&=\max_{p\in K}\frac{F_p(a)+F_p(b)}2\\
&\leq\sum_t\mu(t)\max_{p_t\in K}f_t(p_t).
\end{aligned}
\]
\end{caseenglish}

The first chain fixes a reporting rule $p$ and bounds its worst-case score by averaging over the labels. The second chain begins by maximizing over a single reporting rule $p$ shared by all labels. Only its final inequality permits a separate rule for each $t$.

\caseheading[A7.11]{Explanation of the Chain of Inequalities}

\begin{caseenglish}
For a fixed reporting rule, restricting the input set cannot decrease
its minimum score. On each restricted set, the minimum is no greater
than the uniform average. Averaging these inequalities uses the label
probabilities determined by the four-pair distribution. Only the final
step permits a different reporting rule for each label.

For \(p_a=p_b=1/2\) and \(p_\bot=0\), both inputs have score \(1/2\). No
rule can guarantee more, because its minimum score is bounded above by
its average score \(1/2\). Thus the largest worst-case score is \(1/2\).
The label-dependent average \(5/8\) is a value for a different
objective.
\end{caseenglish}

The explanation identifies which steps use one reporting rule and where it can be chosen separately for each label. We now leave the comparison with more information and consider representing the same reports and scores with different symbols.

\caseheading[A7.12]{Preservation of Scores When Reports Are Renamed}

\begin{caseenglish}
The preceding comparison allowed more choices after information was
revealed. We next consider a different operation: representing the same
choices and scores with different symbols. If a bijective relabeling carries the inputs, reports, and
test and scoring rules together, it preserves the score for each
corresponding input and reporting rule. Carrying the input
distribution along the same relabeling also preserves the average score.
Changing the scoring rule changes what the problem evaluates.
\end{caseenglish}

\passageref{A7.12} describes one problem with two sets of symbols. We identify which inputs and reporting rules correspond and check equality of the corresponding scores and averages.

\caseheading[A7.13]{Correspondence Between the Two Representations}

\begin{caseenglish}
Encode \(a\) by \(0\), \(b\) by \(1\), and retain \(\bot\). Transfer the
two test-result distributions and the acceptance table by this encoding.
Assign probabilities to the encoded inputs by the same correspondence.
For every rule \(p\), define \[
\widetilde p_0=p_a,\qquad
\widetilde p_1=p_b,\qquad
\widetilde p_\bot=p_\bot.
\] Then the encoded score satisfies \[
\widetilde F_{\widetilde p}(0)=F_p(a),\qquad
\widetilde F_{\widetilde p}(1)=F_p(b).
\] The scores are equal at corresponding inputs, so their minima over
inputs are equal. The corresponding input probabilities give equal
averages as well. Since the reporting rules correspond bijectively,
optimizing either score over those rules gives the same value.
\end{caseenglish}

Since corresponding inputs and reporting rules give equal scores, the minima over the inputs are also equal. For the average, assign each renamed input the probability of its original counterpart. The reporting rules are in one-to-one correspondence, so both representations give the same optimum. The correspondence among inputs, reporting rules, scores, and input probabilities establishes that the two representations describe the same problem.

Finally, consider changing the scoring rule. Whether the input was identified correctly and whether the verifier accepted the report under the rule given here are distinct criteria.

\caseheading[A7.14]{Passage Showing the Difference Between Scoring Rules}

\begin{caseenglish}
For exact identification, an incorrect report has score zero. This is
not true for the verification score defined here. At input \(a\), report
\(b\) is incorrect but is accepted with probability \(1/4\). The report
\(\bot\) is never an exact identification but has acceptance probability
\(1/2\). A change of reports justified by zero identification scores
therefore requires a separate check for verification scores.
\end{caseenglish}

This verification rule can accept an incorrect report $b$ or the report $\bot$, which makes no identification. Whether a report that is never correct on a given set can be dropped as contributing zero therefore depends on the score being evaluated. To isolate the effect of disclosure on the choice of rule, keep the allowed report set and the correspondence between reports fixed.

To audit the comparison, check each formula against the setup. Identify what is averaged, what can be chosen after learning which information, and what is sampled uniformly. To repair a gap, explain the missing steps and correspondences and give the required chain of formulas. When rechecking, verify that equalities for averages have not been strengthened to case-by-case equalities, that the test result was unavailable when the report was chosen, and that the input distribution and report set have been preserved.

The example was set up as a task with reporting and verification, so we related those steps to the expectations. If a document defines only a numerical function, assess it without adding observation or reporting procedures absent from it. First identify what it defines and how far its claims extend.

\subsection{Details of Appendix Case A14}\label{c.2-ux5546ux306eux53efux89e3ux6027ux5834ux5408ux5206ux3051traceux5deeux7b2c4.4.4ux7bc0ux306eux8a73ux7d30}\label{sec:quotient-trace-derivation}

In \caseref{case:quotient-trace}, we compared the solvability of the original equation directly with the number of solutions to the modified system. Here we use a quotient class to decide whether the original equation \(Mw=\eta\) is solvable. We then count the solutions of the modified system for each class and use those counts to compute the trace difference. The second component $b$ of the right-hand side $\eta=(\eta_1,b)$ in that case corresponds to the third component $y_3$ of the original bit triple below.

The kernel of the map $M(r_1,r_2)=(r_1,0)$ consists of the inputs mapped to zero, and its image consists of the values that occur as outputs. Identify two right-hand sides when their difference lies in the image. Each class is determined by its second component $b$. The space of all these classes is the cokernel of $M$. The pairing with a kernel element $(0,z)$ is given by $\langle[\eta],(0,z)\rangle=bz$. The following passages check in turn that changing the representative leaves the pairing unchanged and that the pairing can detect nonzero elements.

\caseheading[A14.2]{Passage Stating the Assumptions}

\begin{caseenglish}
First test whether the class represented by \(\eta\) is zero. The test
must give the same result for every representative of the class. This
determines whether the original equation \(Mw=\eta\) has a solution.
Then count the solutions of the enlarged system in each case and
average those counts to compute a trace difference.

All bits below are added and multiplied modulo \(2\). Start with triples
\(y=(y_1,y_2,y_3)\). First identify triples that differ only in their
first bit. A class can then be represented by the pair \((y_2,y_3)\).

On these pairs, define \[
M(r_1,r_2)=(r_1,0).
\] The kernel and image are \[
K=\ker M=\{(0,0),(0,1)\},\qquad
\operatorname{im}M=\{(0,0),(1,0)\}.
\] To form the cokernel of \(M\), identify pairs that differ by an
element of its image. The resulting class is determined by the third bit
\(y_3\) of the original triple. Thus changing \(y_1\) in the first
quotient and changing \(y_2\) in the second quotient leave this final
class unchanged.

For a cokernel class represented by \(y\) and a kernel element
\((0,z)\), define the pairing \[
\langle[y],(0,z)\rangle=y_3z\pmod2.
\]
\end{caseenglish}

The formula is written using a representative. We check whether the following short description tells readers that the value depends only on the quotient class and that the pairing distinguishes different classes.

\caseheading[A14.3]{Passage under Review}

\begin{caseenglish}
The pairing is canonical and perfect.
\end{caseenglish}

The word \emph{canonical} in \passageref{A14.3} leaves open which choices the pairing is independent of. In the specified coordinates, we check that the value is independent of the representative of the cokernel class. We then check that the pairing is perfect by showing that every nonzero element on either side pairs nontrivially with some element on the other side.

\caseheading[A14.4]{Proposed Revision}

\begin{caseenglish}
Changing the first bit of \(y\) does not change \(y_3z\). Adding an
image element changes only the second bit and also leaves \(y_3z\)
unchanged. The formula therefore defines a pairing on the cokernel,
rather than merely on chosen representatives.

The pairing is additive in each argument. It is also perfect: if
\(y_3=1\), pairing with \((0,1)\) gives one; if \(z=1\), pairing with
the class \(y_3=1\) gives one. Thus only the zero class pairs to zero
with every kernel element, and only the zero kernel element pairs to
zero with every class.
\end{caseenglish}

The revision first establishes well-definedness on the quotient by checking independence of the representative. The calculation is in the specified coordinates and makes no claim about other identifications of the spaces. It then checks perfectness by testing both sides for nonzero elements that pair to zero with every element of the other side. In this example each side has two elements.

Having specified the solvability test, we now choose the right-hand side at random. We use the result of the test to count solutions of the enlarged system in the two cases.

\caseheading[A14.5]{Passage Stating Additional Assumptions}

\begin{caseenglish}
Choose a triple \(u\) uniformly from the eight bit triples, and fix a
triple \(c\). Add \(c\) to \(u\) modulo \(2\), and write \[
\eta=(\eta_1,\eta_2)=(u_2+c_2,u_3+c_3),
\qquad b=\eta_2.
\]

Write \(\eta=(\eta_1,b)\). Its cokernel class pairs with \((0,z)\in K\)
as \[
\langle[\eta],(0,z)\rangle=bz\pmod2.
\] The perfect pairing identifies the zero class by testing against all
kernel elements. In this two-element example, it is enough to test
\(z=1\): the pairing vanishes exactly when \(b=0\). This is also exactly
the condition that \(\eta\) belongs to the image of \(M\), or
equivalently that \(M(w_1,h)=\eta\) has a solution. If it has a
solution, \(w_1=\eta_1\) is determined and \(h\) has two choices.

For uniform \(u\) and fixed \(c\), four of the eight triples give
\(b=0\), and four give \(b=1\). Equivalently, the two functionals
\(z\mapsto bz\) each occur four times. Thus the original equation \(Mw=\eta\) has
a solution with probability \(1/2\). We must still count the enlarged system in both
cases; a nonzero class does not make every later contribution vanish.

For the trace calculation, enlarge the system by introducing two further
bits \(s,t\). Write \(w=(w_1,h)\), and require \[
Mw=s\eta,\qquad bt=0.
\] The first equation is equivalent to \(w_1=s\eta_1\) and \(bs=0\).
Thus \(w_1\) is determined by \(s\), while the remaining triples form
the set \[
E_b=\{(h,s,t)\in\{0,1\}^3:bs=0,\ bt=0\}.
\] For every triple in \(E_b\), there is exactly one compatible value of
\(w_1\). Counting \(E_b\) therefore counts the solutions of this
enlarged system. It does not count only the solutions of the earlier
equation \(Mw=\eta\): the new variable \(s\) may be zero.
\end{caseenglish}

Solvability of the original equation distinguishes two cases. The solutions to be counted later are those of the enlarged system. Consider the following calculation of the average using only the case in which the condition holds.

\caseheading[A14.6]{Passage under Review}

\begin{caseenglish}
The condition holds with probability \(1/2\), so the average
contribution is one half of the contribution from that case.
\end{caseenglish}

\passageref{A14.6} drops the contribution of one case solely on the basis of the probability of the condition. Knowing that the condition has probability \(1/2\) does not establish that the other case contributes zero. Solvability of the earlier equation and emptiness of the set \(E_b\) counted in the trace calculation are separate questions.

\caseheading[A14.7]{Proposed Revision}

\begin{caseenglish}
If \(b=0\), the two equations defining \(E_b\) impose no restriction.
All three bits are free, so \(|E_0|=8\). If \(b=1\), they force
\(s=t=0\), but \(h\) remains free. Hence \(|E_1|=2\), not zero.
Averaging the one-site counts therefore gives \[
\frac12\cdot8+\frac12\cdot2=5.
\] Both cases contribute.

\[
\begin{array}{c|c|c}
b&\text{free bits in }E_b&|E_b|\\ \hline
0&h,s,t&8\\
1&h&2
\end{array}
\]
\end{caseenglish}

The revision includes both cases in the average because there are eight solutions for $b=0$ and two for $b=1$. So far we have separately justified uniformity of the quotient class and counted the solutions in each case. Even when $b=1$ makes the original equation unsolvable, the enlarged system has solutions. Their count contributes to the average.

We have counted the solutions in both cases. Choose $b$ once for all $n$ positions. Count the joint choices for each fixed value of $b$, then average the two counts. We use the traces of diagonal matrices to perform this calculation.

\caseheading[A14.8]{Passage Stating Additional Assumptions}

\begin{caseenglish}
Let \(n\geq1\). Index the coordinates of an \(8\)-dimensional space by
the triples \((h,s,t)\). Define an \(8\)-by-\(8\) diagonal matrix
\(T_b\) whose entry at a triple is one if the triple belongs to \(E_b\),
and zero otherwise.

The tensor power \(T_b^{\otimes n}\) is diagonal on ordered \(n\)-tuples
of triples. Its entry is one exactly when every triple belongs to
\(E_b\). There are \(|E_b|^n\) such choices, so \[
\operatorname{Tr}(T_b^{\otimes n})=|E_b|^n.
\] The same bit \(b\) is used at all \(n\) positions. Define the
averaged matrix \[
B_n=\frac12T_0^{\otimes n}+\frac12T_1^{\otimes n}.
\]

For the second matrix, let \(P\) be diagonal with entry one when \(t=0\)
and zero otherwise. The bits \(h,s\) are free, so \(P\) has four nonzero
diagonal entries. Put \[
C_n=P^{\otimes n}.
\] Both \(B_n\) and \(C_n\) act on the same \(8^n\)-dimensional space.
Define the difference matrix \[
D_n=B_n-2^{-n}C_n.
\] We will compute its trace, \(\operatorname{Tr}D_n\).

For \(n=1\), the counts above give \(\operatorname{Tr}B_1=5\) and
\(\operatorname{Tr}C_1=4\), so \(\operatorname{Tr}D_1=5-(1/2)4=3\). We
now count ordered \(n\)-tuples to obtain the corresponding expression
for general \(n\).
\end{caseenglish}

We have specified what each matrix counts, that all positions share $b$, and the weights used for averaging and subtraction. The next passage describes how to use these ingredients to obtain the trace difference.

\caseheading[A14.9]{Passage Describing the Calculation}

\begin{caseenglish}
The count gives the trace. Subtracting the second contribution yields
the required expression.
\end{caseenglish}

\passageref{A14.8} already explains why each count is raised to the $n$th power and gives the probabilities used to average the two cases, the common space, and the coefficient for subtraction. Readers can use these details to understand \passageref{A14.9}. We now substitute $|E_0|=8$ and $|E_1|=2$ into the definitions and show the subtraction of the second trace in detail.

\caseheading[A14.10]{Deriving the Trace Difference From the Counts}

\begin{caseenglish}
The trace of a diagonal indicator matrix is the number of coordinates
where its entry is one. For a fixed \(b\), the \(n\) triples can each be
chosen from \(E_b\). Therefore \[
\begin{aligned}
\operatorname{Tr}B_n
&=\frac12|E_0|^n+\frac12|E_1|^n\\
&=\frac12\,8^n+\frac12\,2^n.
\end{aligned}
\] Similarly, \[
\operatorname{Tr}C_n=4^n.
\] By linearity of the trace, \[
\begin{aligned}
\operatorname{Tr}D_n
&=\operatorname{Tr}B_n-2^{-n}\operatorname{Tr}C_n\\
&=\frac12\,8^n+\frac12\,2^n-2^n\\
&=2^{n-1}(4^n-1).
\end{aligned}
\] This calculation supplies the trace difference; it does not identify
the matrices with any further algebraic model.

The same formulas give traces 34 and 16 for \(n=2\), and therefore
\(\operatorname{Tr}D_2=34-(1/4)16=30\).
\end{caseenglish}

This derivation counts the choices at $n$ positions for each $b$, averages those counts, and subtracts the second trace with its coefficient. Here \(b\) is shared across all positions. In a different problem with independent choices of \(b\) at each position, first average the one-position matrices and then take the $n$-fold tensor product. Its trace is \(5^n\). For \(n=2\) this gives \(25\), whereas the calculation above gives \(34\). Keep the choice between sharing one condition and sampling it separately at each position consistent throughout the calculation.

The trace \(\operatorname{Tr}B_n\) is an average count. An input probability requires its own calculation. For example, to find the average of the diagonal entries of \(D_n\) over all \(8^n\) coordinates, divide by \(8^n\) as well to obtain
\[
\frac{\operatorname{Tr}D_n}{8^n}
=\frac12(1-4^{-n})
\] State this normalization explicitly when the quantity being evaluated calls for it.

To audit the derivation, check what justifies each step from the preceding result. The steps cover the definition on the quotient, the probability of the condition, the count in each case, the diagonal entries of the matrices, the average, and the difference. To repair a gap, use the actual formulas to connect the inputs at that point to the result they yield. Lemma names alone leave that connection implicit.

When rechecking, verify that independence of the representative is distinguished from perfectness, that solutions are counted even when the condition fails, that the same $b$ is shared across positions, that both matrices act on the same space, and that the coefficient for subtraction is preserved. An identification with a different model later requires a separate justification. The trace calculation has its own derivation before that identification is made.

\subsection{Details of Appendix Case A17}\label{c.3-ux6709ux9650ux51faux529bux3078ux306eux8fd1ux4f3cux3068ux5236ux7d04ux56deux5fa9ux7b2c4.5.3ux7bc0ux306eux8a73ux7d30}\label{sec:finite-outputs-derivation}

In \caseref{case:finite-outputs}, we approximated the output by rounding it to finitely many values, then corrected the result to restore the constraints. Here we calculate the discrepancies in the mean and response in a concrete model and show that, in general, the corrected costs approach the original cost. The first passage specifies the probability law of the observations and the conditions on the mean and response of the output.

\caseheading[A17.2]{Passage Stating the Assumptions}

\begin{caseenglish}
Let \(P_0\) be a probability law on a fixed outcome space. Let
\(Z=(Z_1,Z_2)^T\) be observable quantities with \(E_0[Z]=0\) and
\(|Z_i|\leq1\). Define nearby laws by \[
\frac{dP_\theta}{dP_0}=1+\theta_1Z_1+\theta_2Z_2,
\qquad |\theta_1|+|\theta_2|<1.
\] The density is positive and has mean one, so these are probability
laws. We use a two-component output \(U\), a measurable function of the
outcome, to estimate \(\theta=(\theta_1,\theta_2)^T\).

Assume that \(E_0\|U\|^2<\infty\), and require \[
E_0[U]=0,\qquad E_0[ZU^T]=I_2.
\] The first condition fixes the mean at \(\theta=0\). The second gives
unit response to changes in the two parameters. Indeed, because \(Z\) is
bounded and \(U\) is integrable, \[
E_\theta[U]
=E_0[U]+E_0[UZ^T]\theta=\theta.
\] For a fixed real symmetric positive definite matrix \(W\), the cost
is \[
C(U)=E_0[U^TWU].
\]
\end{caseenglish}

Here \(Z\) can be computed from the observations, and \(U\) is the two-component estimate being output. In the response matrix $E_0[ZU^{\mathsf T}]$, rows correspond to parameter directions and columns to output components. This orientation explains why the correction below uses an inverse transpose.

Since the density of the model is explicit, we can check how the conditions on the mean and response arise from the corresponding expectations.

Under these conditions, consider the claim that rounding the output to finitely many values is enough to preserve the mean and response constraints exactly.

\caseheading[A17.3]{Passage under Review}

\begin{caseenglish}
Approximate \(U\) by finite-valued outputs. The constraints are
preserved, so the finite-output and general-output problems have the
same optimum.
\end{caseenglish}

\passageref{A17.3} infers exact preservation of the constraints and equality of the optimal values from approximation of the outputs. Close outputs can still violate an exact constraint. The ability to approximate the cost also leaves open whether a finite-valued output attains the minimum. To fill the gap, first construct a finite-valued approximation and show how to correct its mean and response. Then prove convergence of the corrected costs and compare the two infima.

Before deriving the general correction, consider a concrete example in which a two-component output is rounded to four possible values. We calculate which conditions fail immediately after rounding and how one correction changes the response and cost.

\caseheading[A17.4]{Constraint Discrepancy After Rounding to Four Values}

\begin{caseenglish}
Before constructing a general correction, consider a rounding rule for
which the error can be calculated directly. Under \(P_0\), let
\(Z_1,Z_2\) be independent and uniform on \([-1,1]\), and choose
\(U=3Z\) and \(W=I_2\). This output has zero mean, response
\(E_0[ZU^T]=I_2\), and cost \(C(U)=6\).

Round each \(Z_i\) to the midpoint of its half-interval: use \(-1/2\)
for a negative value and \(1/2\) for a nonnegative value. Multiplying
these midpoints by 3 gives an output \(V\) with four possible values.
Its mean is still zero, but \[
E_0[ZV^T]=\frac34 I_2,\qquad C(V)=\frac92.
\] The smaller cost does not improve the constrained problem, because
the required response has been lost. Rescaling the output gives
\(\widetilde U=(4/3)V\). It has unit response, but its cost is \[
C(\widetilde U)=(4/3)^2(9/2)=8.
\] Thus rounding alone does not preserve the constraints, and correcting
one rounded output does not recover cost 6.
\end{caseenglish}

In \passageref{A17.4}, a single correction restores the response, while the cost differs from its original value. The general argument therefore needs to follow the costs of a sequence with increasingly fine rounding, in addition to constructing a corrected output.

\caseheading[A17.5]{Two Tasks in the General Approximation Argument}

\begin{caseenglish}
We now return to the general law \(P_0\) and the fixed positive definite
weight \(W\). The example suggests two separate tasks: correct the mean
and response exactly, and prove that the cost of the corrected sequence
converges. A single correction with the right constraints is not yet a
convergence argument.
\end{caseenglish}

To carry this out, first construct finite-valued approximations and measure how their means and responses depart from the required values.

\caseheading[A17.6]{Finite-Valued Approximation and Discrepancies in the Constraints}

\begin{caseenglish}
Choose finite-valued outputs \(V_m\) such that \[
E_0\|V_m-U\|^2\longrightarrow0.
\] They can be obtained by first clipping both components of \(U\) to a
bounded interval and then rounding them to a finite grid. Use a common
finite partition of the outcome space for both components.

Let \[
a_m=E_0[V_m],\qquad R_m=E_0[ZV_m^T].
\] The approximation gives \(a_m\to0\) and \(R_m\to I_2\). For the
second convergence, each entry is controlled by Cauchy--Schwarz: \[
|E_0[Z_i((V_m)_j-U_j)]|
\leq(E_0Z_i^2)^{1/2}
(E_0|(V_m)_j-U_j|^2)^{1/2}\longrightarrow0.
\] These convergences do not assert that \(a_m=0\) or \(R_m=I_2\) at any
finite stage.
\end{caseenglish}

Finer approximation reduces the discrepancies, but the constraints need not hold exactly at each stage. We next use the computed mean and response to correct the approximate output.

\caseheading[A17.7]{Exact Correction of the Mean and Response}

\begin{caseenglish}
For sufficiently large \(m\), \(R_m\) is invertible. Define \[
\widetilde U_m=R_m^{-T}(V_m-a_m),
\] where \(R_m^{-T}\) is the transpose of \(R_m^{-1}\). Then \[
E_0[\widetilde U_m]=0.
\] Because \(E_0[Z]=0\), subtracting \(a_m\) does not change the
response matrix. Multiplication of the output column by a matrix
multiplies its response matrix on the right by the transpose. Thus \[
E_0[Z\widetilde U_m^T]
=E_0[Z(V_m-a_m)^T]R_m^{-1}
=R_mR_m^{-1}=I_2.
\]
\end{caseenglish}

Subtracting the mean and then multiplying the output by the inverse transpose restores the mean and response exactly. The phrase “correct using the inverse” leaves the orientation unclear. Multiplying the output on the left by a matrix multiplies the response matrix on the right by its transpose, so the output must be multiplied by the inverse transpose.

\Needspace{9\baselineskip}
Once the mean and response have been restored, two points remain to be checked. The corrected output must still take finitely many values, and its cost must approach the original output's cost as the approximation is refined.

\caseheading[A17.8]{Cost Convergence and Realization With Finite-Valued Outputs}

\begin{caseenglish}
Since \(R_m^{-T}\to I_2\) and \(a_m\to0\), the corrected outputs still
satisfy \[
E_0\|\widetilde U_m-U\|^2\longrightarrow0.
\] For fixed \(W\), this implies \(C(\widetilde U_m)\to C(U)\). For
example, \[
|C(\widetilde U_m)-C(U)|
\leq\|W\|\,
\|\widetilde U_m-U\|_{L^2}
\bigl(\|\widetilde U_m\|_{L^2}+\|U\|_{L^2}\bigr),
\] Here \(\|W\|\) is the operator norm, and
\(\|V\|_{L^2}=(E_0\|V\|^2)^{1/2}\). The right side tends to zero.

Each \(V_m\) is constant on finitely many cells of the outcome space.
Because \(R_m\) is invertible, the affine correction is injective and
maps distinct values of \(V_m\) to distinct values. Thus
\(\widetilde U_m\) takes the same finite number of distinct values as
\(V_m\).
\end{caseenglish}

The corrected finite-valued outputs can therefore approximate the original cost. Apply the construction to each feasible output in the general class and compare the infima of the two cost problems.

\caseheading[A17.9]{Comparing the Two Infima}

\begin{caseenglish}
Let \(c_{\mathrm{all}}\) be the infimum of the costs of all
square-integrable outputs satisfying the two constraints. Let
\(c_{\mathrm{fin}}\) be the infimum over those that are finite-valued.
Assume that at least one feasible square-integrable output exists.

Every finite-valued feasible output belongs to the general class, so \[
c_{\mathrm{all}}\leq c_{\mathrm{fin}}.
\] Conversely, for any feasible \(U\), the construction gives
finite-valued feasible outputs whose costs approach \(C(U)\). Thus \[
c_{\mathrm{fin}}\leq C(U)
\] for every such \(U\). Taking the infimum over \(U\) gives the reverse
inequality. Therefore \[
c_{\mathrm{all}}=c_{\mathrm{fin}}.
\] This equality of infima does not assert that the finite-valued class
contains an optimizer.
\end{caseenglish}

Passages (A17.6)--(A17.8) construct and correct a sequence of finite-valued outputs and show that their costs approach the original cost. \passageref{A17.9} uses that construction to compare the two infima in both directions. It leaves open whether a single finite-valued replacement has the same cost.

We return to the model in which we rounded to four outputs. We first calculate the limit of the costs of the corrected finite-valued outputs as the partition is refined.

\caseheading[A17.10]{The Cost of the Corrected Finite-Valued Outputs Tends to $6$}

\begin{caseenglish}
In the uniform example above, using \(m\) equal intervals per coordinate
gives an explicit version of the corrected sequence. The number of
possible outputs is allowed to grow with \(m\). We can then check both
convergence of the costs and the distinction between an infimum and an
attained minimum.

Divide \([-1,1]\) into \(m\) equal intervals and let \(Q_m(z)\) be the
midpoint of the interval containing \(z\). For \(m\geq2\), define \[
V_m=3(Q_m(Z_1),Q_m(Z_2))^T.
\] It has at most \(m^2\) values. Symmetry gives \(E_0[V_m]=0\), but its
response is \[
R_m=(1-m^{-2})I_2,
\] not \(I_2\). The corrected output is \[
\widetilde U_m=\frac{V_m}{1-m^{-2}},
\] which satisfies both constraints exactly. Its cost is \[
C(\widetilde U_m)=\frac{6}{1-m^{-2}}\longrightarrow6.
\] Before correction, the cost is \(C(V_m)=6(1-m^{-2})\), but \(V_m\)
does not satisfy the response constraint.

Given the interval containing \(Z_i\), the conditional mean of \(Z_i\)
is the midpoint \(Q_m(Z_i)\). Averaging the squared midpoint over the intervals gives \[
E_0[Q_m(Z_i)^2]=\frac{1-m^{-2}}3.
\] Thus \(E_0[Z_i\,3Q_m(Z_i)]=1-m^{-2}\). Independence and symmetry make
the off-diagonal response entries zero.
\end{caseenglish}

In the second-moment calculation, $Z_i$ has variance $1/3$. Conditional on its interval, which has length $2/m$, its variance is $1/(3m^2)$. The conditional mean is the midpoint $Q_m(Z_i)$, which has mean zero over all intervals. The law of total variance therefore gives $E_0[Q_m(Z_i)^2]=1/3-1/(3m^2)$. This value gives the response after rounding and determines the limiting cost after correction.

We now have a sequence with costs tending to $6$. Next we check whether a cost below $6$ is possible and whether a finite-valued output can attain $6$.

\caseheading[A17.11]{An Infimum Unattained by Finite-Valued Outputs}

\begin{caseenglish}
For every feasible output \(U\), \[
E_0\|U-3Z\|^2=C(U)-6.
\] Indeed, \(E_0[Z^TU]=2\) follows from the response constraint, and
\(E_0\|Z\|^2=2/3\). Therefore \(C(U)\geq6\), with equality only if
\(U=3Z\) almost surely. Since \(3Z\) is continuously distributed, no
finite-valued output can equal it almost surely. The finite-valued class
has infimum \(6\), but does not attain it.
\end{caseenglish}

Attaining the infimum $6$ in this model requires the output to agree with the continuously distributed $3Z$, so no finite-valued output attains it. This nonattainment result concerns the model with the specified density. The general approximation theorem gives equality of the infima. The number \(m^2\) of output values in this construction grows with the sequence, so it supplies no common upper bound on their number.

When rechecking the argument, distinguish approximate agreement of the mean and response from exact agreement. Check the orientation of the inverse transpose, convergence of the cost, realization with finite-valued outputs, and both inequalities between the infima. A claim that the minimum is attained needs a separate justification.

\subsection{Details of Appendix Case A21}\label{ux4ed8ux9332d-ux6bd4ux8f03ux5206ux5e03ux306eux4e8aux4f8bux3068ux5c0eux51faux306eux8a73ux7d30}\label{d.1-ux4e00ux822cux306eux6bd4ux8f03ux5148ux304bux3089ux9078ux3093ux3060ux6bd4ux8f03ux5148ux3078ux7b2c5.5ux7bc0ux306eux5168ux5c0eux51fa}\label{sec:comparison-estimate-derivation}

In \caseref{case:distribution-layout}, we first derived an upper bound for an arbitrary reference distribution and then chose one suited to the application. Here we specify the setup for comparing the laws of the first \(k\) coin outcomes. We proceed from a calculation at a single label to an upper bound for the mixture over labels. We then apply the bound when the reference distribution or the acceptance condition changes. We also give an example that opens with the upper bound used in an application.

\addtocontents{toc}{\protect\setcounter{tocdepth}{3}}
\bookmarksetup{depth=3}
\Needspace{12\baselineskip}
\subsubsection{Distributions Being Compared and Notation}\label{d.1.1-ux8a2dux5b9aux3068ux8aadux8005ux304cux78baux304bux3081ux308bux554fux3044}

We compare the law of the first \(k\) outcomes in the generated sequence with the law of \(k\) independent coins. Write \(w_y\) for the probability of choosing label \(y\) and \(q_y\) for the probability of outcome \(1\) under that label. Write \(t\) for the probability of outcome \(1\) for the independent reference coins. The following passage defines the two distributions in this setup.

\caseexcerpt{A21.1}

\begin{caseenglish}
For \(n\geq2\) and \(1\leq k\leq n\), let \(y\) range over a nonempty
finite label set. Its probabilities \(w_y\) are nonnegative and sum to
one. Each label specifies a coin probability \(q_y\in(0,1)\).

Given \(y\), with probability \(1-1/n\) toss \(n\) coins independently.
With probability \(1/n\), toss one coin and copy its outcome to all \(n\) positions.
In either case, each coin toss yields \(1\) with probability \(q_y\). The first \(k\)
outcomes have law \[
P_y=(1-1/n)Q_{q_y}^{(k)}+(1/n)J_{q_y}^{(k)}.
\] Here \(Q_q^{(k)}\) is the law of \(k\) independent coins with
probability \(q\) of one, while \(J_q^{(k)}\) assigns probabilities
\(q\) and \(1-q\) to the all-one and all-zero sequences. Let \[
\overline P=\sum_yw_yP_y.
\] The label weights may be conditional probabilities after an
acceptance event, provided that event has positive probability and the
conditional generation law \(P_y\) is the one specified here. They are
not assumed to be uniform.

The label set, weights, and coin probabilities may depend on \(n\); this
dependence is suppressed in the notation. We compare \(\overline P\)
with \(Q_t^{(k)}\) for an arbitrary \(0<t<1\). The same comparison
probability \(t\) is used for every label. Relative entropy is \[
D(P\|Q)=\sum_xP(x)\log(P(x)/Q(x)),
\] with natural logarithms and zero contribution when \(P(x)=0\). The
selected comparison probability in a later application will be written
\(t_*\). We write \(\operatorname{Ber}(q)\) for the distribution of one
coin with probability \(q\) of one.
\end{caseenglish}

\Needspace{9\baselineskip}
For the following opening, fix a reference probability \(t_*\in(0,1)\) and leave its numerical value unspecified. Stating the bound first lets readers interested in a particular application see what they will need to estimate for its chosen reference probability. Sections~B.4.2 and~B.4.3 then justify the two terms for arbitrary \(t\). The first term bounds dependence from copying an outcome at a fixed label. The second term is $k$ times the weighted average of the relative entropies between the label-specific coin laws and the reference coin law with probability $t_*$. \passageref{A21.6} bounds that term by a squared difference, and Section~B.4.4 chooses reference probabilities for specific applications.

\caseexcerpt{A21.2}

\begin{caseenglish}
Fix any comparison probability \(t_*\in(0,1)\); it need not minimize any
criterion. Combining the correlation and marginal contributions gives \[
D(\overline P\|Q_{t_*}^{(k)})
\leq\frac{(k-1)\log2}{n}
+k\sum_yw_yD(\operatorname{Ber}(q_y)\|
                  \operatorname{Ber}(t_*)).
\] To justify the two contributions, we now return to a general
comparison probability \(t\).
\end{caseenglish}

\Needspace{17\baselineskip}
\subsubsection{Identity for a Fixed Label}\label{d.1.2-ux4e00ux3064ux306eux30e9ux30d9ux30ebux3067ux6bd4ux8f03ux5148ux3092ux5909ux66f4ux3059ux308b}

\passageref{A21.2} states the bound first for the reference used in the application. The proof keeps the reference probability \(t\) arbitrary and starts with an identity at a fixed label. Bounding the marginal relative entropy by a squared difference in \passageref{A21.6} of B.4.3 gives the form of the bound in \eqref{eq:comparison-upper-bound} in Appendix~A. First fix one label and let \(P\) be the law of the first \(k\) outcomes under that label. Each coordinate has the same probability \(q\) of outcome \(1\). We compute the change in relative entropy when the reference goes from independent coins with probability \(q\) to independent coins with probability \(t\). The coordinates under \(P\) need not be independent.

\caseexcerpt{A21.3}

\begin{caseenglish}
Let \(P\) be a distribution on \(\{0,1\}^k\), with every one-coordinate
marginal equal to \(\operatorname{Ber}(q)\), where \(0<q<1\). For any
\(0<t<1\), \[
D(P\|Q_t^{(k)})-D(P\|Q_q^{(k)})
=\sum_xP(x)\log\frac{Q_q^{(k)}(x)}{Q_t^{(k)}(x)}.
\] Both reference laws are products, so the logarithm is a sum over
coordinates. Taking the expectation uses only the one-coordinate
marginals: \[
\begin{aligned}
\sum_xP(x)\log\frac{Q_q^{(k)}(x)}{Q_t^{(k)}(x)}
&=\sum_{i=1}^k\sum_{a=0}^1
  P_i(a)\log\frac{\operatorname{Ber}(q)(a)}
                      {\operatorname{Ber}(t)(a)}\\
&=kD(\operatorname{Ber}(q)\|\operatorname{Ber}(t)).
\end{aligned}
\] Here \(P_i\) is the marginal law at coordinate \(i\). Therefore \[
D(P\|Q_t^{(k)})
=D(P\|Q_q^{(k)})
+kD(\operatorname{Ber}(q)\|\operatorname{Ber}(t)).
\]

Apply the identity to each \(P_y\). Its first term measures the
discrepancy from independent coins with its own marginal probability.
The second compares that marginal probability with the chosen reference
\(t\).
\end{caseenglish}

The identity separates the discrepancy from independent coins with the same marginals from the change due to using a different reference law. At this stage $t$ remains arbitrary. Specify the reference law explicitly and indicate which term accounts for dependence and which concerns the one-coordinate distributions.

\Needspace{12\baselineskip}
\subsubsection{Upper Bound for the Mixture Over Labels}\label{d.1.3-ux30e9ux30d9ux30ebux3092ux5e73ux5747ux3057ux4e8cux3064ux306eux5bc4ux4e0eux3092ux8a55ux4fa1ux3059ux308b}

The preceding step gave the identity for changing the reference law at one label. Now consider \(\overline P\), the mixture of the laws \(P_y\) over labels. Convexity of relative entropy bounds the relative entropy of \(\overline P\) above by the weighted average of the values for \(P_y\). Substitute the preceding identity into that average.

\caseexcerpt{A21.4}

\begin{caseenglish}
For fixed positive \(Q\), relative entropy is convex in its first
argument. This follows from convexity of \(p\log p\), since the
remaining term \(-\sum_xP(x)\log Q(x)\) is linear in \(P\). Hence \[
\begin{aligned}
D(\overline P\|Q_t^{(k)})
&\leq\sum_yw_yD(P_y\|Q_t^{(k)})\\
&=\sum_yw_yD(P_y\|Q_{q_y}^{(k)})
+k\sum_yw_yD(\operatorname{Ber}(q_y)\|
                  \operatorname{Ber}(t)).
\end{aligned}
\]
\end{caseenglish}

The first line in \passageref{A21.4} is an inequality from convexity. The average of the label-wise relative entropies serves as an upper bound on the relative entropy of the mixture.

\Needspace{9\baselineskip}
The bound is the sum of a term due to dependence among the coordinates and a term due to the discrepancy between each label's coin probability and the reference probability. First bound the dependence term using the probability \(1/n\) of copying one outcome to all coordinates.

\caseexcerpt{A21.5}

\begin{caseenglish}
For each label, convexity also gives \[
D(P_y\|Q_{q_y}^{(k)})
\leq \frac1n D(J_{q_y}^{(k)}\|Q_{q_y}^{(k)}).
\] The independent-coin branch has zero relative entropy from its own
law. For the shared-coin branch, only two sequences have nonzero
probability. Direct calculation gives \[
\begin{aligned}
D(J_q^{(k)}\|Q_q^{(k)})
&=q\log\frac{q}{q^k}
 +(1-q)\log\frac{1-q}{(1-q)^k}\\
&=(k-1)H(q),
\end{aligned}
\] where \(H(q)=-q\log q-(1-q)\log(1-q)\leq\log2\). Consequently, \[
\sum_yw_yD(P_y\|Q_{q_y}^{(k)})
\leq\frac{(k-1)\log2}{n}.
\]
\end{caseenglish}

Using \passageref{A21.5} in the first term of \passageref{A21.4} gives the following bound, with the dependence term controlled by the probability $1/n$ of copying the same outcome to all coordinates.
\[
D(\overline P\|Q_t^{(k)})
\leq \frac{(k-1)\log 2}{n}
+k\sum_y w_y D(\operatorname{Ber}(q_y)\|\operatorname{Ber}(t)).
\]
Fixing $t=t_*$ gives exactly the bound stated at the start in \passageref{A21.2}. We now bound the relative entropy between each label's coin law and the reference coin law by a squared difference.

\caseexcerpt{A21.6}

\begin{caseenglish}
To control the marginal discrepancy, apply \(\log z\leq z-1\) to obtain
\[
\begin{aligned}
D(\operatorname{Ber}(q)\|\operatorname{Ber}(t))
&\leq q\left(\frac qt-1\right)
 +(1-q)\left(\frac{1-q}{1-t}-1\right)\\
&=\frac{(q-t)^2}{t(1-t)}.
\end{aligned}
\] Therefore the general bound is \[
\boxed{
D(\overline P\|Q_t^{(k)})
\leq\frac{(k-1)\log2}{n}
+\frac{k}{t(1-t)}\sum_yw_y(q_y-t)^2.
}
\] This holds for every \(0<t<1\). No optimizing property of \(t\) has
been used.
\end{caseenglish}

Combining the two estimates gives a bound for an arbitrary reference distribution. The first term bounds the dependence that arises, conditional on a label, from copying a single coin outcome to all coordinates. The second term requires a separate estimate of the weighted mean squared difference between the coin probabilities $q_y$ and the reference probability $t$.

\Needspace{12\baselineskip}
\subsubsection{Applying the General Upper Bound}\label{d.1.4-ux6bd4ux8f03ux5148ux3092ux9078ux3073ux8ffdux52a0ux6761ux4ef6ux3092ux78baux8a8dux3059ux308b}

With the general upper bound established, choose a reference distribution for each application and determine how far each label's coin probability is from the reference probability. First use the two equally likely labels of \caseref{case:coin-mixture} and choose independent fair coins as the reference. The following passage substitutes the corresponding mean squared difference into the bound and verifies that both terms tend to zero under \(k/n\to0\).

\caseexcerpt{A21.7}

\begin{caseenglish}
For the labels of Case \ref{case:coin-mixture}, \[
w_{-1}=w_{+1}=1/2,\qquad
q_{n,y}=1/2+y/(4\sqrt n).
\] Choose \(t_*=1/2\). The squared marginal discrepancy is \[
\sum_yw_y(q_{n,y}-t_*)^2=\frac1{16n}.
\] Substituting this value into the general bound gives \[
D(\overline P_n^{(k)}\|Q_{1/2}^{(k)})
\leq\frac{(k-1)\log2}{n}+\frac{k}{4n}.
\] Thus the bound tends to zero for \(k=o(n)\).
\end{caseenglish}

For two equally likely labels, we controlled both terms using $1/2$ as the reference probability. The squared discrepancy here averages $(q_{n,y}-t_*)^2$ over the two labels. Next suppose that the center of the two coin probabilities changes with $n$. We compare \(\overline P_n^{(k)}\) with two reference laws for independent coins, one with probability \(t_n\) and one with fixed probability \(t_*\).

\caseexcerpt{A21.8}

\begin{caseenglish}
If instead \(q_{n,y}=t_n+y/(4\sqrt n)\) with equal label probabilities
and \(t_n\in[1/3,2/3]\), compare first with the moving reference
\(t=t_n\). Since \(t_n(1-t_n)\geq2/9\), \[
D(\overline P_n^{(k)}\|Q_{t_n}^{(k)})
\leq\frac{(k-1)\log2}{n}+\frac{9k}{32n}.
\] For a fixed \(0<t_*<1\), however, \[
\frac12\sum_{y\in\{-1,+1\}}(q_{n,y}-t_*)^2
=(t_n-t_*)^2+\frac1{16n},
\] where the sum is over the two labels. Substituting into the general
bound gives \[
D(\overline P_n^{(k)}\|Q_{t_*}^{(k)})
\leq \frac{(k-1)\log2}{n}
 +\frac{k}{t_*(1-t_*)}
 \left((t_n-t_*)^2+\frac1{16n}\right).
\] This gives the sufficient condition \[
k/n+k(t_n-t_*)^2\longrightarrow0.
\]
\end{caseenglish}

The upper bounds in \passageref{A21.8} give sufficient conditions for the relative entropy to converge to zero. For a moving reference, $k/n\to 0$ suffices. For a fixed reference, $k/n+k(t_n-t_*)^2\to 0$ suffices. The constant \(9/32\) for the reference that changes with the sequence length $n$ follows from restricting \(t_n\) to the interval from \(1/3\) to \(2/3\). The same uniform constant cannot be used without further justification if the reference approaches \(0\) or \(1\).

\Needspace{9\baselineskip}
We now consider the case where acceptance depends only on the label and has positive probability. Conditional on an accepted label, the law $P_y$ for generating the first $k$ coordinates stays the same. Only the mixture weights change, becoming the probabilities of the labels conditional on acceptance. Use these weights in the same upper bound. The question is how fast the mean squared discrepancy from the fixed reference probability \(t_*\) tends to zero as \(n\) grows. The next example asks whether concentration of the conditional distribution in every fixed neighborhood implies a rate of \(1/n\).

\caseexcerpt{A21.9}

\begin{caseenglish}
For general conditional label weights, obtaining a small probability of
labels outside every fixed neighborhood of \(t_*\) does not by itself
give \[
\sum_yw_y(q_y-t_*)^2=O(1/n).
\] For example, put all label probability on \(q_n=t_*+n^{-1/4}\), for
sufficiently large \(n\). The label lies inside every fixed neighborhood
eventually, but its squared discrepancy is \(n^{-1/2}\), not \(O(1/n)\).
\end{caseenglish}

In the example, the coin probability eventually lies in every fixed neighborhood, yet the squared error is $n^{-1/2}$, which is larger in order than $1/n$. A bound available for general reference distributions does not by itself establish convergence of the generated law to the chosen one. Small probability outside each fixed neighborhood alone does not give a mean squared error of order $1/n$. We next show why the order of the width of the acceptance window still matters when the window shrinks with $n$.

\caseexcerpt{A21.10}

\begin{caseenglish}
The following is a separate application with one accepted label. It uses
the same independent/shared-coin mechanism, but replaces the two-label
distribution of Case \ref{case:coin-mixture}.

Suppose an acceptance window requires only \[
(q-1/2)^2\leq\frac{\log n}{n}.
\] For \(n\geq16\), take the single label \[
q_n=\frac12+\sqrt{\frac{\log n}{n}},
\] and use the same independent/shared-coin mechanism with this
probability. This label lies in the window. There is only one label, so
its acceptance probability is one. For this example, let \(P_n^{(k)}\)
be the law of the first \(k\) outcomes generated using \(q_n\): \[
P_n^{(k)}:=(1-n^{-1})Q_{q_n}^{(k)}+n^{-1}J_{q_n}^{(k)},
\qquad 1\leq k\leq n.
\] Put \[
k_n=\left\lfloor\frac{n}{\log n}\right\rfloor.
\] Then \(k_n/n\to0\), but the relative entropy of the retained law from
\(Q_{1/2}^{(k_n)}\) does not tend to zero.

To see this, write \[
d(a)=D(\operatorname{Ber}(1/2+a)\|
                  \operatorname{Ber}(1/2)).
\] It satisfies \(d(0)=d'(0)=0\) and \[
d''(a)=\frac1{1/4-a^2}\geq4.
\] Hence \(d(a)\geq2a^2\). The reference-change identity and
nonnegativity of the within-label term give \[
\begin{aligned}
D(P_n^{(k_n)}\|Q_{1/2}^{(k_n)})
&\geq k_n d\!\left(\sqrt{\log n/n}\right)\\
&\geq 2k_n\frac{\log n}{n}\longrightarrow2.
\end{aligned}
\] The lower bound tends to two, so the discrepancy cannot vanish.
\end{caseenglish}

For the label at the edge of this acceptance window, the relative entropy stays away from zero even though $k/n$ tends to zero. The window width of \(\log n/n\) in squared error does not imply a mean squared error of order \(1/n\) among the accepted labels. The example above puts all probability at the edge and gives a counterexample. Using only the window condition, the upper bound gives the sufficient condition \(k\log n/n\to0\), which differs from \(k/n\to0\) in the initial two-label example.

The next application uses a different label set from the two equally likely labels. We use the same general estimate and state the condition under which the required label is available.

\caseexcerpt{A21.11}

\begin{caseenglish}
In this separate example, suppose the allowed labels include a
probability \(q_n\) satisfying \[
|q_n-t_*|\leq\frac1{2n},
\qquad 0<t_*<1,
\] and suppose that label has positive probability. For example, \(q_n\)
may be obtained by rounding \(nt_*\) to the nearest integer and dividing
by \(n\), when such grid labels are allowed. For sufficiently large
\(n\), \(q_n\in(0,1)\).

Condition on this one label. For the \(q_n\) selected in this example,
write the law of the first \(k\) outcomes as \[
P_n^{(k)}:=(1-n^{-1})Q_{q_n}^{(k)}+n^{-1}J_{q_n}^{(k)},
\qquad 1\leq k\leq n.
\] The general bound then gives \[
D(P_n^{(k)}\|Q_{t_*}^{(k)})
\leq\frac{(k-1)\log2}{n}
+\frac{k}{4n^2t_*(1-t_*)}.
\] For this label, \((q_n-t_*)^2\leq 1/(4n^2)\). The conditional
distribution uses this single label.
A general acceptance event requires its own bound on the average
squared difference.
\end{caseenglish}

If the rounded value $q_n$ is available and the corresponding label has positive probability, we can condition on that label. Then the squared difference in the coin probabilities satisfies $(q_n-t_*)^2\leq 1/(4n^2)$. To bound the relative entropy, multiply this squared difference by $k/[t_*(1-t_*)]$ in the second term of the upper bound.

The derivation above obtains the bound for a general reference probability $t$ before substituting the application's choice $t_*$. If the bound is presented first, as in \passageref{A21.2}, direct readers to the identity for arbitrary $t$ and the averaging over labels so they can verify the bound. The next passage summarizes the order of the derivation and its application.

Appendix~B.4.1 defines the distributions and weights, and B.4.2 changes the reference distribution for one label. B.4.3 averages over labels and bounds the dependence and discrepancy in coin probabilities. B.4.4 substitutes the reference probability $t_*$ and checks the conditions under which the error is small for that reference.

\caseexcerpt{A21.12}

\begin{caseenglish}
We first derive the estimate for an arbitrary comparison probability
\(t\). The reference-change identity separates within-label dependence
from the marginal discrepancy. Convexity then controls the mixture, and
the two contributions give the general bound. Only after that
calculation do we choose \(t=t_*\). For the application, check the
weighted squared discrepancy \(\sum_y w_y(q_y-t_*)^2\) and the
availability of any selected label.
\end{caseenglish}

\passageref{A21.12} summarizes the order from general derivation to specific application. The $w_y$ are the label weights. When conditioning on acceptance, use the weights conditional on acceptance. This paragraph follows the setup and formulas, which define the objects and justify the estimate. Moving the summary to the beginning would leave those definitions and grounds to be supplied.

In either order, state the roles of the general reference probability $t$ and the application's choice $t_*$ so readers can trace the justification for the upper bound and the conditions under which it applies.

\addtocontents{toc}{\protect\setcounter{tocdepth}{2}}
\bookmarksetup{depth=2}

\section{Index and Sources of Cases}\label{ux4ed8ux9332b-ux4ebaux5de5ux4f8bux3068ux5341ux306eux89b3ux70b9ux306eux5bfeux5fdc}

\subsection{Case Index, Sources, and Related Materials}\label{sec:case-materials}

See \hyperref[sec:appendix-case-guide]{the opening of Appendix A} for the numbering of cases and how to read the example passages. The index below locates the cases by perspective. The next table identifies the sources of the cases. The right column records specific links to development trials or revisions where applicable. Category (A) concerns the published RLD paper. Category (B) covers cases used during the transition to the ten perspectives, including cases written for those trials. Category (C) covers other real examples and examples adapted from them. The label “Constructed” applies to the remaining examples made for illustration without drawing on a specific real case. The A in an appendix case number follows a separate numbering convention.

The first table links cases in the main text and appendices to the ten perspectives and related derivations. A case can illustrate more than one perspective. Appendix~B gives derivations and compares what happens under changed conditions for averages over reports and verification outcomes (B.1), solution counts and traces (B.2), finite-valued approximation and restoration of constraints (B.3), and bounds with different reference distributions (B.4).

\begin{longtable}[]{@{}
  >{\raggedright\arraybackslash}p{(\columnwidth - 4\tabcolsep) * \real{0.3333}}
  >{\raggedright\arraybackslash}p{(\columnwidth - 4\tabcolsep) * \real{0.3333}}
  >{\raggedright\arraybackslash}p{(\columnwidth - 4\tabcolsep) * \real{0.3333}}@{}}
\toprule\noalign{}
\begin{minipage}[b]{\linewidth}\raggedright
Perspective
\end{minipage} & \begin{minipage}[b]{\linewidth}\raggedright
Cases and related derivations
\end{minipage} & \begin{minipage}[b]{\linewidth}\raggedright
What the cases examine
\end{minipage} \\
\midrule\noalign{}
\endhead
\bottomrule\noalign{}
\endlastfoot
1 Identifying the Objects & \caseref{case:transformed-weights} in Section~4.2 and \caseref{case:terms} and \caseref{case:recovery} in Appendix~A.1 &
What a new symbol denotes, whether one can distinguish quantities called by the same name, and which records a map recovers. \\
2 Definitions, Conditions, and Dependence on Choices & \caseref{case:assumptions} through \caseref{case:verification} in Appendix~A.2 and \hyperref[sec:verification-derivation]{Appendix B.1} &
The cases show which assumptions each result needs. A7 also compares choosing the reporting rule before or after disclosure with the same input--label distribution. \\
3 Attributing Properties and Relations & \caseref{case:icof} in Section~9.2 and \caseref{case:fibers} through \caseref{case:dimension} in Appendix~A.3 &
Whether sets are equal or have the same size, what has the stated optimal value or dimension, and what a map can reach. \\
4 Grounds for Constructions, Counts, and Inferences & \caseref{case:counting} through \caseref{case:quotient-trace} in Appendix~A.4 and \hyperref[sec:quotient-trace-derivation]{Appendix B.2} &
Which divisor turns a count into a probability, what is averaged, and which term can be bounded using a condition. \\
5 Matching Claims to Proof Steps & \caseref{case:quadratic-minimum} through \caseref{case:finite-outputs} in Appendix~A.5 and \hyperref[sec:finite-outputs-derivation]{Appendix B.3} &
Whether the lower bound holds for every candidate and its value is attained in the original problem. For an approximating sequence, which value it approaches. \\
6 Purpose and Connections of Explanations & \caseref{case:compression} through \caseref{case:equal-weight-direction} in Appendix~A.6 &
Why reading only the horizontal component calls for projection, and why strings of equal probability can be represented by one direction. \\
7 Hierarchy and Placement & \caseref{case:coin-mixture} through \caseref{case:moved-proof} in Appendix~A.7, the change of variables in Section~5.3, \caseref{sec:reconstruction-trial} in Section~9.3, \caseref{case:rld} in Section~10.1, and \hyperref[sec:comparison-estimate-derivation]{Appendix B.4} &
Where to define a common transformation, where to place estimates needed for a conclusion and apply a general formula, and how to direct readers to a proof after moving it. \\
8 Syntax, Formulas, and Presentation & \caseref{case:sentence-math} through \caseref{case:reference-direction} in Appendix~A.8 &
Whether a formula states a conclusion, whether conditions carry over to split sentences, and whether directions match the location of formulas. \\
9 Benefits of Naming and Abstraction & \caseref{case:naming} through \caseref{case:torsor} in Appendix~A.9 &
Whether a name saves readers from repeated explanations of later calculations or comparisons. \\
10 Roles of Negation, Internal Notes, and Repetition & \caseref{case:scope} through \caseref{case:repetition} in Appendix~A.10
& What a record verifies, how far a calculation supports a conclusion, and what a preview or restatement conveys at its location. \\
\end{longtable}

\medskip
\noindent\textbf{Sources of Cases and Their Use During Development}

The research manuscripts underlying the cases were written or coauthored by the author. The middle column gives the source of each passage, using the categories defined at the start of Appendix~C.1. The middle column also indicates where English wording comes from an earlier draft. In the right column, use during development refers to the trials in Section~9 and the checks in \appendixref{sec:dev-8-6}{D.2}. The column relates the original passages used and the responses obtained in that work to examples adapted to illustrate the same issues. For the published RLD paper, it gives the relation to the drafts and revision records discussed in Section~10. For examples based on earlier drafts of specific research papers, the source column cites the published paper where the correspondence could be established. These examples illustrate in a different setting a problem with the exposition in the earlier draft.

\begin{longtable}{@{}>{\raggedright\arraybackslash}p{.21\linewidth}>{\raggedright\arraybackslash}p{.40\linewidth}>{\raggedright\arraybackslash}p{.33\linewidth}@{}}
\toprule
Case & Category and source of the displayed material & Relation to materials used during development \\
\midrule
\endhead
\bottomrule
\endlastfoot
\caseref{case:rld} & (A) English passages quoted from the drafts of Hayashi's RLD paper before and after revision. & The input and revised drafts are publicly available (\sectionlink{sec:dev-8-3}{10.2}). \\
\caseref{case:zero-correlation} & (A) Correlation-coefficient example adapted from a revision clarifying the scope of conditions in the manuscript on attainability~\citep{HayashiChannelRLD}. & Illustrates a related earlier local revision. The displayed passages are an adaptation. \caseref{case:rld} concerns restructuring the full manuscript. \\
\caseref{case:icof} & (B) A passage from the abstract of Hayashi and Ouyang's pre-submission draft and an AI response. & The abstract sentence was used in the first trial. The response after the author pointed out the issues is also shown (Section~9.2). \\
\caseref{sec:reconstruction-trial} & (B) Input passage constructed to examine the order of explanations about projection and reconstruction. & Audited in the follow-up trial by the subagents given instruction C, instruction D, and instruction E (Section~9.3). \\
\caseref{case:transformed-weights} & (Constructed) A minimization problem in two real variables illustrates rewriting the cost and constraint. Section~5.3 compares where to explain recovery of the solution in the original variables. & \\
\caseref{case:terms} & (C) Several short examples adapted from a research draft in which a term had shifting referents. & \\
\caseref{case:recovery} & (C) An example about recovering records, adapted from a distinction about the scope of recovery in an earlier draft of the paper on conditional double Markovity~\citep{HayashiZhao2026DoubleMarkov}. & \\
\caseref{case:assumptions} & (Constructed) An estimation problem with two observations compares which assumptions each conclusion requires. & \\
\caseref{case:selection} & (C) Hidden-bit example adapted from a research draft in which the order of disclosure and reporting mattered. & \\
\caseref{case:rotating-support} & (Constructed) A two-by-two matrix example designed to distinguish support conditions. & \\
\caseref{case:verification} & (C) Reporting, verification, and disclosure from a research draft recast with small sets and a different scoring rule. & Illustrates how the information available when choosing a report affects the order of choosing and averaging, a question also examined in \appendixref{sec:development-six-cases}{D.2.2}. The trial used different inputs. \\
\caseref{case:fibers} & (C) A coset example adapted from the distinction between equality of sets and equality of their sizes in an earlier draft of the paper on partial stabilizer learning~\citep{HayashiLu2026PartialStabilizer}. & Addresses the same issue as another passage in \appendixref{sec:dev-8-6}{D.2}. \\
\caseref{case:attribution} & (C) Two problems in an earlier quantum multiparameter estimation draft~\citep{HayashiOuyang2026Adaptive}, recast in a model with independent errors. & The trial used the original wording (\caseref{case:icof}). Passages A9.5 and A9.6 are responses from the separate five-passage comparison in Appendix D.2.1 using that wording. \\
\caseref{case:dimension} & (Constructed) Binary strings illustrate what happens when a space and its dimension are confused. & \\
\caseref{case:counting} & (C) A nine-element example adapted from the distinction between a count, a probability, and the number of distinct values in an earlier draft of the paper on partial stabilizer learning~\citep{HayashiLu2026PartialStabilizer}. & \appendixref{sec:dev-8-6}{D.2} uses related original wording. \\
\caseref{case:operation-order} & (Constructed) An example with a finite distribution and matrix products. & \\
\caseref{case:acceptance} & (C) A numerical-function example adapted from a research draft linking an acceptance window to a later estimate. & \\
\caseref{case:quotient-trace} & (C) A small finite-set example illustrating how solvability in a quotient, probability, and a trace are related. & \\
\caseref{case:quadratic-minimum} & (Constructed) A quadratic-cost example designed to distinguish a candidate, a lower bound, and attainment. & \\
\caseref{case:lifted-optimization} & (C) A small matrix example adapted from steps of a calculation in a working draft on quantum multiparameter estimation~\citep{HayashiOuyang2026Adaptive}. & \\
\caseref{case:finite-outputs} & (C) Approximation by finite measurement outputs and restoration of constraints, recast with a two-component random variable. & \\
\caseref{case:compression} & (Constructed) A two-dimensional example designed to distinguish the domains of inputs and outputs in operator compression. & \\
\caseref{case:equal-weight-direction} & (C) A binary-string example adapted from a research draft in which a direction is selected from the space associated with a common statistic. & \\
\caseref{case:coin-mixture} & (Constructed) Binary strings illustrate dependence and discrepancy from a reference distribution. & \\
\caseref{case:distribution-layout} & (Constructed) Uses the reference distributions in \caseref{case:coin-mixture} to compare where to put the derivation and the substitution. & \\
\caseref{case:moved-proof} & (Constructed) Hypothetical formulas and references illustrate moving an explanation between the main text and an appendix. & \\
\caseref{case:sentence-math} & (Constructed) A simple function illustrates when a formula completes a sentence. & \\
\caseref{case:reference-direction} & (C) An example using hypothetical equation numbers to recreate a reference that misstates the order of the equations in an earlier draft of the paper on partial stabilizer learning~\citep{HayashiLu2026PartialStabilizer}. & \appendixref{sec:dev-8-6}{D.2} uses related original wording. \\
\caseref{case:naming} & (Constructed) An example designed to compare the effects of naming a condition. & \\
\caseref{case:lagrangian} & (C) Two derivations used before and after revision of a draft of the paper on Schur--Weyl reduction for quantum estimation~\citep{ZhangHayashi2026SchurWeyl}, adapted to a small quadratic-cost problem. & \\
\caseref{case:torsor} & (C) A method for generating candidates from an earlier draft of the paper on partial stabilizer learning~\citep{HayashiLu2026PartialStabilizer}, adapted to a small example with residues. & \\
\caseref{case:scope} & (C) A separate calculation inspired by a revision that put a research draft's result first. & \appendixref{sec:dev-8-6}{D.2} checked a necessary negation in a different passage. \\
\caseref{case:saved-checks} & (Constructed) A function and hypothetical records illustrate how to read records of calculation checks. & \\
\caseref{case:stopping-mirror} & (Constructed) Two optimization examples designed to distinguish the end of a search from a mathematical stopping condition. & \\
\caseref{case:numerical-limits} & (Constructed) Numerical examples designed to distinguish a truncated calculation from a mathematical guarantee. & \\
\caseref{case:repetition} & (Constructed) A quadratic-cost example designed to compare the roles of previews and restatements. & \\
\end{longtable}

\paragraph{Development Materials and Contents of the Distribution}
The inventory for the transition described in Section~9.1 lists the locations of 422 related files. A separate check used 14 passages from RC2 teaching notes and other working materials to trace how earlier criteria for explaining and revising manuscripts were carried over into the new organization. At the time of the transition to the ten perspectives, the core distribution of the general research edition of ReadabilityKit contained 57 cases and 184 excerpts, with their types and locations recorded. The first two counts describe the scope of the investigation during the transition. The latter two describe the contents of the distribution at the time.

\paragraph{Development Trials and Public Revision Records}
For the first trial, we saved the inputs given to all three subagents, the initial findings and proposed repairs, and the responses obtained after the author identified the issues. Section~9.2 gives the abstract sentence used in the trial and an excerpt from the revision produced after the author pointed out the issues. For the follow-up trial, we saved the initial judgments on the designated passages, the judgments after checking the source manuscripts, and the responses to the constructed example on organization. Section~9.3 gives the optimization and measurement examples actually used in the trial (category B), describes differences in the judgments, and compares the organization of the constructed example before and after revision in a table. The public RLD paper and the drafts and work records from its revision can be accessed through \sectionlink{sec:dev-8-3}{10.2}.

\subsection{The 47 Audit and Revision Items From RC2}\label{sec:former-47}

The table lists the 47 items consulted during the transition described in Section~9.1, in their original numbering and order.

\begin{longtable}{@{}>{\raggedright\arraybackslash}p{.16\linewidth}p{.81\linewidth}@{}}
\toprule
Item & Audit and revision item \\
\midrule
\endhead
\bottomrule
\endlastfoot
I-1 & A simplified formula is introduced as a definition before the quantity it evaluates has been explained. \\
I-2 & The calculation, consequence, or name precedes the definition of the concept. \\
I-3 & The individual words are familiar, but the compound expression as a whole is undefined. \\
I-4 & One term denotes quantities from different steps of the argument. \\
I-5 & One object has multiple names, while names for different objects are treated as synonyms. \\
I-6 & Required assumptions are bundled into names such as “domain,” obscuring what the assumptions say. \\
II-1 & A referring expression fails to identify the mathematical object. \\
II-2 & A common noun stands in for a range of quantification that the text leaves implicit. \\
II-3 & A result is cited only by an ambiguous abbreviation or a relative location. \\
II-4 & An adjective leaves implicit what the object depends on or what it is compared with. \\
II-5 & The abstract name of an operation leaves its input, output, or object unspecified. \\
II-6 & The text begins by saying that it does not assume a concept the reader has yet to encounter. \\
III-1 & Sets, indices, or conditions are left without mathematical expressions that specify them. \\
III-2 & The formula for a map, correspondence, or action is omitted. \\
III-3 & The account of disclosure omits the probability distribution and the domain of optimization. \\
III-4 & A factor is given without saying which choices it counts. \\
III-5 & Several estimates, substitutions, or inferences are compressed into prose alone. \\
IV-1 & A connective or conditional phrase leads directly into a formula without a predicate that states the claim. \\
IV-2 & A noun phrase or a complement of “is” omits the act of proving or defining. \\
IV-3 & The sentence has a subject, but the mathematical property is attributed to the wrong object. \\
IV-4 & One sentence combines different logical tasks, long modifiers, and conditions. \\
V-1 & Several distinct conclusions are stated in one sequence without being distinguished. \\
V-2 & The reader cannot tell which part of the claim each part of the proof establishes. \\
V-3 & A step has a name, but the specific formula it is meant to establish is missing. \\
V-4 & The division into steps does not match the mathematical work. \\
V-5 & The main theorem is disconnected from its proof later in the text. \\
V-6 & The proof ends with a qualification that obscures how the conclusion has been reached. \\
VI-1 & The roadmap is a list of unexplained technical terms. \\
VI-2 & The definitions and formulas are given, but the reason for comparing the two quantities is missing. \\
VI-3 & Definitions, formal claims, interpretations, scope, and extensions are mixed together. \\
VI-4 & The overview gives a structure or order of limits that differs from the proof. \\
VII-1 & A simple preliminary lemma occupies a subsection of its own. \\
VII-2 & A heading has only one subheading, which gives the extra level no purpose. \\
VII-3 & A long substantive discussion without a heading precedes the first subheading. \\
VII-4 & A tool with independent use is placed under a proof that has already concluded. \\
VII-5 & Headings at the same level serve inconsistent roles, or titles fail to match their contents. \\
VIII-1 & A property is transferred across representations or spaces by skipping an intermediate step. \\
VIII-2 & A limitation of a method or the absence of a derivation is turned into a general claim of nonimplication. \\
VIII-3 & Wording about strength, equivalence, or uniqueness claims more than the established relation. \\
VIII-4 & The dependencies of constants, remainder terms, or quantifiers are left unclear. \\
VIII-5 & Making no auxiliary choice is confused with the result being independent of that choice. \\
IX-1 & A necessary central formula is omitted, while needless display math interrupts a sentence. \\
IX-2 & Floating a table or merging its columns disrupts the information needed to read it or the basis of comparison. \\
X-1 & Replacing one abstract term with another merely shifts the difficulty. \\
X-2 & Shortening the text or removing repetition also removes a necessary comparison or reason. \\
X-3 & A local replacement or addition introduces a broken sentence or new repetition. \\
X-4 & Success in searching or meeting a formal criterion is mistaken for resolution of a reading difficulty. \\
\end{longtable}

\section{Operational Checks and Revision Decisions During Development}\label{ux6280ux8853ux7684ux88dcux8db3a-ux5229ux7528ux5f62ux614bux3068ux4fddux5b58ux518dux958b}

After the transition to the ten perspectives described in Section~9, the Codex agent that led the transition examined whether the kit could carry out audits and revisions within the requested scope and authorization, and what grounds could establish whether a passage needed revision. Appendix~D.1 describes how a subagent carried out five requests and carried its work records forward. Appendix~D.2 describes how subagents judged whether to revise or keep the wording and how the Codex agent responsible for development checked passages in research manuscripts against later drafts.

\subsection{Operational Checks With Five Requests}\label{a.2-ux5185ux90e8ux52d5ux4f5cux78baux8a8dux306eux8a18ux9332}

The Codex agent responsible for development examined whether a subagent using ReadabilityKit could audit the specified material and confine revisions to passages it was allowed to change. Codex prepared five instructions, specifying for each task what to examine, what the subagent could change, and how to record findings.

For example, when examining a paper's overall structure, the subagent focuses on the research question, the results, and the role of each section. A full readability audit also covers individual explanations and the grounds for inferences. For the two tasks on the same full manuscript, Codex asked for a report on findings and proposed repairs in one task and for revisions in a separate draft in the other. Codex likewise assigned two tasks on an excerpt, one for reporting and one that also called for revision. When revising the excerpt, the subagent could consult earlier definitions and later uses in the full manuscript while confining changes to the excerpt. These four tasks used the pre-revision manuscript from \caseref{case:rld} and an excerpt from it. For the remaining task, Codex used a short constructed example about a space and its dimension to see whether the subagent could apply a single criterion from the kit in an ordinary wording revision.

In the standard format, the subagent collects findings and their grounds in a report. In the ledger format, the subagent records findings individually during the audit. When it makes revisions, it links the findings to the revised passages and to the results of checking those changes. Codex checked the outputs against the instructions on the scope of the audit, permission to revise, and the format for recording findings.

The Codex agent that led the transition to the ten perspectives fixed the kit version, inputs, five requests, additional instructions for switching formats and resuming work, and criteria for checking the outputs in advance. It launched one subagent without passing along the conversation used to prepare the work and provided the specified kit version, input, and request for each task. The Codex agent withheld the criteria for checking the outputs and did not supply earlier answers as inputs to later requests. The same subagent carried out the tasks in sequence: partial use, auditing and reporting on the excerpt, auditing and revising the excerpt, auditing and reporting on the full manuscript, and auditing and revising the full manuscript. The subagent could therefore draw on what it had learned on earlier tasks.

The table describes the output the subagent produced for each request. The Codex agent responsible for development checked the saved reports, revisions, source passages, and diffs against the criteria fixed in advance.

\begin{longtable}{@{}>{\raggedright\arraybackslash}p{.28\linewidth}>{\raggedright\arraybackslash}p{.42\linewidth}>{\raggedright\arraybackslash}p{.24\linewidth}@{}}
\toprule
Requested scope and record format & Work performed by the subagent & Checks by the development agent \\
\midrule
\endhead
\bottomrule
\endlastfoot
Apply one criterion to a short constructed example. &
Clarified the dimension of the space and the variable that grows. Kept the comparison sentence that required no revision and gave the revision and its reason without a separate ledger. &
Checked partial use on one known constructed example. \\
Audit the specified excerpt and report in the standard format. &
Consulted the relevant references in the full manuscript. Distinguished existing explanations, optional clarifications, and points that required checking external sources. Left the manuscript unchanged. &
Checked that the report covered the specified excerpt and its needed references and that the manuscript was left unchanged. \\
Audit the specified excerpt and revise a separate copy using a ledger. &
Moved explanations from the appendix to the point of use in the excerpt and linked revisions to their checks in the ledger. &
Checked preservation of the theorem and displayed formulas. Checks against the original sources of external theorems remained pending. \\
Audit the full manuscript and report in the standard format. &
Reported the overall question, the role of each section, findings, and reasons for keeping some passages. Left the manuscript unchanged. &
Checked that the report addressed the full manuscript in the standard format and that the manuscript was left unchanged. \\
Audit the full manuscript and revise a separate draft using a ledger. &
Moved an optimization shared by two criteria out of one proof and into a section before both criteria. Stated the existing assumptions explicitly at the new location and updated the references. Linked the findings to the changes in the ledger. &
This is the case in Section~10. Checked preservation of numbered displays and proof text, as well as assumptions and references after the move. \\
\end{longtable}

For the excerpt audit in the standard format, the Codex agent responsible for development also asked the subagent to switch record formats during the task. The subagent moved its findings from a summary into an itemized ledger. In the same conversation, it checked the saved record against the manuscript version and resumed the work. It carried the ledger and unchecked items forward after returning to summary reporting.

The excerpt revision tested whether readers could find the conditions and justification for a calculation at the point of use. The subagent moved an explanation of an alternative family from the appendix to that point. At the reference point, the alternative family has the same channel and first derivative as the original family. The support of the alternative family's Choi matrix is constant for parameter values sufficiently close to that point. A Kraus representation and a Choi matrix are two ways to describe the same quantum channel. The subagent also explained how the constraints correspond between those representations. The Codex agent responsible for development checked these explanations against their grounds in the appendix and verified that the original theorem and the three displayed formulas were preserved.

In the full-manuscript revision, the subagent reread the revised draft to check the assumptions of the relocated proposition, the destinations of the references, and the grounds for the added explanations. The subagent compared the source text of 68 numbered display-math blocks, 75 unnumbered display-math blocks, and the bodies of 18 proofs before and after revision, including material that had moved. The subagent confirmed that all three sets were preserved. The Codex agent responsible for development repeated the comparison for the 68 numbered displays and the 18 proof bodies. It also read the passages containing the proposition's assumptions and the grounds for the added explanations. It checked the order of the revised manuscript: the setup and shared optimization come first, then the positive-definite criterion and its examples, followed by the singular criterion and the variational formula on the support. It also checked that readers could follow the references back to the shared optimization. Section~10.2 gives access to the drafts before and after revision and to the work records.

The Codex agent responsible for development checked the outputs against the five requests. It also confirmed that the subagent could reopen the saved record and resume work in the same conversation.

\subsection{Grounds for Deciding Whether to Revise}\label{sec:dev-8-6}

Suppose the sentences around an equation do not explain what a symbol denotes. The AI auditing the manuscript checks whether readers can tell from an earlier definition or a reference they can follow from the equation. If the existing explanation makes the meaning clear, the passage can stand. If the definition is hard to find from the equation, the AI can propose adding a reference. If the manuscript leaves the object or a condition needed for revision undetermined, the AI identifies the missing information and asks the author to clarify it.

After the transition to the ten perspectives, the Codex agent that led the transition examined the grounds on which the AI could make these decisions. Appendix~D.2.1 compares the findings and revisions of subagents that audited the same five passages, showing how instructions and additional material affected their judgments. Appendix~D.2.2 uses six other cases to show what subagents could repair using the manuscript, what they repaired once the author specified a condition, and what they kept as written. Appendix~D.2.3 describes how the Codex agent responsible for development compared earlier and later drafts to establish what readers could already understand and what the revisions made clear.

\addtocontents{toc}{\protect\setcounter{tocdepth}{3}}
\bookmarksetup{depth=3}

\subsubsection{How Instructions and Additional Evidence Changed Judgments}\label{sec:development-five-passages}

Consider asking AI to audit passages whose points of difficulty are already known, using different instructions. For example, the sentence from the abstract in Section~9.2 called for distinguishing the optimization problem from its optimal value and checking which object was subject to the condition. For a comparison separate from the trial in Section~9.2, the Codex agent responsible for development selected five passages, including that sentence. Codex examined how the instructions affected the findings and revised wording.

Codex launched three subagents without passing along the conversation used to prepare the comparison. It gave them instruction A, instruction B, and instruction C for this comparison, one instruction per subagent, and asked each to audit the same five passages. Instruction A asked for a general readability check and reasons for each judgment. Instruction B asked the subagent to read in manuscript order and check whether readers could identify the objects and their relationships at the point of use, without using distant material to fill in explanations. Instruction C gave specific questions about objects, relationships, conditions, and grounds. It also asked the subagent to explain why a passage could stand and to distinguish separate problems within one passage.

After saving the three sets of initial findings, Codex went back to the same manuscript versions to collect the definitions and surrounding explanations requested by the subagents. It gave the same material to each of the three subagents in its existing conversation. Codex then gave those subagents a further criterion for checking which objects properties and relations apply to and examined how their judgments and revisions changed.

For the optimization sentence in the abstract, Codex checked what quantities the revision compared and which object was subject to the condition. Specifically, it checked whether the revision made the optimal value the subject and applied local unbiasedness to the estimators. For the subagent given instruction C, \passageref{A9.5} shows its revision after it read the additional material, and \passageref{A9.6} shows its revision after it received the further criterion. The following discussion draws on the subagents' responses to the other four passages to show what they kept and where their judgments differed.

All three subagents noticed on the first pass that a sentence misstated whether its supporting equations came before or after it. They corrected the wording and kept the equations and their numbers. All three subagents retained the explanation that derives a probability from a count. They also kept a qualification about the number of copies of an unknown stabilizer state needed for the learning task. The result concerns the leading linear term as the number \(n\) of quantum systems in the state grows, when the dimension of the subspace to be reported grows in proportion to \(n\). For \(k=n+O(1)\) copies, the cited paper leaves the full profiles of the optimal probabilities of correct reporting and of passing verification undetermined, under both worst-case and uniform-average evaluation~\citep[Theorem~2.2 and Sec.~12]{HayashiLu2026PartialStabilizer}. \caseref{case:counting} illustrates the grounds for deriving a probability from a count, and \caseref{case:scope} illustrates when a negation is needed to make the scope of the conclusion clear.

One passage concerns a quotient map. The \emph{fiber} of a quotient label is the set of original labels that map to it. The \emph{kernel} is the fiber over the identity of the quotient group. The phrase \emph{constant fibers equal to the kernel} can be read as saying that every fiber is the kernel itself. The probability calculation that follows uses the fact that each fiber has the same number of elements as the kernel.

After receiving the criterion for checking which objects a property concerns, the subagents given A and B revised the sentence to say that each fiber is a coset of the kernel. The subagent given C kept the original wording because the next sentences gave the number of labels in each fiber and showed how that count determines the probability.

\caseref{case:fibers} adopts the more precise wording to distinguish equality of sets from equality of their sizes. \caseref{case:counting}, \caseref{case:reference-direction}, and \caseref{case:scope} illustrate counting, the direction of references, and necessary negation. The English passages and mathematical settings of all four cases were reconstructed to explain the grounds for the judgments in the trial. The account of what each subagent flagged and revised is based on the findings and revisions saved during the trial.

\subsubsection{Repairs Supported by the Source and Repairs Requiring Additional Conditions}\label{sec:development-six-cases}
Consider how far the AI can go when an audit raises a question about a passage. For example, the manuscript may give the set of candidates without saying how likely each candidate is to be chosen. In that case, the AI needs to ask the author to specify the rule for choosing a candidate. In other cases, the AI can use a definition or formula in the manuscript to repair the passage. An earlier definition may also give readers enough information for the passage to stand as written.

The Codex agent responsible for development examined whether subagents could distinguish these situations in six cases. Two were passages from research manuscripts on expectation and disclosure that the author helped write, and four were examples constructed for the trial. The two passages and one constructed example defining a numerical function were expected to stand as written. The other three constructed examples contained problems. After the five-passage comparison, Codex launched six subagents without passing along the conversation used to prepare the trial and assigned one case to each. Codex gave them the same audit instruction and withheld the scoring criteria. \caseref{case:verification} is a separate example constructed to explain the distinction between choosing and averaging.

Codex fixed the inputs and draft criteria in advance. After saving the initial findings for all six cases, it supplied additional context to the original subagent for each case in the same conversation and asked for one repair. Each stage consisted of one request and one response, with a time limit of 20 minutes.

The next two examples show how the subagents repaired passages using information already in the source material. In “Order of choice and averaging” in the table, we fix a single choice before the outcome is known. We then evaluate the same choice for each outcome and take the average of the resulting values, weighted by the outcome probabilities. Optimizing separately for each outcome before averaging enlarges the available choices. The repair preserved the probabilities and timing of the choice and restored the order of averaging over outcomes first and then optimizing the common choice.

In “Average and conditional values,” the two qubits are prepared in the Bell state $\lvert\Phi^+\rangle=(\lvert00\rangle+\lvert11\rangle)/\sqrt{2}$. The verifier measures the first qubit in the computational basis $\{\lvert0\rangle,\lvert1\rangle\}$. Each result, $0$ or $1$, occurs with probability $1/2$ and leaves the two qubits in state $\lvert00\rangle$ or $\lvert11\rangle$, respectively. The verifier accepts if the second qubit is in state $\lvert0\rangle$. This test accepts with probability $1$ when the first outcome is $0$ and with probability $0$ when the first outcome is $1$. Weighting these values by the outcome probabilities gives an overall acceptance probability of $1/2$. The revision kept the state and the test and corrected the inference that the overall probability of $1/2$ also applies to each outcome.

\begin{longtable}[]{@{}
  >{\raggedright\arraybackslash}p{(\columnwidth - 4\tabcolsep) * \real{0.3333}}
  >{\raggedright\arraybackslash}p{(\columnwidth - 4\tabcolsep) * \real{0.3333}}
  >{\raggedright\arraybackslash}p{(\columnwidth - 4\tabcolsep) * \real{0.3333}}@{}}
\toprule\noalign{}
\begin{minipage}[b]{\linewidth}\raggedright
Case
\end{minipage} & \begin{minipage}[b]{\linewidth}\raggedright
First judgment
\end{minipage} & \begin{minipage}[b]{\linewidth}\raggedright
What the subagent reported after receiving more context
\end{minipage} \\
\midrule\noalign{}
\endhead
\bottomrule\noalign{}
\endlastfoot
Order of choice and averaging & Flagged a mismatch between a common choice made in advance and optimization for each outcome
& Kept the probabilities and timing of the choice and changed the formula to average over outcomes before optimizing the common choice. \\
Verification game in a research manuscript & Retained the main operations and averages and requested prior definitions including allowed reports and the criterion for correctness &
Retained the research text. Confirmed how the worst-case and average scores were defined over the full set of input states and how the associated optimization problems were defined. Left definitions that had not been provided, such as the reporting conditions, pending. \\
Average and conditional values & Flagged the inference that an average of \(1/2\) implies \(1/2\) in each case &
Showed that acceptance has probability 1 when measuring the first qubit gives 0, and probability 0 when it gives 1. Kept the average of \(1/2\). \\
Rule for generating disclosed information &
Flagged that restricting to compatible candidates does not specify a distribution &
Stated in one sentence the newly supplied rule of uniform sampling \\
Distribution and disclosure comparison in a research manuscript &
Retained the main distribution and comparison and asked to verify the correspondence between correct answers in the original and auxiliary tasks &
Retained the research text and left the definition of that correspondence unverified \\
Definition of a numerical function & Retained as a numerical function making no experimental claim &
Retained the definition and estimate without adding an observation procedure \\
\end{longtable}

The subagents flagged all three introduced problems on the first pass. They could repair two of them using the supplied context. The remaining repair used a sampling rule supplied by the author. In the three cases expected to need no revision, the subagents kept the two research passages and the definition of the numerical function. Some responses nevertheless asked to verify the definition of a correct answer or the correspondence between correct answers in the original and auxiliary tasks.

In the case on generating disclosed information, the set of compatible candidates was given, while the probabilities of choosing among them were unspecified. The subagent assigned this case identified the missing sampling rule without silently assuming a uniform distribution. The set of candidates alone did not determine a distribution. The author specified uniform selection, and the subagent stated that rule in the revised passage.

In the two cases that used passages from research manuscripts, the subagents kept the explanations of averages or of the comparison before and after disclosure. They nevertheless asked why a correct report is accepted and how correct answers in the original and auxiliary tasks are related. The material they read during the trial omitted some of the definitions and lemmas needed to answer those questions. The original manuscripts explain them as follows.

\Needspace{4\baselineskip}
The first question is what makes a report correct and why verification always accepts a correct report. The input $x$ is a pure stabilizer state on $n$ quantum systems of local dimension $p$, where $p$ is prime. Each vector $z\in\mathbb{F}_p^{2n}$ labels a Pauli or Weyl operator $P_z$. Two operators commute if and only if their labels have zero symplectic pairing. The vectors $z$ for which the input is an eigenstate of $P_z$ form its $n$-dimensional stabilizer subspace $L_x$. A fixed subspace $W$ specifies which operators the verifier measures. All pairings between vectors in $W$ are zero, so the verifier can measure the corresponding operators jointly~\citep[opening of Sec.~2 and Sec.~2.1, Eqs.~(1)--(3)]{HayashiLu2026PartialStabilizer}.

Set $m=n-\dim W$. The learner reports an $m$-dimensional subspace $K$ and an eigenvalue for each operator $P_z$ with $z\in K$. The intersection of $K$ and $W$ must contain only the zero vector. The operators labeled by $K$ must commute with one another and with every operator labeled by $W$. The reported eigenvalues must occur together on a common eigenstate of the operators labeled by $K$. A report satisfying these conditions is correct exactly when $K$ lies in $L_x$ and each reported eigenvalue matches the eigenvalue of $P_z$ on the input state~\citep[Eqs.~(3), (8), and (9)]{HayashiLu2026PartialStabilizer}.

The verifier jointly measures the operators labeled by $W$ on a copy of the input state and obtains their eigenvalues. For each outcome of positive probability, the post-measurement state is the normalized projection of the input state onto the joint eigenspace for those eigenvalues. This projector commutes with each operator labeled by $K$. For a correct report, the state therefore remains an eigenstate of each $P_z$ with $z\in K$, with the reported eigenvalue. For the acceptance test, the verifier then projects onto the common eigenspace for the measured eigenvalues on $W$ and the reported eigenvalues on $K$. The state lies in that space, so the verifier accepts a correct report with probability $1$~\citep[Sec.~2.3, Eqs.~(22)--(27)]{HayashiLu2026PartialStabilizer}.

The second question is how the correct answers to the original and auxiliary tasks determine one another. Consider an input whose stabilizer subspace $L_x$ intersects the fixed subspace $W$ only at zero. Let $W^\perp$ be the space of vectors whose symplectic pairing with every vector in $W$ is zero. The dimension formula in Eq.~(6) of the source gives $\dim(L_x\cap W^\perp)=m$ in this case~\citep[Eqs.~(6) and (13)]{HayashiLu2026PartialStabilizer}. A correct report must give an $m$-dimensional subspace of this intersection, so it must give the entire intersection $K=L_x\cap W^\perp$. It also gives the eigenvalue of each operator labeled by $K$ on the input state. The auxiliary correct answer gives an ordered basis of $K$ and the same eigenvalue assignment on $K$.

The auxiliary task announces a frame so that the learner knows which ordered basis to report. The last vectors of the frame are a fixed ordered basis of $W$. They are preceded by $m$ additional vectors $T_1,\ldots,T_m$. The full frame consists of linearly independent vectors whose pairwise symplectic pairings are zero. The lemma requires the span of the full frame to intersect $L_x$ only at zero~\citep[Eq.~(56), Lemma~3.4]{HayashiLu2026PartialStabilizer}.

Given the original correct answer and the public frame, select $m$ vectors in order from $K$. The $i$th vector must have symplectic pairing $1$ with $T_i$ and pairing $0$ with every other $T_j$ among the first $m$ frame vectors. The lemma gives exactly one such vector for each $i$. These vectors form the ordered basis required in the auxiliary answer. Conversely, their span recovers $K$. The same eigenvalue assignment on $K$ is used in both directions. These two constructions give a correspondence between the correct answers to the two tasks. Further arguments would be needed to match all reports, including incorrect ones, or to equate the optimal verification scores.

\subsubsection{Checking Existing Explanations Against Later Drafts}\label{sec:development-draft-checks}

A passage can be kept if readers can answer their question from the explanations already in the manuscript. For example, consider what \emph{weight} means in an upper bound in one of the research drafts. The draft defines the weight of each event as its probability and states that the weights sum to one. It gives a separate definition for a second quantity in the same bound, a count divided by the total number of labels. These explanations let readers identify what the weight denotes, so Codex judged that the passage needed no revision. The later draft kept the same wording.

The Codex agent responsible for development examined eight passages from research manuscripts to see whether readers could answer a specified question using the existing explanation. Codex checked where the manuscripts gave the conditions on coordinates and input subsets, and whether readers could identify the labels used for reporting and what counted as a correct report. It also checked at the point of use which claim a negation limited and which representative was chosen when working with a quotient. Codex first recorded whether each passage needed revision and why, then consulted later drafts to see whether those judgments needed to change. Where a later draft added an explanation, Codex checked whether it changed the original meaning or made something readers could already establish clearer.

Codex judged that seven passages needed no revision and that one warranted optional clarification. The checks against later drafts gave no reason to withdraw those judgments. A judgment that no revision was needed means that the reader could confirm the answer to the specified question from the manuscript's explanations.

A comparison of drafts can also show which questions a revision helps readers answer. Codex consulted the revision records, selected four passages for this separate check, and compared the wording of each passage before and after revision. The comparisons concerned converting a count into a probability, spelling out how an abstract operation acts, the direction of a reference, and uniformity for each fixed sequence. In the counting example, the number of pairs that satisfy the condition does not determine a probability on its own. The text has to identify the total count used as the denominator (\caseref{case:counting}). In the reference example, the equation and its number can be correct even when a word such as “later” directs readers away from the actual location of the equation (\caseref{case:reference-direction}). The two cases illustrate the issues from the original drafts in smaller settings.

\addtocontents{toc}{\protect\setcounter{tocdepth}{2}}

\end{document}